\documentclass[11pt,reqno]{amsart}
\usepackage[T1]{fontenc}
\usepackage{lmodern}
\usepackage{amsmath,amssymb,mathtools,mathrsfs}
\usepackage[a4paper,margin=28mm]{geometry}
\usepackage{microtype}
\usepackage{etoolbox}
\usepackage{tikz}
\usepackage{hyperref}
\usepackage{amsrefs}
\hypersetup{hidelinks,pdftitle={Boundary concentration for the nonlocal Neumann Schrodinger equation},pdfauthor={????}}
\numberwithin{equation}{section}
\mathtoolsset{showonlyrefs}
\newtheorem{theorem}{Theorem}[section]
\newtheorem{lemma}[theorem]{Lemma}
\newtheorem{proposition}[theorem]{Proposition}
\newtheorem{corollary}[theorem]{Corollary}
\theoremstyle{definition}
\newtheorem{definition}[theorem]{Definition}
\theoremstyle{remark}

\newcommand{\R}{\mathbb R}
\newcommand{\XX}{\mathcal X}
\newcommand{\EE}{\mathcal E}
\newcommand{\eps}{\varepsilon}
\newcommand{\ind}{\mathbf 1}
\newcommand{\Span}{\operatorname{span}}
\newcommand{\Tr}{\operatorname{tr}}
\newcommand{\NN}{\mathcal N}
\newcounter{articleproof}
\AtBeginEnvironment{proof}{\stepcounter{articleproof}\edef\articleprooflabel{audit:proof:\thearticleproof:start}\expandafter\label\expandafter{\articleprooflabel}}
\AtEndEnvironment{proof}{\edef\articleprooflabel{audit:proof:\thearticleproof:end}\expandafter\label\expandafter{\articleprooflabel}}
\title[Boundary concentration for a nonlocal Neumann equation]{Boundary concentration \\
for the nonlocal Neumann Schr\"odinger equation\\
in a weakly nonlocal regime}
\author{Serena Dipierro}
\author{Enrico Valdinoci}

\address{Department of Mathematics and Statistics\\
	University of Western Australia,\\
	35 Stirling Highway, WA 6009 Crawley, Australia}
	\email{\href{mailto:serena.dipierro@uwa.edu.au}{serena.dipierro@uwa.edu.au},
	\href{mailto:enrico.valdinoci@uwa.edu.au}{enrico.valdinoci@uwa.edu.au}}

\thanks{This work has been supported by the Australian Future Fellowship FT230100333 {\em New
perspectives on nonlocal equations} and by the Australian Laureate Fellowship FL190100081
{\em Minimal surfaces, free boundaries and partial differential equations}.}
\date{}
\begin{document}

\begin{abstract}
We construct positive solutions of a fractional Schr\"odinger equation
on a bounded smooth domain. These solutions satisfy a homogeneous nonlocal
Neumann condition and concentrate at the boundary. 

For each fractional order sufficiently
close to~$1$ and each strict local maximum or minimum of the boundary mean
curvature, we find a family of solutions concentrating at that point as the perturbation
parameter tends to zero. 

The proof relies on the expansion of
the energy of a half-space
ground state placed near a point of the boundary.
\end{abstract}

\maketitle

\section{Introduction}\label{sec:introduction}

\subsection{State of the art and goal of this paper}
We study positive solutions of a fractional Schr\"odinger equation that
concentrate near the boundary of a domain as the diffusion coefficient
tends to zero, also identifying which boundary concentration points can occur.

For the case of the classical Laplacian, this problem
has a long tradition, dating back
to the celebrated works of Ni and Takagi~\cite{NiTakagi1991,NiTakagi1993}, who showed that, for
small diffusion, a least-energy solution attains its maximum on the boundary
and concentrates near a maximum of the mean curvature,
and of
Del Pino, Felmer and Wei~\cite{delPinoFelmerWei1999},
who constructed solutions concentrating at prescribed curvature
extrema, including degenerate ones.

The case of the fractional Laplacian, instead,
has remained completely open so far, due
to the intrinsic difficulties
provided by the corresponding Neumann condition~\cite{DRV2017}.
Indeed, while the concentration of
the fractional Schr\"odinger equation has been established both
in the whole space (see~\cite{DavilaDelPinoWei2014}) and in bounded domains with Dirichlet data
(see~\cite{DavilaDelPinoDipierroValdinoci2015}), very little about concentration phenomena
was known for the Neumann case
(see however~\cite{Chen2018} for the construction of small energy solutions and~\cite{GandalTyagi2025} for the proof that a least-energy solution attains a maximum on the boundary
when the diffusion coefficient is small). 

The goal of this paper is to fill this gap in the existing literature.
Specifically, here we construct concentrating solutions near every strict local maximum or minimum of
the boundary mean curvature when the fractional order is close to~$1$.

We recall that the study of fractional equations in quantum
mechanics has a long-standing tradition.
The conceptual interplay between relativistic quantum mechanics and fractional differential operators dates back to Dirac's 1928 formulation of the relativistic wave equation for the electron~\cite{DIRAC},
and the case of nonlocal Schr\"odinger equations was discussed in detail in~\cite{Laskin2000Levy,Laskin2002}.

The nonlocal Neumann derivative has also a solid probabilistic
interpretation (see~\cite{DRV2017, MR4245573, BogdanFafulaSztonyk2025})
and models confinement under the
stochastic process associated to the nonlocal diffusion operator
(see~\cite{DipierroValdinoci2021}).

The proof that we present here will rely on the recent results
by María Medina and the authors~\cite{DMV2026}, where the uniqueness and nondegeneracy of the fractional ground state in a halfspace with Neumann conditions are proved when the fractional order is sufficiently close to~$1$. This, in turn, leverages recent general results
on the regularity theory of fractional equations with Neumann data
recently developed by Alessandro
Audrito, Juan-Carlos Felipe-Navarro, Xavier Ros-Oton, 
Marvin Weidner, and the authors
(see~\cite{AudritoFelipeNavarroRosOton2023,DipierroRosOtonValdinociWeidner2025}).

The strategy of the proof presented here borrows some ideas
from the classical case, including placing a rescaled half-space ground state near the boundary, solving the equation orthogonally to its tangential translation modes, and locating critical points of the reduced energy.

Yet, many technical and conceptual modifications are needed
to address the fractional case. Indeed, the nonlocal Neumann condition determines the solution on the whole complement of the domain. A cutoff or a boundary coordinate change therefore modifies interactions across the boundary, and the algebraic decay of the profile requires control of distant pairs of points. All these contributions
need to be estimated 
uniformly in the concentration point before expanding the reduced energy, and the methods used thus rely on bespoke arguments
to account for long-range interactions.

We now dive into the mathematical formulation of the problem under consideration.

\subsection{The Neumann problem}
Let $\Omega\subset\R^n$ be a bounded domain\footnote{Here, by
domain, we mean an open subset of~$\R^n$. In this setting,
a domain does not need to be necessarily connected.
The reason for assuming the domain to be $C^4$
is explained in footnote~\ref{SPIEJSD}.}
of class~$C^4$, with $n\geq3$.
Let also~$p\in\left(1,(n+2)/(n-2)\right)$ be a subcritical exponent for the classical problem
and~$s\in(0,1)$ be a fractional exponent sufficiently close to
one (in particular, $p$ is also subcritical for the nonlocal problem,
namely~$p<(n+2s)/(n-2s)$). 

We consider the fractional Laplacian operator, defined, as customary,
for $v\in C_c^\infty(\R^n)$, as
\begin{equation}\label{eq:article-fractional-laplacian}
 (-\Delta)^s v(x):= c_{n,s}\lim_{\delta\searrow0}
 \int_{\R^n\setminus B_\delta(x)}
       \frac{v(x)-v(y)}{|x-y|^{n+2s}}\,d y ,
\end{equation}
where  \begin{equation}\label{eq:article-fractional-laplacian2}
c_{n,s}:= \frac{\displaystyle 4^s\Gamma\left(\frac{n}2+s\right)}{
\displaystyle \pi^{\frac{n}2}|\Gamma(-s)|}.
\end{equation}

For an open set $D$ and $z\in\R^n\setminus\overline D$, the nonlocal
Neumann derivative of~\cite{DRV2017} is
\begin{equation*}
 \NN_s^D v(z):= c_{n,s}\int_D\frac{v(z)-v(y)}{|z-y|^{n+2s}}\,d y .
\end{equation*}
Given a small parameter~$\eps>0$
(corresponding to a rescaled Planck constant in the semiclassical interpretation, with~$\eps^{2s}$ measuring the diffusion strength, see~\cite{Laskin2002}), we seek positive solutions of
\begin{equation}\label{eq:article-model}
 \begin{cases}
  \eps^{2s}(-\Delta)^s u+u=u^p &\text{in }\Omega,\\
  \NN_s^\Omega u=0 &\text{in }\R^n\setminus\overline\Omega .
 \end{cases}
\end{equation}

For the weak formulation of the problem, it is useful to consider the
``cross domain'' $Q_D$ in the product space in which
at least one point of each pair belongs
to $D$, namely
\begin{equation}\label{eq:article-kernel}
 Q_D:= \R^{2n}\setminus(D^c\times D^c),
\end{equation}
where~$D^c:= \R^n\setminus D$.

Let also
$\XX_s(D)$ be the space of measurable functions $u$ on $\R^n$ for which
\begin{equation}\label{eq:article-space}
 \|u\|_{s,D}:= \left(\frac{c_{n,s}}2\iint_{Q_D}
       \frac{|u(x)-u(y)|^2}{|x-y|^{n+2s}}\,d x\,d y+\int_Du^2\,d x\right)^{\frac12}<+\infty .
\end{equation}
In this setting, a positive weak solution of~\eqref{eq:article-model} is a function
$u\in\XX_s(\Omega)$ that is positive on $\R^n$ and
satisfies, for every $\varphi\in\XX_s(\Omega)$,
\begin{equation}\label{eq:article-weak}
 \frac{c_{n,s}\eps^{2s}}2\iint_{Q_\Omega}
 \frac{(u(x)-u(y))(\varphi(x)-\varphi(y))}{|x-y|^{n+2s}}\,d x\,d y
 +\int_\Omega (u-|u|^{p-1}u)\varphi\,d x=0 .
\end{equation}

We also consider the energy functional associated to the problem, namely
\begin{equation}\label{eq:article-energy}
 \EE_{\eps,D}(u):= \frac{c_{n,s}\eps^{2s}}4\iint_{Q_D}
       \frac{|u(x)-u(y)|^2}{|x-y|^{n+2s}}\,d x\,d y+\int_D 
       \frac{u^2(x)}2-\frac{|u(x)|^{p+1}}{p+1}
       \,d x .
\end{equation}
In particular, positive weak solutions of~\eqref{eq:article-model} are, equivalently, positive
critical points of~$\EE_{\eps,\Omega}$.

\subsection{Concentration at a boundary point}
To understand concentration phenomena at boundary point,
it is useful to observe that,
near a boundary point, rescaling the domain by $1/\eps$ leads to a
half-space. In this spirit, the limit case of the problem considered in this paper is intrinsically related to
the results in~\cite[Theorems~1.2--1.5]{DMV2026} about the Neumann problem
set in half-space
$$\R^n_+:= \{x=(x',x_n)\in\R^n:x_n>0\}.$$ 
In particular, \cite[Theorem~1.4]{DMV2026} 
establishes the existence of a positive minimizer~$w_s$ for
\begin{equation*}
 \nu_s:= \inf\Big\{\|w\|_{s,\R^n_+}^2:
       w\in\XX_s(\R^n_+),\ \|w\|_{L^{p+1}(\R^n_+)}=1\Big\}.
\end{equation*}
Moreover, by~\cite[formula~(1.6)]{DMV2026}, we may take~$w_s$ radial in~$x'$ for each~$x_n>0$. 

Setting
\begin{equation}\label{eq:article-profile}
 U_s:= \nu_s^{\frac{1}{p-1}}w_s ,
\end{equation}
we have that~$U_s$ is a ground state of the problem
\begin{equation}\label{eq:fc:profile-amplitude}
 \begin{cases}
 (-\Delta)^sU_s+U_s=U_s^p &\text{in }\R^n_+,\\
 \NN_s^{\R^n_+}U_s=0 &\text{in }\R^n\setminus\overline{\R^n_+}.
 \end{cases}
\end{equation}
In this setting, the function $U_s$ is thereby
useful to specify the limiting profile in the boundary concentration phenomena.

To this end,
in this paper we will suppose that
the positive half-space ground state~$U_s$
is nondegenerate, in the sense that
\begin{equation}\label{ass:nondegeneracy}
\begin{split}
 &\left\{v\in\XX_s(\R^n_+):
 \begin{array}{ll}
 (-\Delta)^s v+v=pU_s^{p-1}v&\text{in }\R^n_+,\\
 \NN_s^{\R^n_+}v=0&\text{in }\R^n\setminus\overline{\R^n_+}
 \end{array}\right\}\\
 &\qquad=\Span\{\partial_{x_1}U_s,\ldots,\partial_{x_{n-1}}U_s\},
\end{split}
\end{equation}
where the equations are understood in the weak sense
(and when~$s$ is sufficiently close to~$1$,
the nondegeneracy of~$U_s$ is guaranteed by~\cite[Theorem~1.2]{DMV2026}).

We now introduce the notion of boundary concentration point.
For this, let $q\in\partial\Omega$. After translation and rotation, we can suppose that~$q=0$,
the outward unit normal at~$q$ is~$-e_n$, and~$\Omega$ lies locally
above a graph. More precisely, we suppose that
for some~$\delta>0$ there exists a function~$h_q$ with~$h_q(0)=0$ and~$Dh_q(0)=0$ such that, in these coordinates,
\begin{equation}\label{eq:article-graphs}
 \Omega\cap B_\delta=\{x\in B_\delta:x_n>h_q(x')\}.
\end{equation}
Let also
\begin{equation}\label{eq:defpsiq}
 \Psi_q(z',z_n):= (z',h_q(z')+z_n)
\end{equation}
and notice that~$\Psi_q$ maps the upper half-space~$\R^n_+$ locally into~$\Omega$ and that~$\Psi_q(0)=0=q$.

Our convention for the mean curvature\footnote{We point out that a~$C^2$ boundary would suffice to define~$H$ \label{SPIEJSD}
in the classical sense, but in this paper we assume~$\Omega$ to be~$C^4$ because we also differentiate the boundary geodesic
coordinates with respect to both the center $q$ and the tangential
variable in Section~\ref{sec:center-dependence}.} is
\begin{equation}\label{eq:article-curvature}
 H(q):= \frac{\Tr D^2h_q(0)}{n-1},
\end{equation}
so a ball has positive curvature.


\begin{definition}\label{def:article-concentration}
A family $u_\eps$ of positive solutions of~\eqref{eq:article-model}
\emph{concentrates at} $q_0\in\partial\Omega$ if there exist points
$q_\eps\in\partial\Omega$ tending to $q_0$ as $\eps\searrow0$, such that
\begin{equation}\label{eq:article-concentration}
 \lim_{\eps\searrow0}
 \left(\|u_\eps(\Psi_{q_\eps}(\eps\cdot))-U_s\|_{H^s(B_R\cap\R^n_+)}
      +\|u_\eps(\Psi_{q_\eps}(\eps \cdot))-U_s\|_{L^{p+1}(B_R\cap\R^n_+)}\right)=0 ,
\end{equation} for every~$R>0$, and
\begin{equation}\label{eq:article-mass}
 \lim_{\eps\searrow0}\frac1{\eps^{n}}\int_\Omega u_\eps^{p+1}(x)\,d x
       =\int_{\R^n_+} U_s^{p+1}(y)\,d y .
\end{equation}
\end{definition}

We observe that,
by~\eqref{eq:article-concentration}
and~\eqref{eq:article-mass}, the proportion of
$\int_\Omega u_\eps^{p+1}\,d x$ outside any neighborhood of $q_0$ tends to
zero. Equivalently, we have weak convergence of probability measures
\begin{equation}\label{eq:article-measure}
 \frac{u_\eps^{p+1}\ind_\Omega\,d x}{\int_\Omega u_\eps^{p+1}\,d x}
       \rightharpoonup\delta_{q_0},
\end{equation} where we use the notation
$$ \ind_\Omega(x):=\begin{cases}1&{\mbox{ if }}x\in\Omega,\\
0&{\mbox{ if }}x\in\R^n\setminus\Omega
.\end{cases}$$

In this notation, we can now state the main contributions of this work:

\begin{theorem}[Existence and boundary concentration]\label{thm:boundary-existence}
Let $s\in(0,1)$ and $p\in\big(1,\frac{n+2s}{n-2s}\big)$.
Suppose that assumption~\eqref{ass:nondegeneracy} holds.

Then there exists a family of positive weak solutions $u_\eps$
of~\eqref{eq:article-model} for all sufficiently small~$\eps>0$.

Every sequence $\eps_j\searrow0$ has a subsequence along which these
solutions concentrate at a point of $\partial\Omega$, with profile $U_s$.
\end{theorem}

\begin{theorem}[Concentration at curvature extrema]\label{thm:curvature-selection}
Let $s\in\big(\frac12,1\big)$ and $p\in\big(1,\frac{n+2s}{n-2s}\big)$.
Suppose that assumption~\eqref{ass:nondegeneracy} holds. 

Let
\begin{equation}\label{eq:intro-curvature-coefficient}
 a_s:=\frac{c_{n,s}(n+2s)}8\iint_{Q_{\R^n_+}}
 (U_s(x)-U_s(y))^2
 \frac{(x_n-y_n)(|x'|^2-|y'|^2)}{|x-y|^{n+2s+2}}\,d x\,d y,
\end{equation}
and assume that \begin{equation}\label{ASSasnewzero}
a_s\ne0.\end{equation}

Let $q_0\in\partial\Omega$ be a strict local maximum or minimum of $H$.

Then, for every sufficiently small~$\eps>0$, there exists a positive
weak solution~$u_\eps$ of~\eqref{eq:article-model} such that the family~$u_\eps$ concentrates at~$q_0$ as~$\eps\searrow0$.
\end{theorem}

Regarding the assumptions of these results, first,
as mentioned after~\eqref{ass:nondegeneracy},
in light of~\cite[Theorem~1.2]{DMV2026}, we know\footnote{Interestingly,
uniqueness of the ground state up to tangential translations also holds
when~$s$ is close to~$1$, thanks to~\cite[Theorem~1.3]{DMV2026}, but we
do not need to take this as an assumption in this paper.}
that there exists
$s_*=s_*(n,p)\in(0,1)$ such that assumption~\eqref{ass:nondegeneracy}
holds for $s\in(s_*,1)$. In a future project, we plan to investigate
the possible validity of~\eqref{ass:nondegeneracy}
for other values of~$s$.

We will also see in
Proposition~\ref{prop:positive-coefficient} that $a_s>0$ for all $s$
sufficiently close to~$1$. Thus both Theorems~\ref{thm:boundary-existence} and~\ref{thm:curvature-selection}
apply, in particular, so long as~$s$ is sufficiently close to~$1$.

We also observe that the natural restriction of fractional exponents in
Theorems~\ref{thm:boundary-existence} and~\ref{thm:curvature-selection} is different, namely~$s\in(0,1)$ for
Theorem~\ref{thm:boundary-existence} and~$s\in\big(\frac12,1\big)$ for Theorem~\ref{thm:curvature-selection}, in view of the different expansion of the energy
functional when~$s\in\big(0,\frac12\big)$ (in which case,
the classical mean curvature is expected to be replaced by a
nonlocal counterpart).

We also remark that Theorem~\ref{thm:curvature-selection}
requires that~$a_s\ne0$, but not necessarily that~$a_s>0$.
This is consistent with the fact that
if $a_s<0$, Theorem~\ref{thm:curvature-selection} can be applied
with $-f_\eps$ and $-a_s$ in place of $f_\eps$ and $a_s$
(and notice that the critical points of $f_\eps$ and $-f_\eps$ coincide).

In this regard, it is an interesting {\em open problem} to assess whether or not condition~\eqref{ASSasnewzero} holds true for all values of~$s\in\big(\frac12,1\big)$. We refer to Appendix~\ref{app:numerical-curvature} for some exploratory numerics related to this question.

We also stress that Theorem~\ref{thm:curvature-selection} also comprises the case
in which the Hessian of the curvature~$H$ on the tangent space at~$q_0$ is degenerate, namely it may have a zero eigenvalue. Still, we are able to construct concentrating solutions at these points,
since strict maximality or minimality suffices.

\subsection{The case of the half-space} We now briefly discuss
the concentration phenomenon in the case of the half-space,
which serves as a model problem for the case of bounded domains.
In fact, this situation is much simpler since the curvature does not play any role and
we do not need to perform any ``stretching'' of the boundary. 

As a matter of fact, we have that
tangential translations preserve the half-space and the Neumann condition.
Thus every point of the flat boundary can serve as the concentration
point of a rescaled ground state. 

For $n\ge3$, by~\cite[equation~(4.1)]{DMV2026}, there exists~$t_s\ge0$ such that the ground state
in~\eqref{eq:article-profile} satisfies
\begin{equation*}
 U_s(t_s e_n)=\max_{\overline{\R^n_+}}U_s .
\end{equation*}

For this case, concentration is a simple matter of 
rescaling a given ground state. We recall explicitly this situation for later comparison:

\begin{theorem}[Concentration in the half-space]\label{thm:flat-concentration}
Let $U\in\XX_s(\R^n_+)$ be a positive weak solution of
\eqref{eq:fc:profile-amplitude} with 
\begin{equation}\label{gewwfgtieu564788fgdjkdjk}
\int_{\R^n_+} U^{p+1}(y)\,d y<+\infty.\end{equation}
For every $q\in\partial\R^n_+$ and~$\eps>0$, define, for every~$x\in \R^n$,
\begin{equation*}
 u_{\eps,q}(x):= U\!\left(\frac{x-q}{\eps}\right).
\end{equation*}
Then $u_{\eps,q}$ is a positive weak solution of
\begin{equation}\label{cbnwqri3uty2i34567DFGHNvhjew}
 \begin{cases}
  \eps^{2s}(-\Delta)^s u+u=u^p &\text{in }\R^n_+,\\
  \NN_s^{\R^n_+} u=0 &\text{in }\R^n\setminus\overline{\R^n_+} ,
 \end{cases}
\end{equation}
and, for every $r>0$,
\begin{equation*}
 \lim_{\eps\searrow0}
 \frac{\displaystyle\int_{\R^n_+\cap B_r(q)}u_{\eps,q}^{p+1}(x)\,d x}
      {\displaystyle\int_{\R^n_+}u_{\eps,q}^{p+1}(x)\,d x}=1 .
\end{equation*}
\end{theorem}

We point out that if~$U$ in Theorem~\ref{thm:flat-concentration} attains its maximum in~$\overline{\R^n_+}$ at~$t e_n$ for some~$t\ge0$, then~$u_{\eps,q}$ attains its maximum in~$\overline{\R^n_+}$ at~$q+\eps t e_n$, and its nearest boundary point is~$q$ for every~$\eps>0$.

\begin{figure}[htb]
\centering
\begin{tikzpicture}[font=\small, line cap=round, line join=round]
  \foreach \offset/\rad/\peak/\scaleLabel/\radiusLabel in
      {0/1.60/.82/{\eps}/{\eps R},6.25/.80/.41/{\frac{\eps}{2}}/{\frac{\eps R}{2}}}{
    \begin{scope}[xshift=\offset cm]
      \node at (0,2.00) {Scale $\scaleLabel$};
      \fill[teal!15] (-\rad,0) arc[start angle=180,end angle=0,radius=\rad] -- cycle;
      \draw[teal!65!black,densely dashed] (-\rad,0)
        arc[start angle=180,end angle=0,radius=\rad];
      \draw[black!80,line width=.7pt] (-2.55,0) -- (2.55,0);
      \draw[black!65,dashed] (0,0) -- (0,\peak);
      \fill (0,\peak) circle[radius=2pt];
      \draw[fill=white,line width=.8pt] (0,0) circle[radius=2pt];
      \node[below left] at (0,0) {$q$};
      \draw[black!60,|<->|] (0,-.46) -- (\rad,-.46);
      \node[below] at (.5*\rad,-.46) {$\radiusLabel$};
    \end{scope}
  }
\end{tikzpicture}
\caption{A normal section of the half-space at two scales. 
The solid dot marks a maximum, at height~$\eps t_s$ on the left and~$\eps t_s/2$ on the right. When~$t_s=0$, the dot coincides with the
boundary point~$q$ in both pictures.}\label{fig:flat-concentration}
\end{figure}
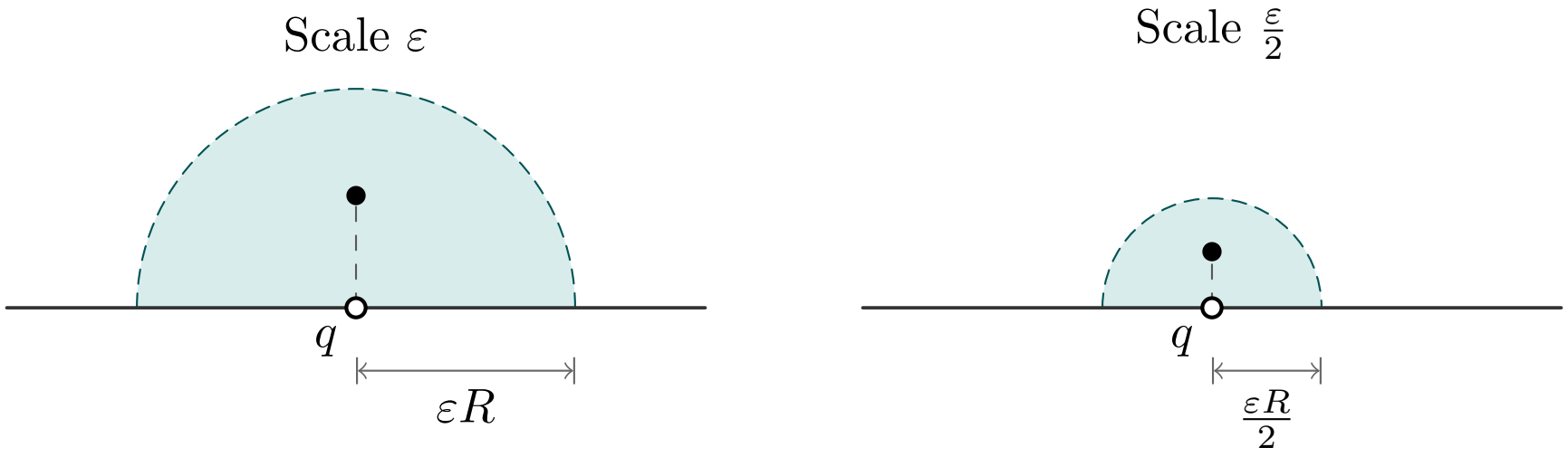

Now let~$U:=U_s$ and recall that
it attains its maximum in~$\overline{\R^n_+}$ at~$t_s e_n$.
Thus, if $t_s>0$, then~$u_{\eps,q}$
has an interior maximum at distance~$\eps t_s$ from the boundary. If instead~$t_s=0$, then~$u_{\eps,q}$ has a boundary maximum at~$q$.
In both cases the rescaled solutions concentrate at~$q$ with profile~$U_s$
in the sense of Definition~\ref{def:article-concentration}.
Figure~\ref{fig:flat-concentration} illustrates the first possibility.

We stress that Theorem~\ref{thm:flat-concentration}
obtains the concentrating solutions by an exact rescaling of an existing solution.
Thus, there is no need to add corrections to make the starting ansatz an exact solution, and accordingly there is no need to invert the
linearized operator. The half-space argument therefore works even for a degenerate solution~$U$, provided the stated existence and integrability assumptions hold.

For a curved bounded domain, instead, the rescaled profile only approximately solves the equation
and our construction uses nondegeneracy, modulo tangential translations, to solve for the correction, as we now further clarify.

\subsection{Concentration on a curved boundary}
\begin{figure}[htb]
\centering
\begin{tikzpicture}[font=\small, line cap=round, line join=round]
  \coordinate (qzero) at (0,0);
  \coordinate (qe) at ({3.25*cos(65)},{1.20-1.20*sin(65)});
  \begin{scope}
    \clip (0,1.20) ellipse[x radius=3.25,y radius=1.20];
    \fill[teal!15] (qzero) circle[radius=1.75];
    \draw[teal!65!black,densely dashed] (qzero) circle[radius=1.75];
  \end{scope}
  \draw[black!80,line width=.7pt] (0,1.20) ellipse[x radius=3.25,y radius=1.20];
  \node at (-2.13,1.46) {$\Omega$};
  \node at (-.25,1.02) {$B_r(q)\cap\Omega$};
  \draw[fill=white,line width=.8pt] (qe) circle[radius=2pt];
  \node[below right] at (qe) {$q_\eps$};
  \fill (qzero) ++(-.07,0) -- ++(.07,.07) -- ++(.07,-.07) -- ++(-.07,-.07) -- cycle;
  \node[below left] at (qzero) {$q$};
\end{tikzpicture}
\caption{The concentration point is $q$. The open circle marks
$q_\eps\in\partial\Omega$, which tends to $q$.}\label{fig:bounded-concentration}
\end{figure}
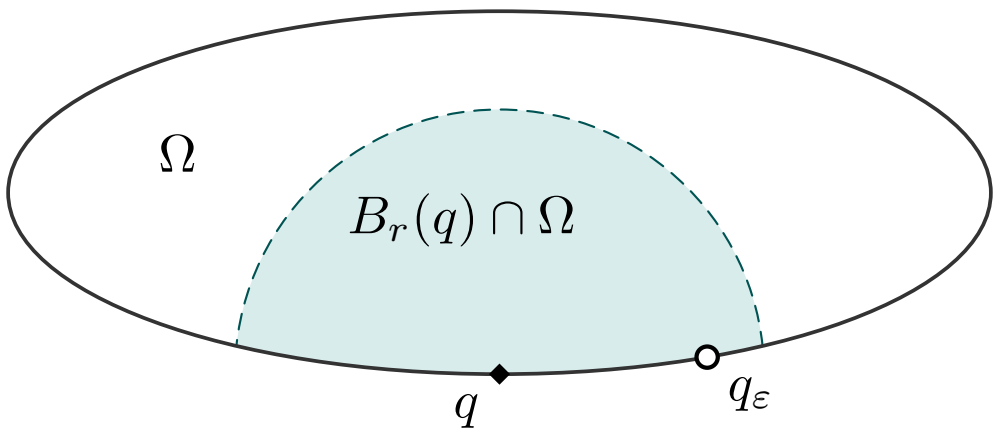

We now describe the strategy for proving
Theorem~\ref{thm:curvature-selection}. Suppose that~$q\in\partial\Omega$ is a strict local maximum or minimum of the mean
curvature. We construct solutions with centers $q_\eps\in\partial\Omega$
tending to~$q$, as illustrated in Figure~\ref{fig:bounded-concentration}.

Using local boundary coordinates, we rescale the half-space profile~$U_s$ to scale $\eps$ and center it at~$q$,
and we multiply the rescaled profile
by a smooth cutoff equal to one near the~$q$ and zero outside a
small neighborhood of~$q$. We denote the resulting function inside~$\Omega$ by~$Z_{\eps,q}$, and extend it outside~$\Omega$ by
requiring the homogeneous nonlocal Neumann condition.

We establish that the normalized energy of this function has the expansion
\begin{equation*}
 \frac1{\eps^{n}}\EE_{\eps,\Omega}(Z_{\eps,q})
 =\EE_{1,\R^n_+}(U_s)-\eps a_s H(q)+o(\eps)
\end{equation*}
The coefficient $a_s$ depends on the half-space ground state and is positive
for~$s$ sufficiently close to~$1$.

Then, we add a
small correction, say~$\phi_{\eps,q}$, so that the equation holds except for~$n-1$ scalar
conditions, one for each tangential direction. The nondegeneracy of~$U_s$
allows us to solve for this correction, and the correction changes the
normalized energy by an order of~$\eps^{2s}$, which allows us to write
\begin{equation*}
f_\eps(q):=\frac1{\eps^{n}}\EE_{\eps,\Omega}(Z_{\eps,q}+\phi_{\eps,q})
=\EE_{1,\R^n_+}(U_s)-\eps a_s H(q)+o(\eps)
\end{equation*}
uniformly on $\partial\Omega$ for each such $s$.

The sign of the curvature term places a local minimum of $f_\eps$
near each strict local maximum of $H$, and a local maximum near each
strict local minimum of $H$.

\subsection{Organization of the paper}
Section~\ref{sec:analysis} presents some preliminary results on the extension and decay estimates for
the half-space ground state. In Section~\ref{sec:compactness}, we use compactness
on rescaled domains to invert the linearized equation. Then, in
Sections~\ref{sec:article-reduction} and~\ref{sec:center-dependence} we
construct the correction and differentiate the energy with respect to its
center. 

In Section~\ref{sec:geometry} we establish the energy expansion, and in Section~\ref{sec:concentration} we prove
Theorems~\ref{thm:boundary-existence} and~\ref{thm:curvature-selection}.

Thus, in Section~\ref{app:positive-coefficient} we prove that~$a_s>0$ when~$s$ is sufficiently close to~$1$.

The paper contains technical appendixes gathering auxiliary results for the convenience of the reader. Namely,
in Appendix~\ref{app:numerical-curvature} we present some
basic numerics related to the sign of~$a_s$ (not used
for the results of this paper, but clarifying the relevance of
assumption~\eqref{ASSasnewzero}).
Then,
Appendix~\ref{app:energy-space-proof} contains the proof of Lemma~\ref{lem:exterior-orthogonality}. Finally, Appendix~\ref{app:standard-lemmas} provides the operator perturbation estimate used in Section~\ref{sec:center-dependence} and useful spherical moment formulas. 

\section{The Neumann extension and the half-space ground state}\label{sec:analysis}

Let $s\in(0,1)$ satisfy $p<(n+2s)/(n-2s)$. 
Unless stated otherwise,
the constants in this section may depend on $n$, $s$, $p$, $\Omega$, the chosen localization charts and cutoffs, but are independent of~$\varepsilon\in(0,1]$.

Let~$D\subseteq\R^n$ be an open set. We set, for all~$u$, $v\in \mathcal{X}_s(D)$,
\begin{equation}\label{cdefseminotutjhfhakj876}
[v]_{s,D}:=\left(\frac{c_{n,s}}2 \iint_{D\times D}\frac{|v(x)-v(y)|^2}{|x-y|^{n+2s}}\,d x\,d y\right)^{\frac12}
\end{equation}
and
\begin{equation}\label{eq:article-regional-form}
 (u,v)_{s,D}:= \frac{c_{n,s}}2\iint_{Q_D}\frac{(u(x)-u(y))(v(x)-v(y))}{|x-y|^{n+2s}}\,d x\,d y
                +\int_Duv\,d x.
\end{equation}

\subsection{Extension by the Neumann condition}
Throughout this subsection, $D$ is either~$\R^n_+$ or~$a+\lambda\mathcal R\Omega$ for~$a\in\R^n$, $\lambda>0$ and an orthogonal
matrix~$\mathcal R$. For~$v\in H^s(D)$, we define
\begin{equation}\label{eq:article-canonical-map}
 N_Dv(z):=
 \begin{cases}
 v(z),&{\mbox{ if }} z\in D,\\
 \displaystyle
 \frac{\displaystyle\int_D\frac{v(y)}{|z-y|^{n+2s}}\,d y}
      {\displaystyle\int_D\frac{1}{|z-y|^{n+2s}}\,d y},
      & {\mbox{ if }}  z\in\R^n\setminus\overline D .
 \end{cases}
\end{equation}
We point out that, for every~$z\in \R^n\setminus\overline D$, the function~$y\mapsto \frac{1}{|z-y|^{n+2s}}$
belongs to~$L^1(D)\cap L^2(D)$. Moreover, we have that~$N_Dv$ satisfies the Neumann condition, namely
\begin{equation}\label{eq:fa:zero-average}
 \int_D\frac{N_Dv(z)-v(y)}{|z-y|^{n+2s}}\,d y=0 .
\end{equation}

We now show that, among all possible extensions, the one in~\eqref{eq:article-canonical-map} minimizes the norm in~$\mathcal{X}_s(D)$, and, what is more,
it is the unique minimizer. See also~\cite[Theorem~2.1]{MR4651677} for a related result.

For this, we point that when $D=\R^n_+$
to produce an extension of finite energy we use reflection. More precisely, for every~$v\in H^s(\R^n_+)$ we define the even extension~$Ev(x',t):= v(x',|t|)$. We observe that
$$\|Ev\|_{L^2(\R^n)}^2=2\|v\|_{L^2(\R^n_+)}^2.$$ 
Moreover, for~$t$, $r>0$,
\begin{equation*}
 |(x',t)-(y',-r)|^2=|x'-y'|^2+(t+r)^2\geq|x'-y'|^2+(t-r)^2 ,
\end{equation*} therefore
\begin{equation}\label{eq:fa:reflection-bound}
 [Ev]_{s,\R^n}^2
=2[v]_{s,\R^n_+}^2+
 c_{n,s}\iint_{\R^n_+\times\R^n_+}
 \frac{|v(x)-v(y)|^2}{(|x'-y'|^2+(x_n+y_n)^2)^{\frac{n+2s}{2}}}\,d x\,d y \leq4[v]_{s,\R^n_+}^2 .
\end{equation}

\begin{lemma}\label{lem:canonical-completion}
Let $v\in H^s(D)$. Then $N_Dv\in\XX_s(D)$ and it is the unique minimizer of
\begin{equation}\label{eq:fa:minimizing-extension}
 \|N_Dv\|_{s,D}^2=\min_{ {u\in\XX_s(D)}\atop{u|_D=v} }\|u\|_{s,D}^2 .
\end{equation}
Also, for every extension $u\in\XX_s(D)$ of $v$, 
\begin{equation}\label{eq:article-completion-square}
 \|u\|_{s,D}^2-\|N_Dv\|_{s,D}^2
 = c_{n,s}\int_{\R^n\setminus D } |u(z)-(N_Dv)(z)|^2
                  \int_D\frac{dy}{|z-y|^{n+2s}} \,d z .
\end{equation}
\end{lemma}

\begin{proof}
We first construct an extension $u$ with finite energy. If $D$ is bounded, the Sobolev extension theorem in~\cite[Theorem~5.4]{DNPV2012} provides~$u\in H^s(\R^n)$ with~$u|_D=v$. If~$D=\R^n_+$, the even extension has finite energy by~\eqref{eq:fa:reflection-bound}.

Let $u$ be any such extension and let $z\in\R^n\setminus\overline D$. 
Using~\eqref{eq:fa:zero-average}, we see that
\begin{equation}\label{eq:article-pointwise-square}\begin{split}
& \int_D\frac{|v(y)-u(z)|^2}{|z-y|^{n+2s}}\,d y
\\=\;&\int_D\frac{|v(y)-N_Dv(z)|^2+2(v(y)-N_Dv(z))(N_Dv(z)-u(z))
+|N_Dv(z)-u(z)|^2}{|z-y|^{n+2s}}\,d y\\
=\;& \int_D\frac{|v(y)-N_Dv(z)|^2}{|z-y|^{n+2s}}\,d y
 + |(N_Dv)(z)-u(z)|^2\int_D\frac{d y }{|z-y|^{n+2s}}.
\end{split}\end{equation}
Notice also that
\begin{equation*}
 \|u\|_{s,D}^2- [v]_{s,D}^2-\int_Dv^2\,d y
 =c_{n,s}\int_{\R^n\setminus D }\int_D\frac{|v(y)-u(z)|^2}{|z-y|^{n+2s}}\,d y\,d z.
\end{equation*} From this and~\eqref{eq:article-pointwise-square}, we deduce that
\[
 \begin{split}
 \|u\|_{s,D}^2
 &= [v]_{s,D}^2+\int_Dv^2\,d y
   +c_{n,s}\int_{\R^n\setminus D }\int_D\frac{|v(y)-(N_Dv)(z)|^2}{|z-y|^{n+2s}}\,d y\,d z\\
 &\qquad+c_{n,s}\int_{\R^n\setminus D }|u(z)-(N_Dv)(z)|^2
             \int_D\frac{\,d y}{|z-y|^{n+2s}} \,d z\\
              &= \|N_Dv\|_{s,D}^2
+c_{n,s}\int_{\R^n\setminus D }|u(z)-(N_Dv)(z)|^2
             \int_D\frac{\,d y}{|z-y|^{n+2s}} \,d z.
\end{split}
\]
This proves~\eqref{eq:fa:minimizing-extension} and~\eqref{eq:article-completion-square}. 

From~\eqref{eq:article-completion-square} we also deduce that~$\|u\|_{s,D}^2=\|N_Dv\|_{s,D}^2$ if and only if~$ u=N_Dv$ in~$\R^n$.
\end{proof}

We now define
\begin{equation}\label{recallthenotationntoydtvhjsehj09876}
Y_D:= \{N_Dv:v\in H^s(D)\}\qquad{\mbox{and}}\qquad
V_D:= \{w\in\XX_s(D):w=0\ \text{in }D\}.
\end{equation}

\begin{lemma}\label{lem:exterior-orthogonality}
The space $\XX_s(D)$, endowed with the scalar product
\eqref{eq:article-regional-form}, is a Hilbert space.
Moreover, $Y_D$ and $V_D$ are closed, mutually orthogonal subspaces and
\begin{equation}\label{eq:article-exterior-splitting}
 \XX_s(D)=Y_D\oplus V_D .
\end{equation}
\end{lemma}

The proof of Lemma~\ref{lem:exterior-orthogonality} uses standard arguments. We provide full details in
Appendix~\ref{app:energy-space-proof} for the convenience of the reader.

Now, for a bounded Lipschitz function~$a:\R^n\to\R$,
we denote by~$\operatorname{Lip}(a)$ its Lipschitz constant and
we define \begin{equation}\label{eq:multiplier-constant}
 \Lambda_s(a):= \sup_{y\in\R^n}\int_{\R^n}
                \frac{|a(x)-a(y)|^2}{|x-y|^{n+2s}}\,d x .
\end{equation}
By a direct computation, one can check that
\begin{equation}\label{eq:fa:multiplier-integral}
 \Lambda_s(a)\leq|\mathbb S^{n-1}|
 \left(\frac{\operatorname{Lip}(a)^2}{2-2s}
       +\frac{4\|a\|_{L^\infty(\R^n)}^2}{2s}\right).
\end{equation}

Moreover,
we define~$a_\ell(x):= a(x/\ell)$, for any~$\ell>0$, and we observe that
\begin{equation}\label{eq:fa:multiplier-scale}
 \Lambda_s(a_\ell)=\frac1{\ell^{2s}}\Lambda_s(a).
\end{equation}

\begin{lemma}\label{lem:bounded-multiplier}
Let $O\subset\R^n$ be open and let $a:\R^n\to\R$ be bounded and Lipschitz.

If $v\in H^s(O)$, then
\begin{equation}\label{eq:article-multiplier}
 [av]_{s,O}^2\leq 2\|a\|_{L^\infty(\R^n)}^2[v]_{s,O}^2
                       +c_{n,s}\Lambda_s(a)\|v\|_{L^2(O)}^2.
\end{equation}

If $v\in\XX_s(O)\cap L^2(\R^n)$, then 
\begin{equation}\label{eq:multiplier-on-pairs}
  \begin{split}&
 \iint_{Q_O}\frac{|a(x)v(x)-a(y)v(y)|^2}{|x-y|^{n+2s}}\,d x\,d y
 \\&\qquad\leq 2\|a\|_{L^\infty(\R^n)}^2
       \iint_{Q_O}\frac{|v(x)-v(y)|^2}{|x-y|^{n+2s}}\,d x\,d y
+4\Lambda_s(a)\|v\|_{L^2(\R^n)}^2 .
 \end{split}
\end{equation}
\end{lemma}

\begin{proof}
We observe that
\begin{equation*}
a(x)v(x)-a(y)v(y)=a(x)(v(x)-v(y))+v(y)(a(x)-a(y))
\end{equation*} and therefore
\begin{equation}\label{eq:fa:multiplier-product}
 |a(x)v(x)-a(y)v(y)|^2\leq
 2|a(x)|^2|v(x)-v(y)|^2+2|v(y)|^2|a(x)-a(y)|^2.
\end{equation}
Thus, for every~$V\subseteq\R^n$,
\begin{equation}\label{vbcnwkqliurtywei675849}\begin{split}&
\iint_{O\times V}
\frac{|a(x)v(x)-a(y)v(y)|^2}{|x-y|^{n+2s}}\,dx\,dy\\
\leq\;&\iint_{O\times V}
\frac{2|a(x)|^2|v(x)-v(y)|^2+2|v(y)|^2|a(x)-a(y)|^2}{|x-y|^{n+2s}}\,dx\,dy
\\ \le\;& 2 \|a\|_{L^\infty(\R^n)}^2
\iint_{O\times V}
\frac{|v(x)-v(y)|^2}{|x-y|^{n+2s}}\,dx\,dy
+2\sup_{y\in\R^n}\int_{\R^n}
                \frac{|a(x)-a(y)|^2}{|x-y|^{n+2s}}\,d x 
\int_{V}|v(y)|^2\,dy.
\end{split}\end{equation}

Now, if~$v\in H^s(O)$,
recalling the definition in~\eqref{cdefseminotutjhfhakj876}, 
we obtain~\eqref{eq:article-multiplier} by taking~$V:=O$ in~\eqref{vbcnwkqliurtywei675849}. 

To establish~\eqref{eq:multiplier-on-pairs},
we use~\eqref{vbcnwkqliurtywei675849} with both~$V:=O$ and~$V:=\R^n\setminus O$.
In this way, we see that
\begin{eqnarray*}&&
\iint_{Q_O}
\frac{|a(x)v(x)-a(y)v(y)|^2}{|x-y|^{n+2s}}\,dx\,dy\\
&&\le \iint_{O\times O}
\frac{|a(x)v(x)-a(y)v(y)|^2}{|x-y|^{n+2s}}\,dx\,dy
+2\iint_{O\times(\R^n\setminus O)}
\frac{|a(x)v(x)-a(y)v(y)|^2}{|x-y|^{n+2s}}\,dx\,dy\\
&&\le 
2 \|a\|_{L^\infty(\R^n)}^2
\iint_{O\times O}
\frac{|v(x)-v(y)|^2}{|x-y|^{n+2s}}\,dx\,dy
+2\Lambda_s(a) \int_{O}|v(y)|^2\,dy
\\&&\quad+
4 \|a\|_{L^\infty(\R^n)}^2
\iint_{O\times(\R^n\setminus O)}
\frac{|v(x)-v(y)|^2}{|x-y|^{n+2s}}\,dx\,dy
+4\Lambda_s(a) \int_{\R^n\setminus O}|v(y)|^2\,dy\\&&\le
2 \|a\|_{L^\infty(\R^n)}^2  \iint_{Q_O}\frac{|v(x)-v(y)|^2}{|x-y|^{n+2s}}\,d x\,d y
+4\Lambda_s(a) \int_{\R^n}|v(y)|^2\,dy,
\end{eqnarray*}
as desired.
\end{proof}

\subsection{Sobolev inequalities on the rescaled domains}

We now provide some useful inequalities in the dilated domain
\begin{equation}\label{omegaesilbohbr}\Omega_\eps:=\frac1{\eps}\Omega,\end{equation} for~$\eps\in(0,1]$. The main catch here is that the constants do not depend on~$\eps$. 

\begin{lemma}\label{lem:uniform-extension}
There exists a linear extension $\mathcal A_{\Omega_\eps}:H^s(\Omega_\eps)\to H^s(\R^n)$
such that, for every~$v\in H^s(\Omega_\eps)$,
\begin{equation*}
 \|\mathcal A_{\Omega_\eps}v\|_{L^2(\R^n)}\leq C\|v\|_{L^2(\Omega_\eps)}
\end{equation*}
and
\begin{equation}\label{eq:article-scaled-extension}
 [\mathcal A_{\Omega_\eps}v]_{s,\R^n}^2
 \leq C\left([v]_{s,\Omega_\eps}^2+\eps^{2s}\|v\|_{L^2(\Omega_\eps)}^2\right),
\end{equation} where~$C>0$ depends only on~$n$, $s$, and~$\Omega$.
\end{lemma}

\begin{proof} 
The strategy is to construct an extension for~$\Omega$ and then use a scaling argument to obtain one for~$\Omega_\eps$. The construction of the extension for~$\Omega$ requires some tedious technical steps, that we provide here below for the facility of the reader. 

Let~$Q:= (-1,1)^n$. Since~$\Omega$ is bounded, we can find
a covering~$\{P_i\}$, with~$i\in\{1,\dots,m\}$, of~$\partial\Omega$ and
boundary charts~$\Phi_i:Q\to P_i$
such that~$\Phi_i(Q\cap\R^n_+)=P_i\cap\Omega$. 

We also choose a smooth partition of unity~$\zeta_0,\ldots,\zeta_m$ in~$\overline\Omega$, with~$\operatorname{supp}\zeta_0\Subset\Omega$ and~$\operatorname{supp}\zeta_i\Subset P_i$ for all~$i\in\{1,\dots,m\}$.
For every~$v\in H^s(\Omega)$
we define~$g_i:Q\cap\R^n_+\to\R$ as~$g_i:= (\zeta_i v)\circ\Phi_i$.

For every~$X=(X',X_n)\in Q$, we use the notation~$X^*:= (X',|X_n|)$ and we define, for all~$i\in\{1,\dots,m\}$,
\begin{equation*}
 E_iv(x):=
 \begin{cases}g_i\big((\Phi_i^{-1}(x))^*\big),&{\mbox{ if }}x\in P_i,\\0,&
 {\mbox{ if }}x\notin P_i.
 \end{cases}
\end{equation*}
Let also
\begin{equation*}
E_0v(x):=
 \begin{cases}\zeta_0v(x),&{\mbox{ if }}x\in \Omega,
 \\0,&{\mbox{ if }}x\notin \Omega
 \end{cases}
\end{equation*}
and define \begin{equation}\label{ncklwfuit4i45678ijkhfhhrs}
\mathcal A_\Omega v:= \sum_{i=0}^m E_i v.\end{equation}
In this way, we find that, in~$\Omega$,
\begin{equation*}
\mathcal A_\Omega v =\sum_{i=0}^m\zeta_i v =v  .
\end{equation*}

For all~$i\in\{1,\ldots,m\}$, let~$K_i\geq1$ be such that, for every~$X$, $Y\in Q$,
\begin{equation*}
 K_i^{-1}|X-Y|\leq|\Phi_i(X)-\Phi_i(Y)|\leq K_i|X-Y|.
\end{equation*} Therefore, for every $X\in Q$,
\begin{equation*}
 |\det D\Phi_i(X)|\leq K_i^n
\end{equation*}
and, for every~$x\in P_i$,
\begin{equation*}
 |\det D\Phi_i^{-1}(x)|\leq K_i^n.
\end{equation*}

We also observe that~$E_iv(\Phi_i(X))=g_i(X^*)$ for~$X\in Q$. Hence,
changing variables~$X:=\Phi_i^{-1}(x)$ and~$Y:=\Phi_i^{-1}(y)$,
\begin{equation*}
 \begin{split}
 [E_iv]_{s,P_i}^2&=\frac{c_{n,s}}2\iint_{Q\times Q}
 \frac{|g_i(X^*)-g_i(Y^*)|^2}{|\Phi_i(X)-\Phi_i(Y)|^{n+2s}} |\det D\Phi_i(X)|\,|\det D\Phi_i(Y)|\,dX\,dY\\
 &\le \frac{c_{n,s} K_i^{3n+2s}}2\iint_{Q\times Q}
 \frac{|g_i(X^*)-g_i(Y^*)|^2}{|X-Y|^{n+2s}}\,dX\,dY.
 \end{split}
\end{equation*}

Moreover, for every~$X$, $Y\in Q\cap\R^n_+$,
\begin{equation*}
 |X'-Y'|^2+(X_n+Y_n)^2
 \geq |X'-Y'|^2+(X_n-Y_n)^2=|X-Y|^2.
\end{equation*} Using this, we see that
\begin{equation*}
 \begin{split}
 &\frac{c_{n,s}}2\iint_{Q\times Q}
 \frac{|g_i(X^*)-g_i(Y^*)|^2}{|X-Y|^{n+2s}}\,dX\,dY\\
 &=2[g_i]_{s,Q\cap\R^n_+}^2+
  c_{n,s}\iint_{(Q\cap\R^n_+)\times(Q\cap\R^n_+)}
 \frac{|g_i(X)-g_i(Y)|^2}
 {\big(|X'-Y'|^2+(X_n+Y_n)^2\big)^{\frac{n+2s}{2}}}\,dX\,dY
 \\
 &\leq4[g_i]_{s,Q\cap\R^n_+}^2.
 \end{split}
\end{equation*}
Accordingly,
\begin{equation}\label{eq:fa:chart-extension}
[E_iv]_{s,P_i}^2
\le 4 K_i^{3n+2s}[g_i]_{s,Q\cap\R^n_+}^2.
\end{equation}

Now we recall that~$g_i(X)=(\zeta_i v)(\Phi_i(X))$ for all~$X\in Q\cap\R^n_+$.
Thus, changing variables~$x:=\Phi_i(X)$ and~$y:=\Phi_i (Y)$, we find that
\begin{equation*}
 \begin{split}
 [g_i]_{s,Q\cap\R^n_+}^2
 &=\frac{c_{n,s}}2\iint_{(P_i\cap\Omega)\times(P_i\cap\Omega)}
 \frac{|\zeta_i(x)v(x)-\zeta_i(y)v(y)|^2}
 {|\Phi_i^{-1}(x)-\Phi_i^{-1}(y)|^{n+2s}} |\det D\Phi_i^{-1}(x)|\,
 |\det D\Phi_i^{-1}(y)|\,dx\,dy\\&\leq K_i^{3n+2s}[\zeta_i v]_{s,P_i\cap\Omega}^2.
 \end{split}
\end{equation*}
Combining this with \eqref{eq:fa:chart-extension},
we obtain that
\begin{equation}\label{eq:fa:local-reflected-seminorm}
 [E_iv]_{s,P_i}^2
 \leq4K_i^{6n+4s}[\zeta_i v]_{s,P_i\cap\Omega}^2
 \leq4K_i^{6n+4s}[\zeta_i v]_{s,\Omega}^2.
\end{equation}

Furthermore, 
for each~$i\in\{0,\ldots,m\}$, we exploit~\eqref{eq:article-multiplier}
with~$O:=\Omega$ and~$a:=\zeta_i$, finding that
\begin{equation}\label{eq:fa:extension-cutoff-bound}
 [\zeta_i v]_{s,\Omega}^2
 \leq2\|\zeta_i\|_{L^\infty(\R^n)}^2[v]_{s,\Omega}^2
 +c_{n,s}\Lambda_s(\zeta_i)\|v\|_{L^2(\Omega)}^2.
\end{equation}
This and~\eqref{eq:fa:local-reflected-seminorm} imply that, for every~$i\in\{1,\ldots,m\}$,
\begin{equation}\label{eq:fa:local-extension-bound}
 [E_iv]_{s,P_i}^2
 \leq C_i\left([v]_{s,\Omega}^2+\|v\|_{L^2(\Omega)}^2\right).
\end{equation} 

For $i=0$, we deduce from~\eqref{eq:fa:extension-cutoff-bound} that
\begin{equation}\label{ckwjirg3yi657483dsmjhvfjfbejkTYUIO}
 [E_0v]_{s,\Omega}^2=[\zeta_0v]_{s,\Omega}^2
 \leq C_0\left([v]_{s,\Omega}^2+\|v\|_{L^2(\Omega)}^2\right).
\end{equation}
Here $C_0,\ldots,C_m\in(0,+\infty)$ depend only on $n$, $s$ and the charts and partition of unity
chosen for~$\Omega$.

In a similar manner, we now estimate the~$L^2$ norms. For all~$i\in\{1,\ldots,m\}$, we see that
\begin{equation}\label{eq:fa:local-extension-L2}\begin{split}&
 \|E_iv\|_{L^2(\R^n)}^2
 =\int_Q|g_i(X^*)|^2|\det D\Phi_i(X)|\,dX
 \leq K_i^n\int_Q|g_i(X^*)|^2\,dX\\&\quad
 = 2K_i^n\int_{Q\cap\R^n_+}|g_i(X)|^2\,dX
 =2K_i^n\int_{P_i\cap\Omega}|\zeta_i(x)v(x)|^2
                  |\det D\Phi_i^{-1}(x)|\,dx\\&\quad
\leq 2 K_i^{2n}\|\zeta_i\|_{L^\infty(\R^n)}^2\|v\|_{L^2(\Omega)}^2.
\end{split}
\end{equation}
For $i=0$, we have
\begin{equation}\label{ckwjirg3yi657483dsmjhvfjfbejkTYUIO2}
 \|E_0v\|_{L^2(\R^n)}^2=\|\zeta_0v\|_{L^2(\Omega)}^2
 \leq\|\zeta_0\|_{L^\infty(\R^n)}^2\|v\|_{L^2(\Omega)}^2.
\end{equation}
As a result, recalling the definition in~\eqref{ncklwfuit4i45678ijkhfhhrs},
\begin{equation}\label{eq:fa:fixed-extension-L2}
 \|\mathcal A_\Omega v\|_{L^2(\R^n)}^2
 \leq(m+1)\sum_{i=0}^m\|E_iv\|_{L^2(\R^n)}^2
 \leq C\|v\|_{L^2(\Omega)}^2.
\end{equation}

We now set~$P_0:=\Omega$ and~$\mathcal K_0:=\operatorname{supp}\zeta_0$. For $i\in\{1,\ldots,m\}$, we also define
\begin{equation*}
 \mathcal K_i:=\Phi_i\big(\{X\in Q:
                  \Phi_i(X^*)\in\operatorname{supp}\zeta_i\}\big).
\end{equation*}
We observe that the set $\Phi_i^{-1}(\operatorname{supp}\zeta_i)$ is compact in~$Q$ and the cube~$Q$ is invariant under reflection across $X_n=0$, so~$\Phi_i^{-1}(\mathcal K_i)$ is contained in the union of~$\Phi_i^{-1}(\operatorname{supp}\zeta_i)$ and
its reflection. Moreover, $\Phi_i^{-1}(\mathcal K_i)$ is closed in this union. Consequently, for every~$i\in\{0,\ldots,m\}$,
\begin{equation*}
 \operatorname{supp}(E_iv)\subset\mathcal K_i\Subset P_i.
\end{equation*}
In particular,
\begin{equation*}
 d:=\min_{0\leq i\leq m}\operatorname{dist}(\mathcal K_i,\R^n\setminus P_i)>0
\end{equation*}
and~$d$ depends only on the chosen charts and cutoffs, but not on~$v$.

Accordingly, if~$x\in\mathcal K_i$ and~$y\in \R^n\setminus P_i$, we have that~$|x-y|\geq d$, hence
\begin{equation*}
 \int_{\R^n\setminus P_i}\frac{dy}{|x-y|^{n+2s}}
 \leq\int_{\R^n\setminus B_d(x)}\frac{dy}{|x-y|^{n+2s}}
 =\frac{|\mathbb S^{n-1}|}{2s\,d^{2s}}.
\end{equation*}
From this, we infer that
\begin{equation*}
 \begin{split}
 [E_iv]_{s,\R^n}^2
 &=[E_iv]_{s,P_i}^2+c_{n,s}\int_{\mathcal K_i}\left(|E_iv(x)|^2
       \int_{\R^n\setminus P_i}\frac{dy}{|x-y|^{n+2s}}\right)\,dx\\
 &\leq[E_iv]_{s,P_i}^2+
       \frac{c_{n,s}|\mathbb S^{n-1}|}{2s\,d^{2s}}
       \|E_iv\|_{L^2(\R^n)}^2.
 \end{split}
\end{equation*}

Using this, together with~\eqref{eq:fa:local-extension-bound}
and~\eqref{eq:fa:local-extension-L2} for all~$i\in\{1,\ldots,m\}$,
and with~\eqref{ckwjirg3yi657483dsmjhvfjfbejkTYUIO}
and~\eqref{ckwjirg3yi657483dsmjhvfjfbejkTYUIO2} for~$i=0$,
we conclude that, up to renaming constants,
$$  [E_iv]_{s,\R^n}^2\le  C_i\left([v]_{s,\Omega}^2+\|v\|_{L^2(\Omega)}^2\right). $$

Moreover, by the definition in~\eqref{ncklwfuit4i45678ijkhfhhrs}, for all~$x$, $y\in\R^n$,
\begin{equation*}
 |\mathcal A_\Omega v(x)-\mathcal A_\Omega v(y)|^2
 \leq(m+1)\sum_{i=0}^m|E_iv(x)-E_iv(y)|^2,
\end{equation*} therefore
\begin{equation}\label{eq:article-fixed-extension}
 [\mathcal A_\Omega v]_{s,\R^n}^2
\leq(m+1)\sum_{i=0}^m[E_iv]_{s,\R^n}^2
\leq C\left([v]_{s,\Omega}^2+\|v\|_{L^2(\Omega)}^2\right).
\end{equation}

We now construct the extension for~$\Omega_\eps$ by a scaling argument. For all~$v\in H^s(\Omega_\eps)$, we define~$v_\Omega(x):=v(x/\eps)$ for all~$x\in\Omega$,
and, for all~$y\in\R^n$, we set
\begin{equation*}
\mathcal A_{\Omega_\eps}v(y):=\mathcal A_\Omega v_\Omega(\eps y).
\end{equation*}
Note that, for all~$y\in\Omega_\eps$,
\begin{equation*}
\mathcal A_{\Omega_\eps}v(y)=v_\Omega(\eps y)=v(y).
\end{equation*}

Now, we see that
\begin{equation*}
 \|v_\Omega\|_{L^2(\Omega)}^2
 =\int_\Omega\left|v\!\left(\frac{x}{\eps}\right)\right|^2dx
 =\eps^n\|v\|_{L^2(\Omega_\eps)}^2, 
\end{equation*}which,
together with~\eqref{eq:fa:fixed-extension-L2}, gives
\begin{equation*}
 \|\mathcal A_{\Omega_\eps}v\|_{L^2(\R^n)}^2=\eps^{-n}\|\mathcal A_\Omega v_\Omega\|_{L^2(\R^n)}^2
\leq C\eps^{-n}\|v_\Omega\|_{L^2(\Omega)}^2
 =C\|v\|_{L^2(\Omega_\eps)}^2.
\end{equation*}
Also,
\begin{equation*}
 [v_\Omega]_{s,\Omega}^2
=\frac{c_{n,s}}2\iint_{\Omega_\eps\times\Omega_\eps}
    \frac{|v(X)-v(Y)|^2}{\eps^{n+2s}|X-Y|^{n+2s}}\,
    \eps^{2n}\,dX\,dY=\eps^{n-2s}[v]_{s,\Omega_\eps}^2,
\end{equation*} therefore,
by~\eqref{eq:article-fixed-extension},
\begin{equation}\label{eq:fa:extension-scaling}
 \begin{split}
 &[\mathcal A_{\Omega_\eps}v]_{s,\R^n}^2
 =\eps^{2s-n}[\mathcal A_\Omega v_\Omega]_{s,\R^n}^2\leq C\eps^{2s-n}\left([v_\Omega]_{s,\Omega}^2+
                                  \|v_\Omega\|_{L^2(\Omega)}^2\right)
                                 \\&\qquad =C\left([v]_{s,\Omega_\eps}^2+\eps^{2s}
                                  \|v\|_{L^2(\Omega_\eps)}^2\right).
 \end{split}
\end{equation}
These observations complete the proof of Lemma~\ref{lem:uniform-extension}.
\end{proof}

\begin{lemma}\label{lem:rescaled-sobolev} With the notation
introduced in~\eqref{eq:article-canonical-map}, we have that,
for every~$v\in H^s(\Omega_\eps)$,
\begin{equation}\label{eq:article-completion-bound}
 [v]_{s,\Omega_\eps}^2+\|v\|_{L^2(\Omega_\eps)}^2
 \leq\|N_{\Omega_\eps}v\|_{s,\Omega_\eps}^2
 \leq C\left([v]_{s,\Omega_\eps}^2+(1+\eps^{2s})\|v\|_{L^2(\Omega_\eps)}^2\right).
\end{equation}
For every $t\in[2,2_s^*]$, where $2_s^*:=2n/(n-2s)$, and every~$v\in\XX_s(\Omega_\eps)$,
\begin{equation}\label{eq:article-uniform-sobolev}
 \|v\|_{L^t(\Omega_\eps)}\leq C_t\|v\|_{s,\Omega_\eps}.
\end{equation}
For every $t\in[2,2_s^*]$ and every $v\in\XX_s(\R^n_+)$,
\begin{equation}\label{eq:fa:halfspace-sobolev}
 \|v\|_{L^t(\R^n_+)}\leq C_{n,s,t}\|v\|_{s,\R^n_+}.
\end{equation}
The positive constants $C$ and $C_t$ depend only on~$n$, $s$, $t$, and~$\Omega$, and are independent of~$\eps\in(0,1]$.
The constant $C_{n,s,t}$ in~\eqref{eq:fa:halfspace-sobolev} depends only on~$n$, $s$, and~$t$.
\end{lemma}

\begin{proof}
The first inequality in~\eqref{eq:article-completion-bound}
follows from the definitions of norm and semi-norm in~\eqref{eq:article-space}
and~\eqref{cdefseminotutjhfhakj876}, respectively.
The second inequality in~\eqref{eq:article-completion-bound}
follows from~\eqref{eq:fa:minimizing-extension} and~\eqref{eq:article-scaled-extension}.

If $v\in\XX_s(\Omega_\eps)$, the Sobolev inequality~\cite[Theorem~6.5]{DNPV2012} gives that
\[
 \|v\|_{L^{2_s^*}(\Omega_\eps)}\leq C[\mathcal A_{\Omega_\eps}(v|_{\Omega_\eps})]_{s,\R^n}
 \leq C\|v\|_{s,\Omega_\eps}.
\] Then, we take~$\theta\in[0,1]$ such that $1/t=\theta/2+(1-\theta)/2_s^*$ and we obtain from the H\"older's inequality that
\[
 \|v\|_{L^t(\Omega_\eps)}\leq\|v\|_{L^2(\Omega_\eps)}^\theta
       \|v\|_{L^{2_s^*}(\Omega_\eps)}^{1-\theta}\leq C_t\|v\|_{s,\Omega_\eps}, 
\] which establishes~\eqref{eq:article-uniform-sobolev}.

For $v\in\XX_s(\R^n_+)$, let $Ev$ be the even extension of $v|_{\R^n_+}$ used in~\eqref{eq:fa:reflection-bound}.
Applying~\cite[Theorem~6.5]{DNPV2012} to $Ev$ and then using~\eqref{eq:fa:reflection-bound}, we obtain
\begin{equation*}
 \|v\|_{L^{2_s^*}(\R^n_+)}
 \leq\|Ev\|_{L^{2_s^*}(\R^n)}
 \leq C_{n,s}[Ev]_{s,\R^n}
 \leq 2C_{n,s}[v]_{s,\R^n_+}
 \leq 2C_{n,s}\|v\|_{s,\R^n_+}.
\end{equation*}
For $t\in[2,2_s^*]$, choose $\theta\in[0,1]$ such that
$\frac1t=\frac\theta2+\frac{1-\theta}{2_s^*}$. H\"older's inequality gives
\begin{equation*}
 \|v\|_{L^t(\R^n_+)}
 \leq\|v\|_{L^2(\R^n_+)}^\theta
       \|v\|_{L^{2_s^*}(\R^n_+)}^{1-\theta}
 \leq C_{n,s,t}\|v\|_{s,\R^n_+}.
\end{equation*}
This proves~\eqref{eq:fa:halfspace-sobolev}.
\end{proof}

For future reference, we now write the Sobolev inequality in~$\Omega$ 
at scale~$\eps$. For this, for all~$u$, $v\in\XX_s(\Omega)$ we define
\begin{equation}\label{eq:article-scaled-norm}
 (u,v)_\eps:= \frac1{\eps^{n}}\left(
 \frac{c_{n,s}\eps^{2s}}2\iint_{Q_\Omega}
 \frac{(u(x)-u(y))(v(x)-v(y))}{|x-y|^{n+2s}}\,d x\,d y
 +\int_\Omega uv\,d x\right)
\end{equation} and denote
the induced norm by~$\|u\|_\eps$.

For $u\in\XX_s(\Omega)$, we set $v(y):=u(\eps y)$ and we see that~$\|v\|_{s,\Omega_\eps}=\|u\|_\eps$
and, for every~$t\in[2,2_s^*]$,
\begin{equation*}
 \|v\|_{L^t(\Omega_\eps)}=\eps^{-\frac nt}\|u\|_{L^t(\Omega)}.
\end{equation*}
Therefore, writing~$|u|_{t,\eps}:=\eps^{-n/t}\|u\|_{L^t(\Omega)}$, we deduce from~\eqref{eq:article-uniform-sobolev} that
\begin{equation}\label{eq:fa:physical-sobolev}
 |u|_{t,\eps}\leq C_t\|u\|_\eps.
\end{equation}

The next estimate compares the norms when two domains coincide near
the support of a function.

\begin{lemma}\label{lem:domains-near-support}
Let $D,G\subset\R^n$ be open, let $R>0$, and suppose that~$D\cap B_R=G\cap B_R$. Let~$r\in(0,R)$ and let~$w\in L^2(\R^n)$ be such that~$w=0$ in~$\R^n\setminus B_r$.

If $w\in\XX_s(D)$, then $w\in\XX_s(G)$ and
\begin{equation*}
 \left|\|w\|_{s,D}^2-\|w\|_{s,G}^2\right|
 \leq\frac{c_{n,s}|\mathbb S^{n-1}|}{2s}(R-r)^{-2s}
       \|w\|_{L^2(\R^n)}^2.
\end{equation*}
\end{lemma}

\begin{proof}We observe that
$$  \int_Dw^2\,dx=
\int_{D\cap B_R}w^2\,dx= \int_{G\cap B_R}w^2\,dx
=\int_Gw^2\,dx.$$

Let now $Q_D\mathbin{\triangle}Q_G$
denote the symmetric difference of~$Q_D$ and~$Q_G$. Then,
\begin{eqnarray*}
&&\iint_{Q_D\mathbin{\triangle}Q_G}
       \frac{|w(x)-w(y)|^2}{|x-y|^{n+2s}}\,d x\,d y\le 2
       \iint_{  {B_R\times (\R^n\setminus B_R)}}
       \frac{|w(x)|^2}{|x-y|^{n+2s}}\,d x\,d y\\
       &&\qquad\le
       2\int_{B_r}|w(x)|^2\left(\int_{\R^n\setminus B_R}\frac{\,d y}{|x-y|^{n+2s}}\right)\,d x
       \leq{\frac{|\mathbb S^{n-1}|}{s(R-r)^{2s}}}\|w\|_{L^2(\R^n)}^2
       .
\end{eqnarray*}
which gives the desired result, after multiplying
by~$c_{n,s}/2$ and recalling~\eqref{eq:article-space}.
\end{proof}

\begin{lemma}\label{lem:halfspace-L2}
Let $v\in L^2(\R^n_+)$. Then the extension~$N_{\R^n_+}v$ given in~\eqref{eq:article-canonical-map} satisfies
\begin{equation}\label{eq:article-halfspace-L2}
 \|N_{\R^n_+} v\|_{L^2((\R^n_+)^c)}\leq 2s\,B\left(\frac12,2s+\frac12\right)\|v\|_{L^2(\R^n_+)},
\end{equation} where~$B$ denotes the Euler's beta function. 
\end{lemma}

\begin{proof}
We define
\begin{equation*}
 \kappa_{n,s}:=\int_{\R^{n-1}}\frac{d\xi}{(1+|\xi|^2)^{\frac{n+2s}{2}}}.
\end{equation*} 
Thus, for all~$t>0$, changing variables~$z':=(y'-x')/(t+y_n)$ and~$z_n:=y_n$,
\begin{equation}\label{eq:fa:tangential-kernel-integral}
\begin{split}&
\int_{\R^n_+} \frac{\,d y}{|(x',-t)-y|^{n+2s}}=
\int_{\R^{n-1}\times(0,+\infty)} \frac{\,d y'\,dy_n}{((x'-y')^2+(t+y_n)^2)^{\frac{n+2s}{2}}}\\&\quad=
\int_{\R^{n-1}\times(0,+\infty)} \frac{\,d z'\,dz_n}{(t+z_n)^{1+2s}(|z'|^2+1)^{\frac{n+2s}{2}}}=\kappa_{n,s}
           \int_0^{+\infty}\frac{dz_n}{(t+z_n)^{1+2s}}
        =\frac{\kappa_{n,s}}{2s  t^{2s}}.
 \end{split}
\end{equation}

We first prove the estimate for~$v\in C_c^\infty(\R^n_+)$.
We recall the definition in~\eqref{eq:article-canonical-map}
and we use~\eqref{eq:fa:tangential-kernel-integral} to write that,
for all~$x'\in\R^{n-1}$ and~$t>0$,
\begin{equation*}
 N_{\R^n_+}v(x',-t)
 =\frac{2s\,t^{2s}}{\kappa_{n,s}}
 \int_{\R^{n-1}\times(0,+\infty)}
 \frac{v(y',y_n)}{(|x'-y'|^2+(t+y_n)^2 )^{\frac{n+2s}{2}}}\,dy'\,dy_n.
\end{equation*}
As a result, applying Minkowski's integral inequality to the integral in~$y_n$, we obtain that
\begin{equation}\label{ncklaeuir23456ghxvwhg0987654}
 \begin{split}
 &\|N_{\R^n_+}v(\cdot,-t)\|_{L^2(\R^{n-1})}
 =\sqrt{\left(\int_{\R^{n-1}}|N_{\R^n_+}v(x',-t)|^2\,dx'\right)}
 \\
 &\qquad\leq\frac{2s\,t^{2s}}{\kappa_{n,s}}\int_0^{+\infty}
 \left\|\int_{\R^{n-1}}
 \frac{v(y',y_n)}{(|\cdot-y'|^2+(t+y_n)^2 )^{\frac{n+2s}{2}}}
 \,dy'\right\|_{L^2(\R^{n-1})}\,dy_n.
 \end{split}
\end{equation}

Now, we exploit Young's convolution inequality 
and we change variable~$\xi:=z'/(t+y_n)$ to find that
\begin{eqnarray*}&&
\left\|\int_{\R^{n-1}}
 \frac{v(y',y_n)}{ (|\cdot-y'|^2+(t+y_n)^2 )^{\frac{n+2s}{2}}}
 \,dy'\right\|_{L^2(\R^{n-1})}
\\&&\quad \leq\left(\int_{\R^{n-1}}\frac{dz'}{(|z'|^2+(t+y_n)^2 )^{\frac{n+2s}{2}}}\right) \|v(\cdot,y_n)\|_{L^2(\R^{n-1})}\\&&\quad=
\frac{1}{(t+y_n)^{1+2s}}
 \int_{\R^{n-1}}\frac{d\xi}{(1+|\xi|^2)^{\frac{n+2s}{2}}}  \|v(\cdot,y_n)\|_{L^2(\R^{n-1})}
 =\frac{\kappa_{n,s}}{(t+y_n)^{1+2s}}  \|v(\cdot,y_n)\|_{L^2(\R^{n-1})}
.
\end{eqnarray*}
Plugging this into~\eqref{ncklaeuir23456ghxvwhg0987654}, 
and using the Cauchy--Schwarz inequality,
we thus conclude that
\begin{equation}\label{eq:article-halfspace-Schur-kernel}\begin{split}
&\|N_{\R^n_+}v(\cdot,-t)\|_{L^2(\R^{n-1})}
\leq 2s\,t^{2s}\int_0^{+\infty}
 \frac{1}{(t+y_n)^{1+2s}}
  \|v(\cdot,y_n)\|_{L^2(\R^{n-1})}
\,dy_n\\&\leq  2s
\left(\int_0^{+\infty}
                  \frac{t^{2s}}{(t+y_n)^{1+2s}y_n^{\frac12}}\,dy_n\right)^{\frac12}
             \left(\int_0^{+\infty}
                  \frac{t^{2s}y_n^{\frac12}}{(t+y_n)^{1+2s}}
                  \|v(\cdot,y_n)\|_{L^2(\R^{n-1})}^2\,dy_n\right)^{\frac12}
.
\end{split}
\end{equation}

We next observe that,
for every~$t>0$,
\begin{equation}\label{SDFre352r7ufdgh}
\int_0^{+\infty}\frac{t^{2s}}{(t+y_n)^{1+2s}y_n^{\frac12}}\,dy_n
 = {t^{-\frac12}}\int_0^{+\infty}
       \frac{d\tau}{\tau^{\frac12}(1+\tau)^{1+2s}}
 ={t^{-\frac12}}\,B\left(\frac12,2s+\frac12\right)
 \end{equation} and similarly, for every~$y_n>0$,
\begin{equation}\label{SDFre352r7ufdgh2}
 \int_0^{+\infty}\frac{t^{2s-\frac12}}{(t+y_n)^{1+2s}}\,dt
 = {y_n^{-\frac12}}\int_0^{+\infty}
       \frac{\tau^{2s-\frac12}}{(1+\tau)^{1+2s}}\,d\tau
       = {y_n^{-\frac12}}B\left(\frac12,2s+\frac12\right).
\end{equation}

Exploiting~\eqref{SDFre352r7ufdgh} into~\eqref{eq:article-halfspace-Schur-kernel}, we see that
\begin{equation*}\begin{split}
&\|N_{\R^n_+}v(\cdot,-t)\|_{L^2(\R^{n-1})}^2
\leq  (2s)^2 B\left(\frac12,2s+\frac12\right)
\int_0^{+\infty} \frac{t^{2s-\frac12}y_n^{\frac12}}{(t+y_n)^{1+2s}}
 \|v(\cdot,y_n)\|_{L^2(\R^{n-1})}^2\,dy_n
.
\end{split}
\end{equation*}
Now we integrate in~$t\in(0,+\infty)$ and we use~\eqref{SDFre352r7ufdgh2}
(together with Tonelli's theorem)
to find that
\begin{equation*}
 \begin{split}
 &\|N_{\R^n_+}v\|_{L^2((\R^n_+)^c)}^2
 =\int_0^{+\infty}\|(N_{\R^n_+}v)(\cdot,-t)\|_{L^2(\R^{n-1})}^2\,dt\\
 &\quad\leq(2s)^2 B\left(\frac12,2s+\frac12\right)
       \int_0^{+\infty}\int_0^{+\infty}
       \frac{t^{2s-\frac12}y_n^{\frac12}}{(t+y_n)^{1+2s}}
                  \|v(\cdot,y_n)\|_{L^2(\R^{n-1})}^2\,dy_n\,dt
                  \\
              &\quad    \leq\left(2s B\left(\frac12,2s+\frac12\right)\right)^2
       \int_0^{+\infty}\|v(\cdot,y_n)\|_{L^2(\R^{n-1})}^2\,dy_n\\
       &\quad=\left(2s B\left(\frac12,2s+\frac12\right)\right)^2
       \|v\|_{L^2(\R^n_+)}^2.
 \end{split}
\end{equation*} This establishes~\eqref{eq:article-halfspace-L2} for
any~$v\in C_c^\infty(\R^n_+)$.

The general case~$v\in L^2(\R^n_+)$ follows by density.
\end{proof}

\subsection{The half-space profile and its energy tails}

Let~$U_s$ be the ground state of the half-space
problem in~\eqref{eq:fc:profile-amplitude}. For~$i=1,\ldots,n-1$, denote its
tangential derivatives by
\begin{equation}\label{eq:profile-tangential-derivatives}
 z_i:= \partial_{x_i}U_s .
\end{equation}

Throughout this subsection, we recall the notation
in~\eqref{recallthenotationntoydtvhjsehj09876} and we write
$$ Y_{\R^n_+}=  \{{N_{\R^n_+}}v:v\in H^s(\R^n_+)\}.$$

We restate the results in~\cite[Theorems~1.4--1.5 and Proposition~6.3]{DMV2026} in the normalized setting given by~\eqref{eq:article-profile}.

\begin{proposition}\label{prop:profile-input}
Let $s\in(0,1)$ and $p\in\big(1,\frac{n+2s}{n-2s}\big)$.
Then there exists a positive ground state $U_s$ of~\eqref{eq:fc:profile-amplitude}.
Every such ground state is bounded in~$\R^n$, smooth in~$\R^n_+$ and
continuous in~$\overline{\R^n_+}$. After a tangential translation,
it is radial in~$x'$ and strictly decreasing in~$|x'|>0$ for every~$x_n>0$.

For every $\varphi\in\XX_s(\R^n_+)$,
\begin{equation}\label{eq:article-profile-equation}
 (U_s,\varphi)_{s,\R^n_+}=\int_{\R^n_+} U_s^p\varphi\,d x.
\end{equation}
Also, $U_s$ and~$z_i=\partial_{x_i}U_s$, for every~$i\in\{1,\ldots,n-1\}$,
belong to~$Y_{\R^n_+}$. The functions $z_1,\ldots,z_{n-1}$ are linearly
independent in~$L^2(\R^n_+)$. For every~$i\in\{1,\ldots,n-1\}$ and
every~$\varphi\in\XX_s(\R^n_+)$,
\begin{equation}\label{eq:profile-linearized-weak}
 (z_i,\varphi)_{s,\R^n_+}=p\int_{\R^n_+} U_s^{p-1}z_i\varphi\,d x.
\end{equation}

\end{proposition}

The aim of subsection is to compute the errors in the energy coming from
the multiplication of the ground state by a cutoff. 

Recalling the notation in~\eqref{eq:multiplier-constant},
for any~$f\in L^2(\R^n)$ and a bounded Lipschitz function~$a$, we have that
\begin{equation}\label{eq:fa:IMS-commutator}
  \begin{split}
 &\iint_{Q_{\R^n_+}}\frac{|f(x)f(y)||a(x)-a(y)|^2}{|x-y|^{n+2s}}\,d x\,d y
 \\&\quad\leq\frac12\iint_{Q_{\R^n_+}}(f(x)^2+f(y)^2)
                      \frac{|a(x)-a(y)|^2}{|x-y|^{n+2s}}\,d x\,d y
                      \leq \Lambda_s(a)\|f\|_{L^2(\R^n)}^2.
 \end{split}
\end{equation}

\begin{lemma}\label{lem:profile-identity}
Let $V\in L^{(p+1)/(p-1)}(\R^n_+)$ and $f\in Y_{\R^n_+}$. Suppose that,
for each~$\varphi\in\XX_s(\R^n_+)$,
\begin{equation}\label{eq:article-localization-equation}
 (f,\varphi)_{s,\R^n_+}=\int_{\R^n_+} Vf\varphi\,d x.
\end{equation}
Then, for every bounded Lipschitz function $a$ in $\R^n$,
\begin{equation}\label{eq:article-IMS}
 \|af\|_{s,\R^n_+}^2=\int_{\R^n_+} V(af)^2\,d x+
 \frac{c_{n,s}}2\iint_{Q_{\R^n_+}}
 \frac{f(x)f(y)(a(x)-a(y))^2}{|x-y|^{n+2s}}\,d x\,d y.
\end{equation}
\end{lemma}

\begin{proof}Since~$f\in Y_{\R^n_+}$, we have that~$ f=N_{\R^n_+}f$, therefore
we infer from Lemma~\ref{lem:halfspace-L2} that~$f\in L^2(\R^n)$.
This allows us to use Lemma~\ref{lem:bounded-multiplier} to conclude that~$
a^2f\in\XX_s(\R^n_+)$. Hence, we can use~$a^2f$ as a test function in~\eqref{eq:article-localization-equation}, thus obtaining that
$$
(f,a^2f)_{s,\R^n_+}=\int_{\R^n_+} Va^2f^2\,d x.$$
Namely, recalling~\eqref{eq:article-regional-form},
\begin{equation}\label{eq:fa:IMS-tested-equation}
 \begin{split}
 &\frac{c_{n,s}}2\iint_{Q_{\R^n_+}}
 \frac{(f(x)-f(y))(a^2(x)f(x)-a^2(y)f(y))}{|x-y|^{n+2s}}\,dx\,dy
 +\int_{\R^n_+}a^2f^2\,dx
 \\&\qquad\qquad=\int_{\R^n_+}Va^2f^2\,dx.
 \end{split}
\end{equation}

We observe that
\begin{equation}\label{eq:fa:IMS-algebra}
 \begin{split}
 &(f(x)-f(y))(a^2(x)f(x)-a^2(y)f(y))\\
 &\quad=a^2(x)f^2(x)+a^2(y)f^2(y)-(a^2(x)+a^2(y) )f(x)f(y)\\
 &\quad=(a(x)f(x)-a(y)f(y))^2 -f(x)f(y)(a(x)-a(y))^2,
 \end{split}
\end{equation}
therefore
\begin{equation*}
 \begin{split}
 \|af\|_{s,\R^n_+}^2&=
 \frac{c_{n,s}}2\iint_{Q_{\R^n_+}}
 \frac{|a(x)f(x)-a(y)f(y)|^2}{|x-y|^{n+2s}}\,dx\,dy+\int_{\R^n_+}a^2f^2\,dx\\
 &=\frac{c_{n,s}}2\iint_{Q_{\R^n_+}}
 \frac{(f(x)-f(y))(a^2(x)f(x)-a^2(y)f(y))}{|x-y|^{n+2s}}\,dx\,dy\\
 &\qquad+\frac{c_{n,s}}2\iint_{Q_{\R^n_+}}
 \frac{f(x)f(y)(a(x)-a(y))^2}{|x-y|^{n+2s}}\,dx\,dy+\int_{\R^n_+}a^2f^2\,dx.
 \end{split}
\end{equation*}
The desired result then follows from this and~\eqref{eq:fa:IMS-tested-equation}.
\end{proof}

Let now~$\chi\in C_c^\infty(B_2,[0,1])$ with~$\chi=1$ in~$B_1$.
For every~$R\geq1$, let also
\begin{equation}\label{eq:cutoff-definitions}
 \chi_R(x):=\chi\!\left(\frac{x}{R}\right)
 \qquad\text{and}\qquad \eta_R(x):=1-\chi_R(x).
\end{equation}

\begin{lemma}\label{lem:profile-localization}
Let $V\in L^{(p+1)/(p-1)}(\R^n_+)$ and $f\in Y_{\R^n_+}$ satisfy,
for every $\varphi\in\XX_s(\R^n_+)$,
\begin{equation}\label{jwerASDG2547ghj}
(f,\varphi)_{s,\R^n_+}=\int_{\R^n_+} Vf\varphi\,d x.\end{equation}
Let $\vartheta\in C_c^\infty(\R^n,[0,1])$ with~$\vartheta=1$ in~$B_\rho$ for some~$\rho\in(0,1)$, and let~$\vartheta_\eps(x):=\vartheta(\eps x)$.

Then, for~$\eps$ sufficiently small,
\begin{equation}\label{eq:fa:general-profile-cutoff}
 \|(1-\vartheta_\eps )f\|_{s,\R^n_+}\leq C\eps^s \|f\|_{L^2(\R^n)}
\end{equation} and,
for every~$R\geq1$ sufficiently large,
\begin{equation}\label{eq:article-profile-localization}
 \|\eta_Rf\|_{s,\R^n_+}^2+
 \|f-N_{\R^n_+}(\chi_R f)\|_{s,\R^n_+}^2\leq\frac{ C}{R^{2s}}{\|f\|_{L^2(\R^n)}^2},
\end{equation}
where $C>0$ depends only on $n$, $s$, $p$, $V$, $\vartheta$ and~$\chi$.
\end{lemma}

\begin{proof}By H\"older's inequality with conjugate exponents~$(p+1)/(p-1)$ and~$(p+1)/2$,
\begin{equation*}
 \begin{split}
 \left|\int_{\R^n_+}V(1-\vartheta_\eps)^2f^2\,d x\right|
 &=\left|\int_{\R^n_+\setminus B_{\rho/\eps}}V(1-\vartheta_\eps)^2f^2\,d x\right|\\
 &\leq\|V\|_{L^{\frac{p+1}{p-1}}(\R^n_+\setminus B_{\rho/\eps})}
       \|(1-\vartheta_\eps)f\|_{L^{p+1}(\R^n_+)}^2.
 \end{split}
\end{equation*}
Also, since~$p+1\in[2,2^*_s]$, we can employ~\eqref{eq:fa:halfspace-sobolev} with~$t:=p+1$ and obtain that
\begin{equation*}
 \left|\int_{\R^n_+ }V(1-\vartheta_\eps)^2f^2\,d x\right|
 \leq C \|V\|_{L^{\frac{p+1}{p-1}}(\R^n_+\setminus B_{\rho/{\eps}})}
\|(1-\vartheta_\eps)f\|_{s,\R^n_+}^2 .
\end{equation*}
In light of the integrability of~$V$, we can take~$\eps$ sufficiently small in such a way that
\begin{equation}\label{cbhjewj12345tycvbXCV}
 \left|\int_{\R^n_+ }V(1-\vartheta_\eps)^2f^2\,d x\right|
 \leq \frac12\|(1-\vartheta_\eps)f\|_{s,\R^n_+}^2 .
\end{equation}

Now we use~\eqref{eq:article-IMS} with~$a:=1-\vartheta_\eps$ and find that
\begin{eqnarray*}
\|(1-\vartheta_\eps)f\|_{s,\R^n_+}^2
=\int_{\R^n_+} V(1-\vartheta_\eps)^2f^2\,d x+
 \frac{c_{n,s}}2\iint_{Q_{\R^n_+}}
 \frac{f(x)f(y)(\vartheta_\eps(y)-\vartheta_\eps(x))^2}{|x-y|^{n+2s}}\,d x\,d y.
\end{eqnarray*}
From this, \eqref{eq:fa:IMS-commutator} and~\eqref{cbhjewj12345tycvbXCV},
we deduce that
\begin{eqnarray*}
\|(1-\vartheta_\eps)f\|_{s,\R^n_+}^2\le
\frac12\|(1-\vartheta_\eps)f\|_{s,\R^n_+}^2
+\frac{c_{n,s}\eps^{2s}}2\Lambda_s(1-\vartheta)\|f\|_{L^2(\R^n)}^2,
\end{eqnarray*} 
from which we deduce~\eqref{eq:fa:general-profile-cutoff}. 

The estimate in~\eqref{eq:article-profile-localization} follows from~\eqref{eq:fa:general-profile-cutoff} by taking~$\eps:=1/R$ and~$\vartheta:=\chi$ and observing that, by the minimization in~\eqref{eq:fa:minimizing-extension},
\begin{equation*}
 \|f-N_{\R^n_+}(\chi_Rf)\|_{s,\R^n_+}^2
 =\|N_{\R^n_+}(\eta_R f)\|_{s,\R^n_+}^2\leq\|\eta_R f\|_{s,\R^n_+}^2.
\qedhere
\end{equation*}
\end{proof}

\begin{corollary}\label{cor:profile-cutoff}
Let $\vartheta\in C_c^\infty(\R^n,[0,1])$ with~$\vartheta=1$ in~$B_\rho$ for some~$\rho\in(0,1)$, and let~$\vartheta_\eps(x):=\vartheta(\eps x)$.
Then $U_s$ and~$ \partial_{x_i}U_s$ with $i=1,\dots,n-1$ satisfy~\eqref{eq:fa:general-profile-cutoff} and \eqref{eq:article-profile-localization}. 

Moreover,
\begin{equation}\label{eq:article-raw-cutoff}
 \|(1-\vartheta_\eps)U_s\|_{s,\R^n_+}
 +\|U_s^p-(\vartheta_\eps U_s)^p\|_{L^{\frac{p+1}{p}}(\R^n_+)}
 \leq C\eps^s .
\end{equation}

Also, setting~$W_R:= N_{\R^n_+}(\chi_RU_s)$,
\begin{equation}\label{eq:article-cutoff-energy}
 \big|\EE_{1,\R^n_+}(W_R)-\EE_{1,\R^n_+}(U_s)\big|\leq \frac{C}{R^{2s}}.
\end{equation}
The constant $C$ depends only on $n$, $s$, $p$, $\|U_s\|_{L^{2}(\R^n)}$, $\|U_s\|_{L^{p+1}(\R^n)}$, $\vartheta$ and~$\chi$.
\end{corollary}

\begin{proof}
By~\eqref{eq:article-profile-equation} and~\eqref{eq:profile-linearized-weak} in
Proposition~\ref{prop:profile-input}, we know that~$U_s$
and~$z_i=\partial_{x_i}U_s$ solve the equation
in~\eqref{jwerASDG2547ghj} with~$V:=U_s^{p-1}$ and~$V:=pU_s^{p-1}$, respectively. In both cases, the potential~$V$ satisfies the integrability
assumption in Lemma~\ref{lem:profile-localization}, since
\begin{equation*}
 \|U_s^{p-1}\|_{L^{\frac{p+1}{p-1}}(\R^n_+)}=\|U_s\|_{L^{p+1}(\R^n_+)}^{p-1}<+\infty .
\end{equation*}
Accordingly, $U_s$ and~$ \partial_{x_i}U_s$ with $i=1,\dots,n-1$ satisfy~\eqref{eq:fa:general-profile-cutoff} and \eqref{eq:article-profile-localization}. 

In particular, by~\eqref{eq:fa:general-profile-cutoff} with~$f:=U_s$ and~$a:=1-\vartheta_\eps$,
\begin{equation}\label{cnasudq234567io43iopuyio}
\|(1-\vartheta_\eps)U_s\|_{s,\R^n_+}\leq C\eps^s \|U_s\|_{L^2(\R^n)}.
\end{equation} This, together with~\eqref{eq:fa:halfspace-sobolev}, applied here
with~$t:=p+1$, gives that
\begin{equation}\label{eq:fa:raw-cutoff-absorption}
 \|(1-\vartheta_\eps)U_s\|_{L^{p+1}(\R^n_+)}\leq 
 C\|(1-\vartheta_\eps)U_s\|_{s,\R^n_+}\leq C\eps^s \|U_s\|_{L^2(\R^n)}.
\end{equation}

Moreover, by the mean value theorem for the function~$t\mapsto t^p$
in~$[0,U_s(x)]$, we have that
\begin{equation*}
 |U_s^p(x)- \vartheta_\eps^p(x)U_s^p(x) |
 \leq pU_s^{p-1}(x)|(1-\vartheta_\eps( x))U_s(x)|.
\end{equation*}
As a consequence,
by H\"older's inequality with exponents~$p$ and~$p/(p-1)$ and~\eqref{eq:fa:raw-cutoff-absorption},
\begin{equation}\label{eq:fa:nonlinear-cutoff}
  \begin{split}&
 \|U_s^p-(\vartheta_\eps U_s)^p\|_{L^{\frac{p+1}{p}}(\R^n_+)}
 =\left(\int_{\R^n_+}|U_s^p(x)-\vartheta_\eps^p(x)U_s^p(x)|^{\frac{p+1}p}\,dx\right)^{\frac{p}{p+1}} \\
 &\qquad \le p\left(\int_{\R^n_+}
 U_s^{\frac{(p-1)(p+1)}p}(x)|(1-\vartheta_\eps( x))U_s(x)|^{\frac{p+1}p}
 \,dx\right)^{\frac{p}{p+1}} 
 \\
 &\qquad\leq p\|U_s\|_{L^{p+1}(\R^n_+)}^{p-1}
              \|(1-\vartheta_\eps )U_s\|_{L^{p+1}(\R^n_+)}
 \leq C\eps^s \|U_s\|_{L^{p+1}(\R^n_+)}^{p-1}\|U_s\|_{L^2(\R^n)}.
 \end{split}
\end{equation}
This and~\eqref{cnasudq234567io43iopuyio} entail~\eqref{eq:article-raw-cutoff}.

It remains to establish~\eqref{eq:article-cutoff-energy}.
For this, we notice that~$0\leq W_R\leq U_s$.
We set~$e_R:= U_s-W_R$ and we have that
\begin{equation*}
  \begin{split}
 &0\leq (U_s-e_R)^{p+1}-U_s^{p+1}+(p+1)U_s^pe_R\\
 &\qquad=p(p+1)e_R^2\int_0^1(1-t)(U_s-te_R)^{p-1}\,d t
 \leq\frac{p(p+1)}2U_s^{p-1}e_R^2 .
 \end{split}
\end{equation*}
We also note that, using~$e_R$ as a test function in~\eqref{eq:article-profile-equation},
$$ (U_s,e_R)_{s,\R^n_+}=\int_{\R^n_+} U_s^pe_R\,d x.
$$
Thus,
\begin{equation*}
  \begin{split}
 &\EE_{1,\R^n_+}(W_R)-\EE_{1,\R^n_+}(U_s)
 \\&= \frac{c_{n,s}}4\iint_{Q_{\R^n_+}}
       \frac{|W_R(x)-W_R(y)|^2}{|x-y|^{n+2s}}\,d x\,d y+\int_{\R^n_+} 
       \frac{W_R^2(x)}2-\frac{|W_R(x)|^{p+1}}{p+1}
       \,d x\\&\qquad-
       \frac{c_{n,s}}4\iint_{Q_{\R^n_+}}
       \frac{|U_s(x)-U_s(y)|^2}{|x-y|^{n+2s}}\,d x\,d y-\int_{\R^n_+} 
       \frac{U_s^2(x)}2-\frac{|U_s(x)|^{p+1}}{p+1}
       \,d x
 \\&=
 -(U_s,e_R)_{s,\R^n_+}+\frac12\|e_R\|_{s,\R^n_+}^2
       -\frac1{p+1}\int_{\R^n_+}\big((U_s-e_R)^{p+1}-U_s^{p+1}\big)\,d x\\
 &=\frac12\|e_R\|_{s,\R^n_+}^2
 -\frac1{p+1}\int_{\R^n_+}\big((U_s-e_R)^{p+1}-U_s^{p+1}+(p+1)U_s^pe_R\big)\,d x\\
 &\le  \frac12\|e_R\|_{s,\R^n_+}^2
 +\frac{p}{2}\int_{\R^n_+}U_s^{p-1}e_R^2\,d x.
 \end{split}
\end{equation*}

We now use H\"older's inequality and~\eqref{eq:fa:halfspace-sobolev}
and we see that
$$ \EE_{1,\R^n_+}(W_R)-\EE_{1,\R^n_+}(U_s)
\le\frac12\|e_R\|_{s,\R^n_+}^2
 +\frac{p}{2}\|U\|_{L^{p+1}(\R^n_+)}^{p-1}\|e_R\|_{L^{p+1}(\R^n_+)}^2\le C \|e_R\|_{s,\R^n_+}^2.
 $$
The desired result in~\eqref{eq:article-cutoff-energy}
then follows from this and~\eqref{eq:article-profile-localization}.
\end{proof}

\begin{lemma}\label{lem:pair-moments}
Let either~$f=U_s$ or $f=z_i=\partial_{x_i}U_s$ for some $i\in\{1,\ldots,n-1\}$. Then, for every $R\geq1$,
\begin{equation}\label{eq:article-pair-tail}
 \int_{\R^n_+\setminus B_R}f^2\,d x+
 \iint_{Q_{\R^n_+}\setminus(B_R\times B_R)}
       \frac{|f(x)-f(y)|^2}{|x-y|^{n+2s}}\,d x\,d y
 \leq \frac{C}{R^{2s}},
\end{equation} where~$C$ depends only on $n$, $s$, $p$, $\|f\|_{L^{2}(\R^n)}$, and~$\chi$.

Moreover, for every $R\geq1$,
\begin{equation}\label{eq:article-tail-transfer}
 \frac{c_{n,s}}2
 \iint_{Q_{\R^n_+}\setminus(B_{2R}\times B_{2R})}
       \frac{|f(x)-f(y)|^2}{|x-y|^{n+2s}}\,d x\,d y
 \leq4\left(\|\eta_Rf\|_{s,\R^n_+}^2+
          c_{n,s}\Lambda_s(\eta_R)\|f\|_{L^2(\R^n)}^2\right).
\end{equation}
\end{lemma}

\begin{proof} We recall that if~$x\in\R^n\setminus B_{2R}$, then~$\eta_R(x)=1$. Hence, for all~$x$, $y\in\R^n\setminus B_{2R}$,
\begin{equation}\label{eq:article-tail-decomposition}
 f(x)-f(y)=\eta_R(x)f(x)-\eta_R(y)f(y)-f(y)(\eta_R(x)-\eta_R(y)).
\end{equation}
Thus, recalling~\eqref{eq:multiplier-constant},
\begin{equation}\label{eq:fa:pair-tail-transfer-calculation}
  \begin{split}
 &\iint_{Q_{\R^n_+}\setminus(B_{2R}\times B_{2R})}
       \frac{|f(x)-f(y)|^2}{|x-y|^{n+2s}}\,d x\,d y\\
 &\leq4\iint_{Q_{\R^n_+}}
  \frac{|\eta_R(x)f(x)-\eta_R(y)f(y)|^2}{|x-y|^{n+2s}}\,d x\,d y
 +4\int_{\R^n} f(y)^2\int_{\R^n}
  \frac{|\eta_R(x)-\eta_R(y)|^2}{|x-y|^{n+2s}}\,d x\,d y\\
 &\leq\frac{8}{c_{n,s}}\|\eta_Rf\|_{s,\R^n_+}^2
            +4\Lambda_s(\eta_R)\|f\|_{L^2(\R^n)}^2 ,
 \end{split}
\end{equation}
which entails~\eqref{eq:article-tail-transfer}.

Also, in light of~\eqref{eq:fa:multiplier-scale}, we have that~$\Lambda_s(\eta_R)=R^{-2s}\Lambda_s(1-\chi)$ and
from Corollary~\ref{cor:profile-cutoff} 
we deduce that~$\|\eta_Rf\|_{s,\R^n_+}^2\leq CR^{-2s}$.
In particular,
\begin{equation}\label{eq:fa:interior-tail-calculation}
 \int_{\R^n_+\setminus B_{2R}} f^2\,d x
 \leq \|\eta_R f\|_{s,\R^n_+}^2\leq CR^{-2s}.
\end{equation}
These considerations give~\eqref{eq:article-pair-tail}.
\end{proof}

\begin{lemma}\label{lem:profile-weights}
Let either~$f=U_s$ or $f=z_i=\partial_{x_i}U_s$ for some~$i\in\{1,\ldots,n-1\}$, and let~$\beta\in(0,2s)$.
Then $(1+|x|)^{\beta/2}f\in\XX_s(\R^n_+)$ and
\begin{equation}\label{eq:article-weighted-moments}
 \int_{\R^n_+} (1+|x|)^\beta f^2(x)\,d x+
 \iint_{Q_{\R^n_+}}(1+|x|+|y|)^\beta
       \frac{|f(x)-f(y)|^2}{|x-y|^{n+2s}}\,d x\,d y<+\infty .
\end{equation}
Moreover, for every $\eps\in(0,1]$,
\begin{equation}\label{eq:article-truncated-second-moment}
  \begin{split}
 &\iint_{Q_{\R^n_+}}\left(\min\{\eps(1+|x|+|y|),1\}\right)^2
       \frac{|f(x)-f(y)|^2}{|x-y|^{n+2s}}\,d x\,d y\\
 &\qquad+\int_{\R^n_+}\left(\min\{\eps(1+|x|),1\}\right)^2 f^2(x)\,d x
 \leq C\eps^{2s},
 \end{split}
\end{equation}
where~$C$ depends only on $n$, $s$, $p$, and~$\|f\|_{L^{2}(\R^n)}$.
\end{lemma}

\begin{proof}
Let either~$V:= U_s^{p-1}$ or~$V:= pU_s^{p-1}$.
Set also~$w(x):= (1+|x|)^{\beta/2}$ and~$w_N(x):= \min\{w(x),N\}$.
Since $0<\beta/2<1$, the mean value theorem and the 
subadditivity of~$t^{\beta/2}$ give
\begin{equation*}
 |w_N(x)-w_N(y)|\leq |w(x)-w(y)|
 \leq\min\left\{\frac{\beta}2|x-y|,|x-y|^{\frac{\beta}{2}}\right\}.
\end{equation*}
Thus, recalling the definition
of~$\Lambda_s$ in~\eqref{eq:multiplier-constant}, we have that
\begin{equation}\label{eq:fa:weight-radial-integral}
 \Lambda_s(w_N)\leq\Lambda_s(w)\leq|\mathbb S^{n-1}|
 \left(\frac{\beta^2}{4}\int_0^1r^{1-2s}\,d r+
       \int_1^{+\infty} r^{\beta-1-2s}\,d r\right)<+\infty .
\end{equation}

Let now~$C_{n,s,p}$ be the constant in~\eqref{eq:fa:halfspace-sobolev} with~$t:=p+1$.
Since $V\in L^{\frac{p+1}{p-1}}(\R^n_+)$, we can choose $L>0$ such that
\begin{equation}\label{choiceLLLLLdyu3i}
 C_{n,s,p}^2\|V\|_{L^{\frac{p+1}{p-1}}(\R^n_+\setminus B_L)}\leq\frac12.
\end{equation}

We claim that
\begin{equation}\label{bcjsahjclaim372825ti32}\sup_{N\ge1}
\|w_Nf\|_{s,\R^n_+}<+\infty.\end{equation}
For this, we use~\eqref{eq:article-IMS}
with~$a:=w_N$ and we find that
\begin{equation}\label{cnafuwgu4iti45837qwsd3erdfv5tygh7uijk9o}
 \|w_Nf\|_{s,\R^n_+}^2=\int_{\R^n_+} V(w_N f)^2\,d x+
 \frac{c_{n,s}}2\iint_{Q_{\R^n_+}}
 \frac{f(x)f(y)(w_N(x)-w_N(y))^2}{|x-y|^{n+2s}}\,d x\,d y.
\end{equation}

We observe that if~$x\in B_L$, then $w_N(x)^2\leq(1+L)^\beta$. Therefore,
by H\"older's inequality
with exponents~$\frac{p+1}{p-1}$ and~$\frac{p+1}{2}$ and~\eqref{eq:fa:halfspace-sobolev},
\begin{eqnarray*}
&& \left|\int_{\R^n_+\cap B_L}V(w_Nf)^2\,d x\right|
 \leq(1+L)^\beta\int_{\R^n_+\cap B_L}|V|f^2\,d x
 \\&&\qquad\leq(1+L)^\beta\|V\|_{L^{\frac{p+1}{p-1}}(\R^n_+)}
             \|f\|_{L^{p+1}(\R^n_+)}^2
             \leq (1+L)^\beta C_{n,s,p}^2\|V\|_{L^{\frac{p+1}{p-1}}(\R^n_+)}
             \|f\|_{s,\R^n_+}^2.
\end{eqnarray*}

Moreover, by H\"older's inequality, \eqref{eq:fa:halfspace-sobolev}
and~\eqref{choiceLLLLLdyu3i},
\begin{equation*}
 \begin{split}
& \left|\int_{\R^n_+\setminus B_L}Vw_N^2f^2\,d x\right|
 \leq\|V\|_{L^{\frac{p+1}{p-1}}(\R^n_+\setminus B_L)}
             \|w_Nf\|_{L^{p+1}(\R^n_+)}^2\\
 &\qquad\leq C_{n,s,p}^2\|V\|_{L^{\frac{p+1}{p-1}}(\R^n_+\setminus B_L)}
             \|w_Nf\|_{s,\R^n_+}^2
 \leq\frac12\|w_Nf\|_{s,\R^n_+}^2.
 \end{split}
\end{equation*}

We also use~\eqref{eq:fa:IMS-commutator} with~$a:=w_N$ and~\eqref{eq:fa:weight-radial-integral} to see that
\begin{equation*}
 \begin{split}
 &\left|\frac{c_{n,s}}2\iint_{Q_{\R^n_+}}
 \frac{f(x)f(y)|w_N(x)-w_N(y)|^2}{|x-y|^{n+2s}}\,d x\,d y\right|\\
 &\qquad\qquad\leq\frac{c_{n,s}}2\Lambda_s(w_N)\|f\|_{L^2(\R^n)}^2
 \leq\frac{c_{n,s}}2\Lambda_s(w)\|f\|_{L^2(\R^n)}^2.
 \end{split}
\end{equation*}

Gathering these observations into~\eqref{cnafuwgu4iti45837qwsd3erdfv5tygh7uijk9o} we thus conclude that
\begin{equation*}
 \|w_Nf\|_{s,\R^n_+}^2
\leq(1+L)^\beta C_{n,s,p}^2\|V\|_{L^{\frac{p+1}{p-1}}(\R^n_+)}
             \|f\|_{s,\R^n_+}^2
       +\frac12\|w_Nf\|_{s,\R^n_+}^2
+\frac{c_{n,s}}2\Lambda_s(w)\|f\|_{L^2(\R^n)}^2.
\end{equation*} Namely,
\begin{equation*}
\|w_Nf\|_{s,\R^n_+}^2
 \leq2(1+L)^\beta C_{n,s,p}^2\|V\|_{L^{\frac{p+1}{p-1}}(\R^n_+)}
             \|f\|_{s,\R^n_+}^2
       +{c_{n,s}}\Lambda_s(w)\|f\|_{L^2(\R^n)}^2,
\end{equation*} which entails~\eqref{bcjsahjclaim372825ti32}.

From~\eqref{bcjsahjclaim372825ti32} and 
Fatou's lemma we obtain that
$$\frac{c_{n,s}}2\iint_{Q_{\R^n_+}}
 \frac{|w(x)f(x)-w(y)f(y)|^2}{|x-y|^{n+2s}}\,d x\,d y
       +\int_{\R^n_+}w^2f^2\,d x
       \leq\liminf_{N\to\infty}\|w_Nf\|_{s,\R^n_+}^2<+\infty.
$$

Furthermore, we have that
\begin{equation*}
 \begin{split}
 &\iint_{Q_{\R^n_+}}w^2(x)
       \frac{|f(x)-f(y)|^2}{|x-y|^{n+2s}}\,d x\,d y\\
 &\quad\leq2\iint_{Q_{\R^n_+}}
       \frac{|w(x)f(x)-w(y)f(y)|^2}{|x-y|^{n+2s}}\,d x\,d y+2\int_{\R^n}f^2(y)\int_{\R^n}
       \frac{|w(x)-w(y)|^2}{|x-y|^{n+2s}}\,d x\,d y\\
 &\quad\leq\frac4{c_{n,s}}\|wf\|_{s,\R^n_+}^2
       +2\Lambda_s(w)\|f\|_{L^2(\R^n)}^2
 \end{split}
\end{equation*} and similarly
\begin{equation*}
 \iint_{Q_{\R^n_+}}w^2(y)\frac{|f(x)-f(y)|^2}{|x-y|^{n+2s}}\,d x\,d y
 \leq\frac4{c_{n,s}}\|wf\|_{s,\R^n_+}^2
       +2\Lambda_s(w)\|f\|_{L^2(\R^n)}^2.
\end{equation*}

Also,
\begin{equation*}
 (1+|x|+|y|)^\beta
 \leq2^\beta\max\{(1+|x|)^\beta,(1+|y|)^\beta\}
 \leq2^\beta(w^2(x)+w^2(y)),
\end{equation*} therefore
\begin{equation*}\begin{split}
 &\iint_{Q_{\R^n_+}}(1+|x|+|y|)^\beta
       \frac{|f(x)-f(y)|^2}{|x-y|^{n+2s}}\,d x\,d y\\
 &\qquad\leq
 2^\beta \iint_{Q_{\R^n_+}}w^2(x)
       \frac{|f(x)-f(y)|^2}{|x-y|^{n+2s}}\,d x\,d y
       + \iint_{Q_{\R^n_+}}w^2(y)\frac{|f(x)-f(y)|^2}{|x-y|^{n+2s}}\,d x\,d y\\&\qquad\le
 \frac{2^{\beta+3}}{c_{n,s}}\|wf\|_{s,\R^n_+}^2
       +2^{\beta+2}\Lambda_s(w)\|f\|_{L^2(\R^n)}^2<+\infty,
 \end{split}
\end{equation*} which completes the proof of~\eqref{eq:article-weighted-moments}.

It remains to prove~\eqref{eq:article-truncated-second-moment}.
For $t\geq4$, the condition $1+|x|+|y|>t$ implies
\begin{equation*}
 \max\{|x|,|y|\}\geq\frac{|x|+|y|}{2}
 >\frac{t-1}{2}\geq\frac t4.
\end{equation*}
Thus, taking $R:=t/4$ in~\eqref{eq:article-pair-tail}, we obtain that
\begin{equation}\label{eq:fa:weighted-pair-level-bound}
 \begin{split}
 &\iint_{Q_{\R^n_+}\cap\{1+|x|+|y|>t\}}
       \frac{|f(x)-f(y)|^2}{|x-y|^{n+2s}}\,d x\,d y\\&\qquad
       \leq\iint_{Q_{\R^n_+}\setminus(B_{t/4}\times B_{t/4})}
       \frac{|f(x)-f(y)|^2}{|x-y|^{n+2s}}\,d x\,d y
 \leq\frac{C}{t^{2s}}.
 \end{split}
\end{equation}
Similarly,
\begin{equation}\label{eq:fa:weighted-interior-level-bound}
 \int_{\R^n_+\cap\{1+|x|>t\}} f^2(x)\,d x
 \leq\int_{\R^n_+\setminus B_{t/4}}f^2(x) \,d x
 \leq\frac{C}{t^{2s}}.
\end{equation}

Moreover,
testing the equation for~$f$ with~$f$ and recalling that~$0\leq V\leq p\|U_s\|_{L^\infty(\R^n_+)}^{p-1}$,
\begin{equation*}
 \|f\|_{s,\R^n_+}^2
 =\int_{\R^n_+}Vf^2\,d x
 \leq p\|U_s\|_{L^\infty(\R^n_+)}^{p-1}\|f\|_{L^2(\R^n)}^2.
\end{equation*}
In particular,
\begin{equation*}
 \iint_{Q_{\R^n_+}}\frac{|f(x)-f(y)|^2}{|x-y|^{n+2s}}\,d x\,d y
 +\int_{\R^n_+} f^2(x)\,d x
 \leq C,
\end{equation*}
where $C$ depends only on $n$, $s$, $p$, and $\|f\|_{L^2(\R^n)}$.
Accordingly,
\eqref{eq:fa:weighted-pair-level-bound} and~\eqref{eq:fa:weighted-interior-level-bound} are valid for every~$t\geq1$.

Now, for every $r\geq0$ and $\eps\in(0,1]$,
\begin{equation}\label{eq:fa:truncated-weight-integral}
 \big(\min\{\eps r,1\}\big)^2
 =2\eps^2\int_0^{\min\{r,\eps^{-1}\}}t\,d t
 =2\eps^2\int_0^{\eps^{-1}}t\,\ind_{\{t<r\}}\,d t.
\end{equation}
We use this identity with~$r:=1+|x|+|y|$ and Tonelli's theorem to obtain
from~\eqref{eq:fa:weighted-pair-level-bound} that
\begin{equation*}
 \begin{split}
 &\iint_{Q_{\R^n_+}}\big(\min\{\eps(1+|x|+|y|),1\}\big)^2
       \frac{|f(x)-f(y)|^2}{|x-y|^{n+2s}}\,d x\,d y\\
 &=2\eps^2\int_0^{\eps^{-1}}t
       \iint_{Q_{\R^n_+}\cap\{1+|x|+|y|>t\}}
       \frac{|f(x)-f(y)|^2}{|x-y|^{n+2s}}\,d x\,d y\,d t\\
 &\leq C\eps^2\left(\int_0^1t\,d t+\int_1^{\eps^{-1}}t^{1-2s}\,d t\right)\le
 C\eps^{2s}.
 \end{split}
\end{equation*}

Applying instead~\eqref{eq:fa:truncated-weight-integral}
with~$r:=1+|x|$, we obtain from~\eqref{eq:fa:weighted-interior-level-bound}
that
\begin{equation*}
 \begin{split}
 &\int_{\R^n_+}\big(\min\{\eps(1+|x|),1\}\big)^2f(x)^2\,d x
=2\eps^2\int_0^{\eps^{-1}}t
       \int_{\R^n_+\cap\{1+|x|>t\}}f(x)^2\,d x\,d t\\
 &\qquad
 \leq C\eps^2\left(\int_0^1t\,d t+\int_1^{\eps^{-1}}t^{1-2s}\,d t\right)\le C\eps^{2s}.
 \end{split}
\end{equation*}
The proof of~\eqref{eq:article-truncated-second-moment} is thereby complete.
\end{proof}

\begin{lemma}\label{lem:scaled-multiplier}
For every~$\eps\in(0,1]$, let~$m_\eps:\R^n_+\to\R$ be such that, for every~$y\in\R^n_+$,
\begin{equation}\label{eq:scaled-multiplier-values}
 |m_\eps(y)|\leq M\min\{\eps(1+|y|),1\} 
\end{equation}
and, for every~$x$, $y\in\R^n_+$,
\begin{equation}\label{eq:scaled-multiplier-differences}
 |m_\eps(x)-m_\eps(y)|\leq M\min\{\eps|x-y|,1\},
\end{equation} for some~$M>0$.

Then, for every~$\beta\in(0,2s)$ and every~$f$ satisfying~\eqref{eq:article-weighted-moments},
\begin{equation*}
  \begin{split}
 \|m_\eps f\|_{H^s(\R^n_+)}^2
 &\leq C\eps^\beta\int_{\R^n_+} (1+|y|)^\beta f^2(y)\,d y\\
 &\quad+C\eps^\beta\iint_{Q_{\R^n_+}}(1+|x|+|y|)^\beta
             \frac{|f(x)-f(y)|^2}{|x-y|^{n+2s}}\,d x\,d y
       +C\eps^{2s}\|f\|_{L^2(\R^n_+)}^2 ,
 \end{split}
\end{equation*}
where~$C>0$ depends only on $n$, $s$, $\beta$, and~$M$.
\end{lemma}


\begin{proof}
We use~\eqref{eq:fa:multiplier-product} with~$a:=m_\eps$ and~$v:=f$ and we see that
$$ |m_\eps(x)f(x)-m_\eps(y)f(y)|^2\leq
 2|m_\eps(x)|^2|f(x)-f(y)|^2+2|f(y)|^2|m_\eps(x)-m_\eps(y)|^2.
$$ Consequently, using~\eqref{eq:scaled-multiplier-values} and~\eqref{eq:scaled-multiplier-differences},
\begin{eqnarray*}
&& [m_\eps f]_{s,\R^n_+}^2=\frac{c_{n,s}}2
 \iint_{\R^n_+\times\R^n_+}
         \frac{|m_\eps(x)f(x)-m_\eps(y)f(y)|^2}{|x-y|^{n+2s}}\,d x\,d y\\
         && \le
  {M^2}\,c_{n,s}
 \iint_{\R^n_+\times\R^n_+}
         \frac{(\min\{\eps(1+|x|),1\})^2|f(x)-f(y)|^2+|f(y)|^2
        (\min\{\eps|x-y|,1\})^2}{|x-y|^{n+2s}}\,d x\,d y   .
\end{eqnarray*}
Since $(\min\{t,1\})^2\leq t^\beta$ for $t\geq0$, we obtain that
\begin{equation*}
  \begin{split}
 [m_\eps f]_{s,\R^n_+}^2
 &\leq C\eps^\beta\iint_{\R^n_+\times\R^n_+}
         \frac{(1+|x|)^\beta|f(x)-f(y)|^2}{|x-y|^{n+2s}}\,d x\,d y\\
 &\qquad\quad+C\int_{\R^n_+} |f(y)|^2\int_{\R^n}
            \frac{\min\{\eps|x-y|,1\}^2}{|x-y|^{n+2s}}\,d x\,d y\\
 &\leq C\eps^\beta \iint_{Q_{\R^n_+}}(1+|x|+|y|)^\beta
 \frac{|f(x)-f(y)|^2}{|x-y|^{n+2s}}\,d x\,d y
 +C\eps^{2s}\|f\|_{L^2(\R^n_+)}^2.
 \end{split}
\end{equation*}

Moreover, by \eqref{eq:scaled-multiplier-values},
\begin{equation*}
 \|m_\eps f\|_{L^2(\R^n_+)}^2
 \leq C\int_{\R^n_+}(\min\{\eps(1+|x|),1\})^2f^2(x)\,d x
 \leq C\eps^\beta\int_{\R^n_+}(1+|x|)^\beta f^2(x)\,d x.
\end{equation*}
These considerations complete the proof.
\end{proof}

\section{Compactness on rescaled domains and the linearized equation}\label{sec:compactness}

\subsection{Functions in boundary coordinates}\label{subsec:coord34378321}

We compare functions centered at different points $q\in\partial\Omega$.
On each boundary coordinate neighborhood, let $e_1(q),\ldots,e_n(q)$ be
a smooth orthonormal basis whose first $n-1$ vectors are tangent to~$\partial\Omega$ and whose last vector~$\nu(q):=e_n(q)$ is the inward
unit normal. 
For every $i\in\{1,\ldots,n\}$, we define
\begin{equation}\label{eq:article-rescaling}
 y_i:=\frac{(x-q)\cdot e_i(q)}{\eps}
\end{equation} and
\begin{equation}\label{eq:rescaled-domain-definition}
 D_{\eps,q}:=\left\{y\in\R^n:
 q+\eps\sum_{i=1}^ny_ie_i(q)\in\Omega\right\}.
\end{equation}

In what follows, when we do computations around one single point of the boundary, we suppose that~$q=0$ and~$e_i(q)=e_i$. In this case,
$D_{\eps,0}=\eps^{-1}\Omega=\Omega_\eps$,
as given in~\eqref{omegaesilbohbr}, the outward normal is~$-e_n$, and~$\Omega$ lies locally above a graph, as in~\eqref{eq:article-graphs}.

When instead we need to compare different boundary points, we will
maintain the subscript~$q$.
Notice that each~$D_{\eps,q}$ is a translation and
rotation of~$\Omega_\eps$, therefore the estimates in
Lemmata~\ref{lem:uniform-extension} and~\ref{lem:rescaled-sobolev}
are still valid, with constants independent of~$q$.

For every function $v:\R^n\to\R$, we define
\begin{equation}\label{cnewbyfg3uySDFGHBhjewb98765}
S_{\eps,q}v(x):=
 v\left(\frac{(x-q)\cdot e_1(q)}{\eps},\ldots,
         \frac{(x-q)\cdot e_n(q)}{\eps}\right).
\end{equation}
Recalling~\eqref{eq:article-scaled-norm}, by scaling, we find that
\begin{equation}\label{eq:fa:rescaling-isometry}
 (S_{\eps,q}u,S_{\eps,q}v)_\eps=(u,v)_{s,D_{\eps,q}}.
\end{equation}
The definition~\eqref{eq:article-canonical-map} also gives
\begin{equation}\label{eq:fa:completion-rescaling}
 N_\Omega(S_{\eps,q}v)=S_{\eps,q}(N_{D_{\eps,q}}v).
\end{equation}
Thus extending $v$ from $D_{\eps,q}$ and then changing coordinates produces
the same function as changing coordinates first and then
extending from~$\Omega$.

We now introduce the setting of the Fermi coordinates.
Given~$q\in\partial\Omega$,
let~$\gamma_q(v)$ be the endpoint at time one of the boundary geodesic
with initial point~$q$ and initial velocity~$\displaystyle\sum_{i=1}^{n-1}v_ie_i(q)$. Namely,
\begin{equation}\label{eq:fermi-boundary-geodesic}
 \gamma_q(v):=\operatorname{Exp}_q\!\left(\sum_{i=1}^{n-1}v_ie_i(q)\right).
\end{equation}

We define the Fermi coordinate map by
\begin{equation}\label{eq:article-fermi}
 \Phi_q(v,t):=\gamma_q(v)+t\nu(\gamma_q(v)).
\end{equation}
For $y=(v,t)$ in this coordinate neighborhood, we write the components of~$\Phi_q(y)-q$ in the orthonormal basis at~$q$ as
\begin{equation}\label{defthetaq098765430987654}
\Theta_q(y):=
\Big((\Phi_q(y)-q)\cdot e_1(q),\cdots, (\Phi_q(y)-q)\cdot e_n(q)\Big) .
\end{equation}

We also use the notation
\begin{equation}\label{eq:article-fermi-det} j_q(y):=|\det D_y\Phi_q(y)|.\end{equation}

In the next lemma, we take care of the bounds needed
for the derivatives of~$\Phi_q$.

\begin{lemma}\label{lem:fermi-geometry}
Let $\Gamma\subset\partial\Omega$ be equipped
with a~$C^2$ orthonormal tangent frame~$e_1(q),\ldots,e_{n-1}(q)$,
and let $\Sigma\subset\Gamma$ be compact.

Then there exist~$r_0>0$ and $C>0$ such that, for every~$q\in\Sigma$,
the map~$\Phi_q$ in~\eqref{eq:article-fermi} is a~$C^2$
diffeomorphism from~$B_{r_0}$ onto its image. 

Moreover, for every~$\alpha\in\mathbb N^{n-1}$ and~$\beta\in\mathbb N^n$ with~$|\alpha|+|\beta|\leq2$,
\begin{equation}\label{eq:fermi-map-derivatives}
 \sup_{q\in\Sigma}\sup_{y\in B_{r_0}}
 |\partial_q^\alpha\partial_y^\beta\Phi_q(y)|\leq C
\end{equation} and
\begin{equation}\label{eq:fermi-inverse-derivatives}
 \sup_{q\in\Sigma}\sup_{x\in\Phi_q(B_{r_0})}
 |\partial_q^\alpha\partial_x^\beta\Phi_q^{-1}(x)|\leq C.
\end{equation}

Also, for every $i\in\{1,\ldots,n\}$,
\begin{equation}\label{eq:fr:fermi-origin-differential}
 D\Phi_q(0)e_i=e_i(q).
\end{equation}

Furthermore, $j_q(0)=1$ and, for every~$q\in\Sigma$ and~$y\in B_{r_0}$,
\begin{equation}\label{eq:reduction-fermi-jacobian}
 0<c\leq  j_q(y)\leq C.
\end{equation}
\end{lemma}

\begin{proof} The claim that
the map~$\Phi_q$ is a~$C^2$
diffeomorphism from~$B_{r_0}$ onto its image follows
from~\eqref{eq:article-fermi} and the fact that the geodesic flow depends
in a~$C^2$ fashion on its initial point and velocity.


Also, from the definition of $\gamma_q$ in~\eqref{eq:fermi-boundary-geodesic}
we get
\begin{eqnarray*}&&
 \partial_{v_i}\Phi_q(0,0)=\partial_{v_i}\gamma_q(0)=e_i(q)\qquad
 {\mbox{for every~$i\in\{1,\ldots,n-1\}$}}\\
 {\mbox{and }} &&  \partial_t\Phi_q(0,0)=\nu(q)=e_n(q).
\end{eqnarray*}
These identities prove~\eqref{eq:fr:fermi-origin-differential},
and the orthonormality of~$e_1(q),\ldots,e_n(q)$ gives that~$j_q(0)=1$.

Moreover, by the inverse function theorem with parameter~$q$, the inverse
coordinates also depend in a~$C^2$ way on~$q$ and~$x$.
Thus, up to possibly decreasing~$r_0$,
we obtain the bounds in~\eqref{eq:fermi-map-derivatives} and~\eqref{eq:fermi-inverse-derivatives}.

The claim in~\eqref{eq:reduction-fermi-jacobian} follows from the
continuity of~$j_q$ and the fact that~$j_q(0)=1$.
\end{proof}

We now extend the coordinate frame to all of~$\R^n$.
This will allows us to use the estimates presented in the forthcoming
Section~\ref{sec:article-reduction}.
 
To this end, let~$\theta_\rho\in C_c^\infty(B_{4\rho},[0,1])$ be such that~$\theta_\rho=1$ in~$B_{3\rho}$ and, for all~$k\in\{1,2\}$,
\begin{equation}\label{qazwsxedcrfvtgb1234567}
 \|D^k\theta_\rho\|_{L^\infty(\R^n)}\leq \frac{C}{\rho^{k}}.
\end{equation}
Let~$r_0$ be given by Lemma~\ref{lem:fermi-geometry} and, for all~$\rho\in\left(0,\frac{r_0}4\right)$, define
\begin{equation}\label{eq:article-fermi-global-map}
 \mathscr H_q(y):=y+\theta_\rho(y)\big(\Theta_q(y)-y\big)
\end{equation}
and
\begin{equation}\label{eq:article-fermi-global-map2}
F_{\eps,q}(y):=\frac{\mathscr H_q(\eps y)}{\eps}.\end{equation}

\begin{lemma}\label{lem:fermi-global-geometry}
Let $\Gamma\subset\partial\Omega$ be equipped
with a~$C^2$ orthonormal tangent frame~$e_1(q),\ldots,e_{n-1}(q)$,
and let $\Sigma\subset\Gamma$ be compact.
Let~$r_0$ be as in Lemma~\ref{lem:fermi-geometry}. 

Then, for all sufficiently small~$\rho\in(0,r_0/4)$ and every~$q\in\Sigma$, the map~$\mathscr H_q$
is a global~$C^2$ diffeomorphism satisfying~ $\mathscr H_q(0)=0$,
$D\mathscr H_q(0)=I$,
\begin{equation}\label{weobtardnewyuthefirst8765}
\frac{|x-y|}2\leq|\mathscr H_q(x)-\mathscr H_q(y)|\leq\frac{3|x-y|}2,
\end{equation} for every $x$, $y\in\R^n$,
and \begin{equation}\label{weobtardnewyuthefirst87652}
\sup_{q\in{ \Sigma}}\|D^2\mathscr H_q\|_{L^\infty(\R^n)}\leq C,
\end{equation} with~$C>0$ independent of~$q$.

Furthermore, for every $\eps>0$,
\begin{equation}\label{eq:reduction-fermi-support}
 D_{\eps,q}\cap B_{\frac{\rho}{\eps}}
 =F_{\eps,q}(\R^n_+)\cap B_{\frac{\rho}{\eps}}.
\end{equation}
Also, if $\eta\in C_c^\infty(B_{\rho/4})$, then
\begin{equation}\label{eq:fermi-cutoff-support}
 F_{\eps,q}(\eps^{-1}\operatorname{supp}{\eta})
 \subset B_{\frac{\rho}{2\eps}}.
\end{equation}
\end{lemma}

\begin{proof}
By~\eqref{eq:fr:fermi-origin-differential}, for every~$i$, $j\in\{1,\ldots,n\}$,
\[
 \partial_{y_j}(\Theta_q)_i(0)
 =D\Phi_q(0)e_j\cdot e_i(q)=e_j(q)\cdot e_i(q)=\delta_{ij},
\] thus
\begin{equation}\label{bcbehjwgw345670} D\Theta_q(0)=I.\end{equation} 
Also, since~$\Phi_q(0)=q$, we have that
\begin{equation}\label{bcbehjwgw34567}\Theta_q(0)=0.\end{equation} 
Then, exploiting Taylor's formula at zero, we find that
\begin{eqnarray*}&& \Theta_q(y)-y=\int_0^1(1-t)D^2\Theta_q(ty)[y,y]\,d t\\
{\mbox{and }}&& D\Theta_q(y)-I
=\int_0^1D^2\Theta_q(ty)[y,\cdot]\,d t.\end{eqnarray*}
As a result, recalling also~\eqref{eq:fermi-map-derivatives} and~\eqref{eq:fermi-inverse-derivatives},
\begin{equation}\label{wertyu563246ifjhqazwsdxedc}
|\Theta_q(y)-y|\leq C|y|^2\qquad{\mbox{and}}\qquad
|D\Theta_q(y)-I|\leq C|y|.
\end{equation}

Now, from~\eqref{eq:article-fermi-global-map} and~\eqref{bcbehjwgw34567}, we obtain
\[
 \mathscr H_q(0)=0+\theta_\rho(0)(\Theta_q(0)-0)=0
\]
and, from~\eqref{bcbehjwgw345670},
\[
 D\mathscr H_q(0)
 =I+(\Theta_q(0)-0)\otimes D\theta_\rho(0)
       +\theta_\rho(0)(D\Theta_q(0)-I)=I.
\]

Moreover, setting~$\eta_q(y):= \theta_\rho(y)(\Theta_q(y)-y)$, we have that\footnote{No confusion should arise here between~$\mathrm{id}$,
which denotes
the identity map (as usual, defined by~$\mathrm{id}(x) = x$), and~$I$,
which denotes
the identity matrix.} 
$$D\eta_q =(\Theta_q-\mathrm{id})\otimes D\theta_\rho
+\theta_\rho(D\Theta_q-I).$$
Therefore, by~\eqref{qazwsxedcrfvtgb1234567} and~\eqref{wertyu563246ifjhqazwsdxedc},
\begin{equation}\label{cbxneyrewtyhjsahj}\begin{split}&
 \sup_{q\in\Sigma}\|D\eta_q\|_{L^\infty(\R^n)}
 \leq C\left(\frac{\rho^2}{\rho}+\rho\right)\leq C\rho
\\{\mbox{and }}\qquad &
 \sup_{q\in\Sigma}\|D^2\eta_q\|_{L^\infty(\R^n)}
 \leq C\left(\frac{\rho^2}{\rho^2}
               +\frac{\rho}{\rho}+1\right)\leq C.
\end{split}\end{equation}
Accordingly, we can choose~$\rho$ such that
\begin{equation}\label{vbcnxwyrtwufbdsj456789}
 \kappa:=\sup_{q\in\Sigma}\|D\eta_q\|_{L^\infty(\R^n)}<\frac12.
\end{equation}
Since~$\mathscr H_q(y)=y+\eta_q(y)$, this observation entails~\eqref{weobtardnewyuthefirst8765}.

Since $D^2\mathscr H_q=D^2\eta_q$, it also follows from the second bound in~\eqref{cbxneyrewtyhjsahj} that
\[
 \sup_{q\in\Sigma}\|D^2\mathscr H_q\|_{L^\infty(\R^n)}
 =\sup_{q\in\Sigma}\|D^2\eta_q\|_{L^\infty(\R^n)}\leq C.
\]
This proves~\eqref{weobtardnewyuthefirst87652}.

We now prove that $\mathscr H_q$ is a global $C^2$ diffeomorphism.
For this, we use Lemma~\ref{lem:fermi-geometry}
to say that~$\Theta_q$ is a~$C^2$ diffeomorphism from~$B_{r_0}$
onto its image. Since~$\eta_q$ is supported in~$B_{4\rho}\subset B_{r_0}$,
we have that~$\mathscr H_q$ is~$C^2$.

Furthermore, we observe that~\eqref{vbcnxwyrtwufbdsj456789} also gives
\begin{equation*}
\frac1{2^n}\leq(1-\kappa)^n\leq 
\det D\mathscr H_q(y)\leq(1+\kappa)^n\le\left(\frac{3}2\right)^n.
\end{equation*}
Thus $\mathscr H_q$ has a local $C^2$ inverse at every point.

Moreover, $\mathscr H_q$ is injective, thanks to~\eqref{weobtardnewyuthefirst8765}. Also,
for~each $x\in\R^n$, the map~$y\mapsto x-\eta_q(y)$ is a contraction
of~$\R^n$ with constant at most~$\kappa<1$,
and accordingly its unique fixed point satisfies~$y=x-\eta_q(y)$, that is~$\mathscr H_q(y)=x$.
Therefore $\mathscr H_q$ is onto, and its local inverses is a global~$C^2$ inverse.

We next prove~\eqref{eq:reduction-fermi-support}. 
Thanks to~\eqref{weobtardnewyuthefirst8765},
for every~$x\in B_\rho$,
\[
 |\mathscr H_q^{-1}(x)|
 \leq 2|x|<2\rho
\] and, for every $y\in B_{\rho/4}$,
\[
 |\mathscr H_q(y)|\leq \frac{3|y|}2 <\frac{3\rho}{8}.
\]
Consequently,
\begin{equation}\label{eq:fr:fermi-support-calculation}
 \mathscr H_q^{-1}(B_\rho)\subset B_{2\rho}
 \qquad\text{and}\qquad
 \mathscr H_q(B_{\frac{\rho}{4}})\subset B_{\frac{3\rho}{8}}.
\end{equation}

In particular, if $y\in\mathscr H_q^{-1}(B_\rho)$, then~$|y|<2\rho<3\rho$, and therefore~$\theta_\rho(y)=1$. Using this
in~\eqref{eq:article-fermi-global-map}, we find that
\begin{equation*}
 \mathscr H_q(y)=y+\Theta_q(y)-y=\Theta_q(y).
\end{equation*}
Therefore,
the definition of $\Theta_q$ in~\eqref{defthetaq098765430987654}
and the orthonormality of the frame give
\begin{equation}\label{vbcnmxwuirtw4iutgfukew563478}
 q+\sum_{i=1}^n(\mathscr H_q(y))_i e_i(q)
=q+\sum_{i=1}^n\big((\Phi_q(y)-q)\cdot e_i(q)\big)e_i(q)
=\Phi_q(y).
\end{equation}

Recalling~\eqref{eq:article-fermi}, we also find that
if~$y\in\mathscr H_q^{-1}(B_\rho)$, then
\begin{equation}\label{bcnxmwur3twrfyega}{\mbox{$\Phi_q(y)\in\Omega$
if and only if~$ y_n>0$.}}\end{equation}

Let now~$z\in B_{\rho/\eps}$ and set~$y:=\mathscr H_q^{-1}(\eps z)$.
Then~$y\in\mathscr H_q^{-1}(B_\rho)$ and
\[
 F_{\eps,q}\left(\frac y\eps\right)
 =\frac{\mathscr H_q(y)}\eps=z.
\]
Also, we know that $z\in D_{\eps,q}$
if and only if~$q+\eps\sum_{i=1}^n z_i e_i(q)\in\Omega$,
which is equivalent to~$\Phi_q(y)\in\Omega$, thanks to~\eqref{vbcnmxwuirtw4iutgfukew563478}.
This and~\eqref{bcnxmwur3twrfyega} give that~$z\in D_{\eps,q}$
if and only if~$ y_n>0$,
namely~$z\in F_{\eps,q}(\R^n_+)$, which
completes the proof of~\eqref{eq:reduction-fermi-support}.

Finally, we prove~\eqref{eq:fermi-cutoff-support}. For every~$y\in\eps^{-1}\operatorname{supp} {\eta}$, we have that~$\eps y\in B_{\rho/4}$. Thus the second inclusion
in~\eqref{eq:fr:fermi-support-calculation} gives
\[
 |F_{\eps,q}(y)|
 =\frac{|\mathscr H_q(\eps y)|}{\eps}
 <\frac{3\rho}{8\eps}<\frac{\rho}{2\eps}.
\]
This establishes~\eqref{eq:fermi-cutoff-support} and completes the proof.
\end{proof}

Now we cover~$\partial\Omega$
with a finite number of boundary coordinate neighborhoods,
each equipped with a smooth tangent frame,
and we take~$\rho>0$ small enough for
Lemma~\ref{lem:fermi-global-geometry} to hold in each of them.

Let 
\begin{equation}\label{bcnmehrguerhgohgerho47856349}\begin{split}
&{\mbox{$\chi_\rho\in C_c^\infty(B_{\rho/4},[0,1])$ 
be radial with respect to~$x'$}}\\ &{\mbox{and
satisfy~$\chi_\rho=1$ in a neighborhood of the origin.}}\end{split}
\end{equation} Here above, we have used the notation~$x=(x',x_n)\in\R^{n-1}\times\R$.

For every $q\in\partial\Omega$ and $\eps>0$, we set
\begin{equation}\label{eq:article-graph-shear}
 G_{\eps,q}:=F_{\eps,q}(\R^n_+)
\end{equation}
and
\begin{equation}\label{eq:sec4:coordinate-jacobian}
 j_{\eps,q}(y):=|\det DF_{\eps,q}(y)|
              =|\det D\mathscr H_q(\eps y)|.
\end{equation}
By Lemma~\ref{lem:fermi-global-geometry}, we know that
the derivatives of~$F_{\eps,q}$ and~$F_{\eps,q}^{-1}$
are bounded independently of~$q$ and~$\eps$.
In particular, there exists~$K\geq1$, independent of~$q$ and~$\eps$, such that, for every~$y\in\R^n$,
\begin{equation}\label{eq:fa:fermi-jacobian-bounds}
 K^{-n}\leq j_{\eps,q}(y)\leq K^n.
\end{equation}

By Lemma~\ref{lem:fermi-global-geometry} we also know that~$\mathscr H_q(0)=0$ and~$D\mathscr H_q(0)=I$.
Therefore, employing
Taylor's formula, we have that, for every~$R>0$,
\begin{equation}\label{unifconvg5652467236u5}
 \lim_{\eps\searrow0}\sup_{q\in\partial\Omega}
 \|F_{\eps,q}-\operatorname{id}\|_{C^1(B_R)}=0.
\end{equation}
Consequently,
\begin{equation}\label{eq:fa:fermi-jacobian-limit}
 \lim_{\eps\searrow0}\sup_{{q\in\partial\Omega}\atop{y\in B_R}}
 |j_{\eps,q}(y)-1|=0.
\end{equation}

Moreover, for every $R>0$, if~$\eps R<\rho$, we infer from~\eqref{eq:reduction-fermi-support} that
$$ D_{\eps,q}\cap B_{R}=F_{\eps,q}(\R^n_+)\cap B_{R},$$
that is, for every~$x\in B_R$,
$$ \ind_{D_{\eps,q}}(x)
 =\ind_{\{(F_{\eps,q}^{-1}(x))_n>0\}}.$$
Consequently, for every $x\in\R^n$ with $x_n\ne0$,
\begin{equation}\label{fbuigiu456cbhjsdhvd ch}
 \lim_{\eps\searrow0}\sup_{q\in\partial\Omega}
 |\ind_{D_{\eps,q}}(x)-\ind_{\R^n_+}(x)|=0.
\end{equation}


Also, for every~$f\in H^s(\R^n_+)$, we use the notation 
\begin{equation}\label{effedizero0977u5}
  f^0:=\begin{cases} f&{\mbox{ in }}\R^n_+,\\
0&{\mbox{ in }} (\R^n_+)^c\end{cases}\end{equation} and we define,
for all~$x\in D_{\eps,q}$,
\begin{equation}\label{effedizero0977u52}
 w_{\eps,q}^f(x):=  {\chi_\rho}(\eps F_{\eps,q}^{-1}(x)) f^0(F_{\eps,q}^{-1}(x)).
\end{equation}

Moreover, we set
\begin{equation}\label{eq:article-graph-transplant}
 T_{\eps,q}f:=S_{\eps,q}\big(N_{D_{\eps,q}}w_{\eps,q}^f\big)
\end{equation}
and we define
\begin{equation}\label{recalthet45oitnptotation876}
{Z}_{\eps,q}:=T_{\eps,q}U_s\qquad{\mbox{and}}\qquad
 \tau_{i,\eps,q}:=T_{\eps,q}z_i, 
\end{equation} for every $i\in\{1,\ldots,n-1\}$,
where~$z_i$ are as in~\eqref{eq:profile-tangential-derivatives}.

We know, by~\eqref{eq:article-fermi-global-map}, that~$\mathscr H_q=\Theta_q$ in~$B_\rho$.
Therefore, recalling also~\eqref{defthetaq098765430987654}, if~$\eps y\in B_\rho\cap\R^n_+$,
\begin{equation}\label{eq:fermi-physical-coordinates}
\begin{split}&
 \Phi_q(\eps y)
 =q+\sum_{i=1}^n\big((\Phi_q(\eps y)-q)\cdot e_i(q)\big)e_i(q)\\
&\quad=q+\sum_{i=1}^n(\Theta_q(\eps y))_i e_i(q)
=q+\sum_{i=1}^n(\mathscr H_q(\eps y))_i e_i(q)
=q+\eps\sum_{i=1}^n(F_{\eps,q}(y))_i e_i(q).
\end{split}
\end{equation}
As a result, 
since ${Z}_{\eps,q}=S_{\eps,q}w_{\eps,q}^{U_s}$ in~$\Omega$,
exploiting also the change of variables in~\eqref{cnewbyfg3uySDFGHBhjewb98765},
we have that
\begin{equation}\label{sat1speriamo}
{Z}_{\eps,q}(x)=
 \begin{cases}
{\chi_\rho}(\eps y)U_s(y),
   &{\mbox{ if~$x=\Phi_q(\eps y)$, with~$\eps y\in B_\rho\cap\R^n_+$,}}\\
 0,&{\mbox{ if }}x\in\Omega\setminus\Phi_q(B_\rho\cap\R^n_+).
 \end{cases}
\end{equation}

The following estimates will be used several times in this paper, possibly with a cutoff function that is slightly different from~$\chi_\rho$ defined above. For this reason, we allow some freedom in the choice of the cutoff~$\eta$.

\begin{lemma}\label{lem:uniform-transplant}
Let $\eta\in C_c^\infty(B_{\rho/4})$. Then,
for every~$q\in\partial\Omega$, $\eps\in(0,1]$, and~$f\in H^s(\R^n_+)$,
\begin{equation*}
 \left\|S_{\eps,q}N_{D_{\eps,q}}
 \big[(\eta(\eps\cdot)f^0)\circ F_{\eps,q}^{-1}\big]\right\|_\eps
 \leq C\|f\|_{H^s(\R^n_+)},
\end{equation*} where~$C>0$ depends only on~$n$, $s$, $\Omega$, $\rho$,
$\|\eta\|_{L^\infty(\R^n)}$, and~$\operatorname{Lip}(\eta)$,
but is independent of~$\eps$, $q$, and~$f$.
\end{lemma}

\begin{proof}
In this proof, we write $D:=D_{\eps,q}$ and~$F:=F_{\eps,q}$, and
for every~$x\in D$, we set
$$
 w(x):=\eta(\eps F^{-1}(x))f^0(F^{-1}(x)).$$ In this setting, we write~$T_{\eps,q}f=S_{\eps,q}\big(N_{D}w\big)$.
Recalling~\eqref{eq:fermi-cutoff-support}, we see that~$w$ vanishes
in~$D\setminus B_{\frac{\rho}{2\eps}}$.

Also, the set identity in~\eqref{eq:reduction-fermi-support} gives that~$
F^{-1}(D\cap B_{\frac{\rho}{\eps}})\subset\R^n_+$. Therefore,
for every~$X\in F^{-1}(D\cap B_{\frac{\rho}{\eps}})$,
\[
 w(F(X))=\eta(\eps X)f(X).
\]


Moreover, by~\eqref{eq:article-fermi-global-map2} and~\eqref{weobtardnewyuthefirst8765}, we have that, for every~$X$, $Y\in\R^n$,
\begin{equation*}
\frac{|X-Y|}2\leq|F(X)-F(Y)|\leq \frac{3|X-Y|}2,
\end{equation*}
hence, \begin{equation*}
 |\det DF(X)|\leq \left(\frac32\right)^n.
\end{equation*}
As a result, changing variables~$X:=F^{-1}(x)$,
\begin{equation}\label{eq:fa:transplant-L2}
\begin{split}&
 \|w\|_{L^2(D)}^2=\int_{D\cap B_{\frac{\rho}{\eps}}}|w(x)|^2\,dx
=\int_{F^{-1}(D\cap B_{\frac{\rho}{\eps}})}
       |\eta(\eps X)f(X)|^2|\det DF(X)|\,dX\\
 &\qquad\leq \left(\frac32\right)^n\|\eta\|_{L^\infty(\R^n)}^2\|f\|_{L^2(\R^n_+)}^2.
\end{split}
\end{equation}

Similarly, changing variables~$X:=F^{-1}(x)$ and~$Y:=F^{-1}(y)$,
\begin{equation}\label{eq:fa:transplant-pair-change}
\begin{split}
 &\frac{c_{n,s}}2\iint_{(D\cap B_{\frac{\rho}{\eps}})\times (D\cap B_{\frac{\rho}{\eps}})}
 \frac{|w(x)-w(y)|^2}{|x-y|^{n+2s}}\,dx\,dy\\
 &\leq\frac{c_{n,s}}2 2^{n+2s}\left(\frac32\right)^{2n}
 \iint_{\R^n_+\times\R^n_+}
 \frac{|\eta(\eps X)f(X)-\eta(\eps Y)f(Y)|^2}
      {|X-Y|^{n+2s}}\,dX\,dY\\
 &=2^{n+2s}\left(\frac32\right)^{2n}[\eta(\eps\cdot)f]_{s,\R^n_+}^2.
\end{split}
\end{equation}

In addition, if $w(x)\ne0$ and $y\in D\setminus B_{\frac{\rho}{\eps}}$, then~$|x-y|\geq\frac{\rho}{2\eps}$ and~$w(y)=0$. Thus, exploiting also~\eqref{eq:fa:transplant-L2}
\begin{equation*}
 \begin{split} & c_{n,s} \iint_{(D\cap B_{\frac{\rho}{\eps}})\times (D\setminus B_{\frac{\rho}{\eps}})}
 \frac{|w(x)-w(y)|^2}{|x-y|^{n+2s}}\,d x\,d y
\\&\qquad \le c_{n,s}\int_{D\cap B_{\frac{\rho}{\eps}}}|w(x)|^2
             \int_{D\setminus B_{\frac{\rho}{\eps}}}
             \frac{\,d y}{|x-y|^{n+2s}}\,d x\\
 &\qquad\leq c_{n,s}\|w\|_{L^2(D)}^2
          \int_{\R^n\setminus B_{\frac{\rho}{2\eps}}}\frac{\,d z}{|z|^{n+2s}}\leq C\eps^{2s}\|f\|_{L^2(\R^n_+)}^2.
 \end{split}
\end{equation*}
From this and~\eqref{eq:fa:transplant-pair-change}, we find that
\begin{equation}\label{eq:fa:transplant-interior-estimate}
 [w]_{s,D}^2
 \leq C\left([\eta(\eps\cdot)f]_{s,\R^n_+}^2
       +\eps^{2s}\|f\|_{L^2(\R^n_+)}^2\right).
\end{equation}

Now, by~\eqref{eq:fa:multiplier-scale} and~\eqref{eq:article-multiplier},
used here with~$a:=\eta(\eps\cdot)$,
\begin{equation*}
 [\eta(\eps\cdot)f]_{s,\R^n_+}^2
 \leq2\|\eta\|_{L^\infty(\R^n)}^2[f]_{s,\R^n_+}^2
       +c_{n,s}\eps^{2s}\Lambda_s(\eta)\|f\|_{L^2(\R^n_+)}^2.
\end{equation*}
Consequently,
\begin{equation}\label{eq:fa:graph-interior-bound}
 [w]_{s,D}^2
 \leq C\left([f]_{s,\R^n_+}^2+\eps^{2s}\|f\|_{L^2(\R^n_+)}^2\right).
\end{equation}

We also point out that, since~$D$ is a rigid motion of~$\Omega_\eps$, the estimate in~\eqref{eq:article-completion-bound} can be used with the same constant. Therefore,
by the identity in~\eqref{eq:fa:rescaling-isometry} and the estimates in~\eqref{eq:article-completion-bound}, \eqref{eq:fa:transplant-L2},
and~\eqref{eq:fa:graph-interior-bound}, we obtain
\begin{equation*}
 \|S_{\eps,q}N_Dw\|_\eps^2
 =\|N_Dw\|_{s,D}^2\leq C\left([w]_{s,D}^2
+(1+\eps^{2s})\|w\|_{L^2(D)}^2\right)\leq C\|f\|_{H^s(\R^n_+)}^2,
\end{equation*} as desired.
\end{proof}

\subsection{Convergence on the rescaled domains}
We recall the notation in~\eqref{recallthenotationntoydtvhjsehj09876}
and we first provide a compactness result
as the rescaled domains approach~$\R^n_+$.

\begin{lemma}\label{lem:moving-compactness}
Let $\eps_j\searrow0$, $q_j\in\partial\Omega$, $D_j:= D_{\eps_j,q_j}$,
and $u_j\in Y_{D_j}$ with 
\begin{equation}\label{cnw234567sdfgxcvbpoiuyt}
\sup_j\|u_j\|_{s,D_j}<+\infty.\end{equation}
Then, there exists~$u\in Y_{\R^n_+}$
such that, up a subsequence, $u_j\to u$ almost everywhere in~$\R^n$. 

Moreover, for every $R>0$ and every~$t\in[2,2_s^*)$,
\begin{equation}
\lim_{j\to+\infty}
\|\ind_{D_j}u_j-\ind_{\R^n_+} u\|_{L^t(B_R)}=0.
\label{eq:article-moving-compactness} \end{equation}

Also, for every $\Psi\in L^2(\R^{2n},\frac{d x\,d y}{|x-y|^{n+2s}})$
\begin{equation}
\lim_{j\to+\infty}\iint_{Q_{D_j}}
       \frac{(u_j(x)-u_j(y))\Psi(x,y)}{|x-y|^{n+2s}}\,d x\,d y
       =\iint_{Q_{\R^n_+}}
       \frac{(u(x)-u(y))\Psi(x,y)}{|x-y|^{n+2s}}\,d x\,d y
 \label{eq:fa:moving-weak-differences}\end{equation}
and, for every $\varphi\in L^2(\R^n)$,
\begin{equation}
 \lim_{j\to+\infty}\int_{D_j}u_j(x)\varphi(x)\,d x
 =\int_{\R^n_+}u(x)\varphi(x)\,d x.
 \label{eq:fa:moving-weak-interior}\end{equation}

Furthermore,
\begin{equation}\label{eq:fa:moving-weak-interiorBIS}
 \|u\|_{s,\R^n_+}\leq\liminf_{j\to+\infty}\|u_j\|_{s,D_j}.
\end{equation}
\end{lemma}

\begin{proof} We exploit
Lemma~\ref{lem:uniform-extension} to see that the function~$\widetilde u_j:= \mathcal A_{D_j}u_j$ is bounded in~$H^s(\R^n)$.
Thus, thanks to the compact embedding
in~\cite[Corollary~7.2]{DNPV2012}, up to a subsequence, we have that~$\widetilde u_j\rightharpoonup\widetilde v$ in~$H^s(\R^n)$ and, for every~$R>0$ and
every~$t\in[2,2_s^*)$,
\begin{equation}\label{eq:fa:moving-extension-compactness}
 \lim_{j\to+\infty}\|\widetilde u_j-\widetilde v\|_{L^t(B_R)}=0.
\end{equation}

Moreover, in light of the convergence in~\eqref{fbuigiu456cbhjsdhvd ch},
we can exploit the dominated convergence theorem and find that
\begin{equation}\label{eq:fa:moving-extension-compactness2}
 \lim_{j\to+\infty}\int_{B_R}|(\ind_{D_j}-\ind_{\R^n_+})\widetilde v|^t\,d x=0.
\end{equation}

Let now $v:= \widetilde v$ in~${\R^n_+}$. Since~$u_j=\widetilde u_j$ in~$D_j$,
by~\eqref{eq:fa:moving-extension-compactness} and~\eqref{eq:fa:moving-extension-compactness2} we have that
\begin{equation}\label{eq:fa:moving-interior-product} \lim_{j\to+\infty}
 \|\ind_{D_j}u_j-\ind_{\R^n_+} v\|_{L^t(B_R)}
 \leq  \lim_{j\to+\infty}\|\widetilde u_j-\widetilde v\|_{L^t(B_R)}
       +\|(\ind_{D_j}-\ind_{\R^n_+})\widetilde v\|_{L^t(B_R)} =0
\end{equation}

Let $z\in\R^n$ with $z_n<0$ and $R>2|z|+1$. We claim that
\begin{equation}\label{eq:fa:moving-local-averages}
 \lim_{j\to+\infty}\int_{D_j\cap B_R}\frac{u_j(y)}{|z-y|^{n+2s}}\,d y
 =\int_{\R^n_+\cap B_R}\frac{v(y)}{|z-y|^{n+2s}}\,d y.
\end{equation}
Indeed,
we note that
\begin{equation}\label{cjkwefbiyierty36725iyrifeuwjhgLLLPP}
{\mbox{$B_{|z_n|/2}(z)\cap\R^n_+=\varnothing$ and~$B_{|z_n|/2}(z)\cap D_j=\varnothing$, for all large~$j$.}}\end{equation} 
Thus, by the Cauchy--Schwarz inequality and~\eqref{eq:fa:moving-interior-product} with~$t:=2$,
\begin{eqnarray*}
& &\lim_{j\to+\infty}\left|\int_{D_j\cap B_R}\frac{u_j(y)}{|z-y|^{n+2s}}\,d y
 -\int_{\R^n_+\cap B_R}\frac{v(y)}{|z-y|^{n+2s}}\,d y\right|\\
 &&\qquad\le\lim_{j\to+\infty}\int_{B_R\setminus B_{|z_n|/2}(z)}
 \frac{|\ind_{D_j}(y)u_j(y)-\ind_{\R^n_+}(y)v(y)|}{|z-y|^{n+2s}}\,d y\\
 &&\qquad\le
 \lim_{j\to+\infty}
 \left(\int_{B_R\setminus B_{|z_n|/2}(z)}
              \frac{\,d y}{|z-y|^{2n+4s}}\right)^{\frac12}
 \|\ind_{D_j}u_j-\ind_{\R^n_+}v\|_{L^2(B_R)}\\
 &&\qquad
 \leq \lim_{j\to+\infty}
 \left(\frac{2}{|z_n|}\right)^{n+2s}|B_R|^{\frac12}
 \|\ind_{D_j}u_j-\ind_{\R^n_+}v\|_{L^2(B_R)}=0,
\end{eqnarray*} which entails~\eqref{eq:fa:moving-local-averages}.

We now claim that
\begin{equation}\label{eq:fa:moving-full-numerator}
 \lim_{j\to+\infty}\int_{D_j}\frac{u_j(y)}{|z-y|^{n+2s}}\,d y
 =\int_{\R^n_+}\frac{v(y)}{|z-y|^{n+2s}}\,d y.
\end{equation}
Indeed,
for every $R>2|z|+1$ and every $|y|>R$, we have $|z-y|\geq |y|/2$, therefore
\begin{equation*}
 \int_{\R^n\setminus B_R}\frac{\,d y}{|z-y|^{2n+4s}}
\leq 2^{2n+4s}|\mathbb S^{n-1}|
             \int_R^{+\infty}\frac{\,d r}{r^{n+4s+1}}
             =\frac{2^{2n+4s}|\mathbb S^{n-1}|}{(n+4s)R^{n+4s}}.
\end{equation*}
Thus, by the Cauchy--Schwarz inequality and~\eqref{cnw234567sdfgxcvbpoiuyt},
\begin{equation}\label{eq:article-moving-exterior-tail}
 \left|\int_{D_j\setminus B_R}\frac{u_j(y)}{|z-y|^{n+2s}}\,d y\right|
\leq\|u_j\|_{L^2(D_j)}
       \left(\int_{\R^n\setminus B_R}\frac{\,d y}{|z-y|^{2n+4s}}\right)^{\frac12}
 \leq\frac{C}{R^{\frac n2+2s}}.
 \end{equation}
Similarly,
\begin{equation}\label{eq:fa:moving-halfspace-numerator-tail}
 \left|\int_{\R^n_+\setminus B_R}\frac{v(y)}{|z-y|^{n+2s}}\,d y\right|
 \leq\|v\|_{L^2(\R^n_+)}
       \left(\int_{\R^n\setminus B_R}\frac{\,d y}{|z-y|^{2n+4s}}\right)^{\frac12}\leq\frac{C\|v\|_{L^2(\R^n_+)}}{R^{\frac n2+2s}}.
\end{equation}

Now, thanks to~\eqref{eq:fa:moving-local-averages},
\begin{equation*}
 \begin{split}
 &\lim_{j\to+\infty}\left|\int_{D_j}\frac{u_j(y)}{|z-y|^{n+2s}}\,d y
       -\int_{\R^n_+}\frac{v(y)}{|z-y|^{n+2s}}\,d y\right|\\
 &\quad\leq \lim_{j\to+\infty}
 \left|\int_{D_j\cap B_R}\frac{u_j(y)}{|z-y|^{n+2s}}\,d y
       -\int_{\R^n_+\cap B_R}\frac{v(y)}{|z-y|^{n+2s}}\,d y\right|\\
 &\qquad\quad+
 \left|\int_{D_j\setminus B_R}\frac{u_j(y)}{|z-y|^{n+2s}}\,d y\right|
 +\left|\int_{\R^n_+\setminus B_R}\frac{v(y)}{|z-y|^{n+2s}}\,d y\right|\\
 &\qquad=\lim_{j\to+\infty}\left|\int_{D_j\setminus B_R}\frac{u_j(y)}{|z-y|^{n+2s}}\,d y\right|+\left|\int_{\R^n_+\setminus B_R}\frac{v(y)}{|z-y|^{n+2s}}\,d y\right|.
 \end{split}
\end{equation*}
Consequently, using~\eqref{eq:article-moving-exterior-tail}
and~\eqref{eq:fa:moving-halfspace-numerator-tail}, we find that
\begin{equation*}
 \limsup_{j\to+\infty}
 \left|\int_{D_j}\frac{u_j(y)}{|z-y|^{n+2s}}\,d y
       -\int_{\R^n_+}\frac{v(y)}{|z-y|^{n+2s}}\,d y\right|
 \leq\frac{C\big(1+\|v\|_{L^2(\R^n_+)}\big)}{R^{\frac n2+2s}}.
\end{equation*}
Letting $R\to+\infty$, we obtain~\eqref{eq:fa:moving-full-numerator}.

Furthermore, we show that
\begin{equation}\label{eq:fa:moving-full-denominator}
 \lim_{j\to+\infty}\int_{D_j}\frac{d y}{|z-y|^{n+2s}}
 =\int_{\R^n_+}\frac{d y}{|z-y|^{n+2s}}\in(0,+\infty).
\end{equation}
Indeed, in light of~\eqref{cjkwefbiyierty36725iyrifeuwjhgLLLPP}, we can write
\begin{equation*}
 \begin{split}
 &\lim_{j\to+\infty}\left|\int_{D_j\cap B_R}\frac{d y}{|z-y|^{n+2s}}
       -\int_{\R^n_+\cap B_R}\frac{\,d y}{|z-y|^{n+2s}}\right|\\&\qquad\leq \lim_{j\to+\infty}\int_{B_R\setminus B_{|z_n|/2}(z)}
       \frac{|\ind_{D_j}(y)-\ind_{\R^n_+}(y)|}{|z-y|^{n+2s}}\,d y\\
 &\qquad\leq \lim_{j\to+\infty}\left(\frac{2}{|z_n|}\right)^{n+2s}
       \int_{B_R}|\ind_{D_j}-\ind_{\R^n_+}|\,d y.
 \end{split}
\end{equation*}Accordingly, by~\eqref{fbuigiu456cbhjsdhvd ch} and the dominated convergence theorem,
\begin{equation}\label{eq:fa:moving-local-denominator}
 \lim_{j\to+\infty}\int_{D_j\cap B_R}\frac{\,d y}{|z-y|^{n+2s}}
 =\int_{\R^n_+\cap B_R}\frac{\,d y}{|z-y|^{n+2s}}.
\end{equation}

Moreover, since~$|z-y|\geq |y|/2$,
\begin{equation*}
 \int_{D_j\setminus B_R}\frac{d y}{|z-y|^{n+2s}}+
 \int_{\R^n_+\setminus B_R}\frac{d y}{|z-y|^{n+2s}}
 \leq \frac{2^{n+2s}|\mathbb S^{n-1}|}{sR^{2s}}.
\end{equation*}
From this and~\eqref{eq:fa:moving-local-denominator},
we obtain that
\begin{equation*}
 \limsup_{j\to+\infty}
 \left|\int_{D_j}\frac{d y}{|z-y|^{n+2s}}
       -\int_{\R^n_+}\frac{d y}{|z-y|^{n+2s}}\right|
 \leq\frac{2^{n+2s}|\mathbb S^{n-1}|}{sR^{2s}}.
\end{equation*}
Therefore, \eqref{eq:fa:moving-full-denominator} follows
by sending~$R\to+\infty$.

We now define~$u:=N_{\R^n_+}v$, where the notation in~\eqref{eq:article-canonical-map} is used. Since~$v\in H^s(\R^n_+)$,
Lemma~\ref{lem:canonical-completion} gives that~$u\in Y_{\R^n_+}$.

Now, for every~$z\in\R^n$ with~$z_n<0$, by the convergences in~\eqref{eq:fa:moving-full-numerator} and~\eqref{eq:fa:moving-full-denominator}, we get that
\begin{equation}\label{eq:fa:moving-exterior-quotient}
 \lim_{j\to+\infty}u_j(z)=
 \frac{\displaystyle\int_{\R^n_+}\frac{v(y)}{|z-y|^{n+2s}}\,d y}
      {\displaystyle\int_{\R^n_+}\frac{\,d y}{|z-y|^{n+2s}}}
 =u(z).
\end{equation}

Moreover, thanks to~\eqref{eq:fa:moving-extension-compactness} we know
that~$\widetilde u_j\to\widetilde v$ almost everywhere in~$\R^n_+$.
Also, every point of $\R^n_+$ belongs to $D_j$ for all sufficiently large $j$,
by~\eqref{fbuigiu456cbhjsdhvd ch}. Thus, for almost every $x\in\R^n_+$,
\begin{equation*}
 \lim_{j\to+\infty}u_j(x)
 =\lim_{j\to+\infty}\widetilde u_j(x)=\widetilde v(x)
 =v(x)=u(x).
\end{equation*}
Together with~\eqref{eq:fa:moving-exterior-quotient}, this proves
that~$u_j\to u$ almost everywhere in~$\R^n$.

Since~$u=v$ in~$\R^n_+$, we obtain~\eqref{eq:article-moving-compactness} as a consequence of~\eqref{eq:fa:moving-interior-product}.

We next prove~\eqref{eq:fa:moving-weak-interiorBIS}.
For this, we observe that
\begin{equation*}
 \ind_{Q_{D_j}}(x,y)
 =1-\big(1-\ind_{D_j}(x)\big)\big(1-\ind_{D_j}(y)\big),
\end{equation*} hence $\ind_{Q_{D_j}}\to\ind_{Q_{\R^n_+}}$ almost everywhere
in~$\R^{2n}$. Then, by Fatou's lemma, we infer that
\begin{equation*}
 \begin{split}
 \|u\|_{s,\R^n_+}^2
 &=\frac{c_{n,s}}2\iint_{\R^{2n}}
      \frac{\ind_{Q_{\R^n_+}}(x,y)|u(x)-u(y)|^2}{|x-y|^{n+2s}}\,d x\,d y
       +\int_{\R^n}\ind_{\R^n_+}u^2\,d x\\
 &\leq\liminf_{j\to+\infty}\left(
       \frac{c_{n,s}}2\iint_{\R^{2n}}
       \frac{\ind_{Q_{D_j}}(x,y)|u_j(x)-u_j(y)|^2}{|x-y|^{n+2s}}\,d x\,d y
       +\int_{\R^n}\ind_{D_j}u_j^2\,d x\right)\\
 &=\liminf_{j\to+\infty}\|u_j\|_{s,D_j}^2,
 \end{split}
\end{equation*} which establishes~\eqref{eq:fa:moving-weak-interiorBIS}.

We now prove~\eqref{eq:fa:moving-weak-differences}.
For this, we observe that,
thank to the bounds in~\eqref{cnw234567sdfgxcvbpoiuyt} and~\eqref{eq:fa:moving-weak-interiorBIS},
\begin{equation}\label{eq:fa:moving-difference-L2-bound}
 \begin{split}
 &\iint_{\R^{2n}}
 \frac{\left|\ind_{Q_{D_j}}(x,y)(u_j(x)-u_j(y))
       -\ind_{Q_{\R^n_+}}(x,y)(u(x)-u(y))\right|^2}{|x-y|^{n+2s}}\,d x\,d y\\
 &\qquad\leq\frac4{c_{n,s}}
       \left(\sup_j\|u_j\|_{s,D_j}^2+\|u\|_{s,\R^n_+}^2\right)<+\infty.
 \end{split}
\end{equation}

We first take $\Psi$ smooth and compactly supported away from the diagonal~$\{x=y\}$ and we remark that
the measure~$\frac{d x\,d y}{|x-y|^{n+2s}}$ is finite on~$\operatorname{supp}\Psi$. Therefore, by Egorov's theorem,
for each~$\delta>0$ there exists a measurable set~$E\subset\operatorname{supp}\Psi$ such that
\begin{equation*}
 \iint_E\frac{\,d x\,d y}{|x-y|^{n+2s}}<\delta
\end{equation*}
and \begin{equation*}
 \lim_{j\to+\infty}\iint_{\operatorname{supp}\Psi\setminus E}
 \frac{\left|\ind_{Q_{D_j}}(x,y)(u_j(x)-u_j(y))
       -\ind_{Q_{\R^n_+}}(x,y)(u(x)-u(y))\right|}{|x-y|^{n+2s}}
       |\Psi(x,y)|\,d x\,d y=0.
\end{equation*}
In this way, by the
Cauchy--Schwarz inequality and~\eqref{eq:fa:moving-difference-L2-bound},
\begin{equation*}
 \iint_E
\frac{\left|\ind_{Q_{D_j}}(x,y)(u_j(x)-u_j(y))
       -\ind_{Q_{\R^n_+}}(x,y)(u(x)-u(y))\right|}{|x-y|^{n+2s}}
       |\Psi(x,y)|\,d x\,d y
 \leq C\|\Psi\|_{L^\infty(\R^{2n})}\delta^{\frac12},
\end{equation*}
where $C$ is independent of $j$ and $\delta$.

The last two displays give~\eqref{eq:fa:moving-weak-differences},
by letting $j\to+\infty$ and then~$\delta\searrow0$. 

We now point out that smooth functions that are
compactly supported away from the diagonal
are dense in~$L^2(\R^{2n},\frac{d x\,d y}{|x-y|^{n+2s}})$.
Therefore~\eqref{eq:fa:moving-weak-differences} follows from
a standard density argument.

Finally, we prove~\eqref{eq:fa:moving-weak-interior}.
By the Cauchy--Schwarz inequality, we get that, for any~$\varphi\in L^2(\R^n)$,
\begin{equation*}
 \begin{split}
 &\left|\int_{D_j}u_j\varphi\,d x-\int_{\R^n_+}u\varphi\,d x\right|\\&\quad\leq
 \|\ind_{D_j}u_j-\ind_{\R^n_+}u\|_{L^2(B_R)}\|\varphi\|_{L^2(B_R)}+
 \Big(\|u_j\|_{L^2(D_j)}+\|u\|_{L^2(\R^n_+)}\Big)
       \|\varphi\|_{L^2(\R^n\setminus B_R)}.
 \end{split}
\end{equation*}
Thanks to the bounds in~\eqref{cnw234567sdfgxcvbpoiuyt} and~\eqref{eq:fa:moving-weak-interiorBIS}, we see that
\begin{equation*}
\left|\int_{D_j}u_j\varphi\,d x-\int_{\R^n_+}u\varphi\,d x\right| \leq
 \|\ind_{D_j}u_j-\ind_{\R^n_+}u\|_{L^2(B_R)}\|\varphi\|_{L^2(B_R)}+
 C    \|\varphi\|_{L^2(\R^n\setminus B_R)}.
\end{equation*}
Thus, exploiting~\eqref{eq:article-moving-compactness} with $t=2$,
\begin{equation*}\lim_{j\to+\infty}
\left|\int_{D_j}u_j\varphi\,d x-\int_{\R^n_+}u\varphi\,d x\right| \leq
 C    \|\varphi\|_{L^2(\R^n\setminus B_R)}.
\end{equation*}
Sending~$R\to+\infty$
we obtain~\eqref{eq:fa:moving-weak-interior}.
\end{proof}

Now, recalling~\eqref{eq:article-fermi-global-map2}, we
write~$F_j:= F_{\eps_j,q_j}$,
with~$\eps_j\searrow0$ and~$q_j\in\partial\Omega$.

For every~$ t\in[1,+\infty)$ and every~$g\in L^t(\R^n)$,
let~$g_k\in C^\infty_c(\R^n)$ be such that~$g_k$ converges to~$g$
in~$L^t(\R^n)$. For every~$R>0$, 
we know that~$g_k\circ F_j^{-1}$ converges uniformly to~$g_k$ in~$B_R$, as~$j\to+\infty$, thanks to~\eqref{unifconvg5652467236u5}. 

Also, by~\eqref{eq:fa:fermi-jacobian-bounds},
\[
 \|(g-g_k)\circ F_j^{-1}\|_{L^t(\R^n)}^t
 =\int_{\R^n}|g(y)-g_k(y)|^t j_{\eps_j,q_j}(y)\,dy
 \leq K^n\|g-g_k\|_{L^t(\R^n)}^t.
\]
Therefore,
\begin{equation*}
\begin{split}
 \|g\circ F_j^{-1}-g\|_{L^t(B_R)}
 &\leq\|(g-g_k)\circ F_j^{-1}\|_{L^t(\R^n)}
       +\|g_k\circ F_j^{-1}-g_k\|_{L^t(B_R)}\\
 &\quad+\|g-g_k\|_{L^t(\R^n)}\\
 &\leq\|g_k\circ F_j^{-1}-g_k\|_{L^t(B_R)}
       +(K^{n/t}+1)\|g-g_k\|_{L^t(\R^n)}.
\end{split}
\end{equation*}
Consequently,
\[
 \limsup_{j\to+\infty}\|g\circ F_j^{-1}-g\|_{L^t(B_R)}
 \leq(K^{n/t}+1)\|g-g_k\|_{L^t(\R^n)}.
\]
Sending~$k\to+\infty$, we thus find that
\begin{equation}\label{eq:fa:shear-local-limit}
 \lim_{j\to+\infty}\|g\circ F_j^{-1}-g\|_{L^t(B_R)}=0 .
\end{equation}

With this observation at hand, we now prove the following:

\begin{lemma}\label{lem:energy-recovery}
Let $f\in Y_{\R^n_+}$ and set
$v_{\eps,q}:=S_{\eps,q}^{-1}T_{\eps,q}f$. Then
\begin{equation}\label{eq:article-energy-recovery}
 \lim_{\eps\searrow0}\sup_{q\in\partial\Omega}
 \iint_{\R^{2n}}
 \frac{\left|\ind_{Q_{D_{\eps,q}}}
       \big(v_{\eps,q}(x)-v_{\eps,q}(y)\big)
       -\ind_{Q_{\R^n_+}}\big(f(x)-f(y)\big)\right|^2}
      {|x-y|^{n+2s}}\,d x\,d y=0
\end{equation}
and
\begin{equation}\label{eq:article-recovery-L2}
 \lim_{\eps\searrow0}\sup_{q\in\partial\Omega}
 \|\ind_{D_{\eps,q}}v_{\eps,q}-\ind_{\R^n_+}f\|_{L^2(\R^n)}=0.
\end{equation}

Let $\eps_j\searrow0$, $q_j\in\partial\Omega$, and $D_j:=D_{\eps_j,q_j}$.
If $u_j\in Y_{D_j}$ and $u\in Y_{\R^n_+}$ satisfy the weak convergences
in~\eqref{eq:fa:moving-weak-differences} and~\eqref{eq:fa:moving-weak-interior}, then
\begin{equation}\label{eq:article-recovery-testing}
 \lim_{j\to+\infty}(u_j,v_{\eps_j,q_j})_{s,D_j}=(u,f)_{s,\R^n_+}.
\end{equation}
\end{lemma}

\begin{proof}
Since $f\in Y_{\R^n_+}$, by Lemma~\ref{lem:halfspace-L2} we have that~$f\in L^2(\R^n)$. Moreover, by the minimization in~\eqref{eq:fa:minimizing-extension} we know that~$f\in\mathcal{X}_s(\R^n_+)$.

We use the cutoff $\chi_\rho$ defined in~\eqref{bcnmehrguerhgohgerho47856349}
and set~$\eta_\eps(x):= {\chi_\rho}(\eps x)$.
We claim that
\begin{equation}\label{eq:fa:recovery-cutoff-norm}
 \lim_{\eps\searrow0}\|\eta_\eps f-f\|_{s,\R^n_+}^2=0.
\end{equation}
For this, since~$\eta_\eps$ converges to~$1$ in~$\R^n$, we can use the dominated convergence theorem to see that
\begin{equation}\label{eq:fa:recovery-cutoff-first-term}
 \lim_{\eps\searrow0}\iint_{Q_{\R^n_+}}
 \frac{|\eta_\eps( x)-1|^2|f(x)-f(y)|^2}{|x-y|^{n+2s}}\,d x\,d y=0.
\end{equation}
Moreover, recalling~\eqref{eq:multiplier-constant}
and~\eqref{eq:fa:multiplier-scale},
\begin{equation}\label{eq:article-recovery-cutoff}
\iint_{Q_{\R^n_+}}
 \frac{|f(y)|^2|\eta_\eps( x)-\eta_\eps( y)|^2}{|x-y|^{n+2s}}\,d x\,d y\leq\eps^{2s}\Lambda_s( {\chi_\rho})\|f\|_{L^2(\R^n)}^2.
\end{equation}
Now, since
\begin{equation*}
(\eta_\eps( x)-1)f(x)-(\eta_\eps( y)-1)f(y)=(\eta_\eps( x)-1)(f(x)-f(y))
              +f(y)(\eta_\eps( x)-\eta_\eps( y)),\end{equation*}
we deduce from~\eqref{eq:fa:recovery-cutoff-first-term} and~\eqref{eq:article-recovery-cutoff} that
\begin{equation}\label{chwqkhkfyr643scjhsavcgukjhyt}\lim_{\eps\searrow0}
\iint_{Q_{\R^n_+}}
 \frac{|(\eta_\eps( x)-1)f(x)-(\eta_\eps( y)-1)f(y)|^2}{|x-y|^{n+2s}}\,d x\,d y=0.
\end{equation}

Also, by the dominated convergence theorem,
\begin{equation*}
 \lim_{\eps\searrow0}\int_{\R^n_+}|\eta_\eps (x)-1|^2f(x)^2\,d x=0.
\end{equation*}
This and~\eqref{chwqkhkfyr643scjhsavcgukjhyt} entail~\eqref{eq:fa:recovery-cutoff-norm}.

Now we recall the notation in~\eqref{eq:article-fermi-global-map2}
and the fact that
\begin{equation}\label{eq:fa:recovery-distance-bounds}
 C^{-1}|x-y|\leq|F_{\eps,q}(x)-F_{\eps,q}(y)|\leq C|x-y|,
\end{equation}
where~$C\geq1$ is independent of~$\eps$ and~$q$.

Also, changing variables~$x:=F_{\eps,q}^{-1}(X)$ and~$y:=F_{\eps,q}^{-1}(Y)$
and recalling~\eqref{eq:article-graph-shear}
and~\eqref{eq:sec4:coordinate-jacobian}, we obtain
\begin{equation*}
\begin{split}
 &\|f\circ F_{\eps,q}^{-1}\|_{s,G_{\eps,q}}^2
 \\&\quad=\frac{c_{n,s}}2\iint_{Q_{\R^n_+}}
 \frac{|f(x)-f(y)|^2j_{\eps,q}(x)j_{\eps,q}(y)}
 {|F_{\eps,q}(x)-F_{\eps,q}(y)|^{n+2s}}\,dx\,dy+\int_{\R^n_+}f^2(x) j_{\eps,q}(x)\,dx.
\end{split}
\end{equation*}
Therefore,
\begin{equation}\label{677834bfhjZXCVBN}
\begin{split}
 &\sup_{q\in\partial\Omega}
 \left|\|f\circ F_{\eps,q}^{-1}\|_{s,G_{\eps,q}}^2-\|f\|_{s,\R^n_+}^2\right|\\
 &\quad\leq\frac{c_{n,s}}2\iint_{Q_{\R^n_+}}
 \frac{|f(x)-f(y)|^2}{|x-y|^{n+2s}}\sup_{q\in\partial\Omega}
 \left|\frac{|x-y|^{n+2s}j_{\eps,q}(x)j_{\eps,q}(y)}
 {|F_{\eps,q}(x)-F_{\eps,q}(y)|^{n+2s}}-1\right|\,dx\,dy\\
 &\qquad\qquad+\int_{\R^n_+}f^2(x)
 \sup_{q\in\partial\Omega}|j_{\eps,q}(x)-1|\,dx.
\end{split}
\end{equation}

Now we observe that, thanks to~\eqref{eq:fa:fermi-jacobian-bounds} and~\eqref{eq:fa:recovery-distance-bounds},
\begin{eqnarray*}
&&\sup_{q\in\partial\Omega}
 \left|\frac{|x-y|^{n+2s}j_{\eps,q}(x)j_{\eps,q}(y)}
 {|F_{\eps,q}(x)-F_{\eps,q}(y)|^{n+2s}}-1\right|+ \sup_{q\in\partial\Omega}|j_{\eps,q}(x)-1|
 \le C,\end{eqnarray*}
with~$C>0$ independent of~$\eps$, $x$, and~$y$.

Moreover, by~\eqref{unifconvg5652467236u5} and~\eqref{eq:fa:fermi-jacobian-limit},
for every $x\ne y$,
\[
 \lim_{\eps\searrow0}\sup_{q\in\partial\Omega}
 \left|\frac{|x-y|^{n+2s}j_{\eps,q}(x)j_{\eps,q}(y)}
 {|F_{\eps,q}(x)-F_{\eps,q}(y)|^{n+2s}}-1\right|=0.
\]
Accordingly, we can employ
the dominated convergence theorem in~\eqref{677834bfhjZXCVBN} and obtain that
\begin{equation}\label{eq:fa:recovery-uncut-energy}
 \lim_{\eps\searrow0}\sup_{q\in\partial\Omega}
 \left|\|f\circ F_{\eps,q}^{-1}\|_{s,G_{\eps,q}}^2-\|f\|_{s,\R^n_+}^2\right|=0.
\end{equation}

Similarly,
\begin{equation*}
\begin{split}
 &\|[(\eta_\eps-1)f]\circ F_{\eps,q}^{-1}\|_{s,G_{\eps,q}}^2\\
 &=\frac{c_{n,s}}2\iint_{Q_{\R^n_+}}
 \frac{|(\eta_\eps(x)-1)f(x)-(\eta_\eps(y)-1)f(y)|^2}
 {|F_{\eps,q}(x)-F_{\eps,q}(y)|^{n+2s}}
 j_{\eps,q}(x)j_{\eps,q}(y)\,dx\,dy\\
 &\qquad\quad+\int_{\R^n_+}|\eta_\eps(x)-1|^2f^2(x) j_{\eps,q}(x)\,dx\\
 &\leq C\|\eta_\eps f-f\|_{s,\R^n_+}^2,
\end{split}
\end{equation*}
hence, by the triangle inequality,
\begin{equation*}
\left|\|[\eta_\eps f]\circ F_{\eps,q}^{-1}\|_{s,G_{\eps,q}}
                   -\|f\|_{s,\R^n_+}\right|\leq C\|\eta_\eps f-f\|_{s,\R^n_+}
  +\left|\|f\circ F_{\eps,q}^{-1}\|_{s,G_{\eps,q}}
                   -\|f\|_{s,\R^n_+}\right|.
\end{equation*}
From this, \eqref{eq:fa:recovery-cutoff-norm} and~\eqref{eq:fa:recovery-uncut-energy}, we deduce that
\begin{equation}\label{eq:fa:recovery-energy-error}
 \lim_{\eps\searrow0}\sup_{q\in\partial\Omega}
 \left|\|[\eta_\eps f]\circ F_{\eps,q}^{-1}\|_{s,G_{\eps,q}}^2
                   -\|f\|_{s,\R^n_+}^2\right|=0.
\end{equation}

Now we recall that,
by~\eqref{eq:reduction-fermi-support} and~\eqref{eq:fermi-cutoff-support},
\begin{equation}\label{38BIS}\begin{split}
& D_{\eps,q}\cap B_{\frac\rho\eps}=G_{\eps,q}\cap B_{\frac\rho\eps},
\\{\mbox{and }} \quad&
 \operatorname{supp}\big([\eta_\eps f]\circ F_{\eps,q}^{-1}\big)
 \subset F_{\eps,q}(\eps^{-1}\operatorname{supp} {\chi_\rho})
 \subset B_{\frac\rho{2\eps}}.
\end{split}\end{equation}
Also, the usual change of variable gives that
\begin{equation*}
 \|[\eta_\eps f]\circ F_{\eps,q}^{-1}\|_{L^2(\R^n)}^2
 =\int_{\R^n}\eta_\eps^2(y) f^2(y) j_{\eps,q}(y)\,dy
 \leq K^n\|f\|_{L^2(\R^n)}^2.
\end{equation*}

We now apply Lemma~\ref{lem:domains-near-support}
with~$w:=[\eta_\eps f]\circ F_{\eps,q}^{-1}$, $D:=D_{\eps,q}$,
$G:=G_{\eps,q}$, $R:=\rho/\eps$, and~$r:=\rho/({2\eps})$.
In this way, we obtain that
\begin{equation}\label{eq:article-recovery-remote}
 \begin{split}
 &\left|\|[\eta_\eps f]\circ F_{\eps,q}^{-1}\|_{s,D_{\eps,q}}^2
       -\|[\eta_\eps f]\circ F_{\eps,q}^{-1}\|_{s,G_{\eps,q}}^2\right|\\
 &\qquad\leq\frac{c_{n,s}|\mathbb S^{n-1}|}{2s}
       \left(\frac{2\eps}{\rho}\right)^{2s}
       \|[\eta_\eps f]\circ F_{\eps,q}^{-1}\|_{L^2(\R^n)}^2
       \leq C\eps^{2s}\|f\|_{L^2(\R^n)}^2,
 \end{split}
\end{equation} where~$C>0$ depends only on~$n$, $s$, $\rho$, and the uniform bounds
for the maps in~\eqref{eq:article-fermi-global-map2}.

If $x\in D_{\eps,q}$ and $ {\chi_\rho}(\eps F_{\eps,q}^{-1}(x))\ne0$,
then, by~\eqref{38BIS},
\begin{equation*}
 x\in D_{\eps,q}\cap B_{\frac\rho\eps}
     =G_{\eps,q}\cap B_{\frac\rho\eps}.
\end{equation*}
Hence $F_{\eps,q}^{-1}(x)\in\R^n_+$.
Thus, in the notation of~\eqref{effedizero0977u5} and~\eqref{effedizero0977u52}, for every $x\in D_{\eps,q}$,
\begin{equation*}
( [\eta_\eps f]\circ F_{\eps,q}^{-1})(x)
 ={\chi_\rho}(\eps F_{\eps,q}^{-1}(x))f(F_{\eps,q}^{-1}(x))
 ={\chi_\rho}(\eps F_{\eps,q}^{-1}(x))f^0(F_{\eps,q}^{-1}(x))
 =w_{\eps,q}^f(x),
\end{equation*}

Moreover, recalling~\eqref{eq:article-graph-transplant},
we have that~$v_{\eps,q}=S_{\eps,q}^{-1}T_{\eps,q}f=N_{D_{\eps,q}}w_{\eps,q}^f$.
The minimizing property in~\eqref{eq:fa:minimizing-extension} therefore yields
\begin{equation*}
{ \|v_{\eps,q}\|_{s,D_{\eps,q}}^2
\leq\|[\eta_\eps f]\circ F_{\eps,q}^{-1}\|_{s,D_{\eps,q}}^2}
 \leq\|[\eta_\eps f]\circ F_{\eps,q}^{-1}\|_{s,G_{\eps,q}}^2
          +C\eps^{2s}\|f\|_{L^2(\R^n)}^2,
 \end{equation*} where~\eqref{eq:article-recovery-remote} has been used in the last inequality.
 
Taking the supremum over $q$ and using~\eqref{eq:fa:recovery-energy-error}, we obtain
\begin{equation}\label{eq:fa:recovery-norm-sandwich}
 \limsup_{\eps\searrow0}\sup_{q\in\partial\Omega}
       \|v_{\eps,q}\|_{s,D_{\eps,q}}^2\leq\|f\|_{s,\R^n_+}^2.
\end{equation}

With these preliminary considerations,
we next prove~\eqref{eq:article-energy-recovery} and~\eqref{eq:article-recovery-L2}.
Let~$\eps_j\searrow0$ and $q_j\in\partial\Omega$,
and write $D_j:=D_{\eps_j,q_j}$, $F_j:=F_{\eps_j,q_j}$, and~$v_j:=v_{\eps_j,q_j}$.
For each $R>0$, the bound~\eqref{eq:fa:recovery-distance-bounds}
and the fact that~$F_j(0)=0$ give
\begin{equation*}
 F_j^{-1}(B_R)\subset B_{CR}.
\end{equation*}
Since $\chi_\rho=1$ near the origin, we have that~$ {\chi_\rho}(\eps_j F_j^{-1}(x))=1$
for every~$x\in B_R$ and all large~$j$.
Using also~\eqref{38BIS},
we obtain, for every~$x\in B_R$ and all large~$j$,
\begin{equation*}
 \ind_{D_j}(x)v_j(x)
 =\ind_{\R^n_+}(F_j^{-1}(x))f(F_j^{-1}(x)).
\end{equation*}
Accordingly, exploiting~\eqref{eq:fa:shear-local-limit} with~$g:=\ind_{\R^n_+}f\in L^2(\R^n)$, we find
\begin{equation}\label{eq:fa:recovery-local-L2}
 \lim_{j\to+\infty}\|\ind_{D_j}v_j-\ind_{\R^n_+}f\|_{L^2(B_R)}
 =\lim_{j\to+\infty}
   \|(\ind_{\R^n_+}f)\circ F_j^{-1}-\ind_{\R^n_+}f\|_{L^2(B_R)}=0.
 \end{equation}

We also observe that
the norms~$\|v_j\|_{s,D_j}$ are uniformly bounded, thanks to~\eqref{eq:fa:recovery-norm-sandwich}. Accordingly, we can
apply Lemma~\ref{lem:moving-compactness}, obtaining that there exists~$v\in Y_{\R^n_+}$ such that, up a subsequence,
\begin{equation*}
\lim_{j\to+\infty}
\|\ind_{D_j}v_j-\ind_{\R^n_+} v\|_{L^2(B_R)}=0.
\end{equation*}
This and~\eqref{eq:fa:recovery-local-L2} give that~$f=v\in Y_{\R^n_+}$.

Lemma~\ref{lem:moving-compactness} also gives that the sequence~$v_j$ and the function~$f$ satisfy~\eqref{eq:fa:moving-weak-differences}, \eqref{eq:fa:moving-weak-interior}, and~\eqref{eq:fa:moving-weak-interiorBIS}.
In particular, by~\eqref{eq:fa:moving-weak-interiorBIS} and~\eqref{eq:fa:recovery-norm-sandwich}, we obtain
\begin{equation*}
 \|f\|_{s,\R^n_+}^2
 \leq\liminf_{j\to+\infty}\|v_j\|_{s,D_j}^2
 \leq\limsup_{j\to+\infty}\|v_j\|_{s,D_j}^2
 \leq\|f\|_{s,\R^n_+}^2.
\end{equation*}

We can use~\eqref{eq:fa:moving-weak-differences} with~$\Psi(x,y)=\ind_{Q_{\R^n_+}}(x,y)(f(x)-f(y))$ (which
belongs to the required weighted $L^2$ space because $f\in Y_{\R^n_+}$)
and find that
\begin{equation*}
\lim_{j\to+\infty}\iint_{Q_{\R^n_+}}
 \frac{\ind_{Q_{D_j}}(x,y)(v_j(x)-v_j(y))(f(x)-f(y))}{|x-y|^{n+2s}}\,d x\,d y
 =\iint_{Q_{\R^n_+}}\frac{|f(x)-f(y)|^2}{|x-y|^{n+2s}}\,d x\,d y.
\end{equation*}
Likewise, taking~$\varphi=\ind_{\R^n_+}f$ in~\eqref{eq:fa:moving-weak-interior}, we see that
\begin{equation*}
 \lim_{j\to+\infty}\int_{\R^n_+}\ind_{D_j}v_jf\,d x
 =\int_{\R^n_+}f^2\,d x.
\end{equation*}

Gathering these pieces of information, we conclude that
\begin{equation*}
 \begin{split}
 &\lim_{j\to+\infty}\frac{c_{n,s}}2\iint_{\R^{2n}}
 \frac{\left|\ind_{Q_{D_j}}(x,y)(v_j(x)-v_j(y))
       -\ind_{Q_{\R^n_+}}(x,y)(f(x)-f(y))\right|^2}{|x-y|^{n+2s}}\,d x\,d y\\
 &\qquad\qquad+\int_{\R^n}|\ind_{D_j}v_j-\ind_{\R^n_+}f|^2\,d x\\
 &=\lim_{j\to+\infty}\|v_j\|_{s,D_j}^2+\|f\|_{s,\R^n_+}^2\\
 &\qquad-c_{n,s}\iint_{Q_{\R^n_+}}
 \frac{\ind_{Q_{D_j}}(x,y)(v_j(x)-v_j(y))(f(x)-f(y))}{|x-y|^{n+2s}}\,d x\,d y
       -2\int_{\R^n_+}\ind_{D_j}v_jf\,d x\\
       &=2\|f\|_{s,\R^n_+}^2
       -c_{n,s}\iint_{Q_{\R^n_+}}\frac{|f(x)-f(y)|^2}{|x-y|^{n+2s}}\,d x\,d y
 -2\int_{\R^n_+}f^2\,d x\\&=0.
 \end{split}
\end{equation*}
This entails~\eqref{eq:article-energy-recovery} and~\eqref{eq:article-recovery-L2}.

It remains to prove~\eqref{eq:article-recovery-testing}.
Suppose that $u_j$ and $u$ satisfy~\eqref{eq:fa:moving-weak-differences}
and~\eqref{eq:fa:moving-weak-interior}, hence the sequence~$\|u_j\|_{s,D_j}$ is uniformly bounded.
Therefore, employing the Cauchy--Schwarz inequality, together with the limit
in~\eqref{eq:article-energy-recovery}, we infer that
\begin{equation*}
 \begin{split}
 &\lim_{j\to+\infty}\Bigg|\iint_{\R^{2n}}\ind_{Q_{D_j}}(x,y)(u_j(x)-u_j(y))\frac{\ind_{Q_{D_j}}(x,y)(v_j(x)-v_j(y))
       -\ind_{Q_{\R^n_+}}(x,y)(f(x)-f(y))}{|x-y|^{n+2s}}\,d x\,d y\Bigg|\\
 &\leq \lim_{j\to+\infty}\left(\frac2{c_{n,s}}\right)^{\frac12}\|u_j\|_{s,D_j}\left(\iint_{\R^{2n}}
 \frac{|\ind_{Q_{D_j}}(x,y)(v_j(x)-v_j(y))
       -\ind_{Q_{\R^n_+}}(x,y)(f(x)-f(y))|^2}{|x-y|^{n+2s}}\,d x\,d y\right)^{\frac12}\\&=0.
 \end{split}
\end{equation*}

Moreover, taking $\Psi(x,y):=\ind_{Q_{\R^n_+}}(x,y)(f(x)-f(y))$
in~\eqref{eq:fa:moving-weak-differences}, we find that
\begin{equation*}
 \begin{split}
 &\lim_{j\to+\infty}\iint_{Q_{\R^n_+}}
 \frac{\ind_{Q_{D_j}}(x,y)(u_j(x)-u_j(y))(f(x)-f(y))}{|x-y|^{n+2s}}\,d x\,d y\\
 &\qquad=\iint_{Q_{\R^n_+}}
 \frac{(u(x)-u(y))(f(x)-f(y))}{|x-y|^{n+2s}}\,d x\,d y.
 \end{split}
\end{equation*} The last two displays give that
\begin{equation}\label{eq:fa:recovery-bilinear-limit}
 \begin{split}
 &\lim_{j\to+\infty}\iint_{Q_{D_j}}
 \frac{(u_j(x)-u_j(y))(v_j(x)-v_j(y))}{|x-y|^{n+2s}}\,d x\,d y\\
 &\qquad=\iint_{Q_{\R^n_+}}
 \frac{(u(x)-u(y))(f(x)-f(y))}{|x-y|^{n+2s}}\,d x\,d y.
 \end{split}
\end{equation}

Furthermore, by~\eqref{eq:article-recovery-L2} and~\eqref{eq:fa:moving-weak-interior} (used here with~$\varphi:=\ind_{\R^n_+}f$),
\begin{equation*}
 \begin{split}
&\lim_{j\to+\infty} \left|\int_{D_j}u_jv_j\,d x-\int_{\R^n_+}uf\,d x\right|
\\ &\quad \leq\lim_{j\to+\infty}\|u_j\|_{L^2(D_j)}
       \|\ind_{D_j}v_j-\ind_{\R^n_+}f\|_{L^2(\R^n)}+\left|\int_{\R^n}
       (\ind_{D_j}u_j-\ind_{\R^n_+}u)\ind_{\R^n_+}f\,d x\right|=0.
 \end{split}
\end{equation*}
From this and~\eqref{eq:fa:recovery-bilinear-limit}
we obtain~\eqref{eq:article-recovery-testing}.
\end{proof}

The following convergence result will play a role in passing to the limit
the linearized equation.

\begin{lemma}\label{lem:potential-compactness}
Let $\eps_j\searrow0$, $q_j\in\partial\Omega$, $D_j:= D_{\eps_j,q_j}$ and~$w_j:= w_{\eps_j,q_j}^{U_s}$, with the notation of~\eqref{effedizero0977u52}.
Let If~$u_j$, $v_j\in Y_{D_j}$ be bounded sequences and~$u$, $v\in Y_{\R^n_+}$ satisfy~\eqref{eq:article-moving-compactness}. Then
\begin{equation}\label{eq:article-potential-compactness}
 \lim_{j\to\infty}\int_{D_j}w_j^{p-1}u_jv_j\,d x
                 =\int_{\R^n_+} U_s^{p-1}uv\,d x.
\end{equation}
\end{lemma}

\begin{proof} 
For short,
we write~$F_j:= F_{\eps_j,q_j}$ and let~$K\geq1$ be a uniform bound for the Lipschitz constants for all $j$. 
Thus, if~$|F_j (y)|>R$ then~$|y|>R/K$. 
Therefore, changing variables,
\begin{equation}\label{eq:article-potential-tail}
\begin{split}
 \int_{D_j\setminus B_R}w_j^{p+1}(x)\,dx
 &=\int_{\{y\in\R^n_+:\,|F_{\eps_j,q_j}(y)|>R\}}
\chi_\rho^{p+1}(\eps_j y)U_s^{p+1}(y) j_{\eps_j,q_j}(y)\,dy\\
 &\leq K^n\int_{\R^n_+\setminus B_{\frac{R}{K}}}U^{p+1}_s(y)\,dy.
\end{split}
\end{equation}

We set
\begin{equation*}\begin{split}&
 W_j:= \ind_{D_j}w_j,\qquad a_j:= \ind_{D_j}u_j,\qquad 
 b_j:= \ind_{D_j}v_j ,\\
 &W:= \ind_{\R^n_+} U_s,\qquad a:= \ind_{\R^n_+} u,\qquad{\mbox{and}}\qquad b:= \ind_{\R^n_+} v.
 \end{split}
\end{equation*}
We know by~\eqref{eq:article-moving-compactness} that~$a_j\to a$ and~$b_j\to b$ in~$L^{p+1}(B_R)$.

Moreover, for any $R>0$ and all sufficiently large~$j$, we have that~${\chi_\rho}(\eps_jF_j^{-1}(x))=1$ for all~$x\in B_R$, hence~$W_j=W\circ F_j^{-1}$ in~$B_R$.
Thus, employing~\eqref{eq:fa:shear-local-limit} with~$t:=p+1$,
$$\lim_{j\to+\infty}\|W_j-W\|_{L^{p+1}(B_R)}=
\lim_{j\to+\infty}\|W\circ F_j^{-1}-W\|_{L^{p+1}(B_R)}=
0.$$ From this and~\eqref{eq:article-potential-tail}, we obtain that
\begin{equation*}
 \limsup_{j\to+\infty}\|W_j-W\|_{L^{p+1}(\R^n)}
 \leq { (K^{n/(p+1)}+1)}\|U_s\|_{L^{p+1}(\R^n_+\setminus B_{\frac{R}{K}})}.
\end{equation*}
Sending~$R\to+\infty$, we conclude that~$W_j\to W$ in~$L^{p+1}(\R^n)$.

Also, setting~$\theta:= \min\{1,p-1\}$, 
\begin{equation}\label{eq:fa:potential-power-continuity}
 \|W_j^{p-1}-W^{p-1}\|_{L^{\frac{p+1}{p-1}}(\R^n)}
 \leq C_p\big(\|W_j\|_{L^{p+1}(\R^n)}+\|W\|_{L^{p+1}(\R^n)}\big)^{p-1-\theta}
                        \|W_j-W\|_{L^{p+1}(\R^n)}^\theta ,
\end{equation}
thus $W_j^{p-1}$ converges to $W^{p-1}$ in $L^{(p+1)/(p-1)}(\R^n)$.

Now, by using H\"older's inequality with exponents~$(p+1)/(p-1)$, $p+1$, and~$p+1$, 
\begin{equation*}
  \begin{split}
 &\left|\int_{B_R}\big(W_j^{p-1}a_jb_j-W^{p-1}ab\big)\,d x\right|\\
 &\quad\leq\|W_j^{p-1}-W^{p-1}\|_{L^{\frac{p+1}{p-1}}(B_R)}
                         \|a_j\|_{L^{p+1}(\R^n)}\|b_j\|_{L^{p+1}(\R^n)}\\
 &\qquad+\|W\|_{L^{p+1}(\R^n)}^{p-1}\|a_j-a\|_{L^{p+1}(B_R)}\|b_j\|_{L^{p+1}(\R^n)}\\
 &\qquad+\|W\|_{L^{p+1}(\R^n)}^{p-1}\|a\|_{L^{p+1}(\R^n)}
                                \|b_j-b\|_{L^{p+1}(B_R)} .
 \end{split}
\end{equation*}
The $L^{p+1}$ norms of $a_j$ and~$b_j$ are uniformly bounded,
thanks to~\eqref{eq:article-uniform-sobolev}, therefore
\begin{equation}\label{eq:fa:potential-local-difference} \lim_{j\to+\infty}\left|\int_{B_R}\big(W_j^{p-1}a_jb_j-W^{p-1}ab\big)\,d x\right|=0.
\end{equation}

Besides, by H\"older's inequality and~\eqref{eq:article-potential-tail},
\begin{equation}\label{eq:fa:potential-integral-tail}
  \begin{split}
 \left|\int_{D_j\setminus B_R}w_j^{p-1}u_jv_j\,d x\right|
 &\leq\left(\int_{D_j\setminus B_R}w_j^{p+1}\,d x\right)^{\frac{p-1}{p+1}}
             \|u_j\|_{L^{p+1}(D_j)}\|v_j\|_{L^{p+1}(D_j)}\\
 &\leq C\left(\int_{\R^n_+\setminus B_{\frac{R}{K}}}U_s^{p+1}\,d x\right)^{\frac{p-1}{p+1}}
 .
 \end{split}
\end{equation}
Therefore, first letting $j\to+\infty$ and then~$R\to+\infty$,
we conclude that
\[
 \lim_{R\to+\infty}\limsup_{j\to+\infty}
 \left|\int_{D_j\setminus B_R}w_j^{p-1}u_jv_j\,dx\right|=0.
\]
From this and~\eqref{eq:fa:potential-local-difference} we obtain~\eqref{eq:article-potential-compactness}. 
\end{proof}

\subsection{Solving the linearized equation orthogonally to tangential derivatives}
In light of the nondegeneracy assumption in~\eqref{ass:nondegeneracy}, we know that the kernel of the linearized
half-space equation is~$\Span\{z_1,\ldots,z_{n-1}\}$.

We recall the notation
in~\eqref{recalthet45oitnptotation876} and define
\begin{equation}\label{vcbxnwytriewtfiu34defforthoticvsvba}
 E_{\eps,q}:=\big(\Span\{\tau_{i,\eps,q}:1\leq i\leq n-1\}\big)^{\perp_\eps},
\end{equation}
where the orthogonal is taken with respect to the scalar product~\eqref{eq:article-scaled-norm}.
Let~$P_{\eps,q}$ be the orthogonal projection onto $E_{\eps,q}$. 

We also set
\begin{equation}\label{eq:article-graph-Hessian}
 (L_{\eps,q}\phi,\psi)_\eps
 =B_{\eps,q}(\phi,\psi)
 := (\phi,\psi)_\eps-\frac{p}{\eps^{n}}\int_\Omega
                           {Z}_{\eps,q}^{p-1}\phi\psi\,d x.
\end{equation}

\begin{lemma}\label{lem:graph-tangents}
For all~$1\leq i,k<n$, 
\begin{equation}\label{eq:article-tangent-Gram}
 \lim_{\eps\searrow0}\sup_{q\in\partial\Omega}
 |(\tau_{i,\eps,q},\tau_{k,\eps,q})_\eps-(z_i,z_k)_{s,\R^n_+}|=0.
\end{equation}
In particular, the Gram matrices
\begin{equation*}
 \big((\tau_{i,\eps,q},\tau_{k,\eps,q})_\eps\big)_{i,k=1}^{n-1},
\end{equation*}
are uniformly positive definite for all sufficiently small~$\eps>0$,
uniformly in~$q\in\partial\Omega$.

Moreover,
\begin{equation}\label{eq:fa:tangent-residual}
 \lim_{\eps\searrow0}\sup_{q\in\partial\Omega}
 \|L_{\eps,q}\tau_{i,\eps,q}\|_\eps=0.
\end{equation}
\end{lemma}

\begin{proof}
We first prove~\eqref{eq:article-tangent-Gram}.
Let~$\eps_j\searrow0$ and~$q_j\in\partial\Omega$, and set~$D_j:=D_{\eps_j,q_j}$ and
$$t_{i,j}:=S_{\eps_j,q_j}^{-1}T_{\eps_j,q_j}z_i=S_{\eps_j,q_j}^{-1}\tau_{i,\eps_j,q_j}.$$
By Lemma~\ref{lem:energy-recovery}, we know that~$t_{i,j}$ satisfies the weak
convergences in~\eqref{eq:fa:moving-weak-differences}
and~\eqref{eq:fa:moving-weak-interior} with limit~$z_i$.
Also, recalling~\eqref{eq:fa:rescaling-isometry} and
exploiting~\eqref{eq:article-recovery-testing} with~$u_j:=t_{i,j}$ and $f:=z_k$,
we obtain
\begin{equation*}
 \lim_{j\to+\infty}(\tau_{i,\eps_j,q_j},\tau_{k,\eps_j,q_j})_{\eps_j}
 =\lim_{j\to+\infty}(t_{i,j},t_{k,j})_{s,D_j}
 =(z_i,z_k)_{s,\R^n_+}.
\end{equation*}
From this and the arbitrariness of the
sequences~$\eps_j\searrow0$ and~$q_j\in\partial\Omega$,
we infer~\eqref{eq:article-tangent-Gram}.

We next prove that the Gram matrices are uniformly positive definite.
We know by Proposition~\ref{prop:profile-input} that~$z_1,\ldots,z_{n-1}$ are linearly independent, hence
their limiting Gram matrix~$M_0:= ((z_i,z_k)_{s,\R^n_+})_{i,k=1}^{n-1}$ has smallest eigenvalue~$\lambda_0>0$.
Define
\begin{equation*}
 M_{\eps,q}:=\big((\tau_{i,\eps,q},\tau_{k,\eps,q})_\eps\big)_{i,k=1}^{n-1}.
\end{equation*}
Consequently, by~\eqref{eq:article-tangent-Gram}, if~$\eps$
is sufficiently small,
for every~$b=(b_1,\ldots,b_{n-1})\in\R^{n-1}$ and
every~$q\in\partial\Omega$,
\begin{equation}\label{eq:fa:Gram-lower-bound}
 \left\|\sum_{i=1}^{n-1} b_i\tau_{i,\eps,q}\right\|_\eps^2
 =b^TM_{\eps,q}b
 \geq b^TM_0b-\|M_{\eps,q}-M_0\|\,|b|^2
 \geq\frac12\lambda_0|b|^2,
\end{equation} as desired.

Finally, we prove~\eqref{eq:fa:tangent-residual} for each~$i\in\{1,\ldots,n-1\}$. Suppose, by contradiction, that~\eqref{eq:fa:tangent-residual}
does not hold true for some~$i$.
Then there exist~$\delta>0$, a sequence~$\eps_j\searrow0$, and points~$q_j\in\partial\Omega$ such that, for every~$j$,
\begin{equation}\label{eq:fa:tangent-norm-failure}
 \|L_{\eps_j,q_j}\tau_{i,\eps_j,q_j}\|_{\eps_j}\geq2\delta.
\end{equation}
We use the notation~$w_j:=w^{U_s}_{\eps_j,q_j}$ (recall~\eqref{effedizero0977u52}) and we define
\[
 R_{i,j}(\psi):=(t_{i,j},\psi)_{s,D_j}
       -p\int_{D_j}w_j^{p-1}t_{i,j}\psi\,d x.
\]
With this, changing variables in~\eqref{eq:article-graph-Hessian} and using~\eqref{eq:fa:rescaling-isometry},
we see that, for every~$\psi\in\XX_s(D_j)$, 
\begin{equation*}
 \big(L_{\eps_j,q_j}\tau_{i,\eps_j,q_j},S_{\eps_j,q_j}\psi\big)_{\eps_j}
 =R_{i,j}(\psi).
\end{equation*}
Since the map~$S_{\eps_j,q_j}$ is an isometry from~$\XX_s(D_j)$ onto~$\XX_s(\Omega)$, we can write
\begin{equation*}
 \|L_{\eps_j,q_j}\tau_{i,\eps_j,q_j}\|_{\eps_j}
 =\sup_{ {\psi\in\XX_s(D_j)}\atop{\|\psi\|_{s,D_j}=1}}
 |R_{i,j}(\psi)|.
\end{equation*}

As a matter of fact, we claim that
\begin{equation}\label{eq:fa:tangent-dual-norm}
\|L_{\eps_j,q_j}\tau_{i,\eps_j,q_j}\|_{\eps_j}
 =\sup_{ {\psi\in Y_{D_j}}\atop{\|\psi\|_{s,D_j}=1}}
 |R_{i,j}(\psi)|.\end{equation}
Indeed, we know that~$t_{i,j}\in Y_{D_j}$.
Moreover, recalling the definition in~\eqref{recallthenotationntoydtvhjsehj09876},
for every~$v\in V_{D_j}$, we have that~$v=0$ in~$D_j$, 
therefore the orthogonality given by Lemma~\ref{lem:exterior-orthogonality}
entails that
\begin{equation}\label{cmwieyifi4234567urefhbvhjds}
 R_{i,j}(v)=(t_{i,j},v)_{s,D_j}
       -p\int_{D_j}w_j^{p-1}t_{i,j}v\,d x=0.
\end{equation}

Now, using~\eqref{eq:article-exterior-splitting} in
Lemma~\ref{lem:exterior-orthogonality}, 
for every~$\psi\in\XX_s(D_j)$, we can write~$\psi=y+v$, with~$y\in Y_{D_j}$
and~$v\in V_{D_j}$.
Then, by linearity and~\eqref{cmwieyifi4234567urefhbvhjds},
we have that~$R_{i,j}(\psi)=R_{i,j}(y)$, and
\begin{equation*}
 \|\psi\|_{s,D_j}^2=\|y\|_{s,D_j}^2+\|v\|_{s,D_j}^2
 \geq\|y\|_{s,D_j}^2.
\end{equation*}
These considerations give~\eqref{eq:fa:tangent-dual-norm}.

From~\eqref{eq:fa:tangent-norm-failure}
and~\eqref{eq:fa:tangent-dual-norm}, for every $j$,
there exists a function~$\psi_j\in Y_{D_j}$ with~$\|\psi_j\|_{s,D_j}=1$ such that
\begin{equation}\label{eq:article-tangent-residual-failure}
 \left|(t_{i,j},\psi_j)_{s,D_j}
       -p\int_{D_j}w_j^{p-1}t_{i,j}\psi_j\,d x\right|
                         \geq\delta.
\end{equation}

Notice that since~$\psi_j\in Y_{D_j}$, we can employ
Lemma~\ref{lem:moving-compactness} and obtain that there exists~$\psi\in Y_{\R^n_+}$ such that~$\psi_j$ converges to~$\psi$.

Similarly, 
thanks to Lemma~\ref{lem:energy-recovery}, we know that~$\|t_{i,j}\|_{s,D_j}$ is bounded uniformly in~$j$ and therefore, by Lemma~\ref{lem:moving-compactness}, the sequence~$t_{i,j}$ admits limit~$z_i$.

Now, exploiting~\eqref{eq:article-recovery-testing} with~$u_j:=\psi_j$ and~$f:=z_i$,
and using~\eqref{eq:fa:rescaling-isometry}, we obtain
\begin{equation*}
 \lim_{j\to+\infty}(t_{i,j},\psi_j)_{s,D_j}=(z_i,\psi)_{s,\R^n_+}.
\end{equation*}
Also, by Lemma~\ref{lem:potential-compactness}, used here with~$u_j:=t_{i,j}$
and~$v_j:=\psi_j$,
\begin{equation*}
 \lim_{j\to+\infty}\int_{D_j}w_j^{p-1}t_{i,j}\psi_j\,d x
 =\int_{\R^n_+}U_s^{p-1}z_i\psi\,d x.
\end{equation*}
As a result, since~$z_i$ satisfies~\eqref{eq:profile-linearized-weak},
\begin{eqnarray*} 0&=&
 (z_i,\psi)_{s,\R^n_+}-p\int_{\R^n_+}U_s^{p-1}z_i\psi\,d x\\
 &=& \lim_{j\to+\infty}\left((t_{i,j},\psi_j)_{s,D_j}-p
\int_{D_j}w_j^{p-1}t_{i,j}\psi_j\,d x\right)
\end{eqnarray*}
This contradicts~\eqref{eq:article-tangent-residual-failure} and
proves~\eqref{eq:fa:tangent-residual}.
\end{proof}

\begin{proposition}\label{prop:graph-inverse}
Suppose that~\eqref{ass:nondegeneracy} holds true. Then, there exist $\eps_0>0$ and $C_s>0$ such that, for every $\eps\in(0,\eps_0)$,
$q\in\partial\Omega$, and~$\phi\in E_{\eps,q}$,
\begin{equation}\label{eq:article-graph-inverse}
 \|\phi\|_\eps\leq C_s
 \sup_{{\psi\in E_{\eps,q}}\atop{\|\psi\|_\eps=1}}
          |B_{\eps,q}(\phi,\psi)|.
\end{equation}
Moreover, the operator $P_{\eps,q}L_{\eps,q}$ is an
isomorphism of $E_{\eps,q}$ onto itself.
\end{proposition}

\begin{proof}
We first write the operator in the rescaled domain and determine its action
on the two spaces in~\eqref{eq:article-exterior-splitting}.
To ease notation, for every~$\eps>0$ and~$q\in\partial\Omega$, we write~$D:=D_{\eps,q}$ and~$w:=w^U_{\eps,q}$. Also, for every~$i\in\{1,\ldots,n-1\}$, we set
\[
 t_i:=S_{\eps,q}^{-1}\tau_{i,\eps,q}
     =S_{\eps,q}^{-1}T_{\eps,q}z_i.
\]
Let $P$ be the orthogonal projection in $\XX_s(D)$ onto
\[
 E:=\big(\Span\{t_1,\ldots,t_{n-1}\}\big)^{\perp_{s,D}},
\]
and define
\[
 \widehat L:=S_{\eps,q}^{-1}L_{\eps,q}S_{\eps,q}.
\]

We recall that~$e_1(q),\ldots,e_n(q)$ are the orthonormal vectors
chosen before~\eqref{eq:article-rescaling}, the first~$n-1$ are tangent
to~$\partial\Omega$ at~$q$ and~$e_n(q)$ is the inward unit normal.
For~$y=(y_1,\dots,y_n)\in D$, we consider the point
\begin{equation}\label{cFFF4y56mwewnjfbiuy43}
 x:=q+\eps\sum_{\ell=1}^n y_\ell e_\ell(q)
\end{equation} and we observe that~$x\in\Omega$, in lieu of~\eqref{eq:rescaled-domain-definition}.

Now, for every $i\in\{1,\ldots,n\}$,
\[
 \frac{(x-q)\cdot e_i(q)}{\eps}
 =\sum_{\ell=1}^n y_\ell\big(e_\ell(q)\cdot e_i(q)\big)=y_i.
\]
Substituting these coordinates into the definition of $S_{\eps,q}$ given in~\eqref{cnewbyfg3uySDFGHBhjewb98765},
we obtain, for every function~$v:\R^n\to\R$,
\[
S_{\eps,q}v(x)
 =v\left(\frac{(x-q)\cdot e_1(q)}{\eps},\ldots,
          \frac{(x-q)\cdot e_n(q)}{\eps}\right)=v(y).
\] 
Therefore, recalling also~\eqref{eq:article-graph-transplant} and~\eqref{recalthet45oitnptotation876},
\[
{Z}_{\eps,q}(x)=(T_{\eps,q}U_s)(x)=S_{\eps,q}(N_Dw)(x)=N_Dw(y).
\]
Since~$y\in D$, by~\eqref{eq:article-canonical-map} we thus conclude that~$
{Z}_{\eps,q}(x)=w(y)$. Namely,
\begin{equation}\label{bcjwqgf12345xghawajdcjwhyqdfPOIUY}
{Z}_{\eps,q}\left(q+\eps\sum_{\ell=1}^n y_\ell e_\ell(q)\right)=w(y).
\end{equation}

As a consequence, by changing variable
as in~\eqref{cFFF4y56mwewnjfbiuy43},
we find that, for all~$h$, $k\in\XX_s(D)$,
\begin{equation*}
 \int_D w^{p-1}(y)h(y)k(y)\,d y=\frac1{\eps^n}\int_\Omega
{Z}_{\eps,q}^{p-1}(x)S_{\eps,q}h(x) S_{\eps,q}k(x)\,d x
 .
\end{equation*}
Using this, \eqref{eq:fa:rescaling-isometry} and~\eqref{eq:article-graph-Hessian},
\begin{equation}\label{eq:fa:inverse-rescaled-form}
 \begin{split}
 &(\widehat Lh,k)_{s,D}
 =(S_{\eps,q}\widehat Lh,S_{\eps,q}k)_\eps
=(L_{\eps,q}S_{\eps,q}h,S_{\eps,q}k)_\eps\\
 &\qquad=(S_{\eps,q}h,S_{\eps,q}k)_\eps
   -\frac p{\eps^n}\int_\Omega
      {Z}_{\eps,q}^{p-1}(S_{\eps,q}h)(S_{\eps,q}k)\,d x\\
 &\qquad=(h,k)_{s,D}-p\int_D w^{p-1}hk\,d x.
 \end{split}
\end{equation}
In particular, interchanging the roles of~$h$ and~$k$, we find that
\begin{equation}\label{eq:fa:inverse-self-adjoint}
 (\widehat Lh,k)_{s,D}=(h,\widehat Lk)_{s,D}.
\end{equation}

Let now~$v\in V_D$. Since~$v=0$ in $D$, taking~$h:=v$
in~\eqref{eq:fa:inverse-rescaled-form} gives that, for every~$k\in\XX_s(D)$,
\[
 (\widehat Lv-v,k)_{s,D}=-p\int_D w^{p-1}vk\,d x=0.
\]
Taking~$k:=\widehat Lv-v$, we thus obtain that~$\|\widehat Lv-v\|_{s,D}^2=0$.
Therefore, for every $v\in V_D$,
\begin{equation}\label{eq:fa:inverse-on-exterior-space}
 \widehat Lv=v.
\end{equation}
This, together with~\eqref{eq:fa:inverse-self-adjoint} and
the orthogonality given by~\eqref{eq:article-exterior-splitting}, entails that, for every~$y\in Y_D$ and~$v\in V_D$, \begin{equation}\label{x23456hveuwfu}
 (\widehat Ly,v)_{s,D}=(y,\widehat Lv)_{s,D}=(y,v)_{s,D}=0,
 \end{equation}
that is, $ \widehat L(Y_D)\subset Y_D$.

Moreover, since $t_i\in Y_D$, we have that~$ (v,t_i)_{s,D}=0$
for every~$v\in V_D$. Thus,
\begin{equation}\label{ASDFGcnjkweguiwei987654}
V_D\subset E\end{equation} and~$Pv=v$ for every~$v\in V_D$.

Now, let~$\phi\in E$ and use~\eqref{eq:article-exterior-splitting} to write~$\phi=y+v$ with~$y\in Y_D$ and~$v\in V_D$. Then,
for every~$i\in\{1,\ldots,n-1\}$,
\[
 (y,t_i)_{s,D}=(\phi,t_i)_{s,D}-(v,t_i)_{s,D}=0,
\]
so $y\in Y_D\cap E$. Moreover, recalling~\eqref{x23456hveuwfu},
\begin{equation}\label{cnjwqnjfi479869DFGHK}
 (P\widehat Ly,v)_{s,D}=(\widehat Ly,Pv)_{s,D}
                       =(\widehat Ly,v)_{s,D}=0.
\end{equation}
Also, using~\eqref{eq:fa:inverse-on-exterior-space}, we find that
\[
 P\widehat L\phi=P\widehat Ly+P\widehat Lv=P\widehat Ly+v.
\]
This and the orthogonality in~\eqref{cnjwqnjfi479869DFGHK} give that
\begin{equation}\label{eq:fa:inverse-exterior-split}
 \|P\widehat L\phi\|_{s,D}^2
 =\|P\widehat Ly\|_{s,D}^2+\|v\|_{s,D}^2.
\end{equation}

We claim that there exist $\eps_0>0$ and $C_s\geq1$, independent of~$\eps$ and~$q$, such that, for every~$\eps\in(0,\eps_0)$,
$q\in\partial\Omega$, and~$y\in Y_D\cap E$,
\begin{equation}\label{eq:fa:inverse-on-neumann-space}
 \|y\|_{s,D}\leq C_s\|P\widehat Ly\|_{s,D}.
\end{equation}
We prove this claim by contradiction. If~\eqref{eq:fa:inverse-on-neumann-space}
were false, we could choose~$\eps_j\searrow0$ and~$q_j\in\partial\Omega$
with the following properties. Write $D_j:=D_{\eps_j,q_j}$ and
$w_j:=w^U_{\eps_j,q_j}$, and, for every~$i\in\{1,\ldots,n-1\}$, set
\[
 t_{i,j}:=S_{\eps_j,q_j}^{-1}\tau_{i,\eps_j,q_j}.
\]
Let $P_j$ be the orthogonal projection onto
\[
 E_j:=\big(\Span\{t_{1,j},\ldots,t_{n-1,j}\}\big)^{\perp_{s,D_j}},
\]
and set
\begin{equation}\label{defletahtybc345678}
 \widehat L_j:=S_{\eps_j,q_j}^{-1}L_{\eps_j,q_j}S_{\eps_j,q_j}.
\end{equation}
With this notation,
there would exist~$\phi_j\in Y_{D_j}\cap E_j$ such that
\begin{equation}\label{eq:fa:inverse-unit-vectors}
 \|\phi_j\|_{s,D_j}=1
\end{equation}
and
\begin{equation}\label{eq:article-inverse-failure}
 \|P_j\widehat L_j\phi_j\|_{s,D_j}<\frac1j.
\end{equation}

We first claim that
\begin{equation}\label{eq:fa:inverse-coefficient-bound}
 \lim_{j\to+\infty}\|\widehat L_j\phi_j\|_{s,D_j}=0.
\end{equation}
Since $P_j$ is the orthogonal projection onto $E_j$, there exists~$b_j=(b_{1,j},\ldots,b_{n-1,j})\in\R^{n-1}$ such that
\begin{equation}\label{recal8349hhs987hgtbrb}
 \widehat L_j\phi_j=P_j\widehat L_j\phi_j+
                         \sum_{i=1}^{n-1}b_{i,j}t_{i,j}.
\end{equation}
Moreover,
for every $k\in\{1,\ldots,n-1\}$, we have that~$(P_j\widehat L_j\phi_j,t_{k,j})_{s,D_j}=0$. Accordingly,
recalling also~\eqref{eq:fa:inverse-self-adjoint},
\begin{equation}\label{eq:article-inverse-remove-projection}
 \begin{split}
 &\sum_{i=1}^{n-1}(t_{i,j},t_{k,j})_{s,D_j}b_{i,j}
 =(\widehat L_j\phi_j-P_j\widehat L_j\phi_j,t_{k,j})_{s,D_j}=(\widehat L_j\phi_j,t_{k,j})_{s,D_j}=(\phi_j,\widehat L_jt_{k,j})_{s,D_j}.
 \end{split}
\end{equation}

By Lemma~\ref{lem:graph-tangents} and~\eqref{eq:fa:rescaling-isometry},
there exists~$\lambda_0>0$, independent of~$j$, such that the smallest
eigenvalue of~$((t_{i,j},t_{k,j})_{s,D_j})_{i,k=1}^{n-1}$ is bounded below
by~$\lambda_0$, for all sufficiently large~$j$.
Hence, using also~\eqref{eq:article-inverse-remove-projection},
\[
 \lambda_0|b_j|^2
 \leq\sum_{i,k=1}^{n-1}
      (t_{i,j},t_{k,j})_{s,D_j}b_{i,j}b_{k,j}
      =\sum_{k=1}^{n-1}b_{k,j}(\phi_j,\widehat L_jt_{k,j})_{s,D_j}\le
     |b_j|
 \left(\sum_{k=1}^{n-1}|(\phi_j,\widehat L_jt_{k,j})_{s,D_j}|^2\right)^{\frac12} .
\] As a result, recalling~\eqref{eq:fa:inverse-unit-vectors},
\begin{eqnarray*}&&
 |b_j|\leq\frac1{\lambda_0}
 \left(\sum_{k=1}^{n-1}|(\phi_j,\widehat L_jt_{k,j})_{s,D_j}|^2\right)^{\frac12}\le
 \frac1{\lambda_0}
 { \left(\sum_{k=1}^{n-1}\|\phi_j\|_{s,D_j}^2\|\widehat L_jt_{k,j}\|_{s,D_j}^2\right)^{\frac12}}
 \\&&\qquad= \frac1{\lambda_0}
 { \left(\sum_{k=1}^{n-1} \|\widehat L_jt_{k,j}\|_{s,D_j}^2\right)^{\frac12}}.
\end{eqnarray*}

We now observe that, thanks to~\eqref{eq:fa:rescaling-isometry} and~\eqref{eq:fa:tangent-residual}, for every~$k\in\{1,\ldots,n-1\}$,
\[
 \lim_{j\to+\infty}\|\widehat L_jt_{k,j}\|_{s,D_j}
 =\lim_{j\to+\infty}
   \|L_{\eps_j,q_j}\tau_{k,\eps_j,q_j}\|_{\eps_j}=0,
\]
and therefore
\begin{equation}\label{xmsgdtwe536vewufiye}
\lim_{j\to+\infty} |b_j|=0.\end{equation}

Moreover, recalling~\eqref{eq:article-inverse-failure} and~\eqref{recal8349hhs987hgtbrb},
\[
 \|\widehat L_j\phi_j\|_{s,D_j}
\leq\|P_j\widehat L_j\phi_j\|_{s,D_j}
      +\left\|\sum_{i=1}^{n-1}b_{i,j}t_{i,j}\right\|_{s,D_j}\leq\frac1j+|b_j|
             \left(\sum_{i=1}^{n-1}\|t_{i,j}\|_{s,D_j}^2\right)^{\frac12}.
\]
This and~\eqref{xmsgdtwe536vewufiye} entail~\eqref{eq:fa:inverse-coefficient-bound}.

Furthermore, by~\eqref{eq:fa:inverse-unit-vectors}
and Lemma~\ref{lem:moving-compactness},
there exists~$\phi\in Y_{\R^n_+}$ such that, for every~$R>0$,
\[
 \lim_{j\to+\infty}
 \|\ind_{D_j}\phi_j-\ind_{\R^n_+}\phi\|_{L^{p+1}(B_R)}=0.
\]

We now show that, for every~$f\in\XX_s(\R^n_+)$,
\begin{equation}\label{ncwqnfugivgeuowhgowehoSDFGHty4t9}
 (\phi,f)_{s,\R^n_+}=p\int_{\R^n_+}U_s^{p-1}\phi f\,d x.
\end{equation}
Indeed, if~$f\in Y_{\R^n_+}$, we define
\[
 f_j:=S_{\eps_j,q_j}^{-1}T_{\eps_j,q_j}f.
\]
By Lemma~\ref{lem:energy-recovery}, we have that~$f$ is the weak limit of~$f_j$ and, by Lemma~\ref{lem:moving-compactness},
we see that, for every~$R>0$,
\[
 \lim_{j\to+\infty}
 \|\ind_{D_j}f_j-\ind_{\R^n_+}f\|_{L^{p+1}(B_R)}=0.
\]
We may therefore apply Lemma~\ref{lem:potential-compactness} with~$u_j:=\phi_j$ and~$v_j:=f_j$, obtaining that
\[
 \lim_{j\to+\infty}\int_{D_j}w_j^{p-1}\phi_j f_j\,d x
 =\int_{\R^n_+}U_s^{p-1}\phi f\,d x.
\]
Also, \eqref{eq:article-recovery-testing} gives
\[
 \lim_{j\to+\infty}(\phi_j,f_j)_{s,D_j}=(\phi,f)_{s,\R^n_+}.
\]
Moreover, by the Cauchy--Schwarz inequality and~\eqref{eq:fa:inverse-coefficient-bound}, 
\[ \lim_{j\to+\infty}
 |(\widehat L_j\phi_j,f_j)_{s,D_j}|
 \leq \lim_{j\to+\infty}\|\widehat L_j\phi_j\|_{s,D_j}\|f_j\|_{s,D_j}=0.
\]

Gathering these pieces of information and exploiting~\eqref{eq:fa:inverse-rescaled-form} with~$h:=\phi_j$ and~$k:=f_j$, we obtain that
\begin{equation}\label{eq:fa:inverse-limit-testing-calculation}
 \begin{split}
 &(\phi,f)_{s,\R^n_+}-p\int_{\R^n_+}U_s^{p-1}\phi f\,d x
 =\lim_{j\to+\infty}\left((\phi_j,f_j)_{s,D_j}
                  -p\int_{D_j}w_j^{p-1}\phi_j f_j\,d x\right)\\
 &\qquad=\lim_{j\to+\infty}(\widehat L_j\phi_j,f_j)_{s,D_j}=0.
 \end{split}
\end{equation}

We also observe that, if~$f\in V_{\R^n_+}$, then~$f=0$ in $\R^n_+$.
This and the fact that~$\phi\in Y_{\R^n_+}$ give that
\[
 (\phi,f)_{s,\R^n_+}-p\int_{\R^n_+}U_s^{p-1}\phi f\,d x=0.
\]
The desired result in~\eqref{ncwqnfugivgeuowhgowehoSDFGHty4t9}
then follows from~\eqref{eq:article-exterior-splitting}.

We now claim that
\begin{equation}\label{clavbdsASDFGgd7384tb78}
\phi=0.\end{equation}
Indeed, by the nondegeneracy
assumption in~\eqref{ass:nondegeneracy}, there exist~$c_1,\ldots,c_{n-1}\in\R$ such that
\[
 \phi=\sum_{i=1}^{n-1}c_i z_i.
\]
Also, since~$\phi_j\in E_j$ we have that~$(\phi_j,t_{i,j})_{s,D_j}=0$ for every~$i\in\{1,\ldots,n-1\}$.
Thus, using~\eqref{eq:article-recovery-testing} with~$f:=z_i$,
\begin{equation*}
 (\phi,z_i)_{s,\R^n_+}
 =\lim_{j\to+\infty}(\phi_j,t_{i,j})_{s,D_j}=0.
\end{equation*}
Consequently,
\begin{equation*}
 \|\phi\|_{s,\R^n_+}^2
 =\sum_{i=1}^{n-1}c_i(\phi,z_i)_{s,\R^n_+}=0,
\end{equation*}
which entails~\eqref{clavbdsASDFGgd7384tb78}.

We now take~$h=k=\phi_j$ in~\eqref{eq:fa:inverse-rescaled-form} and,
recalling~\eqref{eq:fa:inverse-unit-vectors},
we see that
\begin{equation}\label{eq:fa:inverse-unit-identity}
 1=p\int_{D_j}w_j^{p-1}\phi_j^2\,d x
                     +(\widehat L_j\phi_j,\phi_j)_{s,D_j}.
\end{equation}
Also, by~\eqref{eq:fa:inverse-unit-vectors} and~\eqref{eq:fa:inverse-coefficient-bound},
\[  \lim_{j\to+\infty}
 |(\widehat L_j\phi_j,\phi_j)_{s,D_j}|
 \leq  \lim_{j\to+\infty}\|\widehat L_j\phi_j\|_{s,D_j}=0
\] and,
by Lemma~\ref{lem:potential-compactness}, applied with $u_j=v_j=\phi_j$,
and~\eqref{clavbdsASDFGgd7384tb78},
\begin{equation*}
 \lim_{j\to+\infty}\int_{D_j}w_j^{p-1}\phi_j^2\,d x
 =\int_{\R^n_+}U_s^{p-1}\phi^2\,d x=0.
\end{equation*}
Accordingly, taking the limit as~$j\to+\infty$ in~\eqref{eq:fa:inverse-unit-identity}, we obtain that~$1=0$.
This contradiction proves the claim in~\eqref{eq:fa:inverse-on-neumann-space}.

We now establish~\eqref{eq:article-graph-inverse}. For this, for every~$\phi\in E$, in light of~\eqref{eq:article-exterior-splitting},
we can write~$\phi=y+v$,
with~$y\in Y_D\cap E$ and~$v\in V_D$ (recall also~\eqref{ASDFGcnjkweguiwei987654}).
Thus, by~\eqref{eq:fa:inverse-exterior-split}
and~\eqref{eq:fa:inverse-on-neumann-space}, 
\begin{equation}\label{eq:fa:inverse-on-full-complement}
 \|\phi\|_{s,D}^2
 =\|y\|_{s,D}^2+\|v\|_{s,D}^2
 \leq C_s^2\|P\widehat Ly\|_{s,D}^2+\|v\|_{s,D}^2
 \leq C_s^2\|P\widehat L\phi\|_{s,D}^2.
 \end{equation}
 
Also, for every~$i\in\{1,\ldots,n-1\}$, the isometry~\eqref{eq:fa:rescaling-isometry} gives
\[
 (S_{\eps,q}\phi,\tau_{i,\eps,q})_\eps=(\phi,t_i)_{s,D},
\]
thus $S_{\eps,q}E=E_{\eps,q}$.
Moreover, for every $\phi\in\XX_s(D)$, we have that~$S_{\eps,q}P\phi\in E_{\eps,q}$ and
\[
 S_{\eps,q}(\phi-P\phi)\in\Span\{\tau_{1,\eps,q},\ldots,\tau_{n-1,\eps,q}\}
.\]
As a result, we see that
\begin{equation}\label{eq:fa:inverse-projection-rescaling}
 P_{\eps,q}S_{\eps,q}=S_{\eps,q}P.
\end{equation}

We define the operator~$A$ on~$E_{\eps,q}$ as
\[
 A:=P_{\eps,q}L_{\eps,q}.
\]
By the definition of $\widehat L$ in~\eqref{defletahtybc345678} and~\eqref{eq:fa:inverse-projection-rescaling},
for every $\phi\in E$ we have
\[
 AS_{\eps,q}\phi=P_{\eps,q}L_{\eps,q}S_{\eps,q}\phi=
 P_{\eps,q}S_{\eps,q}\widehat L\phi=
 S_{\eps,q}P\widehat L\phi.
\]

Thus, for every~$h\in E_{\eps,q}$, we take~$\phi:=S_{\eps,q}^{-1}h$ in~\eqref{eq:fa:inverse-on-full-complement} and, using the isometry~~\eqref{eq:fa:rescaling-isometry}, we find that
\begin{equation}\label{eq:review:operator-lower-bound}
 \|h\|_\eps
 =\|\phi\|_{s,D}\le C_s\|P\widehat L\phi\|_{s,D}=C_s\|S_{\eps,q}P\widehat L\phi\|_\eps=
 C_s\|Ah\|_\eps.
\end{equation}

Moreover, for every~$h$, $\psi\in E_{\eps,q}$, 
recalling that the operator~$P_{\eps,q}$ is the orthogonal projection onto~$E_{\eps,q}$
with respect to~$(\cdot,\cdot)_\eps$
and
using~\eqref{eq:article-graph-Hessian}, we obtain that
\begin{equation}\label{cbjkwqfuwgtg4wuimnbvcerjkghuer9876543}
 \begin{split}
 &(Ah,\psi)_\eps
 =(P_{\eps,q}L_{\eps,q}h,\psi)_\eps=(L_{\eps,q}h,P_{\eps,q}\psi)_\eps=(L_{\eps,q}h,\psi)_\eps\\
 &\qquad=(h,\psi)_\eps-\frac{p}{\eps^n}
          \int_\Omega {Z}_{\eps,q}^{p-1}h\psi\,d x
 =B_{\eps,q}(h,\psi).
 \end{split}
\end{equation} As a result,
\[
 \|Ah\|_\eps
=\sup_{ {\psi\in E_{\eps,q}}\atop { \|\psi\|_\eps=1}}
                  |(Ah,\psi)_\eps|
=\sup_{ {\psi\in E_{\eps,q}}\atop{ \|\psi\|_\eps=1}}
                  |B_{\eps,q}(h,\psi)|.
\]
Together with~\eqref{eq:review:operator-lower-bound}, this proves~\eqref{eq:article-graph-inverse}.

It remains to prove that~$A$ is an isomorphism of~$E_{\eps,q}$ onto itself.
For all~$h$, $k\in E_{\eps,q}$, exploiting~\eqref{cbjkwqfuwgtg4wuimnbvcerjkghuer9876543},
\[
 (Ah,k)_\eps
=B_{\eps,q}(h,k)=B_{\eps,q}(k,h)=(h,Ak)_\eps.
\]
Namely, $A$ is self-adjoint on $E_{\eps,q}$.

We now check that $A$ is bounded. 
For this, we recall the identity in~\eqref{bcjwqgf12345xghawajdcjwhyqdfPOIUY},
which gives that, for every~$x\in\Omega$,
\[
 0\leq {Z}_{\eps,q}(x)=w(y)
 ={ \chi_\rho}(\eps F_{\eps,q}^{-1}(y))U_s^0(F_{\eps,q}^{-1}(y))
 \leq\|U_s\|_{L^\infty(\R^n)}.
\] Also, by~\eqref{eq:article-scaled-norm},
for every~$v\in\XX_s(\Omega)$,
\[
 \left(\frac1{\eps^n}\int_\Omega |v|^2\,d x\right)^{\frac12}
 \leq\|v\|_\eps.
\]
As a consequence, exploiting~\eqref{cbjkwqfuwgtg4wuimnbvcerjkghuer9876543},
for every~$h\in E_{\eps,q}$ and~$\psi\in E_{\eps,q}$ with~$\|\psi\|_\eps=1$,
\[
 \begin{split}
 |(Ah,\psi)_\eps|
 &=\left|(h,\psi)_\eps-\frac{p}{\eps^n}
          \int_\Omega\ {Z}_{\eps,q}^{p-1}h\psi\,d x\right|\\
 &\leq |(h,\psi)_\eps|+\frac{p}{\eps^n}
          \int_\Omega {Z}_{\eps,q}^{p-1}|h|\,|\psi|\,d x\\
 &\leq\|h\|_\eps\|\psi\|_\eps+
    \frac{p\|U\|_{L^\infty(\R^n)}^{p-1}}{\eps^n}
    \left(\int_\Omega |h|^2\,d x\right)^{\frac12}
    \left(\int_\Omega |\psi|^2\,d x\right)^{\frac12}\\
 &=\|h\|_\eps+
    p\|U\|_{L^\infty(\R^n)}^{p-1}
    \left(\frac1{\eps^n}\int_\Omega |h|^2\,d x\right)^{\frac12}
    \left(\frac1{\eps^n}\int_\Omega |\psi|^2\,d x\right)^{\frac12}\\
 &\leq\big(1+p\|U\|_{L^\infty(\R^n)}^{p-1}\big)\|h\|_\eps.
 \end{split}
\]
Taking the supremum over~$\psi$, we thus infer that~$A$ is bounded.

Now, if~$Ah=0$, by~\eqref{eq:review:operator-lower-bound}
we deduce that~$\|h\|_\eps=0$. 
Accordingly, $\ker A=\{0\}$ and the image of~$A$ is dense.

Suppose now that~$Ah_k\to g$ in~$E_{\eps,q}$ as~$k\to+\infty$. By~\eqref{eq:review:operator-lower-bound},
\[
 \|h_k-h_\ell\|_\eps\leq C_s\|Ah_k-Ah_\ell\|_\eps,
\] therefore~$h_k$ is a Cauchy sequence, and 
there exists~$h\in E_{\eps,q}$ such that~$h_k\to h$ as~$k\to+\infty$.
Since $A$ is bounded,
\[
 \|Ah-g\|_\eps
 \leq\lim_{k\to+\infty}
 \big(\|A\|\, \|h-h_k\|_\eps+\|Ah_k-g\|_\eps\big)=0.
\]
Hence $g=Ah$. This proves that the image of~$A$ is closed.

Being the image of~$A$ closed and dense, we conclude that it coincides with~$E_{\eps,q}$. 
\end{proof}

\section{Construction of approximate solutions near the boundary}\label{sec:article-reduction}

In this section, we suppose that~$s\in(0,1)$ and~$p\in\left(1,\frac{n+2s}{n-2s}\right)$.
We will use the notation~$U=U_s$ for the ground state and~$z_i=\partial_iU$, 
with~$i\in\{1,\dots,n-1\}$, for its tangential derivatives.

Also, for a continuous linear functional~$\ell$ on~$\XX_s(\Omega)$, we will denote
\begin{equation}\label{eq:reduction-normalized-norm}
 \|\ell\|_{\eps,*}:=
 \sup_{ {\psi\in\XX_s(\Omega)}\atop{ \|\psi\|_\eps=1}}|\ell(\psi)|.
\end{equation}
The norm $\|\cdot\|_\eps$ and its inner product are defined
in~\eqref{eq:article-scaled-norm}. 

We consider a rescaled version of the energy in~\eqref{eq:article-energy},
that is
\begin{equation}\label{eq:normalized-energy-definition}
 J_\eps:=\frac1{\eps^{n}}\EE_{\eps,\Omega}.
\end{equation}

In this section,
we first construct a function $Z_{\eps,q}$ from the ground state~$U$,
using a cutoff near~$q$ and the Neumann extension outside~$\Omega$.
This function will turn out to be an approximate solution of~\eqref{eq:article-model} and, in particular,
Lemma~\ref{lem:ansatz-residual} below will give
\[
 \|J_\eps'(Z_{\eps,q})\|_{\eps,*}\leq C\eps^s.
\]

We then construct a small correction
$\phi$ in the orthogonal complement $E$ of the tangential directions.
Under the invertibility assumption in
Proposition~\ref{prop:projected-correction}, this correction satisfies
\[
 J_\eps'(Z_{\eps,q}+\phi)[\psi]=0
 \qquad\text{for every }\psi\in E.
\]
Namely, $Z_{\eps,q}+\phi$ satisfies the weak equation in~$E$.

To obtain a true solution of~\eqref{eq:article-weak}, in the forthcoming Section~\ref{sec:center-dependence} we will
then suitably choose the boundary point~$q\in\partial\Omega$
and construct a~$C^1$ family of corrections~$\phi_{\eps,q}$.

\subsection{Estimating the error in the equation}
The aim of this subsection will be to establish
Lemma~\ref{lem:ansatz-residual} below, which allows us to control
the error produced in the energy by the approximate solution. 

We start with some preliminary technical results.

\begin{lemma}\label{lem:full-test-anchor}
Let $L\geq1$, let $D$ be an open subset of~$\R^n$, and let~$0<a_0<b_1<b_3$.
Assume that a measurable set $O_L\subset D\cap B_{a_0L}$ satisfies
\begin{equation}\label{eq:fr:anchor-lemma-data}
 m L^n\leq |O_L|\leq M L^n
 \qquad\text{and}\qquad \operatorname{dist}(O_L,D^c)\geq M_0 L,
\end{equation}
where $m$, $M$, $M_0>0$. 

Then, for every $\psi\in\XX_s(D)$,
\begin{equation*}
\frac1{L^{2s}}\int_{B_{b_3L}}|\psi(x)|^2\,d x
 +\iint_{O_L\times (\R^n\setminus B_{b_1L})}
       \frac{|\psi(y)|^2}{|x-y|^{n+2s}} \,dx\,d y
 \leq C\|\psi\|_{s,D}^2,
\end{equation*}
where~$C>0$ depends only on $n$, $s$, $m$, $M$, $M_0$, $a_0$, $b_1$, and~$b_3$.
\end{lemma}

\begin{proof}
For every~ $x\in O_L$ and~$y\in B_{b_3L}\setminus\overline{O_L}$, we have that~$|x-y|\leq(a_0+b_3)L$.
Therefore, by the first assumption in~\eqref{eq:fr:anchor-lemma-data},
\begin{equation*}
 \int_{O_L}\frac{d x}{|x-y|^{n+2s}}\geq \frac{|O_L|}{(a_0+b_3)^{n+2s}L^{n+2s}}
 \geq \frac{m}{(a_0+b_3)^{n+2s}L^{2s}}.
\end{equation*}
Moreover, for every~$x\in O_L$, using the second assumption in~\eqref{eq:fr:anchor-lemma-data},
\begin{equation*}
 \int_{D^c}\frac{\,d y}{|x-y|^{n+2s}}
 \leq \int_{\R^n\setminus {B_{M_0L}(x)}}
 \frac{d y}{|x-y|^{n+2s}}
 =\frac{|\mathbb S^{n-1}|}{2sM_0^{2s}L^{2s}}.
\end{equation*}
As a result,
\begin{equation*}
\begin{split}&
\frac{m}{(a_0+b_3)^{n+2s}L^{2s}}
\int_{D^c\cap B_{b_3L}}|\psi(y)|^2\,d y\\&\leq
\iint_{O_L\times (D^c\cap B_{b_3L})}\frac{|\psi(y)|^2}{|x-y|^{n+2s}}\,d x\,dy
\\&\leq2\iint_{O_L\times (D^c\cap B_{b_3L})}\frac{|\psi(y)-\psi(x)|^2}{|x-y|^{n+2s}}\,d x\,dy
+2\iint_{O_L\times (D^c\cap B_{b_3L})}\frac{|\psi(x)|^2}{|x-y|^{n+2s}}\,d x\,dy\\&\leq 2\iint_{O_L\times (D^c\cap B_{b_3L})}\frac{|\psi(y)-\psi(x)|^2}{|x-y|^{n+2s}}\,d x\,dy
+\frac{2|\mathbb S^{n-1}|}{2sM_0^{2s}L^{2s}}
\int_{O_L }|\psi(x)|^2\,d x\\&\leq  C\|\psi\|_{s,D}^2.
\end{split}
\end{equation*}

In addition,
\begin{equation*}
\frac{1}{ L^{2s}}\int_{D\cap B_{b_3L}}|\psi(y)|^2\,d y
 \leq\int_D|\psi(y)|^2\,d y\leq\|\psi\|_{s,D}^2,
\end{equation*} and therefore
\begin{equation}\label{c2345fschgwqjbfjkebk98765}
\frac{1}{ L^{2s}}\int_{  B_{b_3L}}|\psi(y)|^2\,d y
\leq{C}\,\|\psi\|_{s,D}^2.
\end{equation} 

Also, for every~$x\in O_L$ and~$y\in\R^n\setminus B_{b_1L}$,
we have that~$|y-x|\geq(b_1-a_0)L$, hence
\begin{equation*}
 \int_{\R^n\setminus B_{b_1L}}\frac{d y}{|x-y|^{n+2s}}\le
 \int_{\R^n\setminus B_{(b_1-a_0)L}}\frac{d z}{|z|^{n+2s}}
 =\frac{|\mathbb S^{n-1}|}{2s(b_1-a_0)^{2s}L^{2s}}.
\end{equation*}
Consequently,
\begin{equation*}\begin{split}
 &\iint_{O_L\times (\R^n\setminus B_{b_1L})}
       \frac{|\psi(y)|^2}{|x-y|^{n+2s}}\,d x\,d y
 \\ \qquad&\leq 2\iint_{O_L\times (\R^n\setminus B_{b_1L})}
 \frac{|\psi(y)-\psi(x)|^2}{|x-y|^{n+2s}}\,d x\,d y
 +\frac{|\mathbb S^{n-1}|}{s(b_1-a_0)^{2s}L^{2s}}
                 \int_{O_L}|\psi(x)|^2\,d x\\
 &\leq\frac{4}{c_{n,s}}\|\psi\|_{s,D}^2
       +\frac{C}{L^{2s}}\|\psi\|_{L^2(D)}^2
 \leq C\|\psi\|_{s,D}^2.
\end{split}
\end{equation*}
From this and~\eqref{c2345fschgwqjbfjkebk98765},
we obtain the desired estimate.
\end{proof}

The next result 
is similar in spirit to Lemma~\ref{lem:full-test-anchor},
but involves a multiplication by a cutoff function.

\begin{lemma}\label{lem:full-test-localization}
Let $L\geq1$, $c$, $M_0>0$, $0<a_0<b_1<b_2<b_3$, and~$x_L\in\R^n$.
Let $D$ and~$G$ be open subsets of~$\subset\R^n$ satisfying
\begin{equation}\label{eq:sec4:domains-coincide}
 D\cap B_{b_3L}=G\cap B_{b_3L}.
\end{equation}
Assume that
\begin{equation}\label{eq:sec4:domains-coincideBIS}
 B_{cL}(x_L)\subset D\cap B_{a_0L}\qquad{\mbox{and}}\qquad
 \operatorname{dist}\big(B_{cL}(x_L),D^c\big)\geq M_0L.
\end{equation}
Let $\theta_L\in W^{1,\infty}(\R^n,[0,1])$ be such that~$\theta_L=1$ in~$B_{b_1L}$ and $\operatorname{supp}\theta_L\subset B_{b_2L}$.
Assume also that
\begin{equation}\label{eq:sec4:localization-cutoff}
 L\|\nabla\theta_L\|_{L^\infty(\R^n)}\leq K_\theta.
\end{equation}

Then, for every $\psi\in\XX_s(D)$, we have that~$\theta_L\psi\in\XX_s(G)$ and
\begin{equation}\label{eq:reduction-full-test-bounds}
\frac1{L^{2s}}\|\psi\|_{L^2(B_{b_3L})}^2
 +\iint_{B_{cL}(x_L)\times(\R^n\setminus B_{b_1L})}
       \frac{|\psi(y)|^2}{|x-y|^{n+2s}}\,d x\,d y
       +\|\theta_L\psi\|_{s,G}^2\leq C\|\psi\|_{s,D}^2,
\end{equation} where~$C>0$ depends only on~$n$, $s$, $c$, $M_0$, $a_0$, $b_1$, $b_2$, $b_3$, and~$K_\theta$, but is independent
of~$L$ and~$x_L$.
\end{lemma}

\begin{proof}
We point out that we are in the position of exploiting
Lemma~\ref{lem:full-test-anchor} with~$O_L:=B_{cL}(x_L)$.
In this way, we obtain that
\begin{equation}\label{eq:aggr32rhfvshkd0}
\frac1{L^{2s}}\|\psi\|_{L^2(B_{b_3L})}^2
 +\iint_{B_{cL}(x_L)\times(\R^n\setminus B_{b_1L})}
       \frac{|\psi(y)|^2}{|x-y|^{n+2s}}\,d x\,d y
\leq C\|\psi\|_{s,D}^2.
\end{equation}
Hence, to complete the proof of~\eqref{eq:reduction-full-test-bounds},
it suffices now to show that
\begin{equation}\label{eq:aggr32rhfvshkd}
\|\theta_L\psi\|_{s,G}^2\leq C\|\psi\|_{s,D}^2.
\end{equation}

For this, we use the assumption in~\eqref{eq:sec4:localization-cutoff}
to find that
\begin{equation}\label{eq:sec4:pair-domains-coincide00}
\begin{split}
 \sup_{y\in\R^n}\int_{\R^n}
  \frac{|\theta_L(x)-\theta_L(y)|^2}{|x-y|^{n+2s}}\,d x
&\leq C\left(\frac1{L^2}\int_0^L t^{1-2s}\,d t
                         +\int_L^{+\infty}\frac{dt}{ t^{1+2s}}\right)
\\&                         =\frac{C}{L^{2s}}\left(\frac1{2-2s}+\frac1{2s}\right).
\end{split}
\end{equation}
Moreover, we make use of~\eqref{eq:sec4:domains-coincide} to write that
\begin{equation}\label{eq:sec4:pair-domains-coincide}
 Q_D\cap(B_{b_3L}\times B_{b_3L})
 =Q_G\cap(B_{b_3L}\times B_{b_3L}).
\end{equation}

We also observe that, for all $x$, $y\in\R^n$,
\[
 \theta_L(x)\psi(x)-\theta_L(y)\psi(y)
 =\theta_L(x)(\psi(x)-\psi(y))
   +(\theta_L(x)-\theta_L(y))\psi(y),
\]
therefore
\[
 |\theta_L(x)\psi(x)-\theta_L(y)\psi(y)|^2
 \leq2|\psi(x)-\psi(y)|^2
       +2|\theta_L(x)-\theta_L(y)|^2|\psi(y)|^2.
\]
From this, \eqref{eq:sec4:pair-domains-coincide00} and~\eqref{eq:sec4:pair-domains-coincide}, we obtain that
\begin{equation}\label{eq:sec4:localized-near-integral}
\begin{split}
 &\iint_{Q_G\cap(B_{b_3L}\times B_{b_3L})}
 \frac{|\theta_L(x)\psi(x)-\theta_L(y)\psi(y)|^2}{|x-y|^{n+2s}}\,d x\,d y\\
 &\quad\leq2\iint_{Q_D}\frac{|\psi(x)-\psi(y)|^2}{|x-y|^{n+2s}}\,d x\,d y
       +\frac{C}{L^{2s}}\int_{B_{b_3L}}|\psi(y)|^2\,d y.
\end{split}
\end{equation}

Furthermore, we remark that~$\theta_L(x)=0$ for all~$x\in\R^n\setminus B_{b_3L}$, and~$|x-y|\geq(b_3-b_2)L$
for all~$x\in B_{b_2L}$ and $y\in\R^n\setminus B_{b_3L}$.
Accordingly,
\begin{equation*}
\begin{split}
 &\iint_{Q_G\setminus(B_{b_3L}\times B_{b_3L})}
 \frac{|\theta_L(x)\psi(x)-\theta_L(y)\psi(y)|^2}{|x-y|^{n+2s}}\,d x\,d y\\
 &\quad\leq2\iint_{B_{b_2L}\times(\R^n\setminus B_{b_3L}) }\frac{|\psi(x)|^2}{|x-y|^{n+2s}}\,d x\,dy
                    \leq\frac{|\mathbb S^{n-1}|}{s(b_3-b_2)^{2s}L^{2s}}
                    \int_{B_{b_2L}}|\psi(x)|^2\,d x.
\end{split}
\end{equation*}
From this and~\eqref{eq:sec4:localized-near-integral}, we conclude that
\begin{equation}\label{eq:fr:localized-energy}
\begin{split}
 &\iint_{Q_G}\frac{|\theta_L(x)\psi(x)-\theta_L(y)\psi(y)|^2}
 {|x-y|^{n+2s}}\,d x\,d y\\
 &\qquad\leq 2\iint_{Q_D}\frac{|\psi(x)-\psi(y)|^2}{|x-y|^{n+2s}}\,d x\,d y
            +\frac{C}{L^{2s}}\int_{B_{b_3L}}|\psi|^2\,d x.
\end{split}
\end{equation}

Also, by~\eqref{eq:sec4:domains-coincide},
\[
 \int_G|\theta_L\psi|^2\,d x
 =\int_D|\theta_L\psi|^2\,d x\leq\int_D|\psi|^2\,d x.
\]
This and~\eqref{eq:fr:localized-energy} give that
$$  \|\theta_L\psi\|_{s,G}^2\le C\|\psi\|_{s,D}^2+
\frac{C}{L^{2s}}\int_{B_{b_3L}}|\psi|^2\,d x.$$
The desired estimate in~\eqref{eq:aggr32rhfvshkd}
then follows from this and~\eqref{eq:aggr32rhfvshkd0}.
\end{proof}

We now check the error produced in the scalar product when one function
is multiplied by a cutoff function.

\begin{lemma}\label{lem:local-domain-comparison}
Let $L\geq1$, $c$, $M_0>0$,
$0<a_0<b_0<b_1<b_2<b_3$, and~$x_L\in\R^n$. 
Let~$D$ and~$G$ be open subsets of~$\R^n$ satisfying~\eqref{eq:sec4:domains-coincide}
and~\eqref{eq:sec4:domains-coincideBIS}.

Let $\theta_L\in W^{1,\infty}(\R^n,[0,1])$ be such that~$\theta_L=1$ in~$B_{b_1L}$ and~$\operatorname{supp}\theta_L\subset B_{b_2L}$
and satisfy~\eqref{eq:sec4:localization-cutoff}.

Let $u\in\XX_s(G)\cap L^2(\R^n)$ vanish outside $B_{b_0L}$.

Then $u\in\XX_s(D)$ and
\begin{equation}\label{eq:reduction-domain-quadratic}
 \big|\|u\|_{s,D}^2-\|u\|_{s,G}^2\big|
 \leq \frac{C}{L^{2s}}\|u\|_{L^2(\R^n)}^2.
\end{equation}
Moreover, for every $\psi\in\XX_s(D)$,
\begin{equation}\label{eq:reduction-domain-mixed}
 |(u,\psi)_{s,D}-(u,\theta_L\psi)_{s,G}|
 \leq \frac{C}{L^{s}}\|u\|_{L^2(\R^n)}\|\psi\|_{s,D}.
\end{equation}
The constant $C>0$ depends only on~$n$, $s$, $c$, $M_0$, $a_0$, $b_0$, $b_1$, $b_2$, $b_3$, and~$K_\theta$, but is
independent of~$L$ and~$x_L$.
\end{lemma}

\begin{proof}
Exploiting the estimate in Lemma~\ref{lem:domains-near-support}
with~$r:=b_0L$ and~$R:=b_3L$,
we obtain that if~$u\in\XX_s(G)$ then~$u\in\XX_s(D)$
and
\begin{equation}\label{eq:fr:separated-quadratic}
 \left|\|u\|_{s,D}^2-\|u\|_{s,G}^2\right|
 \leq\frac{c_{n,s}|\mathbb S^{n-1}|}{2s(b_3-b_0)^{2s}L^{2s}}
                       \|u\|_{L^2(\R^n)}^2,
\end{equation}
which entails~\eqref{eq:reduction-domain-quadratic}.

Now we prove~\eqref{eq:reduction-domain-mixed}.
Since~$u$ vanishes outside $B_{b_0L}$
and~$\theta_L=1$ in~$B_{b_1L}$, we have that
\begin{equation*}
\int_Du\psi\,d x=\int_{D\cap B_{b_0L}}u\psi\,d x
=\int_{G\cap B_{b_0L}}u\psi\,d x
=\int_{G\cap B_{b_0L}}u\theta_L\psi\,d x=\int_Gu\theta_L\psi\,d x.
\end{equation*}
Moreover, by~\eqref{eq:sec4:pair-domains-coincide},
\begin{equation*}
\iint_{Q_G\cap(B_{b_1L}\times B_{b_1L})}
 \frac{|\theta_L(x)\psi(x)-\theta_L(y)\psi(y)|^2}{|x-y|^{n+2s}}\,d x\,d y
 =\iint_{Q_D\cap(B_{b_1L}\times B_{b_1L})}
 \frac{| \psi(x)-\psi(y)|^2}{|x-y|^{n+2s}}\,d x\,d y.
\end{equation*}
From the last two displays we thus deduce that
\begin{equation*}
\begin{split}
 &(u,\psi)_{s,D}-(u,\theta_L\psi)_{s,G}\\
 &=c_{n,s}\iint_{B_{b_0L}\times (\R^n\setminus B_{b_1L})}
 \frac{u(x)}{|x-y|^{n+2s}}\\
 &\qquad \qquad
 \Big[(\ind_{Q_D}(x,y)-\ind_{Q_G}(x,y))\psi(x)
       -(\ind_{Q_D}(x,y)-\theta_L(y)\ind_{Q_G}(x,y))\psi(y)\Big]\,dx\,dy
\end{split}
\end{equation*} and therefore
\begin{equation}\label{eq:reduction-domain-tail-integral}
 |(u,\psi)_{s,D}-(u,\theta_L\psi)_{s,G}|
 \leq C\iint_{B_{b_0L}\times(\R^n\setminus B_{b_1L})} |u(x)|
 \frac{|\psi(x)|+|\psi(y)|}{|x-y|^{n+2s}}\,dx\,dy.
\end{equation}

Now, we notice that, by~\eqref{eq:reduction-full-test-bounds},
\begin{equation}\label{eq:fr:mixed-local-term}
\begin{split}
 \iint_{B_{b_0L}\times(\R^n\setminus B_{b_1L})}\frac{|u(x)\psi(x)|}{|x-y|^{n+2s}}\,d x\,d y&\leq\frac{|\mathbb S^{n-1}|}{2s(b_1-b_0)^{2s}L^{2s}}
                   \|u\|_{L^2(\R^n)}\|\psi\|_{L^2(B_{b_3L})}\\
 &\leq\frac{ C}{L^{s}}\|u\|_{L^2(\R^n)}\|\psi\|_{s,D}.
\end{split}
\end{equation}

Furthermore, for every~$x\in B_{b_0L}$ and~$y\in \R^n\setminus B_{b_1L}$,
$$ |x-y|\ge|y|-|x|\ge \left(1-\frac{b_0}{b_1}\right)|y|
.$$
Thus, using the first assumption in~\eqref{eq:sec4:domains-coincideBIS},
\begin{eqnarray*}&&
\int_{B_{b_0L}}\frac{\,d x}{|x-y|^{n+2s}}
 \leq\frac{|B_1|b_0^nL^n}{(1-\frac{b_0}{b_1})^{n+2s}|y|^{n+2s}}
\\&&\quad=\frac{b_0^n (1+\frac{a_0}{b_1})^{n+2s}}{c^n (1-\frac{b_0}{b_1})^{n+2s}}
  \frac{|B_1|c^nL^n}{(1+\frac{a_0}{b_1})^{n+2s}
 |y|^{n+2s}}\le  \frac{b_0^n (1+\frac{a_0}{b_1})^{n+2s}}{c^n (1-\frac{b_0}{b_1})^{n+2s}}\int_{B_{cL}(x_L)}\frac{\,dx}{|x-y|^{n+2s}}.
 \end{eqnarray*}
From this and the Cauchy--Schwarz inequality,
\[
\begin{split}
\int_{B_{b_0L}}\frac{|u(x)|}{|x-y|^{n+2s}}\,d x
 &\leq\left(\int_{B_{b_0L}}\frac{d x}{|x-y|^{n+2s}}\right)^{\frac12}
 \left(\int_{B_{b_0L}}\frac{|u(x)|^2}{|x-y|^{n+2s}}\,d x\right)^{\frac12}
       \\
 &\leq C\left(\int_{B_{cL}(x_L)}\frac{d x}{|x-y|^{n+2s}}\right)^{\frac12}
       \left(\int_{B_{b_0L}}\frac{|u(x)|^2}{|x-y|^{n+2s}}\,d x\right)^{\frac12}.
\end{split}
\]

Exploiting this and then again the Cauchy--Schwarz inequality, but now in the integral in~$y$,
\begin{equation}\label{bcjwqufigwi785t493r3ihfvjsgablfoeuwoe897654e}
\begin{split}
 &\iint_{ B_{b_0L}\times(\R^n\setminus B_{b_1L}) }
 \frac{|u(x)|\,|\psi(y)|}{|x-y|^{n+2s}}\,d x\,d y\\
 &\quad \le C \int_{\R^n\setminus B_{b_1L}} \left(\int_{B_{cL}(x_L)}\frac{d x}{|x-y|^{n+2s}}\right)^{\frac12}
       \left(\int_{B_{b_0L}}\frac{|u(x)|^2}{|x-y|^{n+2s}}\,d x\right)^{\frac12}|\psi(y)|\,dy\\
 &\quad\leq C\left( \iint_{B_{cL}(x_L)\times (\R^n\setminus B_{b_1L})}
       \frac{|\psi(y)|^2}{|x-y|^{n+2s}}\,d x\,d y\right)^{\frac12}
    \left( \iint_{ B_{b_0L}\times(\R^n\setminus B_{b_1L}) }
 \frac{|u(x)|^2}{|x-y|^{n+2s}}\,d x\,d y\right)^{\frac12}.
\end{split}
\end{equation}
We note that
\begin{equation*}
\iint_{ B_{b_0L}\times(\R^n\setminus B_{b_1L}) }
 \frac{|u(x)|^2}{|x-y|^{n+2s}}\,d x\,d y
\leq\frac{|\mathbb S^{n-1}|}{2s(b_1-b_0)^{2s}L^{2s}}
               \|u\|_{L^2(\R^n)}^2.
\end{equation*}
Thus, using this and~\eqref{eq:reduction-full-test-bounds}
into~\eqref{bcjwqufigwi785t493r3ihfvjsgablfoeuwoe897654e}, we conclude that
$$ \iint_{ B_{b_0L}\times(\R^n\setminus B_{b_1L}) }
 \frac{|u(x)|\,|\psi(y)|}{|x-y|^{n+2s}}\,d x\,d y\le 
\frac{C}{L^{s}}\|u\|_{L^2(\R^n)}\|\psi\|_{s,D}.$$
Plugging this and~\eqref{eq:fr:mixed-local-term}
into~\eqref{eq:reduction-domain-tail-integral}, we obtain~\eqref{eq:reduction-domain-mixed}.
\end{proof}


We now use the Fermi maps $\mathscr H_q$ and ${F}_{\eps,q}$ from~\eqref{eq:article-fermi-global-map} and~\eqref{eq:article-fermi-global-map2}. We recall that,
by Lemma~\ref{lem:fermi-global-geometry}, for every~$q\in\partial\Omega$
and~$x$, $y\in\R^n$,
\begin{equation}\label{eq:sec4:chart-lipschitz}
 K^{-1}|x-y|\leq|\mathscr H_q(x)-\mathscr H_q(y)|\leq K|x-y|,
\end{equation}
and
\begin{equation}\label{eq:sec4:chart-second-derivative}
 \sup_{q\in\partial\Omega}\|D^2\mathscr H_q\|_{L^\infty(\R^n)}\leq B.
\end{equation}
Here $K\geq1$ and $B>0$ are independent of $q$. 

For~$x$, $y\in\R^n$ with~$x\neq y$, the kernel obtained by this change of variables is
\begin{equation}\label{eq:sec4:transformed-kernel}
{K}_{\eps,q}(x,y):=
 \frac{j_{\eps,q}(x)j_{\eps,q}(y)}
 {| {F}_{\eps,q}(x)- {F}_{\eps,q}(y)|^{n+2s}}.
\end{equation}
The next lemma estimates the difference between this kernel and~$|x-y|^{-n-2s}$.

\begin{lemma}\label{lem:coordinate-density}
For every $\eps>0$, $q\in\partial\Omega$ and $y\in\R^n$,
\begin{equation}\label{eq:sec4:jacobian-difference}
 |j_{\eps,q}(y)-1|\leq C\min\{\eps|y|,1\}.
\end{equation}

Also, for every pair of distinct points $x$, $y\in\R^n$,
\begin{equation}\label{eq:reduction-coordinate-density}
 \Big|\,|x-y|^{n+2s} {K}_{\eps,q}(x,y)-1\Big|
 \leq C\min\{\eps(1+|x|+|y|),1\}.
\end{equation}
The constant $C>0$ depends only on $n$, $s$, $K$, and~$B$.
\end{lemma}

\begin{proof}We observe that
\begin{equation}\label{eq:fr:determinant-calculation}
 |j_{\eps,q}(y)-1|
 \leq C_nK^{n-1}\|D\mathscr H_q(\eps y)-I\|\leq C_nK^{n-1}B\eps|y|.
\end{equation}
Also, $|j_{\eps,q}(y)-1|\leq K^n+1$ by~\eqref{eq:fa:fermi-jacobian-bounds}. These two estimates prove~\eqref{eq:sec4:jacobian-difference}.

Now, we exploit the fundamental theorem of calculus and~\eqref{eq:sec4:chart-second-derivative} to see that
\begin{equation*}
\begin{split}
 | {F}_{\eps,q}(x)- {F}_{\eps,q}(y)-(x-y)|
 &=\left|\int_0^1
 \Big(D\mathscr H_q(\eps(y+t(x-y)))-I\Big)(x-y)\,d t\right|\\&\le
 \int_0^1
 \|D\mathscr H_q(\eps(y+t(x-y)))-I\|\,|x-y|\,dt\\&\le
 B\int_0^1 \big(\eps|y+t(x-y)|\big)\,|x-y|\,dt\\&\le B\eps(|x|+|y|)|x-y|.
\end{split}
\end{equation*} Also,
by~\eqref{eq:sec4:chart-lipschitz},
\begin{eqnarray*}&&
 | {F}_{\eps,q}(x)- {F}_{\eps,q}(y)-(x-y)|\le
 | {F}_{\eps,q}(x)- {F}_{\eps,q}(y)|+|x-y|\\&&\qquad\le
 \frac1{\eps}|
\mathscr H_q(\eps x)-{ \mathscr H_q(\eps y)}|+|x-y|
 \leq(K+1)|x-y|.
\end{eqnarray*}
From these two bounds, we obtain that
\begin{equation*}
 | {F}_{\eps,q}(x)- {F}_{\eps,q}(y)-(x-y)|
 \leq C\min\{\eps(|x|+|y|),1\}|x-y|.
\end{equation*}
This and an application of the
mean value theorem give that
\begin{equation}\label{eq:sec4:kernel-distance-ratio}
\begin{split}
 \left|\frac{|x-y|^{n+2s}}
{| {F}_{\eps,q}(x)- {F}_{\eps,q}(y)|^{n+2s}}-1\right|
& \leq(n+2s)K^{n+2s+1}
 \left|\frac{| {F}_{\eps,q}(x)- {F}_{\eps,q}(y)|}{|x-y|}-1\right|\\
& \leq C\min\{\eps(|x|+|y|),1\}.
\end{split}
\end{equation}

Moreover, by the definition in~\eqref{eq:sec4:transformed-kernel},
\begin{equation*}
\begin{split}
 &|x-y|^{n+2s} {K}_{\eps,q}(x,y)-1
 \\=\;&\frac{|x-y|^{n+2s}}
 {| {F}_{\eps,q}(x)- {F}_{\eps,q}(y)|^{n+2s}}
 \Big( (j_{\eps,q}(x)-1)j_{\eps,q}(y)+(j_{\eps,q}(y)-1)\Big) 
 \\&\qquad+\frac{|x-y|^{n+2s}}
 {| {F}_{\eps,q}(x)- {F}_{\eps,q}(y)|^{n+2s}}-1.
\end{split}
\end{equation*}
This,\eqref{eq:fa:fermi-jacobian-bounds},
\eqref{eq:sec4:jacobian-difference} and~\eqref{eq:sec4:kernel-distance-ratio},
entail~\eqref{eq:reduction-coordinate-density}.
\end{proof}

We are now ready to check the error produced by the approximate solution.
For this, we recall the definition of the norm~$ \|\cdot\|_{\eps,*}$
in~\eqref{eq:reduction-normalized-norm}.

We use the cutoff $\chi_\rho$ introduced in~\eqref{bcnmehrguerhgohgerho47856349}. For all~$x\in\R^n$, we define
\begin{equation}\label{eq:reduction-general-coordinate}
 C_{\eps,q}(x):=
 \chi_\rho\big(\eps  {F}_{\eps,q}^{-1}(x)\big)
 U\big( {F}_{\eps,q}^{-1}(x)\big).
\end{equation}
We observe that, thanks to~\eqref{eq:fermi-cutoff-support},
\begin{equation}\label{eq:sec4:residual-support-assumption}
 \operatorname{supp}C_{\eps,q}\subset B_{\frac\rho{2\eps}}
\end{equation} and, thanks to~\eqref{eq:reduction-fermi-support},
$$  D_{\eps,q}\cap B_{\frac\rho{2\eps}}= {G}_{\eps,q}\cap B_{\frac\rho{2\eps}},$$
where~${G}_{\eps,q}$ is defined in~\eqref{eq:article-graph-shear}.

Consequently, recalling the notation in~\eqref{effedizero0977u5}
and~\eqref{effedizero0977u52}, for every $x\in D_{\eps,q}$,
\[
 C_{\eps,q}(x)
 =\chi_\rho\big(\eps {F}_{\eps,q}^{-1}(x)\big)
 U^0\big( {F}_{\eps,q}^{-1}(x)\big)=w_{\eps,q}^U(x).
\]
Thus the approximate solution defined
in~\eqref{recalthet45oitnptotation876} satisfies
\begin{equation}\label{eq:reduction-raw-canonical}
 Z_{\eps,q}=T_{\eps,q}U
 =S_{\eps,q}\big(N_{D_{\eps,q}}C_{\eps,q}\big).
\end{equation}
In particular, $Z_{\eps,q}=S_{\eps,q}C_{\eps,q}$ in $\Omega$.

\begin{lemma}\label{lem:ansatz-residual}
For every $q\in\partial\Omega$ and all~$\eps\in(0,1)$ sufficiently small,
\begin{equation}\label{eq:sec4:energy-derivative-small}
 \|J_\eps'(S_{\eps,q}C_{\eps,q})\|_{\eps,*}
 +\|J_\eps'(Z_{\eps,q})\|_{\eps,*}\leq C\eps^s.
\end{equation}
Also,
\begin{equation}\label{eq:sec4:exterior-difference-small}
 \|S_{\eps,q}C_{\eps,q}-Z_{\eps,q}\|_\eps\leq C\eps^s.
\end{equation}
Moreover,
\begin{equation}\label{eq:article-exterior-optimization}
 0\leq J_\eps(S_{\eps,q}C_{\eps,q})-J_\eps(Z_{\eps,q})
 =\frac12\|S_{\eps,q}C_{\eps,q}-Z_{\eps,q}\|_\eps^2
 \leq C\eps^{2s}.
\end{equation}
The constant $C>0$ depends only on~$n$, $s$, $p$, $\Omega$, $U$, ${\chi_\rho}$, $\rho$, $K$, and~$B$, but is independent of~$\eps$ and~$q$.
\end{lemma}

\begin{proof}
In this proof, to ease notation, we write~$F:= {F}_{\eps,q}$, $G:= {G}_{\eps,q}$ and~$D:=D_{\eps,q}$.
Also, we define~$f_\eps(y):= {\chi_\rho}(\eps y)U(y)$ and~$e_\eps:=f_\eps-U$.
In this way, we have that
\begin{equation}\label{1234rjhawfhkehwe8709i-jhkbgftrj}
C_{\eps,q}\circ F=f_\eps.\end{equation}

By~\eqref{eq:article-raw-cutoff}, we have that
\begin{equation}\label{eq:reduction-cutoff-residual}
 \|e_\eps\|_{s,\R^n_+}+
 \|U^p-f_\eps^p\|_{L^{\frac{p+1}{p}}(\R^n_+)}\leq C\eps^s.
\end{equation} In particular,
\begin{equation}\label{ncwqfuufuiwt43785690}
f_\eps\in\XX_s(\R^n_+).\end{equation} 

We now check that 
\begin{equation}\label{ncwqfuufuiwt4378569}
C_{\eps,q}\in\XX_s(G).\end{equation}
For this, recall that, by~\eqref{eq:article-graph-shear}, $G=F(\R^n_+)$.
Also, the map~$F$ is a bijection in~$\R^n$, so~$
 F^{-1}(G^c)=\R^n\setminus\R^n_+$.
Consequently, for every~$x$, $y\in\R^n$,
$$
 \ind_{Q_G}(F(x),F(y))
 =1-\ind_{G^c}(F(x))\ind_{G^c}(F(y))=1-\ind_{\R^n\setminus\R^n_+}(x)
       \ind_{\R^n\setminus\R^n_+}(y)
 =\ind_{Q_{\R^n_+}}(x,y).
$$

Accordingly, recalling also~\eqref{eq:sec4:coordinate-jacobian},
\eqref{eq:sec4:transformed-kernel} and~\eqref{1234rjhawfhkehwe8709i-jhkbgftrj}, changing variables~$X:=F(x)$ and~$Y:=F(y)$, we find that
\begin{equation*}
\begin{split}
 &\iint_{Q_G}\frac{|C_{\eps,q}(X)-C_{\eps,q}(Y)|^2}
                       {|X-Y|^{n+2s}}\,dX\,dY\\
 &\quad=\iint_{Q_{\R^n_+}}
 \frac{|C_{\eps,q}(F(x))-C_{\eps,q}(F(y))|^2}
      {|F(x)-F(y)|^{n+2s}}
 j_{\eps,q}(x)j_{\eps,q}(y)\,dx\,dy\\
 &\quad=\iint_{Q_{\R^n_+}}
 |f_\eps(x)-f_\eps(y)|^2 {K}_{\eps,q}(x,y)\,dx\,dy.
\end{split}
\end{equation*}
Now, from~\eqref{eq:fa:fermi-jacobian-bounds} and~\eqref{eq:sec4:chart-lipschitz} we infer that
$$   {K}_{\eps,q}(x,y)
 =\frac{j_{\eps,q}(x)j_{\eps,q}(y)}{|F(x)-F(y)|^{n+2s}}
 \leq\frac{K^{2n}}{\left(\frac{|x-y|}{K}\right)^{n+2s}}
 =\frac{K^{3n+2s}}{|x-y|^{n+2s}},$$ hence
 \begin{equation}\label{eq:sec4:first-change-double-integral}
 \iint_{Q_G}\frac{|C_{\eps,q}(X)-C_{\eps,q}(Y)|^2}
                       {|X-Y|^{n+2s}}\,dX\,dY\le C
                       \iint_{Q_{\R^n_+}}
 \frac{|f_\eps(x)-f_\eps(y)|^2}{|x-y|^{n+2s}}\,dx\,dy.
 \end{equation}
 
On a similar note,
 \begin{equation*}
\begin{split}
 &\int_G|C_{\eps,q}(X)|^2\,dX
=\int_{\R^n_+}|C_{\eps,q}(F(x))|^2j_{\eps,q}(x)\,dx
\\&\qquad=\int_{\R^n_+}|f_\eps(x)|^2j_{\eps,q}(x)\,dx\le
K^n\int_{\R^n_+}|f_\eps(x)|^2\,dx.
\end{split}
\end{equation*}
This and~\eqref{eq:sec4:first-change-double-integral} give that
\[
\begin{split}
 \|C_{\eps,q}\|_{s,G}^2
 &=\frac{c_{n,s}}2\iint_{Q_G}
 \frac{|C_{\eps,q}(X)-C_{\eps,q}(Y)|^2}{|X-Y|^{n+2s}}\,dX\,dY
 +\int_G|C_{\eps,q}(X)|^2\,dX\\
 &\leq\frac{c_{n,s}K^{3n+2s}}2\iint_{Q_{\R^n_+}}
 \frac{|f_\eps(x)-f_\eps(y)|^2}{|x-y|^{n+2s}}\,dx\,dy
 +K^n\int_{\R^n_+}|f_\eps(x)|^2\,dx\\
 &\leq K^{3n+2s}\|f_\eps\|_{s,\R^n_+}^2,
\end{split}
\] which, together with~\eqref{ncwqfuufuiwt43785690},
entails~\eqref{ncwqfuufuiwt4378569}.

We now claim that, for every $\Phi\in\XX_s(G)$,
\begin{equation}\label{eq:reduction-global-image-residual}
 \left|(C_{\eps,q},\Phi)_{s,G}-\int_G C_{\eps,q}^p\Phi\,d x\right|
 \leq C\eps^s\|\Phi\|_{s,G}.
\end{equation}
To prove this, we set~$\phi:=\Phi\circ F$ and we use the substitutions~$X:=F(x)$ and~$Y:=F(y)$, together with~\eqref{eq:fa:fermi-jacobian-bounds}, \eqref{eq:sec4:chart-lipschitz}, and~\eqref{eq:sec4:chart-second-derivative}, to see that
\begin{equation}\label{eq:reduction-test-pullback}
\begin{split}
 \|\Phi\|_{s,G}^2
 &=\frac{c_{n,s}}2\iint_{Q_{\R^n_+}}
       |\phi(x)-\phi(y)|^2 {K}_{\eps,q}(x,y)\,d x\,d y
       +\int_{\R^n_+}|\phi(y)|^2j_{\eps,q}(y)\,d y\\
 &\geq\frac{c_{n,s}}{2K^{3n+2s}}
       \iint_{Q_{\R^n_+}}\frac{|\phi(x)-\phi(y)|^2}{|x-y|^{n+2s}}\,d x\,d y
       +\frac1{K^{n}}\int_{\R^n_+}|\phi|^2\,d y\\
       &\geq C  \,{\|\phi\|_{s,\R^n_+}^2}.
\end{split}
\end{equation}

Now, from~\eqref{eq:article-truncated-second-moment}, used here with~$f:=U$, we have
\begin{equation}\label{eq:sec4:truncated-pair-integral}\begin{split}
 &\iint_{Q_{\R^n_+}}\left(\min\{\eps(1+|x|+|y|),1\}\right)^2
       \frac{|U(x)-U(y)|^2}{|x-y|^{n+2s}}\,d x\,d y\\
 &\qquad+\int_{\R^n_+}\left(\min\{\eps(1+|x|),1\}\right)^2 U^2(x)\,d x
 \leq C\eps^{2s}.\end{split}
\end{equation}
Hence, denoting the difference of the two kernels by
\[
 \Delta K_\eps(x,y):= {K}_{\eps,q}(x,y)-\frac1{|x-y|^{n+2s}}
\] and recalling~\eqref{eq:reduction-coordinate-density},
\begin{equation}\label{eq:fr:kinetic-residual-estimates}
\begin{split}
 &\left|\iint_{Q_{\R^n_+}}\Delta K_\eps(x,y)
       (U(x)-U(y))(\phi(x)-\phi(y))\,d x\,d y\right|\\
 &\quad\leq C\left(\iint_{Q_{\R^n_+}}
 \frac{\min\{\eps(1+|x|+|y|),1\}^2|U(x)-U(y)|^2}
 {|x-y|^{n+2s}}\,d x\,d y\right)^{\frac12}\\
 &\qquad\qquad\cdot\left(\iint_{Q_{\R^n_+}}
 \frac{|\phi(x)-\phi(y)|^2}{|x-y|^{n+2s}}\,d x\,d y\right)^{\frac12}
 \\&\quad \leq C\eps^s\|\phi\|_{s,\R^n_+}.
\end{split}
\end{equation}

Similarly, using also~\eqref{eq:reduction-cutoff-residual},
\begin{equation}\label{eq:kinetic-cutoff-residual}
\begin{split}
 &\left|\iint_{Q_{\R^n_+}}\Delta K_\eps(x,y)
       (e_\eps(x)-e_\eps(y))(\phi(x)-\phi(y))\,d x\,d y\right|\\
 &\qquad\leq C\|e_\eps\|_{s,\R^n_+}\|\phi\|_{s,\R^n_+}
 \leq C\eps^s\|\phi\|_{s,\R^n_+}.
\end{split}
\end{equation}

Moreover, since $0\leq f_\eps\leq U$, we have
that~$|f_\eps-f_\eps^p|\leq(1+\|U\|_{L^\infty(\R^n)}^{p-1})U$.
Thus, \eqref{eq:sec4:jacobian-difference} and~\eqref{eq:sec4:truncated-pair-integral} give that
\begin{equation}\label{eq:reduction-reaction-jacobian}
\begin{split}
 \left|\int_{\R^n_+}(j_{\eps,q}-1)(f_\eps-f_\eps^p)\phi\,d y\right|
 &\leq C\left(\int_{\R^n_+}\min\{\eps|y|,1\}^2U^2\,d y\right)^{\frac12}
                  \|\phi\|_{L^2(\R^n_+)}\\
 &\leq C\eps^s\|\phi\|_{s,\R^n_+}.
\end{split}
\end{equation}

Also, by H\"older's inequality, \eqref{eq:reduction-cutoff-residual} and~\eqref{eq:fa:halfspace-sobolev} (used here with~$t:=p+1$), we see that
\begin{equation}\label{eq:sec4:cutoff-weak-equation}
\begin{split}
& \left|(e_\eps,\phi)_{s,\R^n_+}
              -\int_{\R^n_+}(f_\eps^p-U^p)\phi\,d y\right|
 \\&\quad\leq\|e_\eps\|_{s,\R^n_+}\|\phi\|_{s,\R^n_+}+\|f_\eps^p-U^p\|_{L^{\frac{p+1}{p}}(\R^n_+)}
                      \|\phi\|_{L^{p+1}(\R^n_+)}
                      \leq C\eps^s\|\phi\|_{s,\R^n_+}.
\end{split}
\end{equation}

We recall that, by~\eqref{eq:article-profile-equation},
\[
 (U,\phi)_{s,\R^n_+}-\int_{\R^n_+}U^p\phi\,d y=0.
\]
Gathering this, \eqref{eq:fr:kinetic-residual-estimates}, \eqref{eq:kinetic-cutoff-residual},
\eqref{eq:reduction-reaction-jacobian}, and~\eqref{eq:sec4:cutoff-weak-equation}, we thus find that
\begin{equation}\label{eq:fr:residual-decomposition}
\begin{split}
 & \left|(C_{\eps,q},\Phi)_{s,G}-\int_G C_{\eps,q}^p\Phi\,d x\right|\\
 &\le \left|(U,\phi)_{s,\R^n_+}-\int_{\R^n_+}U^p\phi\,d y\right|
   +\left|(e_\eps,\phi)_{s,\R^n_+}-\int_{\R^n_+}(f_\eps^p-U^p)\phi\,d y\right|\\
 &\qquad+\frac{c_{n,s}}2\left|\iint_{Q_{\R^n_+}}\Delta K_\eps(x,y)
                 (U(x)-U(y))(\phi(x)-\phi(y))\,d x\,d y\right|\\
 &\qquad+\frac{c_{n,s}}2\left|\iint_{Q_{\R^n_+}}\Delta K_\eps(x,y)
                 (e_\eps(x)-e_\eps(y))(\phi(x)-\phi(y))\,d x\,d y\right|\\
 &\qquad+\left|\int_{\R^n_+}(j_{\eps,q}-1)(f_\eps-f_\eps^p)\phi\,d y\right|
 .\end{split}
\end{equation}
This and~\eqref{eq:reduction-test-pullback}
prove~\eqref{eq:reduction-global-image-residual}.

In addition, we recall that~$U\in L^2(\R^n)$, thanks to
Lemma~\ref{lem:halfspace-L2}. Therefore,
\begin{equation}\label{eq:sec4:cutoff-global-L2}
 \|C_{\eps,q}\|_{L^2(\R^n)}^2
 =\int_{\R^n}\chi_\rho^2(\eps y)U^2(y) j_{\eps,q}(y)\,d y
 \leq K^n\|U\|_{L^2(\R^n)}^2.
\end{equation}

Let now~$r_*\in\left(0,\frac\rho8\right)$ be such that, for every~$q\in\partial\Omega$,
\begin{equation}\label{eq:sec4:physical-interior-ball}
 B_{2r_*}(q+2r_*\nu(q))\subset\Omega,
\end{equation} where~$\nu(q)$ is the inward unit normal to~$\Omega$.
We point out that such~$r_*$
does exist, since~$\partial\Omega$ is smooth and compact.

We claim that
\begin{equation}\label{eq:sec4:rescaled-interior-small-ball}
 B_{\frac{r_*}{\eps}}\!\left(\frac{2r_*}{\eps}e_n\right)
 \subset D\cap B_{\frac{3r_*}{\eps}}.
\end{equation}
To prove this, take $y\in B_{\frac{2r_*}{\eps}}(\frac{2r_*}{\eps}e_n)$
and set
\[
 x:=q+\eps\sum_{i=1}^n y_i e_i(q).
\]
The vectors $e_1(q),\ldots,e_n(q)$ are orthonormal and~$e_n(q)=\nu(q)$ 
(recall the discussion before~\eqref{eq:article-rescaling}).
Therefore,
\begin{eqnarray*}&&
 |x-(q+2r_*\nu(q))|^2
 =\left|\eps\sum_{i=1}^{n-1}y_i e_i(q)
                 +(\eps y_n-2r_*)e_n(q)\right|^2\\
 &&\qquad=\eps^2\sum_{i=1}^{n-1}y_i^2+(\eps y_n-2r_*)^2
=\eps^2\left|y-\frac{2r_*}{\eps}e_n\right|^2
<4r_*^2.
\end{eqnarray*}
Hence, it follows from~\eqref{eq:sec4:physical-interior-ball} that~$x\in\Omega$.
The definition of $D=D_{\eps,q}$ in~\eqref{eq:rescaled-domain-definition}
then gives that~$y\in D$, and the claim in~\eqref{eq:sec4:rescaled-interior-small-ball} is thereby established.

Thanks to~\eqref{eq:sec4:rescaled-interior-small-ball},
for every~$y\in B_{\frac{r_*}{\eps}}(\frac{2r_*}{\eps}e_n)$
and~$z\in D^c$,
\[
 |z-y|\geq\left|z-\frac{2r_*}{\eps}e_n\right|
             -\left|y-\frac{2r_*}{\eps}e_n\right|
 >\frac{2r_*}{\eps}-\frac{r_*}{\eps}
 =\frac{r_*}{\eps},
\] and therefore
\begin{equation}\label{eq:sec4:rescaled-interior-distance}
 \operatorname{dist}\!\left(
 B_{\frac{r_*}{\eps}}\!\left(\frac{2r_*}{\eps}e_n\right),D^c\right)
 \geq\frac{r_*}{\eps}.
\end{equation}

For all sufficiently small~$\eps\in(0,1]$, we would like to apply
Lemmata~\ref{lem:full-test-localization}
and~\ref{lem:local-domain-comparison} with 
\begin{eqnarray*}
&&L:=\frac1\eps,\qquad
c:=r_*,\qquad M_0:=r_*,\qquad x_L:=\frac{2r_*}{\eps}e_n,\\
&& a_0:=3r_*,\qquad
b_0:=\frac\rho2,\qquad b_1:=\frac{5\rho}8,\qquad
b_2:=\frac{3\rho}4,\qquad{\mbox{and}}\qquad
b_3:=\rho.
\end{eqnarray*}
Notice that the condition~$r_*<\frac\rho8$ gives that~$a_0<b_0$.
Moreover, 
the assumption in~\eqref{eq:sec4:domains-coincide}
is satisfied in light of~\eqref{eq:reduction-fermi-support},
and the assumptions in~\eqref{eq:sec4:domains-coincideBIS} follow
from~\eqref{eq:sec4:rescaled-interior-small-ball} and~\eqref{eq:sec4:rescaled-interior-distance}.
Also, we know that~$C_{\eps,q}\in\XX_s(G)\cap L^2(\R^n)$,
thanks to~\eqref{ncwqfuufuiwt4378569} and~\eqref{eq:sec4:cutoff-global-L2}, and~$C_{\eps,q}$ vanishes outside~$B_{\frac\rho{2\eps}}$, thanks
to~\eqref{eq:sec4:residual-support-assumption}.

Furthermore,
let~$\theta_{\eps}\in C_c^\infty(B_{\frac{3\rho}{4\eps}},[0,1])$ be
such that
\begin{equation}\label{eq:sec4:applied-cutoff-one}
 \theta_{\eps}(y)=1
 \quad\text{for every }y\in B_{\frac{5\rho}{8\eps}},
\end{equation}
and 
\[
 \frac1\eps\|\nabla\theta_{ \eps}\|_{L^\infty(\R^n)}
 \leq K_\theta.
\]

All in all, we have that all the assumptions of Lemmata~\ref{lem:full-test-localization}
and~\ref{lem:local-domain-comparison} are fulfilled. Accordingly,
for every~$\psi\in\XX_s(D)$, by Lemma~\ref{lem:full-test-localization}
we obtain that~$\theta_{\eps}\psi\in\XX_s(G)$ and
\begin{equation}\label{eq:sec4:applied-localization-bound}
 \|\theta_{ \eps}\psi\|_{s,G}\leq C\|\psi\|_{s,D}.
\end{equation}
Moreover, by Lemma~\ref{lem:local-domain-comparison} with $u:=C_{\eps,q}$,
we obtain that~$C_{\eps,q}\in\XX_s(D)$ and,
\begin{equation*}
 \left|(C_{\eps,q},\psi)_{s,D}
       -(C_{\eps,q},{\theta_{\eps}}\psi)_{s,G}\right|
 \leq C\eps^s\|C_{\eps,q}\|_{L^2(\R^n)}\|\psi\|_{s,D}.
\end{equation*}
In light of the bound in~\eqref{eq:sec4:cutoff-global-L2}, we can write
\begin{equation}\label{eq:sec4:applied-domain-comparison}
 \left|(C_{\eps,q},\psi)_{s,D}
       -(C_{\eps,q},{\theta_{\eps}}\psi)_{s,G}\right|
 \leq C\eps^s \|\psi\|_{s,D}.
\end{equation}
We stress that
the constants in~\eqref{eq:sec4:applied-localization-bound}
and~\eqref{eq:sec4:applied-domain-comparison} are independent of~$\eps$, $q$, and~$\psi$.

Now, making use of~\eqref{eq:reduction-fermi-support},
\eqref{eq:sec4:residual-support-assumption},
and~\eqref{eq:sec4:applied-cutoff-one}, we see that
\[
\begin{split}
 &\int_D C_{\eps,q}^p\psi\,dy
=\int_{D\cap B_{\frac\rho{2\eps}}}C_{\eps,q}^p\psi\,dy
=\int_{G\cap B_{\frac\rho{2\eps}}}C_{\eps,q}^p\psi\,dy\\
 &\qquad=\int_{G\cap B_{\frac\rho{2\eps}}}
       C_{\eps,q}^p\theta_{ \eps}\psi\,dy
 =\int_G C_{\eps,q}^p\theta_{ \eps}\psi\,dy.
\end{split}
\] 
Hence, exploiting~\eqref{eq:reduction-global-image-residual} with~$\Phi:=\theta_{\eps}\psi$, \eqref{eq:sec4:applied-localization-bound},
and~\eqref{eq:sec4:applied-domain-comparison},
\begin{equation}\label{eq:fr:raw-domain-transfer}
\begin{split}&\left|
 (C_{\eps,q},\psi)_{s,D}-\int_DC_{\eps,q}^p\psi\,d y\right|
 \\&\leq\left|(C_{\eps,q},\theta_{ \eps}\psi)_{s,G}-\int_GC_{\eps,q}^p\theta_{ \eps}\psi\,d y\right|
 +\left|(C_{\eps,q},\psi)_{s,D}-(C_{\eps,q},\theta_{ \eps}\psi)_{s,G}\right|\\
 &\le  C\eps^s\|\theta_{ \eps}\psi\|_{s,G}
       +C\eps^s \|\psi\|_{s,D}\\
       &\leq C\eps^s\|\psi\|_{s,D}.
\end{split}
\end{equation}

Now, let
\begin{equation}\label{recaldewivbjrguoe54546783046}
W:=N_D C_{\eps,q}\qquad {\mbox{and}}\qquad V:=C_{\eps,q}-W.
\end{equation} 
By Lemma~\ref{lem:exterior-orthogonality}, we have that~$V=0$ in~$D$ and~$(W,V)_{s,D}=0$.
Therefore, for every~$\psi\in\XX_s(D)$,
\begin{equation*}
\begin{split}
 (W,\psi)_{s,D}-\int_DW^p\psi\,d y
 &=(W,N_D \psi )_{s,D}-\int_DC_{\eps,q}^pN_D\psi \,d y\\
 &=(C_{\eps,q},N_D\psi )_{s,D}-\int_DC_{\eps,q}^pN_D\psi \,d y.
\end{split}
\end{equation*}
Thus, exploiting~\eqref{eq:fr:raw-domain-transfer} (with~$\psi$
replaced by~$N_D\psi$),
\begin{equation}\label{eq:sec4:neumann-weak-bound}\begin{split}&
 \left|(W,\psi)_{s,D}-\int_DW^p\psi\,d y\right|\le
 \left|(C_{\eps,q},N_D\psi )_{s,D}-\int_DC_{\eps,q}^pN_D\psi \,d y\right|
 \\&\qquad\leq C\eps^s\|N_D\psi)\|_{s,D}
 \le  C\eps^s \|\psi\|_{s,D}.
\end{split}\end{equation}

Making again use of~\eqref{eq:fr:raw-domain-transfer}, now with~$\psi:=V$,
we also obtain that
\[
 \|V\|_{s,D}^2=(C_{\eps,q},V)_{s,D}-\int_DC_{\eps,q}^pV\,d y
 \leq C\eps^s\|V\|_{s,D}.
\]
As a result, if~$V\not\equiv0$,
\begin{equation}\label{eq:sec4:neumann-extension-difference}
 \|C_{\eps,q}-W\|_{s,D}=\|V\|_{s,D}\leq C\eps^s.
\end{equation}
We point out that~\eqref{eq:sec4:neumann-extension-difference}
trivially holds true also when~$V\equiv0$.

Now, recalling~\eqref{eq:normalized-energy-definition},
for every~$v\in\XX_s(D)$,
\begin{equation}\label{eq:sec4:rescaled-energy-identity}
J_\eps(S_{\eps,q}v)=\frac1{\eps^n}\EE_{\eps,\Omega}(S_{\eps,q}v)
=\EE_{1,D}(v).\end{equation}
Consequently, for every~$\psi\in\XX_s(D)$,
\begin{equation}\label{eq:sec4:rescaled-derivative-identity}
 J_\eps'(S_{\eps,q}v)[S_{\eps,q}\psi]
 =(v,\psi)_{s,D}-\int_D|v|^{p-1}v\psi\,d y.
\end{equation}

We now prove~\eqref{eq:sec4:energy-derivative-small}.
For this, let $h\in\XX_s(\Omega)$ with~$\|h\|_\eps=1$
and, for every~$y\in\R^n$, set
\[
 \psi(y):=h\!\left(q+\eps\sum_{i=1}^n y_i e_i(q)\right).
\]
The definition of $S_{\eps,q}$ in~\eqref{cnewbyfg3uySDFGHBhjewb98765} gives that~$ S_{\eps,q}\psi=h$.
Moreover, by~\eqref{eq:fa:rescaling-isometry}, we find that~$\psi\in\XX_s(D)$ and
\[
 \|\psi\|_{s,D}=\|S_{\eps,q}\psi\|_\eps=\|h\|_\eps=1.
\]
Accordingly, we can use ~\eqref{eq:sec4:rescaled-derivative-identity} with~$v:=C_{\eps,q}$ and~\eqref{eq:fr:raw-domain-transfer},
and obtain that
\begin{equation}\label{eq:sec4:physical-raw-derivative-bound}
\begin{split}
 &\big|J_\eps'(S_{\eps,q}C_{\eps,q})[h]\big|
 =\big|J_\eps'(S_{\eps,q}C_{\eps,q})[S_{\eps,q}\psi]\big|
 =\left|(C_{\eps,q},\psi)_{s,D}
               -\int_D C_{\eps,q}^p\psi\,dy\right|\\
 &\qquad\qquad\leq C\eps^s\|\psi\|_{s,D}=C\eps^s.
\end{split}
\end{equation}

Also, recalling~\eqref{eq:reduction-raw-canonical} and~\eqref{recaldewivbjrguoe54546783046},
\begin{equation}\label{ASDFGH732trfvhajvwqhj648372}
Z_{\eps,q}=S_{\eps,q}\big(N_{D}C_{\eps,q}\big)=S_{\eps,q}W.
\end{equation}
Thus, exploiting~\eqref{eq:sec4:rescaled-derivative-identity} with~$v:=W$
and then~\eqref{eq:sec4:neumann-weak-bound}, we also obtain
\begin{equation*}
\big|J_\eps'(Z_{\eps,q})[h]\big|
=\big|J_\eps'(S_{\eps,q}W)[S_{\eps,q}\psi]\big|
=\left|(W,\psi)_{s,D}-\int_D W^p\psi\,dy\right|
\leq C\eps^s\|\psi\|_{s,D}=C\eps^s.
\end{equation*}
From this and~\eqref{eq:sec4:physical-raw-derivative-bound},
recalling the definition of the norm
in~\eqref{eq:reduction-normalized-norm}, we deduce~\eqref{eq:sec4:energy-derivative-small}.

In addition, using~\eqref{eq:fa:rescaling-isometry},
\eqref{eq:sec4:neumann-extension-difference},
and~\eqref{ASDFGH732trfvhajvwqhj648372}, we find that
$$
 \|S_{\eps,q}C_{\eps,q}-Z_{\eps,q}\|_\eps=\|S_{\eps,q}(C_{\eps,q}-W)\|_\eps
=\|C_{\eps,q}-W\|_{s,D}
 \leq C\eps^s,
$$
which is~\eqref{eq:sec4:exterior-difference-small}.

Finally, we prove~\eqref{eq:article-exterior-optimization}.
We observe that, since~$C_{\eps,q}=W$ in $D$,
\begin{equation*}
\begin{split}
 &\EE_{1,D}(C_{\eps,q})-\EE_{1,D}(W)
 =\frac12\Big((W+V,W+V)_{s,D}-(W,W)_{s,D}\Big)\\
 &\qquad=(W,V)_{s,D}+\frac12\|V\|_{s,D}^2
 =\frac12\|V\|_{s,D}^2.
\end{split}
\end{equation*}
Therefore, utilizing~\eqref{eq:sec4:rescaled-energy-identity} both with~$v:=C_{\eps,q}$
and with~$v:=W$, and recalling~\eqref{eq:fa:rescaling-isometry},
we obtain
\[
\begin{split}
 &J_\eps(S_{\eps,q}C_{\eps,q})-J_\eps(Z_{\eps,q})
 =\EE_{1,D}(C_{\eps,q})-\EE_{1,D}(W)
 =\frac12\|V\|_{s,D}^2
 =\frac12\|C_{\eps,q}-W\|_{s,D}^2\\
 &\qquad=\frac12\|S_{\eps,q}(C_{\eps,q}-W)\|_\eps^2=\frac12\|S_{\eps,q}C_{\eps,q}-Z_{\eps,q}\|_\eps^2.
\end{split}
\]
From this and~\eqref{eq:sec4:exterior-difference-small},
we thereby infer~\eqref{eq:article-exterior-optimization}.
\end{proof}

\subsection{Solving the equation in the orthogonal complement}
We recall the normalized energy~$J_\eps:\XX_s(\Omega)\to\R$, defined in~\eqref{eq:normalized-energy-definition} as
\begin{equation*}
 J_\eps(u)=\frac12\|u\|_\eps^2
             -\frac1{p+1}\int_\Omega|u|^{p+1}\frac{dx}{\eps^n}.
\end{equation*} Moreover,
for every~$u$, $v\in\XX_s(\Omega)$,
\begin{equation}\label{eq:sec4:gradient-definition}
 J_\eps'(u)[v]=(u,v)_\eps
                 -\int_\Omega|u|^{p-1}uv\frac{dx}{\eps^n}.
\end{equation}
For a closed subspace $E\subset\XX_s(\Omega)$, we seek~$\phi\in E$ such that,
for every~$v\in E$,
\begin{equation}\label{eq:sec4:projected-equation}
J_\eps'(Z+\phi)[v]=0.
\end{equation}

Similarly to the dual norm in~\eqref{eq:reduction-normalized-norm},
for a functional~$\ell\in E^*$
we use the notation 
\begin{equation}\label{eq:sec4:restricted-dual-norm}
 \|\ell\|_{\eps,*}:=
 \sup_{ {v\in E}\atop{ \|v\|_\eps=1}}|\ell(v)|.
\end{equation}
For $T:\XX_s(\Omega)\to\XX_s(\Omega)^*$, we write the norm as
\begin{equation}\label{eq:sec4:dual-operator-norm}
 \|T\|_{\mathrm{op}}:=
 \sup_{{\|v\|_\eps=1}\atop{ \|w\|_\eps=1}}|(Tv)[w]|.
\end{equation}

Let~$\gamma:=\min\{1,p-1\}$. Define the functional
\begin{equation}\label{eq:reduction-nonlinear-remainder}
\mathcal{N}_Z(h):=J_\eps'(Z+h)-J_\eps'(Z)-J_\eps''(Z)[h,\cdot].
\end{equation}
The next result provides estimates for these objects in a form that is suitable for solving~\eqref{eq:sec4:projected-equation} exploiting a contraction argument.

\begin{lemma}\label{lem:nonlinear-estimates}
Let $Z\in\XX_s(\Omega)$. Suppose that
\begin{equation}\label{eq:reduction-sobolev-hypothesis0}
\|Z\|_{L^{p+1}(\Omega,\frac{dx}{\eps^n})}\leq M\end{equation}
and that, for every~$v\in\XX_s(\Omega)$,
\begin{equation}\label{eq:reduction-sobolev-hypothesis}
 \|v\|_{L^{p+1}(\Omega,\frac{dx}{\eps^n})}\leq S\|v\|_\eps.
\end{equation}
Then $J_\eps$ is twice continuously
Fr\'echet differentiable in~$\XX_s(\Omega)$, equipped with the norm~$\|\cdot\|_\eps$, and
\begin{equation}\label{eq:fr:gradient-hessian}
 J_\eps''(u)[v,w]=(v,w)_\eps
                 -p\int_\Omega|u|^{p-1}vw\frac{dx}{\eps^n}.
\end{equation}

For every $\rho\in(0,1]$ and every~$h$, $k\in\XX_s(\Omega)$ satisfying~$\max\{\|h\|_\eps,\|k\|_\eps\}\leq\rho$, we have
\begin{equation}\label{eq:reduction-nonlinear-lipschitz}
 \|\mathcal{N}_Z(h)-\mathcal{N}_Z(k)\|_{\eps,*}\leq C\rho^\gamma\|h-k\|_\eps.
\end{equation}
For every $h\in\XX_s(\Omega)$ with $\|h\|_\eps\leq\rho$, we also have
\begin{equation}\label{eq:sec4:nonlinear-derivative-statement}
 \|D\mathcal{N}_Z(h)\|_{\mathrm{op}}\leq C\rho^\gamma.
\end{equation}

For every $u\in\XX_s(\Omega)$ with $\|u-Z\|_\eps\leq1$,
\begin{equation}\label{eq:fr:hessian-ball-bound}
 \|J_\eps''(u)\|_{\mathrm{op}}\leq1+pS^2(M+S)^{p-1}.
\end{equation}
For every $\widetilde Z\in\XX_s(\Omega)$ with $\|\widetilde Z\|_{L^{p+1}(\Omega,\frac{dx}{\eps^n})}\leq M$,
\begin{equation}\label{eq:fr:hessian-difference}
 \|J_\eps''(\widetilde Z)-J_\eps''(Z)\|_{\mathrm{op}}
 \leq C\|\widetilde Z-Z\|_{L^{p+1}(\Omega,\frac{dx}{\eps^n})}^\gamma.
\end{equation}
The constant $C>0$ depends only on~$p$, $S$, and~$M$.
\end{lemma}

\begin{proof}We first prove~\eqref{eq:fr:gradient-hessian}.
For this, let~$u$, $ h$, and~$v\in\XX_s(\Omega)$, and use H\"older's
inequality and~\eqref{eq:reduction-sobolev-hypothesis} to find that
\begin{equation}\label{eq:fr:hessian-holder}
\begin{split}
 \left|\int_\Omega |u|^{p-1}hv\frac{dx}{\eps^n}\right|
 &\leq\|u\|_{L^{p+1}(\Omega,\frac{dx}{\eps^n})}^{p-1}
       \|h\|_{L^{p+1}(\Omega,\frac{dx}{\eps^n})}
       \|v\|_{L^{p+1}(\Omega,\frac{dx}{\eps^n})}\\
 &\leq S^2\|u\|_{L^{p+1}(\Omega,\frac{dx}{\eps^n})}^{p-1}
             \|h\|_\eps\|v\|_\eps.
\end{split}
\end{equation}

Moreover, for every $a$, $b\in\R$,
\begin{equation*}
 \big||a+b|^{p-1}-|a|^{p-1}\big|\leq
 \begin{cases}
 |b|^{p-1},&{\mbox{ if }}1<p\leq2,\\
 C_p(|a|+|b|)^{p-2}|b|,& {\mbox{ if }}p>2.
 \end{cases}
\end{equation*}
Using this with~$a:=u(x)$ and~$b:=th(x)$, with~$t\in[0,1]$,
we get that, if $1<p\leq2$,
\begin{equation}\label{eq:sec4:power-increment-low}
 \big\||u+th|^{p-1}-|u|^{p-1}\big\|_{L^{\frac{p+1}{p-1}}(\Omega,\frac{dx}{\eps^n})}
 \leq t^{p-1}\|h\|_{L^{p+1}(\Omega,\frac{dx}{\eps^n})}^{p-1},
\end{equation}
while, if~$p>2$,
\begin{equation}\label{eq:sec4:power-increment-high}
\begin{split}
 &\big\||u+th|^{p-1}-|u|^{p-1}\big\|_{L^{\frac{p+1}{p-1}}(\Omega,\frac{dx}{\eps^n})} \\&\qquad \leq C_p\big\|(|u|+t|h|)^{p-2}\big\|_{L^{\frac{p+1}{p-2}}(\Omega,\frac{dx}{\eps^n})}
                   t\|h\|_{L^{p+1}(\Omega,\frac{dx}{\eps^n})}\\
 &\qquad\leq C_p\left(\|u\|_{L^{p+1}(\Omega,\frac{dx}{\eps^n})}
                      +t\|h\|_{L^{p+1}(\Omega,\frac{dx}{\eps^n})}\right)^{p-2}
                   t\|h\|_{L^{p+1}(\Omega,\frac{dx}{\eps^n})}.
\end{split}
\end{equation}

Also, by the fundamental theorem of calculus, for every~$a$, $b\in\R$,
\[
 |a+b|^{p-1}(a+b)-|a|^{p-1}a-p|a|^{p-1}b
 =p\int_0^1\big(|a+tb|^{p-1}-|a|^{p-1}\big)b\,dt.
\] Therefore, recalling~\eqref{eq:sec4:gradient-definition},
\begin{eqnarray*}&&
J_\eps'(u+h)[v]-J_\eps'(u)[v]-(h,v)_\eps
                  +p\int_\Omega |u|^{p-1}hv\frac{dx}{\eps^n}\\
&&\qquad=-\int_\Omega\Big(|u+h|^{p-1}(u+h)-|u|^{p-1}u
                 -p |u|^{p-1}h\Big)  v\,\frac{dx}{\eps^n}    \\
                 &&\qquad=
                 -p\int_0^1\left(\int_\Omega
            \big(|u+th|^{p-1}-|u|^{p-1}\big)hv\,\frac{dx}{\eps^n}\right)\,dt                          
.
\end{eqnarray*}
Thus, using~\eqref{eq:reduction-sobolev-hypothesis},
for every~$\|v\|_\eps=1$,
\begin{equation*}
\begin{split}
 &\left|J_\eps'(u+h)[v]-J_\eps'(u)[v]-(h,v)_\eps
                  +p\int_\Omega |u|^{p-1}hv\frac{dx}{\eps^n}\right|\\
 &\qquad\leq pS^2\|h\|_\eps\int_0^1
 \big\||u+th|^{p-1}-|u|^{p-1}\big\|_{L^{\frac{p+1}{p-1}}(\Omega,\frac{dx}{\eps^n})}\,dt.
\end{split}
\end{equation*}
This, together with~\eqref{eq:sec4:power-increment-low}
and~\eqref{eq:sec4:power-increment-high}, gives that
\begin{eqnarray*}
&&\left|J_\eps'(u+h)[v]-J_\eps'(u)[v]-(h,v)_\eps
                  +p\int_\Omega |u|^{p-1}hv\frac{dx}{\eps^n}\right|\\
 &&\qquad\le 
  \begin{cases}
 C_pS^{p+1}\|h\|_\eps^{p},&{\mbox{ if }}1<p\leq2,\\
 C_pS^3\left(\|u\|_{L^{p+1}(\Omega,\frac{dx}{\eps^n})}
                    +S\|h\|_\eps\right)^{p-2}\|h\|^2_\eps,&{\mbox{ if }}p>2,
 \end{cases}
\end{eqnarray*} up to renaming~$C_p>0$.

From this and~\eqref{eq:fr:hessian-holder}, we obtain that~$J_\eps'$ is
Fr\'echet differentiable at~$u$ and~\eqref{eq:fr:gradient-hessian} holds true.

Now, from~\eqref{eq:fr:gradient-hessian},
\begin{equation}\label{eq:sec4:hessian-increment}
\begin{split}
 \|J_\eps''(u+h)-J_\eps''(u)\|_{\mathrm{op}}
 &=p\sup_{\|v\|_\eps=\|w\|_\eps=1}
   \left|\int_\Omega\big(|u+h|^{p-1}-|u|^{p-1}\big)vw\,\frac{dx}{\eps^n}\right|\\
 &\leq pS^2\big\||u+h|^{p-1}-|u|^{p-1}\big\|_{L^{\frac{p+1}{p-1}}(\Omega,\frac{dx}{\eps^n})}.
\end{split}
\end{equation}
Thus, using either~\eqref{eq:sec4:power-increment-low} or~\eqref{eq:sec4:power-increment-high}, we obtain that
$$ \lim_{\|h\|_\eps\to0}\|J_\eps''(u+h)-J_\eps''(u)\|_{\mathrm{op}}=0,$$
which establishes the continuity of~$J_\eps''$.

We next prove~\eqref{eq:reduction-nonlinear-lipschitz}.
For this, let~$w\in\XX_s(\Omega)$ with~$\|w\|_\eps\leq\rho$
and utilize~\eqref{eq:sec4:power-increment-low} and~\eqref{eq:sec4:power-increment-high},
here with~$u:=Z$, $h:=w$ and~$t:=1$, to see that
\begin{equation}\label{eq:fr:power-norm-change}\begin{split}
 \big\||Z+w|^{p-1}-|Z|^{p-1}\big\|_{L^{\frac{p+1}{p-1}}(\Omega,\frac{dx}{\eps^n})}
& \leq
 \begin{cases}
 (S\rho)^{p-1},&{\mbox{ if }}1<p\leq2,\\
 C_p(M+S\rho)^{p-2}S\rho,&{\mbox{ if }}p>2,
 \end{cases}\\&\le C\rho^\gamma.
 \end{split}
\end{equation}

Also, for every~$v\in\XX_s(\Omega)$ with~$\|v\|_\eps=1$, the definition~\eqref{eq:reduction-nonlinear-remainder}
and the fundamental theorem of calculus yield that
\begin{equation*}
\begin{split}
 (\mathcal{N}_Z(h)-\mathcal{N}_Z(k))[v]
 &=J_\eps'(Z+h)[v]-J_\eps'(Z+k)[v]-J_\eps''(Z)[h-k,v]\\
 &=-p\int_0^1\left(\int_\Omega
   \big(|Z+k+t(h-k)|^{p-1}-|Z|^{p-1}\big)(h-k)v
                         \,\frac{dx}{\eps^n}\right)\,dt.
\end{split}
\end{equation*}
As a result, by H\"older inequality and~\eqref{eq:reduction-sobolev-hypothesis},
\begin{equation}\label{eq:fr:nonlinear-segment}
\begin{split}
 &\|\mathcal{N}_Z(h)-\mathcal{N}_Z(k)\|_{\eps,*}
 \\&\qquad\leq pS^2\|h-k\|_\eps\int_0^1
 \big\||Z+k+t(h-k)|^{p-1}-|Z|^{p-1}\big\|_{L^{\frac{p+1}{p-1}}(\Omega,\frac{dx}{\eps^n})}\,dt.
\end{split}
\end{equation}

We also observe that, for every~$t\in[0,1]$,
\[
 \|k+t(h-k)\|_\eps\leq(1-t)\|k\|_\eps+t\|h\|_\eps\leq\rho,
\]
therefore we can employ~\eqref{eq:fr:power-norm-change} with~$w:=k+t(h-k)$, thus obtaining from~\eqref{eq:fr:nonlinear-segment} that
$$ \|\mathcal{N}_Z(h)-\mathcal{N}_Z(k)\|_{\eps,*}\le 
C\rho^\gamma\|h-k\|_\eps.$$
This proves~\eqref{eq:reduction-nonlinear-lipschitz}.

We now prove~\eqref{eq:sec4:nonlinear-derivative-statement}.
From~\eqref{eq:reduction-nonlinear-remainder} and~\eqref{eq:fr:gradient-hessian}, we have that, for every~$v$, $w\in\XX_s(\Omega)$,
\begin{equation*}
\begin{split}
 (D\mathcal{N}_Z(h)v)[w]
 &=J_\eps''(Z+h)[v,w]-J_\eps''(Z)[v,w]\\
 &=-p\int_\Omega\big(|Z+h|^{p-1}-|Z|^{p-1}\big)vw\,\frac{dx}{\eps^n}.
\end{split}
\end{equation*}
Hence, recalling~\eqref{eq:fr:power-norm-change},
\begin{equation*}
 \|D\mathcal{N}_Z(h)\|_{\mathrm{op}}
\leq pS^2\big\||Z+h|^{p-1}-|Z|^{p-1}\big\|_{L^{\frac{p+1}{p-1}}(\Omega,\frac{dx}{\eps^n})}\leq C \rho^\gamma,
\end{equation*} as desired.

To prove~\eqref{eq:fr:hessian-ball-bound}, we use~\eqref{eq:reduction-sobolev-hypothesis0} and~\eqref{eq:reduction-sobolev-hypothesis} to see that
\[
 \|u\|_{L^{p+1}(\Omega,\frac{dx}{\eps^n})}
 \leq\|Z\|_{L^{p+1}(\Omega,\frac{dx}{\eps^n})}
      +S\|u-Z\|_\eps\leq M+S.
\]
Therefore~\eqref{eq:fr:gradient-hessian} and~\eqref{eq:fr:hessian-holder} give that
\[
 \|J_\eps''(u)\|_{\mathrm{op}}
=\sup_{\|v\|_\eps=\|w\|_\eps=1}|J_\eps''(u)[v,w]|
\leq1+pS^2\|u\|_{L^{p+1}(\Omega,\frac{dx}{\eps^n})}^{p-1}
 \leq1+pS^2(M+S)^{p-1},
\] as desired.

Furthermore,
we make use of~\eqref{eq:sec4:hessian-increment} with~$u:=Z$ and~$h:=\widetilde Z-Z$, thus finding that
\[
 \|J_\eps''(\widetilde Z)-J_\eps''(Z)\|_{\mathrm{op}}
 \leq pS^2\big\||\widetilde Z|^{p-1}-|Z|^{p-1}\big\|_{L^{\frac{p+1}{p-1}}(\Omega,\frac{dx}{\eps^n})}.
\]
If~ $1<p\leq2$, this and~\eqref{eq:sec4:power-increment-low} give that
\[
 \|J_\eps''(\widetilde Z)-J_\eps''(Z)\|_{\mathrm{op}}
 \leq pS^2\|\widetilde Z-Z\|_{L^{p+1}(\Omega,\frac{dx}{\eps^n})}^{p-1},
\] which is~\eqref{eq:fr:hessian-difference} in this case.

If instead~$p>2$, we exploit~\eqref{eq:sec4:power-increment-high} and obtain that
\begin{eqnarray*}
 \|J_\eps''(\widetilde Z)-J_\eps''(Z)\|_{\mathrm{op}}
& \leq& pS^2 C_p\left(\|Z\|_{L^{p+1}(\Omega,\frac{dx}{\eps^n})}
                      +\|\widetilde Z-Z\|_{L^{p+1}(\Omega,\frac{dx}{\eps^n})}\right)^{p-2}
                   \|\widetilde Z-Z\|_{L^{p+1}(\Omega,\frac{dx}{\eps^n})}
\\&\le& pS^2 C_p(3M)^{p-2}\|\widetilde Z-Z\|_{L^{p+1}(\Omega,\frac{dx}{\eps^n})}.
\end{eqnarray*}
This completes the proof of~\eqref{eq:fr:hessian-difference}.
\end{proof}

The aim is now to solve~\eqref{eq:sec4:projected-equation}, by 
suitably ``correcting'' the approximate solution.

Throughout the rest of this section,
let~$M>0$ and~$Z\in Y_\Omega$ be nonnegative and such that
\begin{equation}\label{eq:sec4:correction-profile-bound}
 \|Z\|_{L^{p+1}(\Omega,\frac{dx}{\eps^n})}\leq M.
\end{equation}
Suppose that, for every~$v\in\XX_s(\Omega)$,
\begin{equation*}
 \|v\|_{L^{p+1}(\Omega,\frac{dx}{\eps^n})}\leq S\|v\|_\eps,
\end{equation*} for some~$S>0$, independent of~$\eps$.

Given $w_1,\ldots,w_m\in Y_\Omega$, define
\begin{equation}\label{eq:sec4:correction-subspace}
 E:=\{h\in\XX_s(\Omega):(h,w_i)_\eps=0
                     \text{ for every }i\in\{1,\ldots,m\}\}
\end{equation}
and let $P$ denote the orthogonal projection onto $E$.

Let also~$A:E\to E^*$ defined, for all~$h$, $v\in E$, by
\begin{equation}\label{eq:sec4:restricted-hessian}
 (Ah)[v]:=J_\eps''(Z)[h,v] .
\end{equation}
When $A$ is invertible, we use the notation in~\eqref{eq:sec4:restricted-dual-norm} and write
\[
 \|A^{-1}\|_{\mathrm{op}}:=
 \sup_{ {\ell\in E^*}\atop{ \|\ell\|_{\eps,*}=1}}\|A^{-1}\ell\|_\eps.
\]

Finally, we set
\begin{equation}\label{eq:sec4:small-derivative-assumption}
 \delta:=\|J_\eps'(Z)\|_{\eps,*}.
\end{equation}

The first statement is about existence, uniqueness and estimates
for the correction.

\begin{proposition}\label{prop:projected-correction}
Suppose that~$A:E\to E^*$ is invertible and that
\begin{equation}\label{eq:reduction-abstract-inverse}
 \|A^{-1}\|_{\mathrm{op}}\leq C_0, 
\end{equation} for some $C_0>0$.

Then, there exist~$\rho$, $\delta_0\in(0,1]$, depending only on~$p$, $S$, $ M$, and~$C_0$,
such that, if~$\delta\in(0, \delta_0]$, there exists a unique~$\phi\in E$ with~$\|\phi\|_\eps\leq\rho$ satisfying, for every~$v\in E$,
\begin{equation}\label{eq:sec4:correction-equation-conclusion}
 J_\eps'(Z+\phi)[v]=0.
\end{equation}
Moreover, $\phi\in Y_\Omega$ and
\begin{equation}\label{eq:reduction-abstract-correction}
 \|\phi\|_\eps\leq2C_0\delta\leq\frac\rho2.
\end{equation}
\end{proposition}

\begin{proof}
Let $C$ be the constant appearing in~\eqref{eq:reduction-nonlinear-lipschitz} and~\eqref{eq:sec4:nonlinear-derivative-statement}, and choose~$\rho\in(0,1]$ such that
\begin{equation}\label{eq:fr:contraction-choices}
 C_0C\rho^\gamma\leq\frac12,
\end{equation}
and then choose
\begin{equation}\label{eq:sec4:smallness-delta}
 \delta_0\in\left(0,\min\left\{1,\frac{\rho}{4C_0}\right\}\right).
\end{equation}


Also, for every $h\in E$ with $\|h\|_\eps\leq\rho$, we define
\begin{equation}\label{eq:reduction-contraction}
 \mathcal T(h):=-A^{-1}
             \big(J_\eps'(Z)+\mathcal{N}_Z(h)\big)
\end{equation} and we observe that, by~\eqref{eq:reduction-nonlinear-remainder} and~\eqref{eq:sec4:restricted-hessian},
\begin{equation*}
 J_\eps'(Z+h)[v]=J_\eps'(Z)[v]+J_\eps''(Z)[h,v]+\mathcal{N}_Z(h)[v]
 =J_\eps'(Z)[v]+(Ah)[v]+\mathcal{N}_Z(h)[v].
\end{equation*}
Therefore,
\begin{equation}\label{bcjwkqgfweytiw6574839054368ASDFGHJ}
\begin{split}&
(A(h-\mathcal T(h)))[v]
=(Ah)[v]-(AT(h))[v]\\&\qquad=
(Ah)[v]+
J_\eps'(Z)[v]+\mathcal{N}_Z(h)[v]=J_\eps'(Z+h)[v].\end{split}
\end{equation}

We also recall that, by~\eqref{eq:reduction-abstract-inverse},
\begin{equation}\label{usingetdasghd456again96}
 \|A^{-1}\ell\|_\eps
 \leq\|A^{-1}\|_{\mathrm{op}}\|\ell\|_{\eps,*}
 \leq C_0\|\ell\|_{\eps,*}.
\end{equation}

We now prove that 
\begin{equation}\label{ASDFGH734tyuweo4yt98634}
{\mbox{$\mathcal T$ is a contraction in~$\{h\in E:\|h\|_\eps\leq\rho\}$.}}
\end{equation}
We first check that
\begin{equation}\label{cnjwqifugeifgeiwu468370987654}
{\mbox{$\mathcal T$ maps~$\{h\in E:\|h\|_\eps\leq\rho\}$
into~$\{h\in E:\|h\|_\eps\leq\rho\}$.}}\end{equation}
For this, let~$h\in E$ with~$\|h\|_\eps\leq\rho$.

Since~$ \mathcal{N}_Z(0)=0$, exploiting~\eqref{eq:reduction-nonlinear-lipschitz} with~$k:=0$, we obtain
\begin{equation*}
 \|\mathcal{N}_Z(h)\|_{\eps,*}
 =\|\mathcal{N}_Z(h)-\mathcal{N}_Z(0)\|_{\eps,*}
 \leq C\rho^\gamma\|h\|_\eps.
\end{equation*}
As a result, by~\eqref{eq:sec4:small-derivative-assumption},
\eqref{eq:fr:contraction-choices}, and~\eqref{usingetdasghd456again96},
\begin{equation}\label{eq:fr:contraction-bounds}
\begin{split}&
 \|\mathcal T(h)\|_\eps\leq C_0\|
J_\eps'(Z)+\mathcal{N}_Z(h)\|_{\eps,*}
\leq C_0\|J_\eps'(Z)\|_{\eps,*}
          +C_0\|\mathcal{N}_Z(h)\|_{\eps,*}\\
 &\qquad\leq C_0\delta+C_0C\rho^\gamma\|h\|_\eps
 \leq C_0\delta+\frac12\|h\|_\eps.
\end{split}
\end{equation}
In particular, if~$\delta\in(0,\delta_0]$, we use~\eqref{eq:sec4:smallness-delta} and conclude that
\begin{equation*}
 \|\mathcal T(h)\|_\eps
 \leq C_0\delta_0+\frac\rho2
 \leq\frac\rho4+\frac\rho2<\rho,
\end{equation*} which establishes~\eqref{cnjwqifugeifgeiwu468370987654}.

Furthermore, let~$h$, $k\in E$ with~$\max\{\|h\|_\eps,\|k\|_\eps\}\leq\rho$.
Using~\eqref{eq:reduction-nonlinear-lipschitz},
\eqref{eq:fr:contraction-choices}, and~\eqref{usingetdasghd456again96},
\begin{equation*}
\begin{split}
 &\|\mathcal T(h)-\mathcal T(k)\|_\eps=
 \|-A^{-1}
      \big(\mathcal{N}_Z(h)-\mathcal{N}_Z(k)\big)\|_\eps
 \leq C_0\left\|\mathcal{N}_Z(h)-\mathcal{N}_Z(k)\right\|_{\eps,*}\\
 &\qquad\leq C_0C\rho^\gamma\|h-k\|_\eps
 \leq\frac12\|h-k\|_\eps,
\end{split}
\end{equation*} which completes the proof of~\eqref{ASDFGH734tyuweo4yt98634}.

In light of~\eqref{ASDFGH734tyuweo4yt98634}, we can employ
the contraction mapping theorem and obtain
the existence of a unique~$\phi\in E$ with~$\|\phi\|_\eps\leq\rho$ and~$\mathcal T(\phi)=\phi$. Accordingly, from~\eqref{bcjwkqgfweytiw6574839054368ASDFGHJ}
we deduce the desired existence and uniqueness statement
for~\eqref{eq:sec4:correction-equation-conclusion}.

Using~\eqref{eq:fr:contraction-bounds} with~$h:=\phi$
and~\eqref{eq:sec4:smallness-delta}, we get
\[
\|\phi\|_\eps=\|\mathcal T(\phi)\|_\eps
\leq C_0\delta+\frac12\|\phi\|_\eps
\leq C_0\delta_0+\frac12\|\phi\|_\eps \leq\frac\rho4+\frac12\|\phi\|_\eps
, \]
from which we obtain~\eqref{eq:reduction-abstract-correction}.
 
Finally, we prove that $\phi\in Y_\Omega$.
Since~$w_i\in Y_\Omega$ for all~$i\in\{1,\dots,m\}$,
in light of Lemma~\ref{lem:exterior-orthogonality}
we have that~$(v,w_i)_\eps=0$ for all~$v\in V_\Omega $.
Thus, recalling~\eqref{eq:sec4:correction-subspace},
we find that~$v\in E$.

Thus, we can use~$v$ as a test function in~\eqref{eq:sec4:correction-equation-conclusion}. In this way, recalling also~\eqref{eq:sec4:gradient-definition},
we obtain
\begin{equation}\label{eq:sec4:correction-exterior-testing}
\begin{split}
 &0=J_\eps'(Z+\phi)[v]=(Z+\phi,v)_\eps
       -\int_\Omega|Z+\phi|^{p-1}(Z+\phi)v\,\frac{dx}{\eps^n}\\
  &\qquad=(Z,v)_\eps+(\phi,v)_\eps=(\phi,v)_\eps.
\end{split}
\end{equation}
Now, we notice that~$N_\Omega\phi\in Y_\Omega$, thanks to
Lemma~\ref{lem:canonical-completion}, and we set~$v:=\phi-N_\Omega\phi\in V_\Omega$.
Then,
$$  \|v\|_\eps^2
=((\phi-N_\Omega \phi ),v)_\eps\\
=(\phi,v)_\eps-(N_\Omega\phi,v)_\eps=0.
$$
As a result, $v$ vanishes identically, and therefore~$\phi=
N_\Omega\phi\in Y_\Omega$, as desired.
\end{proof}

We next estimate the errors in the energy terms
produced by the correction~$\phi$
given by Proposition~\ref{prop:projected-correction}.

\begin{corollary}\label{cor:correction-energy-bounds}
Let $\phi$ be given by Proposition~\ref{prop:projected-correction}.
Then,
\begin{equation}\label{eq:abstract-correction-energy}
 |J_\eps(Z+\phi)-J_\eps(Z)|\leq C\delta^2
\end{equation} and
\begin{equation}\label{eq:abstract-correction-power}
 \left|\frac1{\eps^n}\int_\Omega
            (|Z+\phi|^{p+1}-Z^{p+1})\,dx\right|\leq C\delta,
\end{equation}
where~$C>0$ depends only on~$p$, $S$, $M$, and~$C_0$.
\end{corollary}

\begin{proof}
By Taylor's formula, we have that
\begin{equation}\label{eq:reduction-correction-energy}
  \begin{split}
 J_\eps(Z+\phi)-J_\eps(Z)
 &=J_\eps'(Z)[\phi]
       +\int_0^1(1-t)J_\eps''(Z+t\phi)[\phi,\phi]\,d t.
 \end{split}
\end{equation}
In light of~\eqref{eq:reduction-abstract-correction}, we have that~$\|t\phi\|_\eps\leq1$ for all~$t\in[0,1]$, and therefore we can use the bound in~\eqref{eq:fr:hessian-ball-bound}.
In this way, recalling also~\eqref{eq:sec4:small-derivative-assumption}
and~\eqref{eq:reduction-abstract-correction},
\begin{equation*}
  \begin{split}
 |J_\eps(Z+\phi)-J_\eps(Z)|
 &\leq\delta\|\phi\|_\eps
   +\frac{1+pS^2(M+S)^{p-1}}2\|\phi\|_\eps^2\\
 &\leq\Big(2C_0+2C_0^2(1+pS^2(M+S)^{p-1})\Big)\delta^2,
 \end{split}
\end{equation*} which establishes~\eqref{eq:abstract-correction-energy}.

Moreover, for all~$a$, $b\in\R$,
\[
 \big||a+b|^{p+1}-|a|^{p+1}\big|
 \leq C_p\big(|a|^p|b|+|b|^{p+1}\big).
\]
Using this with~$a:=Z(x)$ and~$b=\phi(x)$,
and H\"older inequality with exponents~$(p+1)/p$ and~$p+1$,
\begin{equation*}
  \begin{split}
 &\left|\int_\Omega(|Z+\phi|^{p+1}-Z^{p+1})\frac{dx}{\eps^n}\right|
 \leq C_p\int_\Omega (|Z|^p|\phi|+|\phi|^{p+1})\frac{dx}{\eps^n}\\
 &\qquad\leq C_p\Big(M^pS\|\phi\|_\eps+S^{p+1}\|\phi\|_\eps^{p+1}\Big)
 \leq C(\delta+\delta^{p+1})\leq C\delta,
 \end{split}
\end{equation*} which proves~\eqref{eq:abstract-correction-power}.
\end{proof}

We now allow $Z$ and $w_1,\ldots,w_m$ to depend on a point~$q$ in an open set~$ O\subset\R^{n-1}$. Namely, for every~$q\in O$,
let~$Z(q)\in Y_\Omega$ be nonnegative
and~$w_1(q),\ldots,w_m(q)\in Y_\Omega$.
Define $E(q)$, $P(q)$, $A(q)$ and $\delta(q)$ as
in~\eqref{eq:sec4:correction-subspace}, \eqref{eq:sec4:restricted-hessian},
and~\eqref{eq:sec4:small-derivative-assumption}.

Assume that
\begin{equation}\label{eq:sec4:family-profile-bound}
 \sup_{q\in O}\|Z(q)\|_{L^{p+1}(\Omega,\frac{dx}{\eps^n})}\leq M,
\end{equation}
that each $A(q):E(q)\to E(q)^*$ is invertible, with
\begin{equation}\label{eq:sec4:family-inverse-bound}
 \sup_{q\in O}\|A(q)^{-1}\|_{\mathrm{op}}\leq C_0,
\end{equation}
and that
\begin{equation}\label{eq:sec4:family-smallness}
 \sup_{q\in O}\delta(q)\leq\delta_0.
\end{equation}

Proposition~\ref{prop:projected-correction} then gives the existence
of a unique solution~$\phi(q)\in E(q)\cap Y_\Omega$ of 
\begin{equation}\label{483BIS} J_\eps'(Z(q)+\phi(q))[v]=0\qquad {\mbox{for every~$v\in E(q)$}},
\end{equation}
satisfying \begin{equation}\label{483BIS2} 
\|\phi(q)\|_\eps\leq\rho/2.\end{equation}

In the next statement, we use the notation~$\mathcal L(\XX_s(\Omega),\XX_s(\Omega))$ to denote the space of bounded
linear operators on~$\XX_s(\Omega)$, with norm
\begin{equation}\label{eq:sec4:projection-operator-norm}
 \|T\|_{\mathrm{op}}:=
 \sup_{ {v\in\XX_s(\Omega)}\atop{ \|v\|_\eps=1}}\|Tv\|_\eps.
\end{equation}
We also say that~$P\in C^1(O;\mathcal L(\XX_s(\Omega),\XX_s(\Omega)))$
if, for every~$q\in O$ and every~$ m\in\{1,\ldots,n-1\}$, there exists a bounded
linear operator~$\partial_mP(q)$ such that
\begin{eqnarray*}
&& \lim_{t\to0}
 \left\|\frac{P(q+te_m)-P(q)}{t}-\partial_mP(q)\right\|_{\mathrm{op}}=0\\
 {\mbox{and }}&&
 \lim_{ {r\to q}\atop{ r\in O}}
 \|\partial_mP(r)-\partial_mP(q)\|_{\mathrm{op}}=0.
\end{eqnarray*}

\begin{lemma}\label{lem:correction-parameter-dependence}
Suppose that~$ Z\in C^1(O;\XX_s(\Omega))$
and~$ P\in C^1(O;\mathcal L(\XX_s(\Omega),\XX_s(\Omega)))$.
Then, we have that~$ \phi\in C^1(O;\XX_s(\Omega))$.
\end{lemma}

\begin{proof}
For every~$q\in O$ and~$h\in\XX_s(\Omega)$, we consider~$\mathcal F(q,h)\in \XX_s(\Omega)^*$, defined, for every~$v\in\XX_s(\Omega)$, as
\begin{equation}\label{eq:reduction-fixed-ambient-equation}
 \mathcal F(q,h)[v]:=
 J_\eps'(Z(q)+P(q)h)[P(q)v]+((I-P(q))h,v)_\eps.
\end{equation}

We claim that
\begin{equation}\label{eq:sec4:ambient-map-c1}
 \mathcal F\in C^1\big(O\times\XX_s(\Omega);\XX_s(\Omega)^*\big).
\end{equation}
Indeed, for every~$q\in O$ and~$h$, $k$, $v\in\XX_s(\Omega)$, we have that
\begin{equation}\label{eq:sec4:ambient-h-derivative}
 (D_h\mathcal F(q,h)k)[v]
 =J_\eps''(Z(q)+P(q)h)[P(q)k,P(q)v]+((I-P(q))k,v)_\eps.
\end{equation}
Thus, the regularity assumptions on~$Z$ and~$P$,
together with the
continuity of~$J_\eps''$, given by Lemma~\ref{lem:nonlinear-estimates}, give that
\begin{equation*}
 \lim_{{z\in O,\ g\in\XX_s(\Omega)}\atop{
                 |z-q|+\|g-h\|_\eps\to0} }
 \|D_h\mathcal F(z,g)-D_h\mathcal F(q,h)\|_{\mathrm{op}}=0.
\end{equation*}

Similarly, for every $m\in\{1,\ldots,n-1\}$,
\begin{equation*}
\begin{split}
 (\partial_m\mathcal F(q,h))[v]
 =&J_\eps''(Z(q)+P(q)h)
       [\partial_mZ(q)+(\partial_mP(q))h,P(q)v]\\
 &\quad+J_\eps'(Z(q)+P(q)h)[(\partial_mP(q))v]-((\partial_mP(q))h,v)_\eps,
\end{split}
\end{equation*} and therefore
\begin{equation*}
 \lim_{{z\in O,\ g\in\XX_s(\Omega)}\atop{
                 |z-q|+\|g-h\|_\eps\to0}}
 \|\partial_m\mathcal F(z,g)-\partial_m\mathcal F(q,h)\|_{\eps,*}=0.
\end{equation*}
These considerations prove~\eqref{eq:sec4:ambient-map-c1}.

Now, for each $q\in O$, we set
\[
 B_q:=D_h\mathcal F(q,\phi(q)):
       \XX_s(\Omega)\longrightarrow\XX_s(\Omega)^*.
\]
Since $\phi(q)\in E(q)$, we have that~$P(q)\phi(q)=\phi(q)$.
Thus, taking~$h:=\phi(q)$ in~\eqref{eq:sec4:ambient-h-derivative},
we obtain that, for all~$k$, $v\in\XX_s(\Omega)$,
\begin{equation}\label{eq:reduction-fixed-ambient-derivative}
 (B_qk)[v]=J_\eps''(Z(q)+\phi(q))[P(q)k,P(q)v]
                      +((I-P(q))k,v)_\eps.
\end{equation}

We now show that
\begin{equation}\label{bqinvertible}
{\mbox{$B_q$ is invertible.}}\end{equation}
To this end, we define~$R_q:E(q)\to E(q)^*$ as
\[
 (R_qk)[v]:=(D\mathcal{N}_{Z(q)}(\phi(q))k)[v].
\]
From the definition in~\eqref{eq:reduction-nonlinear-remainder} we deduce that
\[
 J_\eps''(Z(q)+\phi(q))[k,v]
   =J_\eps''(Z(q))[k,v]+(D\mathcal{N}_{Z(q)}(\phi(q))k)[v],
\] hence
$$  (R_qk)[v]=J_\eps''(Z(q)+\phi(q))[k,v]-J_\eps''(Z(q))[k,v].$$
Consequently, by~\eqref{eq:sec4:restricted-hessian} and
\eqref{eq:reduction-fixed-ambient-derivative}, for all $k,v\in\XX_s(\Omega)$,
\begin{equation}\label{eq:sec4:ambient-block-form}\begin{split}
 (B_qk)[v]&= (R_qP(q)k)[P(q)v] +J_\eps''(Z(q))[P(q)k,P(q)v]
                      +((I-P(q))k,v)_\eps
\\&=
 \big((A(q)+R_q)P(q)k\big)[P(q)v]
              +((I-P(q))k,(I-P(q))v)_\eps.
              \end{split}
\end{equation}

Now we observe that
\begin{equation*}
 \|A(q)^{-1}R_qk\|_\eps
\leq\|A(q)^{-1}\|_{\mathrm{op}}\|R_qk\|_{\eps,*}
\leq\|A(q)^{-1}\|_{\mathrm{op}}\|R_q\|_{\mathrm{op}}\|k\|_\eps,
\end{equation*} hence, taking the supremum over~$k\in E(q)$ with~$\|k\|_\eps=1$, and using~\eqref{eq:sec4:family-inverse-bound},
\begin{equation*}
 \|A(q)^{-1}R_q\|_{\mathrm{op}}
\leq\|A(q)^{-1}\|_{\mathrm{op}}\|R_q\|_{\mathrm{op}}
\leq C_0\|D\mathcal{N}_{Z(q)}(\phi(q))\|_{\mathrm{op}}.
\end{equation*}
As a result, by~\eqref{eq:sec4:nonlinear-derivative-statement}
and~\eqref{eq:fr:contraction-choices},
\begin{equation*}
 \|A(q)^{-1}R_q\|_{\mathrm{op}}
\leq C_0C\rho^\gamma\le \frac12.
\end{equation*}

This observation allows us to write
\[
 (A(q)+R_q)^{-1}
 =\sum_{k=0}^{+\infty}(-A(q)^{-1}R_q)^kA(q)^{-1}
\]
with
\begin{equation}\label{eq:fr:ambient-neumann-inverse}
 \|(A(q)+R_q)^{-1}\|_{\mathrm{op}}
 \leq\sum_{k=0}^{+\infty}2^{-k}C_0=2C_0.
\end{equation}

Let now $\ell\in\XX_s(\Omega)^*$. By the Riesz representation theorem on~$E(q)^\perp$, there exists a unique~$k\in E(q)^\perp$ satisfying~$
 (k,v)_\eps=\ell[v]$ for every~$v\in E(q)^\perp$, and~ $\|k\|_\eps\leq\|\ell\|_{\eps,*}$.

We can define~$ h:=(A(q)+R_q)^{-1}(\ell)+k$ and obtain from~\eqref{eq:sec4:ambient-block-form} that, for every $v\in\XX_s(\Omega)$,
\begin{eqnarray*}&&
(B_qh)[v]=\big((A(q)+R_q)(A(q)+R_q)^{-1}(\ell )\big)[P(q)v]
+(k,(I-P(q))v)_\eps
\\&&\qquad= \ell[P(q)v]+\ell[(I-P(q))v]=\ell[v].
\end{eqnarray*}
This proves that~$B_q$ is surjective.

Let now $h\in\XX_s(\Omega)$ satisfy~$ B_qh=0$ in~$\XX_s(\Omega)^*$.
Taking $v:=(I-P(q))h$ and~$k:=h$
in~\eqref{eq:sec4:ambient-block-form}, we get
\begin{equation*}
\begin{split}
 0&=(B_qh)[(I-P(q))h]\\
  &=\big((A(q)+R_q)P(q)h\big)[P(q)(I-P(q))h]+((I-P(q))h,(I-P(q))^2h)_\eps\\
  &=0+\|(I-P(q))h\|_\eps^2,
\end{split}
\end{equation*} which gives that
\begin{equation}\label{cdafghjkretywurijigher}
(I-P(q))h=0.\end{equation}

Next, let $v\in E(q)$, thus~$P(q)v=v$ and~$(I-P(q))v=0$.
From~\eqref{eq:sec4:ambient-block-form} with~$k:=h$, we infer that
\begin{equation*}
0=(B_qh)[v]=\big((A(q)+R_q)P(q)h\big)[v]+((I-P(q))h,0)_\eps
=\big((A(q)+R_q)P(q)h\big)[v].
\end{equation*}
That is, $(A(q)+R_q)P(q)h=0$ in~$E(q)^*$.

Applying the inverse of $A(q)+R_q$, we obtain
\begin{equation*}
 P(q)h=(A(q)+R_q)^{-1}\big((A(q)+R_q)P(q)h\big)=0.
\end{equation*}
This and~\eqref{cdafghjkretywurijigher} give that~$h=0$.
Hence $B_q$ is injective, and the proof of~\eqref{bqinvertible} is complete.

By~\eqref{eq:sec4:ambient-map-c1}, the operator
$B_q=D_h\mathcal F(q,\phi(q))$ is bounded and linear. Its bijectivity,
proved in~\eqref{bqinvertible}, and the bounded inverse theorem give
\begin{equation}\label{eq:sec4:ambient-bounded-inverse}
 B_q^{-1}\in\mathcal L\big(\XX_s(\Omega)^*,\XX_s(\Omega)\big).
\end{equation}

Now, recalling~\eqref{483BIS} and~\eqref{eq:reduction-fixed-ambient-equation}, we have that, for every~$q\in O$,
\begin{equation}\label{eq:sec4:ambient-correction-zero}
\begin{split}
 \mathcal F(q,\phi(q))[v]
=J_\eps'(Z(q)+\phi(q))[P(q)v]
            +((I-P(q))\phi(q),v)_\eps=0.
\end{split}
\end{equation}

Hence, if $q_0\in O$,
by~\eqref{eq:sec4:ambient-map-c1},
\eqref{eq:sec4:ambient-correction-zero}, and the bounded invertibility of~$D_h\mathcal F(q_0,\phi(q_0))=B_{q_0}$, given by~\eqref{eq:sec4:ambient-bounded-inverse}, we have that we can employ the 
implicit function theorem. In this way, we find
an open neighborhood~$O_0\subset O$ of~$q_0$ and~$h\in C^1(O_0;\XX_s(\Omega))$ such that~$h(q_0)=\phi(q_0)$ and, for every~$q\in O_0$,
\[
 \mathcal F(q,h(q))=0\quad\text{in }\XX_s(\Omega)^*.
\]
Taking~$v:=(I-P(q))h(q)$ in~\eqref{eq:reduction-fixed-ambient-equation},
we obtain that
\[
 0=\mathcal F(q,h(q))[(I-P(q))h(q)]
   =\|(I-P(q))h(q)\|_\eps^2,
\] which entails that~$h(q)\in E(q)$.
 
Also, for every~$v\in E(q)$, we now have
\[
 0=\mathcal F(q,h(q))[v]=J_\eps'(Z(q)+h(q))[v].
\]
Moreover, by~\eqref{483BIS2}, we know that~$\|h(q_0)\|_\eps\leq\rho/2$
and, by continuity, $\|h(q)\|_\eps<\rho$ in a neighborhood of~$q_0$.

The uniqueness statement in Proposition~\ref{prop:projected-correction}
then gives that~$h(q)=\phi(q)$ in a neighborhood of $q_0$.

Also, these local functions found via the implicit function theorem agree
on the intersections of their domains, by uniqueness. Therefore,
we conclude that~$
 \phi\in C^1(O;\XX_s(\Omega))$,
as desired.
\end{proof}

\section{Dependence of the energy on the concentration point}\label{sec:center-dependence}

In this section we construct a correction~$\phi_{\eps,q}$ that depends in a~$C^1$ fashion on the boundary point~$q$.
For this, we will use
the Fermi coordinates~\eqref{eq:article-fermi} introduced in
Subsection~\ref{subsec:coord34378321}. These coordinates are suitable for our strategy, since differentiation
with respect to~$q\in\partial\Omega$ uses only the tangential derivatives of the half-space ground state~$U$.

We then exploit the theory developed in Section~\ref{sec:article-reduction} to solve the equation in the orthogonal complement of the tangential directions.
Finally, we show
that critical points of the map~$q\mapsto J_\eps(Z_{\eps,q}+\phi_{\eps,q})$
produce solutions of~\eqref{eq:article-weak}. Here $Z_{\eps,q}$ is the
approximate solution
given in~\eqref{eq:reduction-raw-canonical}.

We now present the technical details of this construction.

\subsection{Differentiation with respect to the concentration point}

We recall the following ancillary approximation result:

\begin{lemma}\label{lem:tangential-density}
If $f,\partial_1f,\ldots,\partial_{n-1}f\in H^s(\R^n_+)$, then there
exists~$f_k\in C_c^\infty(\overline{\R^n_+})$ such that
\begin{equation}\label{eq:reduction-tangential-density}
 \lim_{k\to\infty} \|f_k-f\|_{H^s(\R^n_+)}
 +\sum_{i=1}^{n-1}\|\partial_i f_k-\partial_i f\|_{H^s(\R^n_+)} =0.
\end{equation}
If $f$ is radial in~$x'$, then the approximation~$f_k$ can be chosen
radial in~$x'$.
\end{lemma}

\begin{proof}
Let $h$ be the even reflection of $f$ across~$\partial\R^n_+$. Then,
the even reflection of~$\partial_i f$ equals~$\partial_i h$ for all~$i\in\{1,\dots,n-1\}$. The functions~$h$, $\partial_i h$ belong
to~$H^s(\R^n)$. Therefore, by the density
of~$C_c^\infty(\R^n)$ in~$H^s(\R^n)$, there exists~$h_k\in C_c^\infty(\R^n)$ such that
$$ \lim_{k\to+\infty}\| h_k-h\|_{H^s(\R^n)}+
\sum_{i=1}^{n-1}\|\partial_i h_k-\partial_i h\|_{H^s(\R^n)}=0.$$
Thus, taking~$f_k(x):=h_k(x)$ for all~$x\in\R^n_+$, we obtain
the desired approximation.
\end{proof}

We now compute the derivative of $Z_{\eps,q}$ with respect to~$q$
and compare it with the functions~${\tau}_{i,\eps,q}$ in~\eqref{recalthet45oitnptotation876}.
For this, let~$\Gamma\subset\partial\Omega$ be equipped with a~$C^2$ orthonormal tangent frame~$e_1(q),\ldots,e_{n-1}(q)$.
For~$q\in\Gamma$, let~$q(t)$ be any~$C^1$ curve in~$\Gamma$ with~$q(0)=q$ and~$q'(0)=e_i(q)$.
The differentiation with respect to~$q$ then reads
\[
 \partial_{e_i(q)}Z_{\eps,q}
 :=\left.\frac{d}{dt}Z_{\eps,q(t)}\right|_{t=0}.
\]
With this notation, we have the following:

\begin{proposition}\label{prop:center-transport}
For each~$\eps\in(0,1]$ the map $q\in\Gamma\mapsto Z_{\eps,q}\in\XX_s(\Omega)$ is~$C^1$, and, for every~$\beta\in(0,2s)$
and~$i\in\{1,\ldots,n-1\}$,
\begin{equation}\label{eq:reduction-center-derivative}
 \left\|\eps\partial_{e_i(q)}Z_{\eps,q}
        +{\tau}_{i,\eps,q}\right\|_\eps
 \leq C_\beta\eps^{\frac{\beta}{2}},
\end{equation}
uniformly for $q$ in any compact subset of $\Gamma$.
\end{proposition}

We carry out the proof of Proposition~\ref{prop:center-transport}
via an approximation argument. To achieve this goal, we provide
the following result which deal with
smooth and compactly supported functions.

\begin{lemma}\label{lem:smooth-center-transport}
For each $\eps\in(0,1]$ and every $f\in C_c^\infty(\overline{\R^n_+})$,
the map~$q\in\Gamma\mapsto T_{\eps,q}f\in\XX_s(\Omega)$ is~$C^1$,
and, for every~$i\in\{1,\ldots,n-1\}$,
\begin{equation}\label{eq:reduction-smooth-transport}
 \left\|T_{\eps,q}f\right\|_\eps
 +\left\|\eps\partial_{e_i(q)}T_{\eps,q}f\right\|_\eps
 \leq C\left(\|f\|_{H^s(\R^n_+)}
              +\sum_{j=1}^{n-1}\|\partial_j f\|_{H^s(\R^n_+)}\right),
\end{equation}
uniformly for $q$ in any compact subset of $\Gamma$.
\end{lemma}

\begin{proof}
Let~$\Phi_q$ be the Fermi coordinate in~\eqref{eq:article-fermi}.
For any~$x\in\Omega\cap\Phi_q(B_\rho)$, we denote by~$\pi(x)$ the (unique) projection to~$\partial\Omega$ and by~$d(x):= \operatorname{dist}(x,\partial\Omega)$. 
Then, we have that~$ x-\pi(x)=d(x)\nu(\pi(x))$, being~$\nu$ the inward unit normal at~$\partial\Omega$.
Thus, taking~$v:=\gamma_q^{-1}(\pi(x))$ and~$t:=d(x)$ in~\eqref{eq:article-fermi}, we find that
$$ \Phi_q\big(\gamma_q^{-1}(\pi(x)),d(x)\big)=
\pi(x) +d(x)\nu(\pi(x))=x.$$
As a result,
\begin{equation}\label{eq:fr:fixed-point-coordinates}
y:=\frac1\eps\Phi_q^{-1}(x)=
\left(\frac1\eps \gamma_q^{-1}(\pi(x)), \frac1\eps d(x)\right)
\in\R^{n-1}\times(0,\infty).\end{equation}

Let now~$i\in\{1,\ldots,n-1\}$, which is fixed in the remaining part of the proof. Then, 
\begin{equation}\label{eq:fr:normal-center-derivative}
 \partial_{e_i(q)}(\Phi_q^{-1}(x))_n
 =\partial_{e_i(q)}d(x)=0.
\end{equation}

We claim that
\begin{equation}\label{eq:fr:inverse-center-origin}
(\partial_{e_i(q)}\Phi_q^{-1})(q)=-e_i.
\end{equation}
For this, we recall that~$\Phi_{q(t)}^{-1}(q(t))
=\Phi_{q(t)}^{-1}\big(\Phi_{q(t)}(0)\big)=0$, for sufficiently small~$t$. Therefore,
\[
\begin{split}
0&=\lim_{t\to0}\frac{\Phi_{q(t)}^{-1}(q(t))-\Phi_q^{-1}(q)}{t}\\
 &=\lim_{t\to0}\left(
 \frac{\Phi_{q(t)}^{-1}(q(t))-\Phi_{q(t)}^{-1}(q)}{t}
 +\frac{\Phi_{q(t)}^{-1}(q)-\Phi_q^{-1}(q)}{t}\right).
\end{split}
\]
We have that
\begin{eqnarray*}
 \lim_{t\to0}\frac{\Phi_{q(t)}^{-1}(q(t))-\Phi_{q(t)}^{-1}(q)}{t}
& =&\lim_{t\to0}\int_0^1
 D_x\Phi_{q(t)}^{-1}\big(q+\theta(q(t)-q)\big)
 \frac{q(t)-q}{t}\,d\theta
\\& =&D_x\Phi_q^{-1}(q)e_i(q).
\end{eqnarray*}
and
\[
\lim_{t\to0}
\frac{\Phi_{q(t)}^{-1}(q)-\Phi_q^{-1}(q)}{t}
=\left.\frac{d}{dt}\Phi_{q(t)}^{-1}(q)\right|_{t=0}
= {(\partial_{e_i(q)}\Phi_q^{-1})(q)}.
\]
Accordingly,
\begin{equation}\label{eq:fr:inverse-center-origin2}
0=D_x\Phi_q^{-1}(q)e_i(q)+(\partial_{e_i(q)}\Phi_q^{-1})(q).
\end{equation}

Also, recalling~\eqref{eq:fr:fermi-origin-differential},
$$ D_x\Phi_q^{-1}(q)e_i(q)
=D_x\Phi_q^{-1}\big(\Phi_q(0)\big)D\Phi_q(0)e_i=D(\Phi_q^{-1}\circ\Phi_q)(0)e_i=e_i.$$
This and~\eqref{eq:fr:inverse-center-origin2} give~\eqref{eq:fr:inverse-center-origin}.

From~\eqref{eq:fr:inverse-center-origin} and the fundamental theorem of
calculus, together with the~$C^2$ bounds in Lemma~\ref{lem:fermi-geometry}, we infer that, if~$\eps y\in B_\rho\cap\R^n_+$,
\begin{equation}\label{eq:reduction-footpoint-derivative}
\begin{split}
 &\left|(\partial_{e_i(q)}\Phi_q^{-1})(\Phi_q(\eps y))+e_i\right|
 =\left|\int_0^1
 D\big((\partial_{e_i(q)}\Phi_q^{-1})\circ\Phi_q\big)(t\eps y)
           [\eps y]\,dt\right|\leq C\eps|y|.
\end{split}
\end{equation}

Furthermore, recalling the notation in~\eqref{effedizero0977u52}
and~\eqref{eq:article-graph-transplant},
for every~$\eps y\in B_\rho\cap\R^n_+$,
\begin{equation*}
(T_{\eps,q}f)(\Phi_q(\eps y))
=S_{\eps,q}\big(N_{D_{\eps,q}}w_{\eps,q}^f\big)(\Phi_q(\eps y))
=S_{\eps,q}\big( w_{\eps,q}^f\big)(\Phi_q(\eps y))
\end{equation*}
Therefore, since, in light of~\eqref{eq:fermi-physical-coordinates},
$$
 \Phi_q(\eps y)
= q+\eps\sum_{j=1}^n(F_{\eps,q}(y))_j e_j(q),
$$ we conclude that, if~$\eps y\in B_\rho\cap\R^n_+$,
\begin{equation}\label{eq:fermi-interior-values}
(T_{\eps,q}f)(\Phi_q(\eps y))
=\chi_\rho(\eps y)f(y).
\end{equation}
Moreover, \begin{equation}\label{bcnxweuirt34783sdfgh}
{\mbox{$T_{\eps,q}f$ vanishes in~$\Omega\setminus\Phi_q(B_\rho\cap\R^n_+)$.}}\end{equation}

From~\eqref{eq:fermi-interior-values},
using~\eqref{eq:fr:fixed-point-coordinates} and~\eqref{eq:fr:normal-center-derivative}, we infer that
\begin{equation}\label{eq:reduction-transport-chain-rule}
\begin{split}
\eps\partial_{e_i(q)}T_{\eps,q}f(\Phi_q(\eps y))
                       &=\chi_\rho(\eps y)\sum_{j=1}^{n-1}
     (\partial_{e_i(q)}(\Phi_q^{-1})_j)(\Phi_q(\eps y))\,
                                      \partial_j f(y)\\&\qquad+\eps f(y)\sum_{j=1}^{n-1}(\partial_j\chi_\rho)(\eps y)
     (\partial_{e_i(q)}(\Phi_q^{-1})_j)(\Phi_q(\eps y)).
\end{split}
\end{equation}

We claim that
\begin{equation}\label{eq:fr:smooth-interior-bound}
 \|T_{\eps,q}f\|_{H^s(\Omega)}
 \leq C\eps^{\frac n2-s}\|f\|_{H^s(\R^n_+)},
\end{equation} where
$C>0$ is independent of $\eps$ and $f$, and is uniform for~$q$
in a fixed compact subset of~$\Gamma$.

Indeed, by
Lemma~\ref{lem:uniform-transplant}, used here with~$\eta:=\chi_\rho$,
we have that\begin{equation}\label{eq:fr:smooth-transport-norm}
 \|T_{\eps,q}f\|_\eps\leq C\|f\|_{H^s(\R^n_+)}.
\end{equation}
Also, by~\eqref{eq:article-scaled-norm}, for every~$w\in\XX_s(\Omega)$
and~$\eps\in(0,1]$, we have that
\begin{equation}\label{eq:fr:interior-normalized-norm}
\begin{split}
 \|w\|_{H^s(\Omega)}^2
 &\leq C_s\left(\int_\Omega |w|^2
   +\frac{c_{n,s}}2\iint_{\Omega\times\Omega}
       \frac{|w(x)-w(z)|^2}{|x-z|^{n+2s}}\,dx\,dz\right)\\
 &\leq C_s\eps^{n-2s}\left(
       \eps^{-n}\int_\Omega |w|^2
       +\frac{c_{n,s}\eps^{2s-n}}2\iint_{Q_\Omega}
          \frac{|w(x)-w(z)|^2}{|x-z|^{n+2s}}\,dx\,dz\right)\\
 &=C_s\eps^{n-2s}\|w\|_\eps^2.
\end{split}
\end{equation}
Thus, applying this inequality
with~$w:=T_{\eps,q}f$ and using~\eqref{eq:fr:smooth-transport-norm},
we obtain~\eqref{eq:fr:smooth-interior-bound}, as desired.

We also claim that
\begin{equation}\label{vbncmxejwhfgeyigyi87654}
 \|\partial_{e_i(q)}T_{\eps,q}f\|_{H^s(\Omega)}
 \leq C \eps^{\frac n2-s-1}\left(\|f\|_{H^s(\R^n_+)}
             +\sum_{j=1}^{n-1}\|\partial_j f\|_{H^s(\R^n_+)}\right),
\end{equation}
where~$C>0$ is uniform for~$q$ in a fixed
compact subset of~$\Gamma$ and is independent of~$f$.

Recalling the definition of~$\chi_\rho$ in~\eqref{bcnmehrguerhgohgerho47856349}, we know that~$\chi_\rho(\eps y)=0$
if~$\eps|y|>\rho/4$.
Thus, for every~$y\in\R^n_+\cap\eps^{-1}\operatorname{supp}\chi_\rho$ and~$j\in\{1,\ldots,n-1\}$, we obtain from~\eqref{eq:reduction-footpoint-derivative} that
\begin{equation}\label{eq:fr:transport-coefficient-size}
 \left|(\partial_{e_i(q)}(\Phi_q^{-1})_j)(\Phi_q(\eps y))\right|
 \leq 1+C\eps|y|\leq1+\frac{C\rho}4.
\end{equation}
Moreover,
\begin{eqnarray*}
 &&D_y \left(\chi_\rho(\eps y)
       (\partial_{e_i(q)}(\Phi_q^{-1})_j)(\Phi_q(\eps y))\right)\\
 &&=\eps(D\chi_\rho)(\eps y)
       (\partial_{e_i(q)}(\Phi_q^{-1})_j)(\Phi_q(\eps y))+\eps\chi_\rho(\eps y)
       D_x(\partial_{e_i(q)}(\Phi_q^{-1})_j)(\Phi_q(\eps y))
       D\Phi_q(\eps y)
\end{eqnarray*} and
\begin{eqnarray*}
 &&D_y\left(\eps(\partial_j\chi_\rho)(\eps y)
       (\partial_{e_i(q)}(\Phi_q^{-1})_j)(\Phi_q(\eps y))\right)\\
 &&=\eps^2D(\partial_j\chi_\rho)(\eps y)
       (\partial_{e_i(q)}(\Phi_q^{-1})_j)(\Phi_q(\eps y))
       \\&&\qquad+\eps^2(\partial_j\chi_\rho)(\eps y)
       D_x(\partial_{e_i(q)}(\Phi_q^{-1})_j)(\Phi_q(\eps y))
       D\Phi_q(\eps y).
\end{eqnarray*}
From~\eqref{eq:fr:transport-coefficient-size}
and the~$C^2$ bounds in Lemma~\ref{lem:fermi-geometry} we
therefore obtain
\begin{equation*}
\left\|\chi_\rho(\eps\cdot)
   \big((\partial_{e_i(q)}(\Phi_q^{-1})_j)\circ\Phi_q(\eps\cdot)\big)
                                                      \right\|_{L^\infty(\R^n)}+\frac1{\eps}\operatorname{Lip}\left(
   \chi_\rho(\eps\cdot)
   \big((\partial_{e_i(q)}(\Phi_q^{-1})_j)\circ\Phi_q(\eps\cdot)\big)\right)
 \leq C
\end{equation*}
and
\begin{equation*}
\begin{split}
 &\left\|\eps(\partial_j\chi_\rho)(\eps\cdot)
   \big((\partial_{e_i(q)}(\Phi_q^{-1})_j)\circ\Phi_q(\eps\cdot)\big)
                                                      \right\|_{L^\infty(\R^n)}\\
 &\qquad+\frac1{\eps}\operatorname{Lip}\left(
   \eps(\partial_j\chi_\rho)(\eps\cdot)
   \big((\partial_{e_i(q)}(\Phi_q^{-1})_j)\circ\Phi_q(\eps\cdot)\big)\right)
 \leq C\eps.
\end{split}
\end{equation*}
Using these bounds into~\eqref{eq:fa:multiplier-integral}, we see that
\[
\Lambda_s\left(\chi_\rho(\eps\cdot)
    \big((\partial_{e_i(q)}(\Phi_q^{-1})_j)\circ\Phi_q(\eps\cdot)\big)\right)
    \leq|\mathbb S^{n-1}|
      \left(\frac{C^2\eps^2}{2-2s}+\frac{4C^2}{2s}\right)\leq C
\]
and
\[
\Lambda_s\left(\eps(\partial_j\chi_\rho)(\eps\cdot)
    \big((\partial_{e_i(q)}(\Phi_q^{-1})_j)\circ\Phi_q(\eps\cdot)\big)\right)
    \leq|\mathbb S^{n-1}|
      \left(\frac{C^2\eps^4}{2-2s}+\frac{4C^2\eps^2}{2s}\right)
       \leq C\eps^2.
\]

We can thereby apply formula~\eqref{eq:article-multiplier} in Lemma~\ref{lem:bounded-multiplier}, with~$O:=\R^n_+$ and both~$v:=\partial_j f$ and~$v:=f$. In this way, we obtain that
\begin{equation*}
\begin{split}
 &\left\|\chi_\rho(\eps\cdot)
   \big((\partial_{e_i(q)}(\Phi_q^{-1})_j)\circ\Phi_q(\eps\cdot)\big)
                         \partial_j f\right\|_{H^s(\R^n_+)}^2\\
 &\quad\leq C_s\Big(C^2\|\partial_j f\|_{L^2(\R^n_+)}^2
             +2C^2[\partial_j f]_{s,\R^n_+}^2
             +c_{n,s}C\|\partial_j f\|_{L^2(\R^n_+)}^2\Big)\\
 &\quad\leq C\|\partial_j f\|_{H^s(\R^n_+)}^2,
\end{split}
\end{equation*}
and
\begin{equation*}
\begin{split}
 &\left\|\eps(\partial_j\chi_\rho)(\eps\cdot)
   \big((\partial_{e_i(q)}(\Phi_q^{-1})_j)\circ\Phi_q(\eps\cdot)\big)
                                 f\right\|_{H^s(\R^n_+)}^2\\
 &\quad\leq C_s\Big(C^2\eps^2\|f\|_{L^2(\R^n_+)}^2
        +2C^2\eps^2[f]_{s,\R^n_+}^2
        +c_{n,s}C\eps^2\|f\|_{L^2(\R^n_+)}^2\Big)\\
 &\quad\leq C\eps^2\|f\|_{H^s(\R^n_+)}^2.
\end{split}
\end{equation*}
From these bounds and the triangle inequality, we thus infer that
\begin{equation}\label{eq:fr:transport-profile-bound}
\begin{split}
 &\left\|\chi_\rho(\eps y)\sum_{j=1}^{n-1}
       (\partial_{e_i(q)}(\Phi_q^{-1})_j)(\Phi_q(\eps y))\partial_j f(y)\right.\\
 &\qquad\quad\left.+\eps f(y)\sum_{j=1}^{n-1}(\partial_j\chi_\rho)(\eps y)
       (\partial_{e_i(q)}(\Phi_q^{-1})_j)(\Phi_q(\eps y))
\right\|_{H^s(\R^n_+)}\\
 &\quad\leq C\sum_{j=1}^{n-1}\|\partial_j f\|_{H^s(\R^n_+)}
             +C\eps\|f\|_{H^s(\R^n_+)}.
\end{split}
\end{equation}

By~\eqref{eq:reduction-transport-chain-rule} and
\eqref{eq:fr:transport-profile-bound}, 
the function defined, when~$\eps y\in B_{\rho}\cap\R^n_+$, by
$$  y
\longmapsto\eps(\partial_{e_i(q)}T_{\eps,q}f)(\Phi_q(\eps y))
$$ 
belongs to $H^s(\R^n_+)$ and vanishes outside~$\eps^{-1}\operatorname{supp}\chi_\rho$.

Now, since $\chi_\rho\in C_c^\infty(B_{\rho/4})$, we have
\[
 \operatorname{dist}\big(\operatorname{supp}\chi_\rho,
                  \R^n\setminus B_{\rho/4}\big)>0.
\]
We can therefore choose $\eta\in C_c^\infty(B_{\rho/4},[0,1])$ such that~$\eta=1$ in the support of~$\chi_\rho$.
This gives that, for every~$ y\in\R^n$,
\begin{equation*}
\eta(\eps y)\chi_\rho(\eps y)=\chi_\rho(\eps y)\qquad{\mbox{and}}
 \qquad \eta(\eps y)(\partial_j\chi_\rho)(\eps y)
                  =(\partial_j\chi_\rho)(\eps y).\end{equation*}
In particular, for all~$y\in\R^n_+$,
\begin{equation*}
 \eta(\eps y)\,\eps(\partial_{e_i(q)}T_{\eps,q}f)(\Phi_q(\eps y))
 =\eps(\partial_{e_i(q)}T_{\eps,q}f)(\Phi_q(\eps y)) .
\end{equation*}

Therefore, if~$\eps y\in B_\rho\cap\R^n_+$, the definition of $S_{\eps,q}$
in~\eqref{cnewbyfg3uySDFGHBhjewb98765} and the identity in~\eqref{eq:fermi-physical-coordinates} give
\begin{equation*}
\begin{split}
 &\left(S_{\eps,q}\left[
   \left(\eta(\eps\cdot)
     [\eps(\partial_{e_i(q)}T_{\eps,q}f)\circ\Phi_q(\eps\cdot)]^0\right)
        \circ F_{\eps,q}^{-1}\right]\right)(\Phi_q(\eps y))\\
 &\quad=\left(\eta(\eps\cdot)
     [\eps(\partial_{e_i(q)}T_{\eps,q}f)\circ\Phi_q(\eps\cdot)]^0\right)
              (F_{\eps,q}^{-1}(F_{\eps,q}(y)))\\
 &\quad=\eta(\eps y)\,\eps(\partial_{e_i(q)}T_{\eps,q}f)(\Phi_q(\eps y))\\
 &\quad=\eps(\partial_{e_i(q)}T_{\eps,q}f)(\Phi_q(\eps y)).
\end{split}
\end{equation*}
We point out that this equality holds true also for~$x\in\Omega\setminus\Phi_q(B_\rho\cap\R^n_+)$,
since in this set the functions vanish.

As a result, exploiting the identity in~\eqref{eq:fa:completion-rescaling},
\begin{equation*}
N_\Omega\left(\eps\partial_{e_i(q)}
                      T_{\eps,q}f \right)=S_{\eps,q}N_{D_{\eps,q}}\left(
   \left(\eta(\eps\cdot)
     (\eps(\partial_{e_i(q)}T_{\eps,q}f)\circ\Phi_q(\eps\cdot))^0\right)
             \circ F_{\eps,q}^{-1}\right).
\end{equation*}
Using this together with Lemma~\ref{lem:uniform-transplant},   
\eqref{eq:reduction-transport-chain-rule} and~\eqref{eq:fr:transport-profile-bound}, we obtain that
\begin{equation}\label{eq:fr:completed-smooth-bound}
\begin{split}
 &\left\|N_\Omega\left(
      \eps\partial_{e_i(q)}T_{\eps,q}f\right)\right\|_\eps
      \\&\quad=\left\|S_{\eps,q}N_{D_{\eps,q}}\left(
    \left(\eta(\eps\cdot)
      (\eps(\partial_{e_i(q)}T_{\eps,q}f)\circ\Phi_q(\eps\cdot))^0\right)
                 \circ F_{\eps,q}^{-1}\right)\right\|_\eps\\
 &\quad\leq C\left\|\eps(\partial_{e_i(q)}T_{\eps,q}f)
                   \circ\Phi_q(\eps\cdot)\right\|_{H^s(\R^n_+)}\\
 &\quad=C\left\|
\chi_\rho(\eps y)\sum_{j=1}^{n-1}
  (\partial_{e_i(q)}(\Phi_q^{-1})_j)(\Phi_q(\eps y))\partial_j f(y)\right.\\
 &\qquad\qquad\left.+\eps f(y)\sum_{j=1}^{n-1}(\partial_j\chi_\rho)(\eps y)
  (\partial_{e_i(q)}(\Phi_q^{-1})_j)(\Phi_q(\eps y))\right\|_{H^s(\R^n_+)}\\
 &\quad\leq C\left(\sum_{j=1}^{n-1}\|\partial_j f\|_{H^s(\R^n_+)}
                   +\eps\|f\|_{H^s(\R^n_+)}\right).
\end{split}
\end{equation}

As a consequence, applying~\eqref{eq:fr:interior-normalized-norm} with
$w:=N_\Omega\left(\eps\partial_{e_i(q)}(T_{\eps,q}f)\right)$, we find
\begin{equation*}
\begin{split}
& \|\partial_{e_i(q)}T_{\eps,q}f\|_{H^s(\Omega)}
 = \left\|N_\Omega\left(\partial_{e_i(q)}T_{\eps,q}f\right)\right\|_{H^s(\Omega)}
 \\&\qquad\leq C_s\eps^{\frac n2-s-1}
       \left\|N_\Omega\left(
       \eps\partial_{e_i(q)} T_{\eps,q}f\right)
                                                   \right\|_\eps\\
 &\qquad\leq C\eps^{\frac n2-s-1}
       \left(\sum_{j=1}^{n-1}\|\partial_j f\|_{H^s(\R^n_+)}
                         +\eps\|f\|_{H^s(\R^n_+)}\right),
\end{split}
\end{equation*}
which proves the claim in~\eqref{vbncmxejwhfgeyigyi87654}.


We next prove that the map
\begin{equation}\label{456vbcnxeuifgeiy345678}
{\mbox{$q\in\Gamma \mapsto T_{\eps,q}f\in H^s(\Omega)$ is~$C^1$.}}
\end{equation}
To achieve this goal, we first show that, for every~$x\in\Omega$,
\begin{equation}\label{eq:fr:pointwise-center-continuity}
\lim_{\widetilde q\to q} \partial_{e_i(\widetilde q)}T_{\eps,\widetilde q}f(x)
=\partial_{e_i(q)}T_{\eps,q}f(x).
\end{equation}
To prove~\eqref{eq:fr:pointwise-center-continuity},
we first suppose that~$x\in\Phi_q(B_\rho\cap\R^n_+)$.
Then, by Lemma~\ref{lem:fermi-geometry},
\begin{equation*}
 \lim_{\widetilde q\to q}\Phi_{\widetilde q}^{-1}(x)
                         =\Phi_q^{-1}(x).
\end{equation*}
Since the functions $\chi_\rho$ and~$f$ are smooth,
this implies that
\begin{eqnarray*}
& &\lim_{\widetilde q\to q}
   \chi_\rho(\Phi_{\widetilde q}^{-1}(x))\partial_jf(\eps^{-1}\Phi_{\widetilde q}^{-1}(x))=\chi_\rho(\Phi_q^{-1}(x))
                      \partial_jf(\eps^{-1}\Phi_q^{-1}(x))\\{\mbox{and }}
                      &&
\lim_{\widetilde q\to q}
   (\partial_j\chi_\rho)(\Phi_{\widetilde q}^{-1}(x))
                        f(\eps^{-1}\Phi_{\widetilde q}^{-1}(x))
=(\partial_j\chi_\rho)(\Phi_q^{-1}(x))
                                  f(\eps^{-1}\Phi_q^{-1}(x)).
\end{eqnarray*}
Moreover, the regularity of the tangent frame give that, for every~$j\in\{1,\ldots,n-1\}$,
\begin{equation*}
 \lim_{\widetilde q\to q}
  (\partial_{e_i(\widetilde q)}(\Phi_{\widetilde q}^{-1})_j)(x)
  =(\partial_{e_i(q)}(\Phi_q^{-1})_j)(x).
\end{equation*}
Combining these limits with~\eqref{eq:reduction-transport-chain-rule},
we obtain~\eqref{eq:fr:pointwise-center-continuity}
for any~$x\in\Phi_q(B_\rho\cap\R^n_+)$. 

Suppose now that $x\in\Omega\setminus\Phi_q(B_\rho\cap\R^n_+)$.
Since $\operatorname{supp}\chi_\rho\Subset B_{\rho/4}$, we have
\[
 \operatorname{dist}\left(x,
      \Phi_q(\operatorname{supp}\chi_\rho\cap\overline{\R^n_+})\right)>0.
\] Also,
the continuity of the Fermi maps on compacts set gives
\[
 \lim_{\widetilde q\to q}
 \sup_{z\in\operatorname{supp}\chi_\rho\cap\overline{\R^n_+}}
              |\Phi_{\widetilde q}(z)-\Phi_q(z)|=0.
\]
As a consequence, for every $\widetilde q$ sufficiently close to~$q$,
\[
\begin{split}
 &\operatorname{dist}\!\left(x,
      \Phi_{\widetilde q}(\operatorname{supp}\chi_\rho\cap\overline{\R^n_+})\right)\\
 &\quad
      \geq\operatorname{dist}\!\left(x,
      \Phi_q(\operatorname{supp}\chi_\rho\cap\overline{\R^n_+})\right)-\sup_{z\in\operatorname{supp}\chi_\rho\cap\overline{\R^n_+}}
                |\Phi_{\widetilde q}(z)-\Phi_q(z)|>0.
\end{split}
\] In light of~\eqref{bcnxweuirt34783sdfgh}, we thus conclude that~$
T_{\eps,\widetilde q}f(x)=0$, and therefore
 \[
 \partial_{e_i(\widetilde q)}T_{\eps,\widetilde q}f(x)
 =0=\partial_{e_i(q)}T_{\eps,q}f(x),
\] which completes the proof of~\eqref{eq:fr:pointwise-center-continuity}.

Furthermore, the $C^2$ bounds in Lemma~\ref{lem:fermi-geometry}
give that, locally uniformly in~$q$,
\[
 \sup_{x\in\Omega}
       |\partial_{e_i(q)}T_{\eps,q}f(x)|\leq C_{\eps,f},
\]
and, for all~$x$, $z\in\Omega$,
\begin{equation}\label{eq:fr:spatial-Lipschitz-center-derivative}
 |\partial_{e_i(q)}T_{\eps,q}f(x)
        -\partial_{e_i(q)}T_{\eps,q}f(z)|
 \leq C_{\eps,f}\min\{1,|x-z|\}
\end{equation}
Consequently,
\begin{equation*}
\begin{split}
 &
 \left|\partial_{e_i(\widetilde q)}T_{\eps,\widetilde q}f(x)
             -\partial_{e_i(q)}T_{\eps,q}f (x)
-\partial_{e_i(\widetilde q)} T_{\eps,\widetilde q}f (z)
             +\partial_{e_i(q)}T_{\eps,q}f (z)
\right|^2\\
 &\qquad\leq4C_{\eps,f}^2 \min\{1,|x-z|^2\}.
\end{split}
\end{equation*}

In light of this and~\eqref{eq:fr:pointwise-center-continuity},
we can employ the dominated convergence theorem and obtain that
\begin{equation}\label{eq:fr:Hs-center-derivative-continuity}
 \lim_{\widetilde q\to q}
 \|\partial_{e_i(\widetilde q)}T_{\eps,\widetilde q}f
             -\partial_{e_i(q)}T_{\eps,q}f\|_{H^s(\Omega)}=0.
\end{equation}

Let now~$q(t)$ be a curve such that~$q(0)=q$ and~$q'(t)=e_i(q(t))$ for small~$t$.
For any~$x\in\Omega$, the fundamental theorem of calculus gives
\[
T_{\eps,q(t)}f(x)-T_{\eps,q}f(x)
 =\int_0^t\partial_{e_i(q(r))}T_{\eps,q(r)}f(x)\,dr.
\]
As a consequence, utilizing~\eqref{eq:fr:Hs-center-derivative-continuity},
\begin{equation}\label{eq:fr:Hs-center-difference-quotient}
\begin{split}
 &\lim_{t\to0}\left\|\frac{T_{\eps,q(t)}f-T_{\eps,q}f}{t}
                -\partial_{e_i(q)}T_{\eps,q}f\right\|_{H^s(\Omega)}\\
 &\quad=\lim_{t\to0}\left\|\int_0^1
    \left(\partial_{e_i(q(\theta t))}T_{\eps,q(\theta t)}f
                       -\partial_{e_i(q)}T_{\eps,q}f\right)d\theta
                                              \right\|_{H^s(\Omega)}\\
 &\quad\leq \lim_{t\to0}\sup_{0\leq\theta\leq1}
   \|\partial_{e_i(q(\theta t))}T_{\eps,q(\theta t)}f
                       -\partial_{e_i(q)}T_{\eps,q}f\|_{H^s(\Omega)}
=0.
\end{split}
\end{equation}
This establishes~\eqref{456vbcnxeuifgeiy345678}.

We now recall that,
by Lemma~\ref{lem:exterior-orthogonality} with~$D:=\Omega$,
\[
 \|N_\Omega v\|_{s,\Omega}\leq C\|v\|_{H^s(\Omega)}.
\] Therefore, using also~\eqref{eq:fr:Hs-center-difference-quotient},
\[
\begin{split}
 &\lim_{t\to0}\left\|\frac{T_{\eps,q(t)}f-T_{\eps,q}f}{t}
       -N_\Omega\left(\partial_{e_i(q)}
                     T_{\eps,q}f\right)
                                                   \right\|_{s,\Omega}\\
 &\quad=\lim_{t\to0}\left\|N_\Omega\left(
       \frac{T_{\eps,q(t)}f - T_{\eps,q}f }{t}
       -\partial_{e_i(q)}T_{\eps,q}f\right)
                                                   \right\|_{s,\Omega}\\
 &\quad\leq \lim_{t\to0}C\left\|\frac{T_{\eps,q(t)}f-T_{\eps,q}f}{t}
                  -\partial_{e_i(q)}T_{\eps,q}f
                                              \right\|_{H^s(\Omega)}
=0.
\end{split}
\]
Together with~\eqref{456vbcnxeuifgeiy345678}, this proves that the map~$
q\in\Gamma\mapsto T_{\eps,q}f\in\XX_s(\Omega)$ is~$C^1$, and
\begin{equation}\label{eq:fr:smooth-completed-derivative}
 \eps\partial_{e_i(q)}T_{\eps,q}f
 =N_\Omega\left(\eps\partial_{e_i(q)}T_{\eps,q}f\right).
\end{equation}

From this and~\eqref{eq:fr:completed-smooth-bound}, we conclude that
\begin{equation*}
 \|\eps\partial_{e_i(q)}T_{\eps,q}f\|_\eps
 \leq C\left(\|f\|_{H^s(\R^n_+)}
              +\sum_{j=1}^{n-1}\|\partial_j f\|_{H^s(\R^n_+)}\right).
\end{equation*}
This and~\eqref{eq:fr:smooth-transport-norm} prove~\eqref{eq:reduction-smooth-transport} and complete the proof.
\end{proof}

\begin{proof}[Proof of Proposition~\ref{prop:center-transport}]
Let $\Sigma\subset\Gamma$ be compact.
By Lemma~\ref{lem:tangential-density},
there exists~$U_k\in C_c^\infty(\overline{\R^n_+})$ such that
\[
\lim_{k\to+\infty}
 \|U_k-U\|_{H^s(\R^n_+)}
 +\sum_{i=1}^{n-1}\|\partial_i U_k-z_i\|_{H^s(\R^n_+)}=0.
\]
Therefore, by Lemma~\ref{lem:uniform-transplant},
\begin{eqnarray*}&& \lim_{k\to+\infty}
 \sup_{q\in\Sigma}\|T_{\eps,q}U_k-Z_{\eps,q}\|_\eps
 =\lim_{k\to+\infty}\sup_{q\in\Sigma}\|T_{\eps,q}U_k-T_{\eps,q}U\|_\eps
\\&&\qquad \leq C\lim_{k\to+\infty}\|U_k-U\|_{H^s(\R^n_+)}=0.
\end{eqnarray*}

We now use Lemma~\ref{lem:smooth-center-transport} to say that
the maps~$q\mapsto T_{\eps,q}U_k$ are~$C^1$, and we exploit~\eqref{eq:reduction-smooth-transport}. In this way, we obtain that
\begin{equation*}
\sup_{q\in\Sigma}
   \|\partial_{e_j(q)}T_{\eps,q}(U_k-U_l)\|_\eps
   \leq\frac{C}{\eps}\left(
   \|U_k-U_l\|_{H^s(\R^n_+)}
   +\sum_{i=1}^{n-1}\|\partial_i(U_k-U_l)\|_{H^s(\R^n_+)}\right),
\end{equation*} which is infinitesimal as~$k$, $l\to+\infty$.

Since the norm $\|\cdot\|_\eps$ is
equivalent to the norm of~$\XX_s(\Omega)$, we deduce that the limit map~$q\mapsto Z_{\eps,q}$ is~$C^1$, and
\begin{equation*}
 \lim_{k\to+\infty}\sup_{q\in\Sigma}
 \|\partial_{e_j(q)}T_{\eps,q}U_k
            -\partial_{e_j(q)}Z_{\eps,q}\|_\eps=0.
\end{equation*}

We can therefore pass to the limit the identity in~\eqref{eq:reduction-transport-chain-rule} and obtain that
\begin{equation}\label{eq:reduction-transport-chain-rule2}
\begin{split}
\eps\partial_{e_i(q)}T_{\eps,q}U(\Phi_q(\eps y))
                       &=\chi_\rho(\eps y)\sum_{j=1}^{n-1}
     \partial_{e_i(q)}(\Phi_q^{-1})_j(\Phi_q(\eps y))\,
                                      \partial_j U(y)\\&\qquad+\eps U(y)\sum_{j=1}^{n-1}\partial_j\chi_\rho(\eps y)
     \partial_{e_i(q)}(\Phi_q^{-1})_j(\Phi_q(\eps y)).
\end{split}
\end{equation}

We next prove~\eqref{eq:reduction-center-derivative}. For this, 
we use~\eqref{eq:reduction-footpoint-derivative} and the $C^2$ bounds in
Lemma~\ref{lem:fermi-geometry} to infer that
\begin{equation}\label{eq:fr:transport-multiplier-bounds}
 \left|\chi_\rho(\eps y)
 \left(\partial_{e_j(q)}(\Phi_q^{-1})_i(\Phi_q(\eps y))
+e_i\cdot e_j\right)\right|\leq C\min\{\eps|y|,1\}
\end{equation}
and
\[
 \left\|D_y\left( \chi_\rho(\eps \cdot)
\partial_{e_j(q)}(\Phi_q^{-1})_i(\Phi_q(\eps \cdot))\right)
 \right\|_{L^\infty(\R^n)}\leq C\eps.
\]

Let now~$0<\beta<2s$.
Since the assumptions in~\eqref{eq:scaled-multiplier-values} and~\eqref{eq:scaled-multiplier-differences} are satisfied,
we can apply Lemma~\ref{lem:scaled-multiplier} with~$f:=z_i$ to obtain
\begin{equation*}
\begin{split}
 &\left\|\chi_\rho(\eps y)
 \left( \partial_{e_j(q)}(\Phi_q^{-1})_i(\Phi_q(\eps y))+e_i\cdot e_j\right)
                 z_i(y)\right\|_{H^s(\R^n_+)}^2\\
 &\quad\leq C\eps^\beta\int_{\R^n_+}(1+|y|)^\beta z_i(y)^2\,dy\\
 &\qquad+C\eps^\beta\iint_{Q_{\R^n_+}}(1+|x|+|y|)^\beta
       \frac{|z_i(x)-z_i(y)|^2}{|x-y|^{n+2s}}\,dx\,dy
       +C\eps^{2s}\|z_i\|_{L^2(\R^n_+)}^2.
\end{split}
\end{equation*}
Thus,
by Lemma~\ref{lem:profile-weights}, applied with~$f:=z_i$,
\begin{equation}\label{eq:fr:transport-error-multipliers}
\left\|\chi_\rho(\eps y)
 \left( \partial_{e_j(q)}(\Phi_q^{-1})_i(\Phi_q(\eps y))+e_i\cdot e_j\right)
                 z_i(y)\right\|_{H^s(\R^n_+)}
 \leq C_\beta\eps^{\frac\beta2} +C\eps^{s}\le C_\beta\eps^{\frac\beta2}.
\end{equation}

In a similar fashion, we see that
\begin{eqnarray*}
&& \left\|
 \eps\sum_{i=1}^{n-1}\partial_i\chi_\rho(\eps \cdot)
       \partial_{e_j(q)}(\Phi_q^{-1})_i(\Phi_q(\eps \cdot))
 \right\|_{L^\infty(\R^n)}\\&&\qquad+
 \left\| D_y\left(
 \eps\sum_{i=1}^{n-1}\partial_i\chi_\rho(\eps \cdot)
       \partial_{e_j(q)}(\Phi_q^{-1})_i(\Phi_q(\eps \cdot))\right)
 \right\|_{L^\infty(\R^n)}\leq C\eps.
\end{eqnarray*}
Therefore, using this bound 
into~\eqref{eq:fa:multiplier-integral},
\begin{equation*}
\Lambda_s\left(\eps\sum_{i=1}^{n-1}\partial_i\chi_\rho(\eps\cdot)
       \partial_{e_j(q)}(\Phi_q^{-1})_i(\Phi_q(\eps\cdot))\right)
       \leq|\mathbb S^{n-1}|\left(
       \frac{C^2\eps^2}{2-2s}+\frac{4C^2\eps^2}{2s}\right)
 \leq C\eps^2.
\end{equation*}
As a result, we deduce
from~\eqref{eq:article-multiplier} in
Lemma~\ref{lem:bounded-multiplier}, used here with~$O:=\R^n_+$ and~$v:=U$,
that\begin{equation*}
\left[\eps U\sum_{i=1}^{n-1}\partial_i\chi_\rho(\eps \cdot)
       \partial_{e_j(q)}(\Phi_q^{-1})_i(\Phi_q(\eps \cdot))
                              \right]_{s,\R^n_+}^2\leq 2C^2\eps^2[U]_{s,\R^n_+}^2
                 +c_{n,s}C\eps^2\|U\|_{L^2(\R^n_+)}^2.
\end{equation*}

Also,
\begin{equation*}
\left\|\eps U\sum_{i=1}^{n-1}\partial_i\chi_\rho(\eps \cdot)
       \partial_{e_j(q)}(\Phi_q^{-1})_i(\Phi_q(\eps \cdot))
                              \right\|_{L^2(\R^n_+)}^2
\leq C\eps^2\int_{\R^n_+}U^2(y)\,dy.
\end{equation*}
Combining the last two displays,
\begin{equation*}
\left\|\eps U\sum_{i=1}^{n-1}\partial_i\chi_\rho(\eps \cdot)
       \partial_{e_j(q)}(\Phi_q^{-1})_i(\Phi_q(\eps \cdot))
                              \right\|_{H^s(\R^n_+)}^2\leq C\eps
                              \left(\|U\|_{L^2(\R^n_+)}+[U]_{s,\R^n_+}\right)
 \leq C\eps.
\end{equation*}

From this and~\eqref{eq:fr:transport-error-multipliers}, we conclude that
\begin{equation}\label{eq:fr:transport-error-norm}
\begin{split}
 &\left\|\sum_{i=1}^{n-1}\chi_\rho(\eps \cdot)
 \left( \partial_{e_j(q)}(\Phi_q^{-1})_i(\Phi_q(\eps \cdot))
 +e_i\cdot e_j\right)z_i(y)\right.\\
 &\qquad\left.+\eps U\sum_{i=1}^{n-1}\partial_i\chi_\rho(\eps \cdot)
       \partial_{e_j(q)}(\Phi_q^{-1})_i(\Phi_q(\eps \cdot))
                              \right\|_{H^s(\R^n_+)}\\&\qquad
                              \leq C_\beta\eps^{\frac\beta2}+C\eps
 \leq C_\beta\eps^{\frac\beta2}.
\end{split}
\end{equation}

Now we recall that~$\tau_{j,\eps,q}=T_{\eps,q}z_j$.
Thus, thanks to~\eqref{eq:reduction-transport-chain-rule2} we have that
\begin{equation}\label{eq:fr:transport-interior-error}
\begin{split}
 &\left(\eps\partial_{e_j(q)}Z_{\eps,q}
                +\tau_{j,\eps,q}\right)(\Phi_q(\eps y))\\
 &=\sum_{i=1}^{n-1}\chi_\rho(\eps y)
 \left( \partial_{e_j(q)}(\Phi_q^{-1})_i(\Phi_q(\eps y))+e_i\cdot e_j\right)z_i(y)\\
 &\qquad+\eps U(y)\sum_{i=1}^{n-1}\partial_i\chi_\rho(\eps y)
       \partial_{e_j(q)}(\Phi_q^{-1})_i(\Phi_q(\eps y)).
\end{split}
\end{equation}
This and Lemma~\ref{lem:uniform-transplant} give
\begin{equation*}
\begin{split}
 \|\eps\partial_{e_j(q)}Z_{\eps,q}+\tau_{j,\eps,q}\|_\eps
 &\leq C\left\|\sum_{i=1}^{n-1}\chi_\rho(\eps \cdot)
 \left(  \partial_{e_j(q)}(\Phi_q^{-1})_i(\Phi_q(\eps \cdot))+e_i\cdot e_j\right)z_i(y)\right.\\
 &\qquad\quad\left.+\eps U\sum_{i=1}^{n-1}\partial_i\chi_\rho(\eps \cdot)
       \partial_{e_j(q)}(\Phi_q^{-1})_i(\Phi_q(\eps \cdot))
                              \right\|_{H^s(\R^n_+)}.
\end{split}
\end{equation*}
Together with~\eqref{eq:fr:transport-error-norm}, this proves~\eqref{eq:reduction-center-derivative}.
\end{proof}

By Lemma~\ref{lem:tangential-density} applied to $U$, for each $\delta>0$
we may choose $g\in C_c^\infty(\overline{\R^n_+})$ radial in $y'$ such that
\begin{equation}\label{eq:reduction-radial-density}
 \|g-U\|_{H^s(\R^n_+)}
 +\sum_{i=1}^{n-1}\|\partial_i g-z_i\|_{H^s(\R^n_+)}<\delta.
\end{equation}
We recall that~$\Gamma\subset\partial\Omega$ is equipped
with a~$C^2$ orthonormal tangent frame~$e_1(q),\ldots,e_{n-1}(q)$.

For every $i\in\{1,\ldots,n-1\}$, we set
\begin{equation}\label{eq:fermi-smooth-tangent-functions}
 W_{i,\eps,q}:= T_{\eps,q}(\partial_i g),
\end{equation} where~$T_{\eps,q}$ has been introduced in~\eqref{eq:article-graph-transplant}, and define
\begin{equation}\label{eq:reduction-radial-spaces}
 E^g_{\eps,q}:=\Span\{W_{1,\eps,q},\ldots,W_{n-1,\eps,q}\}^{\perp_\eps}.
\end{equation}
Let also~$P^g_{\eps,q}$ denote the orthogonal projection onto~$E^g_{\eps,q}$.

We first bound the Gram matrices of the tangential functions and
their smooth approximations uniformly in~$\eps$ and~$q$.

\begin{lemma}\label{lem:radial-templates}
Let $\Sigma\subset\Gamma$ be compact.
Then, there exist~$c$, $C>0$,
independent of~$\eps$, $q$, and~$g$, such that, for every sufficiently small~$\eps>0$,
$q\in\Sigma$, and~$b\in\R^{n-1}$,
\begin{equation}\label{eq:reduction-template-bounds}
 c|b|^2\leq\left\|\sum_{i=1}^{n-1}b_i {\tau}_{i,\eps,q}\right\|_\eps^2\leq C|b|^2,
\end{equation}
\begin{equation}\label{eq:fr:template-approximation}
 \sum_{i=1}^{n-1}\|W_{i,\eps,q}- {\tau}_{i,\eps,q}\|_\eps\leq C\delta,
\end{equation}
and
\begin{equation}\label{eq:sec5:W-gram-bounds}
 c|b|^2\leq\left\|\sum_{i=1}^{n-1}b_iW_{i,\eps,q}\right\|_\eps^2\leq C|b|^2.
\end{equation}
\end{lemma}

\begin{proof} 
We use the short notation~$\tau_i:={\tau}_{i,\eps,q}$ and~$W_i:=W_{i,\eps,q}$.

By~\eqref{eq:article-tangent-Gram} in Lemma~\ref{lem:graph-tangents},
the Gram matrices of~$\tau_1,\ldots,\tau_{n-1}$ converge, uniformly
in~$q$, to the positive definite matrix
$\big((z_i,z_j)_{s,\R^n_+}\big)_{i,j=1}^{n-1}$.
Consequently,~\eqref{eq:reduction-template-bounds} holds,
as advertised.

Moreover, in view of Lemma~\ref{lem:uniform-transplant},
\begin{equation*}
 \sum_{i=1}^{n-1}\|W_i- {\tau}_i\|_\eps
\leq C\sum_{i=1}^{n-1}\|\partial_i g-z_i\|_{H^s(\R^n_+)}\leq C\delta,
\end{equation*} which is~\eqref{eq:fr:template-approximation}.

Now, in light of~\eqref{eq:reduction-template-bounds}
and~\eqref{eq:fr:template-approximation}, we find that
\begin{equation*}
 \left\|\sum_{i=1}^{n-1} b_iW_i\right\|_\eps
 \geq \left\|\sum_{i=1}^{n-1} b_i  {\tau}_i\right\|_\eps
       - |b|\sum_{i=1}^{n-1}\|W_i- {\tau}_i\|_\eps
 \geq {\left(\sqrt{c}-C\delta\right)|b|}.
\end{equation*}
Choosing~$\delta$ sufficiently small, we get
\begin{equation*}
 \left\|\sum_{i=1}^{n-1} b_iW_i\right\|_\eps
 \geq {\frac{\sqrt c}{2}|b|}.
\end{equation*}
This gives the lower bound in~\eqref{eq:sec5:W-gram-bounds},
after decreasing~$c$ if necessary,
and the upper bound follows from~\eqref{eq:reduction-template-bounds} and~\eqref{eq:fr:template-approximation}.
\end{proof}

We now show that
the smooth approximation of the half-space ground state
makes the orthogonal projection
differentiable with respect to the boundary point~$q$, with estimates.

\begin{lemma}\label{lem:projection-parameter-dependence}
For every sufficiently small~$\eps>0$ and~$i\in\{1,\ldots,n-1\}$,
\begin{equation}\label{eq:sec5:W-C1}
{\mbox{the map~$q\in\Gamma\mapsto W_{i,\eps,q}\in\XX_s(\Omega)$ is $C^1$.}}
\end{equation}
Moreover,
\begin{equation}\label{eq:sec5:projection-C1}
{\mbox{the map~$
q\in\Gamma\mapsto P^g_{\eps,q}\in\mathcal L(\XX_s(\Omega),\XX_s(\Omega))$ is~$C^1$.}}
\end{equation}

Also, for every compact set~$\Sigma\subset\Gamma$ and every~$k\in\{1,\ldots,n-1\}$,
\begin{equation}\label{eq:fr:template-derivatives}
\sup_{q\in\Sigma}\Big(
 \|W_{i,\eps,q}\|_\eps+\|\eps\partial_{e_k(q)} W_{i,\eps,q}\|_\eps
 +\|\eps\partial_{e_k(q)}P^g_{\eps,q}\|_{\mathrm{op}}\Big)\leq C_g,
\end{equation} where the operator norm is defined in~\eqref{eq:sec4:projection-operator-norm} and~$C_g>0$ is independent of~$\eps$.
\end{lemma}

\begin{proof}In this proof, we write $W_i:=W_{i,\eps,q}$,
$E^g_{\eps,q}:=E^g$, and~$P^g_{\eps,q}:=P^g$.

The claim in~\eqref{eq:sec5:W-C1} is a consequence of
Lemma~\ref{lem:smooth-center-transport}, applied here
with~$f:=\partial_i g$.
Also, by~\eqref{eq:reduction-smooth-transport},
\begin{equation}\label{QWERvcbnx245etdcvsdchksdvgkseh}
\|W_i\|_\eps+\|\eps\partial_{e_k(q)}W_i\|_\eps\le C_g\end{equation}
uniformly for~$q$ in any compact subset of~$\Gamma$.

We denote the matrix~$M:=((W_i,W_j)_\eps)_{i,j=1}^{n-1}$.
By~\eqref{eq:sec5:W-gram-bounds},
for every~$b\in\R^{n-1}$,
\[
 b^TMb=\left\|\sum_{i=1}^{n-1}b_iW_i\right\|_\eps^2\geq c|b|^2.
\]
As a result, the matrix~$M$ is invertible and
\begin{equation}\label{QWERvcbnx245etdcvsdchksdvgkseh2}\|M^{-1}\|\leq c^{-1}.\end{equation}

Differentiating each entry of~$M$, we find that
\begin{equation*}
 \eps\partial_{e_k(q)}M_{ij}=(\eps\partial_{e_k(q)}W_i,W_j)_\eps+
                             (W_i,\eps\partial_{e_k(q)}W_j)_\eps .
\end{equation*}
Therefore, by Cauchy--Schwarz and~\eqref{QWERvcbnx245etdcvsdchksdvgkseh}, we have that~$\|\eps\partial_{e_k(q)}M\|\leq C_g$. 

Moreover, differentiating the identity~$M^{-1}M=I$, we arrive at 
\begin{equation}\label{QWERvcbnx245etdcvsdchksdvgkseh3}
 \|\eps\partial_{e_k(q)} M^{-1}\|
 =\|M^{-1}(\eps\partial_{e_k(q)} M)M^{-1}\|
 \leq { \frac{C_g}{c^2}} .
\end{equation}

We point out that the~$W_i$s are not orthonormal, hence the projection onto~$E^g$ is
\begin{equation}\label{eq:reduction-gram-projection}
 P^gu=u-\sum_{i,j=1}^{n-1}W_i(M^{-1})_{ij}(u,W_j)_\eps.
\end{equation}
Also, the entries of $M$ and $M^{-1}$ are~$C^1$ functions of~$q$.
Together with~\eqref{eq:sec5:W-C1}, this proves~\eqref{eq:sec5:projection-C1}.

Now, differentiating~\eqref{eq:reduction-gram-projection}, we get
\begin{equation*}
  \begin{split}
 \eps(\partial_{e_k(q)}P^g)u&=-\sum_{i,j=1}^{n-1}\Big[
 (\eps\partial_{e_k(q)}W_i)(M^{-1})_{ij}(u,W_j)_\eps\\
 &\qquad+W_i(\eps\partial_{e_k(q)}(M^{-1})_{ij})(u,W_j)_\eps
 +W_i(M^{-1})_{ij}(u,\eps\partial_{e_k(q)}W_j)_\eps\Big].
 \end{split}
\end{equation*}
Combining this with~\eqref{QWERvcbnx245etdcvsdchksdvgkseh},
\eqref{QWERvcbnx245etdcvsdchksdvgkseh2}, and~\eqref{QWERvcbnx245etdcvsdchksdvgkseh3},
we obtain~\eqref{eq:fr:template-derivatives}.
\end{proof}

We finally check that our construction
does not depend on the choice of the tangent frame.

\begin{lemma}\label{lem:frame-independence}
Let~$q\in\partial\Omega$ and let~$e_1(q),\ldots,e_{n-1}(q)$ and~$e'_1(q),\ldots,e'_{n-1}(q)$ be two orthonormal tangent frames. Suppose that~$e'=eO$, for some~$O\in O(n-1)$. 

Then, for every $\eps>0$,
\begin{equation}\label{eq:sec5:frame-profile}
 Z'_{\eps,q}=Z_{\eps,q},
\end{equation}
\begin{equation}\label{eq:reduction-frame-covariance}
 W'_{j,\eps,q}=\sum_{i=1}^{n-1}O_{ij}W_{i,\eps,q},\quad{\mbox{for every $j\in\{1,\ldots,n-1\}$,}}
\end{equation} 
\begin{equation}\label{eq:sec5:frame-space}
 (E^g_{\eps,q})'=E^g_{\eps,q},\qquad
{\mbox{and}}\qquad
 (P^g_{\eps,q})'=P^g_{\eps,q}.
\end{equation}
\end{lemma}

\begin{proof} Given~$q\in\partial\Omega$, we 
denote by~$\gamma_q$ and~$\Phi_q$ the maps
in~\eqref{eq:fermi-boundary-geodesic} and~\eqref{eq:article-fermi}
constructed using~$e_1(q),\ldots,e_{n-1}(q)$, and by~$\gamma'_q$ and~$\Phi'_q$ the ones 
constructed using~$e'_1(q),\ldots,e'_{n-1}(q)$.
Since~$e'=eO$, for~$v\in\R^{n-1}$ sufficiently close to zero, we have
\begin{equation*}
\begin{split}
& \gamma'_q(v)
=\operatorname{Exp}_q\left(\sum_{j=1}^{n-1}v_je'_j(q)\right)
=\operatorname{Exp}_q\left(\sum_{i,j=1}^{n-1}
O_{ij}v_j e_i(q)\right)\\
 &\qquad=\operatorname{Exp}_q\left(\sum_{i=1}^{n-1}(Ov)_ie_i(q)\right)
 =\gamma_q(Ov).
\end{split}
\end{equation*}
We also notice that the inward unit normal~$\nu$ is the same for both frames. Hence, for every~$(v,t)\in B_\rho$,
\begin{equation}\label{eq:fr:frame-fermi-map}
 \Phi'_q(v,t)
=\gamma'_q(v)+t\nu(\gamma'_q(v))
=\gamma_q(Ov)+t\nu(\gamma_q(Ov))=\Phi_q(Ov,t).
\end{equation}

In particular, if~$y=(y',y_n)$, with~$\eps y\in B_\rho\cap\R^n_+$,
and~$x:=\Phi_q(\eps y)$, then~\eqref{eq:fr:frame-fermi-map} gives
\[
 \Phi'_q(\eps O^Ty',\eps y_n)
 =\Phi_q(\eps OO^Ty',\eps y_n)
 =\Phi_q(\eps y)=x.
\]
Consequently, the rescaled coordinates of~$x$ in the second frame are given by
\begin{equation}\label{eq:fr:frame-coordinate-change}
 \frac1\eps(\Phi'_q)^{-1}(x)
 =\frac1\eps(\eps O^Ty',\eps y_n)
 =(O^Ty',y_n).
\end{equation}

Since~$O$ is orthogonal and the last coordinate is unchanged,
\eqref{eq:fr:frame-fermi-map} also yields
\[
 \Phi'_q(B_\rho\cap\R^n_+)=\Phi_q(B_\rho\cap\R^n_+).
\]

Now, we use~\eqref{eq:fr:frame-coordinate-change} and we recall~\eqref{sat1speriamo}, according to which, if~$x=\Phi_q(\eps y)$,
\[
 Z'_{\eps,q}(x)
 =\chi_\rho(\eps O^Ty',\eps y_n)U(O^Ty',y_n)
 =\chi_\rho(\eps y)U(y)=Z_{\eps,q}(x).
\]
Also, both~$Z_{\eps,q}$ and~$Z'_{\eps,q}$ vanish in~$\Omega\setminus\Phi_q(B_\rho\cap\R^n_+)$.
Moreover, both~$Z_{\eps,q}$ and~$Z'_{\eps,q}$
belong to~$Y_\Omega$, hence their values outside~$\Omega$ are obtained
via the Neumann extension~\eqref{eq:article-canonical-map}. These considerations establish~\eqref{eq:sec5:frame-profile}.

Furthermore, differentiating the identity~$g(O^Ty',y_n)=g(y',y_n)$
we get~$\nabla' g(O^Ty',y_n)=O^T\nabla'g(y',y_n)$.
Therefore, recalling~\eqref{eq:fermi-interior-values},
\eqref{eq:fermi-smooth-tangent-functions}, and~\eqref{eq:fr:frame-coordinate-change},
for~$x=\Phi_q(\eps y)$,
\begin{equation}\label{eq:fr:frame-calculation}
\begin{split}
& W'_{j,\eps,q}(x)
 =\chi_\rho(\eps O^Ty',\eps y_n)(\partial_jg)(O^Ty',y_n)\\
 &\qquad=\chi_\rho(\eps y)\sum_{i=1}^{n-1}O_{ij}(\partial_i g)(y)=\sum_{i=1}^{n-1}O_{ij}W_{i,\eps,q}(x).
\end{split}
\end{equation}
Since both~$ W_{j,\eps,q}$ and~$ W'_{j,\eps,q}$
vanish in~$\Omega\setminus\Phi_q(B_\rho\cap\R^n_+)$ and are defined
outside~$\Omega$ via the Neumann extension, we obtain~\eqref{eq:reduction-frame-covariance}.

In light of~\eqref{eq:reduction-frame-covariance} and the fact that~$O$ is invertible, we see that~$W_i$s in the two frames span the same space. Their orthogonal complements and the projections onto them therefore agree, thus establishing~\eqref{eq:sec5:frame-space}.
\end{proof}

\subsection{Critical points of the energy as a function of the concentration point}
We will now perform the dimensional reduction, by showing that
critical points of the map~$q\mapsto J_\eps(Z_{\eps,q}+\phi_{\eps,q})$
are solutions of~\eqref{eq:article-weak}.

\begin{lemma}\label{lem:critical-point-lifting}
Let $g\in C_c^\infty(\overline{\R^n_+})$ be radial in~$y'$ and satisfy~\eqref{eq:reduction-radial-density} for sufficiently small~$\delta>0$.

Let~$\eps>0$ sufficiently small. 
Suppose that the map~$q\mapsto\phi_{\eps,q}$ is~$C^1$ in an open subset of~$\partial\Omega$, takes values in~$Y_\Omega\cap E^g_{\eps,q}$, and satisfies
\begin{equation}\label{eq:reduction-lifting-hypotheses}
 J_\eps'(Z_{\eps,q}+\phi_{\eps,q})=0\quad{\mbox{ in }} {E^g_{\eps,q}}.
\end{equation}
Suppose also that
\begin{equation}\label{eq:sec5:lifting-correction-bound}
 \|\phi_{\eps,q}\|_\eps\leq C\eps^s.
\end{equation}

Let~$q\in\partial\Omega$ be a critical point of the map~$q\mapsto J_\eps(Z_{\eps,q}+\phi_{\eps,q})$.
Then, the function~$Z_{\eps,q}+\phi_{\eps,q}$ is a solution of~\eqref{eq:article-weak}.
\end{lemma}

\begin{proof}We recall the notation in~\eqref{eq:fermi-smooth-tangent-functions} and we write~$Z:=Z_{\eps,q}$, $\phi:=\phi_{\eps,q}$, and~$W_i:=W_{i,\eps,q}$ for all~$i\in\{1,\ldots,n-1\}$.

We claim that there exist
unique coefficients~$\lambda_1,\ldots,\lambda_{n-1}$ such that, for every~$v\in\XX_s(\Omega)$,
\begin{equation}\label{eq:fr:lifting-gradient}
 J_\eps'(Z+\phi)[v]=\sum_{i=1}^{n-1}\lambda_i(W_i,v)_\eps.\end{equation}
Indeed, we observe that both sides of~\eqref{eq:fr:lifting-gradient}
vanish on~$E^g_{\eps,q}$, thanks to the assumption in~\eqref{eq:reduction-lifting-hypotheses}.
 
Moreover, the Gram matrix of~$W_1,\ldots,W_{n-1}$ is invertible by Lemma~\ref{lem:radial-templates}. Hence, there exist
unique coefficients~$\lambda_1,\ldots,\lambda_{n-1}$ such that,
for every~$j\in\{1,\ldots,n-1\}$,
\begin{equation*}
 \sum_{i=1}^{n-1}\lambda_i(W_i,W_j)_\eps=J_\eps'(Z+\phi)[W_j].
\end{equation*}
These considerations establish~\eqref{eq:fr:lifting-gradient}.

Now, since $\phi\in E^g_{\eps,q}$, the map~$q\mapsto(\phi,W_i)_\eps$
vanishes identically. Thus, for every~$k\in\{1,\ldots,n-1\}$,
\begin{equation}\label{eq:fr:lifting-constraint-derivative}
 0=\eps\partial_{e_k(q)}(\phi,W_i)_\eps
   =(\eps\partial_{e_k(q)}\phi,W_i)_\eps
                          +(\phi,\eps\partial_{e_k(q)}W_i)_\eps.
\end{equation}

We set~$f(q):= J_\eps(Z+\phi)$ and,
for any~$i$, $k\in\{1,\ldots,n-1\}$, we define
\[
 M_{ik}:= (W_i,\eps\partial_{e_k(q)} Z)_\eps
                    -(\phi,\eps\partial_{e_k(q)}W_i)_\eps.
\] 
Then, using~\eqref{eq:fr:lifting-gradient}
and~\eqref{eq:fr:lifting-constraint-derivative},
\begin{equation}\label{eq:reduction-lifting-matrix}
\begin{split}
 \eps\partial_{e_k(q)} f
 &=J_\eps'(Z+\phi)[\eps\partial_{e_k(q)} Z+\eps\partial_{e_k(q)}\phi]\\
 &=\sum_{i=1}^{n-1}\lambda_i
     \big((W_i,\eps\partial_{e_k(q)} Z)_\eps+(W_i,\eps\partial_{e_k(q)}\phi)_\eps\big)\\
 &=\sum_{i=1}^{n-1}\lambda_i
     \big((W_i,\eps\partial_{e_k(q)} Z)_\eps-(\phi,\eps\partial_{e_k(q)}W_i)_\eps\big)
 \\&=\sum_{i=1}^{n-1}\lambda_i M_{ik}.
\end{split}
\end{equation}

We also set $B_{ij}:= (W_i, {\tau}_j)_\eps$, $A_{ij}:= ({\tau}_i,{\tau}_j)_\eps$, and~$R:= M+B$. 
For any~$\beta\in(0,2s)$, we deduce from
Proposition~\ref{prop:center-transport},
Lemma~\ref{lem:projection-parameter-dependence},
and the bound on~$\phi$ in~\eqref{eq:sec5:lifting-correction-bound} that
\begin{equation}\label{aQWERdhjewk54y5her}
\begin{split}
 |R_{ik}|&=\left|(W_i,\eps\partial_{e_k(q)}Z)_\eps
                     -(\phi,\eps\partial_{e_k(q)}W_i)_\eps
                     + (W_i,\tau_k)_\eps
                     \right|\\
 &=\left|(W_i,\eps\partial_{e_k(q)}Z+\tau_k)_\eps
                     -(\phi,\eps\partial_{e_k(q)}W_i)_\eps\right|\\
 &\leq \|W_i\|_\eps\left\|\eps\partial_{e_k(q)}Z+\tau_k\right\|_\eps
       +\|\phi\|_\eps\|\eps\partial_{e_k(q)}W_i\|_\eps
   \\&    \leq C_{\delta,\beta}(\eps^{\frac{\beta}{2}}+\eps^s).
\end{split}
\end{equation}

Moreover, thanks to~\eqref{eq:reduction-template-bounds} and~\eqref{eq:fr:template-approximation}, we see that the least eigenvalue of~$A$ is bounded from below, and~$|B_{ij}-A_{ij}|=|(W_i-{\tau}_i,{\tau}_j)_\eps|\leq C\delta$. Thus, for sufficiently small~$\delta$, which is now fixed once and for all, we have that~$\|B^{-1}\|\le C$. From this and~\eqref{aQWERdhjewk54y5her}, we deduce that, for~$\eps$ sufficiently small,
\begin{equation*}
 \|B^{-1}R\|\leq C_{\delta,\beta}(\eps^{\frac{\beta}{2}}+\eps^s)<\tfrac12.
\end{equation*}
The matrix~$I-B^{-1}R$ is therefore invertible
and, since~$M=-B\big(I-B^{-1}R\big)$, we find that~$M$ is also invertible.

Now, at a critical point of $f$, we infer from~\eqref{eq:reduction-lifting-matrix} that~$M^T\lambda=0$. We thus deduce
from the invertibility of $M$ that~$\lambda=0$.
Substituting $\lambda=0$ into~\eqref{eq:fr:lifting-gradient}, we find that,
for every~$\psi\in\XX_s(\Omega)$,
\begin{equation*}
 J_\eps'(Z+\phi)[\psi]=0,
\end{equation*} as desired.
\end{proof}

We now construct the correction~$\phi_{\eps,q}$ at every point~$q\in\partial\Omega$, by also employing the results of
Section~\ref{sec:article-reduction}.

\begin{proposition}\label{prop:global-reduction}
Suppose that assumption~\eqref{ass:nondegeneracy} holds true.
Let~$g\in C_c^\infty(\overline{\R^n_+})$ be radial in~$y'$ and satisfy~\eqref{eq:reduction-radial-density} for sufficiently small~$\delta>0$.

Then, for all sufficiently small $\eps>0$, there exists a~$C^1$ map~$q\in\partial\Omega\mapsto\phi_{\eps,q}\in Y_\Omega\cap E^g_{\eps,q}$ such that
\begin{equation}\label{eq:sec5:global-projected-equation}
 J_\eps'(Z_{\eps,q}+\phi_{\eps,q})=0\quad{\mbox{ in }}{E^g_{\eps,q}}.
\end{equation}

Moreover, $\phi_{\eps,q}$
is the unique solution of~\eqref{eq:sec5:global-projected-equation}
in~$\{h\in E^g_{\eps,q}:\|h\|_\eps\leq\rho\}$, for some~$\rho>0$
independent of~$\eps$ and~$q$. 

Also, for every $q\in\partial\Omega$,
\begin{equation}\label{eq:article-correction-bounds}
 \|\phi_{\eps,q}\|_\eps\leq C\eps^s,
\end{equation}
where~$C>0$ depends only on~$n$, $s$, $p$, $\Omega$, $U$,
the covering of~$\partial\Omega$, and~$g$.
\end{proposition}

\begin{proof}
We recall the notation in~\eqref{recalthet45oitnptotation876} and~\eqref{vcbxnwytriewtfiu34defforthoticvsvba}, and
we let~$\tau_i:= {\tau}_{i,\eps,q}$, for all~$i\in\{1,\dots,n-1\}$, and~$P:=P_{\eps,q}$ the projection onto the orthogonal complement~$E:=E_{\eps,q}$. Similarly, we use the notation~$E^g:=E^g_{\eps,q}$ and~$P^g:=P^g_{\eps,q}$.

Let also~$L:=L_{\eps,q}$ be the operator defined in~\eqref{eq:article-graph-Hessian}. Namely,
for every~$v$, $w\in\XX_s(\Omega)$,
\begin{equation*}
 (Lv,w)_\eps=J_\eps''(Z_{\eps,q})[v,w]
 =(v,w)_\eps-p\int_\Omega Z_{\eps,q}^{p-1}vw\frac{dx}{\eps^n}.
\end{equation*}

We claim that
\begin{equation}\label{WERTYU7r348vbcnxmwuihruiwe}
 \|L\|_{\mathrm{op}}\le C,\end{equation}
with~$C>0$ independent of~$\eps$ and~$q$,
where the operator norm is defined in~\eqref{eq:sec4:projection-operator-norm}.

To check~\eqref{WERTYU7r348vbcnxmwuihruiwe}, we use~\eqref{eq:reduction-raw-canonical} and
Lemma~\ref{lem:uniform-transplant}, applied here with~$f:=U$ and~$\eta:=\chi_\rho$, to see that
\[
 \|Z_{\eps,q}\|_\eps=\|T_{\eps,q}U\|_\eps
 \leq C\|U\|_{H^s(\R^n_+)}\leq C.
\] Therefore, utilizing~\eqref{eq:fa:physical-sobolev} with~$t:=p+1$,
\begin{equation*}
 \|Z_{\eps,q}\|_{L^{p+1}(\Omega,\frac{dx}{\eps^n})}
 =|Z_{\eps,q}|_{p+1,\eps}
 \leq C_{p+1}\|Z_{\eps,q}\|_\eps\leq C.
\end{equation*}
Consequently, the hypotheses of Lemma~\ref{lem:nonlinear-estimates}
hold with~$Z:=Z_{\eps,q}$ and constants independent of~$\eps$ and~$q$. As a result,
applying~\eqref{eq:fr:hessian-ball-bound} with~$u:=Z_{\eps,q}$,
we infer that
\begin{equation*}
 \|L\|_{\mathrm{op}}
 =\sup_{{v,w\in\XX_s(\Omega)}\atop{\|v\|_\eps=\|w\|_\eps=1}}
       |(Lv,w)_\eps|
 =\|J_\eps''(Z_{\eps,q})\|_{\mathrm{op}}\leq C,
\end{equation*}
which proves~\eqref{WERTYU7r348vbcnxmwuihruiwe}.

Now, we define the operators~$B$, $\widetilde B:\R^{n-1}\to\XX_s(\Omega)$ as
$$Bb:=\sum_{i=1}^{n-1}b_iW_i\qquad {\mbox{and}}\qquad
\widetilde Bb:=\sum_{i=1}^{n-1}b_i {\tau}_i.$$
We denote by~$B^*$, $\widetilde B^*:\XX_s(\Omega)\to\R^{n-1}$ the
adjoint operators with respect to the Euclidean scalar product on~$\R^{n-1}$
and the scalar product~$(\cdot,\cdot)_\eps$ on~$\XX_s(\Omega)$, that is,
for every~$b\in\R^{n-1}$ and~$v\in\XX_s(\Omega)$,
$$
 (Bb,v)_\eps=b\cdot B^*v\qquad {\mbox{and}}\qquad
 (\widetilde Bb,v)_\eps  =b\cdot\widetilde B^*v.$$
Explicitly, for every~$v\in\XX_s(\Omega)$,
$$
B^*v=\big((W_1,v)_\eps,\ldots,(W_{n-1},v)_\eps\big)
\qquad{\mbox{and}}\qquad
 \widetilde B^*v=\big((\tau_1,v)_\eps,\ldots,(\tau_{n-1},v)_\eps\big).
$$

In particular, we have that
$$ B^*B=\big((W_i,W_j)_\eps\big)_{i,j=1}^{n-1}
\qquad{\mbox{and}}\qquad
 \widetilde B^*\widetilde B
       =\big((\tau_i,\tau_j)_\eps\big)_{i,j=1}^{n-1}.$$
Accordingly, recalling~\eqref{eq:reduction-gram-projection}, we see that
$$ P^g=I-B(B^*B)^{-1}B^*\qquad{\mbox{and}}\qquad
 P=I-\widetilde B(\widetilde B^*\widetilde B)^{-1}\widetilde B^*.$$
As a result,
\begin{equation}\label{QWERTCHFChjfeuiw0987}\begin{split}&
 \|P^g-P\|_{\mathrm{op}}=
 \left\|B(B^*B)^{-1}B^*
 -\widetilde B(\widetilde B^*\widetilde B)^{-1}\widetilde B^*
 \right\|_{\mathrm{op}}\\
&\qquad \leq\|B-\widetilde B\|_{\mathrm{op}}
       \|(B^*B)^{-1}\|_{\mathrm{op}}\|B^*\|_{\mathrm{op}}+\|\widetilde B\|_{\mathrm{op}}
       \|(B^*B)^{-1}-(\widetilde B^*\widetilde B)^{-1}\|_{\mathrm{op}}
       \|B^*\|_{\mathrm{op}}\\
 &\qquad\qquad+\|\widetilde B\|_{\mathrm{op}}
       \|(\widetilde B^*\widetilde B)^{-1}\|_{\mathrm{op}}
       \|B^*-\widetilde B^*\|_{\mathrm{op}}
\end{split}\end{equation}

We now use the identity~$M^{-1}-N^{-1}=M^{-1}(N-M)N^{-1}$
with~$M:=B^*B$ and~$N:=\widetilde B^*\widetilde B$. In this way, we obtain that
\[
 (B^*B)^{-1}-(\widetilde B^*\widetilde B)^{-1}
 =(B^*B)^{-1}(\widetilde B^*\widetilde B-B^*B)
                 (\widetilde B^*\widetilde B)^{-1},
\] therefore
\begin{equation*}
\|(B^*B)^{-1}-(\widetilde B^*\widetilde B)^{-1}\|_{\mathrm{op}}
\leq\|(B^*B)^{-1}\|_{\mathrm{op}}
        \|\widetilde B^*\widetilde B-B^*B\|_{\mathrm{op}}
        \|(\widetilde B^*\widetilde B)^{-1}\|_{\mathrm{op}}\leq C\|B-\widetilde B\|_{\mathrm{op}}.
\end{equation*}
Plugging this information into~\eqref{QWERTCHFChjfeuiw0987}, 
and using that~$\|B^*-\widetilde B^*\|_{\mathrm{op}}=\|B-\widetilde B\|_{\mathrm{op}}$,
$$ \|P^g-P\|_{\mathrm{op}}\le C\|B-\widetilde B\|_{\mathrm{op}}.$$
Consequently,
by~\eqref{eq:fr:template-approximation} in 
Lemma~\ref{lem:radial-templates},
\begin{equation}\label{eq:fr:global-projection-comparison}
 \|P^g-P\|_{\mathrm{op}}
\leq C\sum_{i=1}^{n-1}\|W_i- {\tau}_i\|_\eps\leq C\delta.
\end{equation}

We now choose~$\delta$ sufficiently small such that~$C\delta\leq d_0$,
where~$d_0$ is the threshold provided by Lemma~\ref{lem:inverse-perturbation}. In this way, we can write
\begin{equation}\label{eq:fr:global-smallness-order}
 \|P^g-P\|_{\mathrm{op}}+\|L-L\|_{\mathrm{op}}\leq d_0.
\end{equation}
Moreover, thanks to the assumption~\eqref{ass:nondegeneracy}, we can employ Proposition~\ref{prop:graph-inverse},
thus obtaining that the operator~$P L$ is an
isomorphism of~$E$ onto itself. All the assumptions
of Lemma~\ref{lem:inverse-perturbation} are thereby satisfied with~$(P,Q,L,M)=(P,P^g,L,L)$. 

As a result, we deduce from Lemma~\ref{lem:inverse-perturbation} that
\begin{equation}\label{eq:sec5:projected-fermi-inverse}
 \big\|(P^gL|_{E^g})^{-1}\big\|_{\mathrm{op}}\leq C
\end{equation}
uniformly in $q$ and sufficiently small~$\eps$.

Now, we define the operator~$A:E^g\to(E^g)^*$,
for all~$h$, $v\in E^g$, as
\[
 (Ah)[v]:=J_\eps''(Z_{\eps,q})[h,v].
\]
We claim that
\begin{equation}\label{SDFGWERTY4308tweyo}
{\mbox{$A$ is invertible and~$ \|A^{-1}\|_{\mathrm{op}}\leq C$.}}\end{equation} 
For this, for every~$\ell\in(E^g)^*$, let~$k\in E^g$ be  such that~$
 (k,v)_\eps=\ell[v]$, for every~$v\in E^g$. Then~$\|k\|_\eps=\|\ell\|_{\eps,*}$. We set~$h:=(P^gL|_{E^g })^{-1}k$, then, for every~$v\in E^g$,
\[
 (Ah)[v]=(Lh,v)_\eps
        =(P^gLh,v)_\eps=(k,v)_\eps=\ell[v],
\] and, by~\eqref{eq:sec5:projected-fermi-inverse},
\begin{equation}\label{eq:sec5:dual-inverse-bound}
 \|h\|_\eps\leq C\|k\|_\eps=C\|\ell\|_{\eps,*}.
\end{equation}
Thus, if~$Ah=0$ then~$h=0$. These observations entail~\eqref{SDFGWERTY4308tweyo}.

Thanks to~\eqref{SDFGWERTY4308tweyo} we can employ
Proposition~\ref{prop:projected-correction} and obtain that,
for every~$q$ in a subset of~$\partial\Gamma$ with Fermi coordinates
and all sufficiently small~$\eps>0$,
there exists a unique~$\phi_{\eps,q}\in E^g$ with~$\|\phi_{\eps,q}\|_\eps\leq\rho$ such that, for every~$v\in E^g $,
\[
 J_\eps'(Z_{\eps,q}+\phi_{\eps,q})[v]=0.
\]
Moreover, $\phi_{\eps,q}\in Y_\Omega$.

Furthermore, thanks to~\eqref{eq:sec4:energy-derivative-small} in Lemma~\ref{lem:ansatz-residual}, we know that
\begin{equation}\label{vncmeuig478ef79r4rfgSDFGHgdewyi}
\delta_{\eps,q}:=\|J_\eps'(Z_{\eps,q})\|_{\eps,*}
 \leq C\eps^s.\end{equation}
This and~\eqref{eq:reduction-abstract-correction} give that
 \begin{equation}\label{eq:fr:global-correction-output}
 \|\phi_{\eps,q}\|_\eps\leq2C_0\delta_{\eps,q}\leq C\eps^s,
\end{equation} up to renaming~$C>0$.

The local existence and uniqueness statement for the correction~$\phi_{\eps,q}$ are thereby proved,
together with~\eqref{eq:article-correction-bounds}.

We next prove the~$C^1$ dependence of~$\phi_{\eps,q}$ on~$q$.
For this, we use Proposition~\ref{prop:center-transport} to say that
the map~$q\in\Gamma\mapsto Z_{\eps,q}\in\XX_s(\Omega)$ is~$C^1$.
Also, by~\eqref{eq:sec5:projection-C1} in
Lemma~\ref{lem:projection-parameter-dependence}, we know that
the map~$q\in\Gamma\mapsto P^g\in\mathcal L(\XX_s(\Omega),\XX_s(\Omega))$ is~$C^1$.
Therefore, 
we can apply Lemma~\ref{lem:correction-parameter-dependence} in a local
parametrization of~$\Gamma$, with~$Z(q):=Z_{\eps,q}$ and~$P(q):=P^g_{\eps,q}$, and conclude that the map~$q\in\Gamma\mapsto\phi_{\eps,q}\in\XX_s(\Omega)$ is~$C^1$.

Now, we choose a finite cover of~$\partial\Omega$ with Fermi coordinates in each neighborhood.
For~$q$ in the intersection of two of these neighborhoods,
Lemma~\ref{lem:frame-independence} guarantees the same approximate solution~$Z_{\eps,q}$ and the same projection~$P^g$ in both frames~$e^{(1)}$ and~$e^{(2)}$. Also, both corrections~$ \phi^{(1)}_{\eps,q}$ and~$\phi^{(2)}_{\eps,q}$ solve~$J_\eps'(Z_{\eps,q}+h)=0$ in~${E^g_{\eps,q}}$ and
belong to~$\{h\in E^g_{\eps,q}:\|h\|_\eps\leq\rho\}$.
The uniqueness statement in Proposition~\ref{prop:projected-correction} therefore gives
\begin{equation*}
 \phi^{(1)}_{\eps,q}=\phi^{(2)}_{\eps,q}.
\end{equation*}
Consequently the local maps~$q\mapsto\phi^{(k)}_{\eps,q}$
define a~$C^1$ map~$q\mapsto\phi_{\eps,q}$ on~$\partial\Omega$.
\end{proof}

Let now~$\phi_{\eps,q}$
be the correction given by Proposition~\ref{prop:global-reduction}
and define
\begin{equation}\label{eq:article-reduced-function}
 f_\eps(q):=J_\eps(Z_{\eps,q}+\phi_{\eps,q}).
\end{equation}

The next result estimates the error in the energy produce by this correction.

\begin{corollary}\label{cor:global-energy-bounds}
We have that~$f_\eps\in C^1(\partial\Omega)$ and, for every~$q\in\partial\Omega$,
\begin{equation}\label{eq:fr:reduced-energy-error}
 |f_\eps(q)-J_\eps(Z_{\eps,q})|\leq C\eps^{2s}
\end{equation}
and
\begin{equation}\label{eq:fr:reduced-power-error}
 \left|\int_\Omega\big(|Z_{\eps,q}+\phi_{\eps,q}|^{p+1}
                     -Z_{\eps,q}^{p+1}\big)\frac{dx}{\eps^n}\right|
 \leq C\eps^s,
\end{equation}
where $C>0$ depends only on~$n$, $s$, $p$, $\Omega$, $U$,
the covering of~$\partial\Omega$, and~$g$.
\end{corollary}

\begin{proof}
By Lemma~\ref{lem:nonlinear-estimates}, we know that~$J_\eps\in C^2(\XX_s(\Omega);\R)$. Also, Propositions~\ref{prop:center-transport} and~\ref{prop:global-reduction}
give the~$C^1$ dependence of~$Z_{\eps,q}$ and~$\phi_{\eps,q}$ on~$q$.
The chain rule therefore gives that~$f_\eps\in C^1(\partial\Omega)$.

We can also use Corollary~\ref{cor:correction-energy-bounds} with~$Z:=Z_{\eps,q}$
and~$\phi=\phi_{\eps,q}$. In this way, recalling~\eqref{vncmeuig478ef79r4rfgSDFGHgdewyi} we get
\[
 |f_\eps(q)-J_\eps(Z_{\eps,q})|
 \leq C\|J_\eps'(Z_{\eps,q})\|_{\eps,*}^2\leq C\eps^{2s}
\]
and
\[
 \left|\int_\Omega\big(|Z_{\eps,q}+\phi_{\eps,q}|^{p+1}
              -(Z_{\eps,q})^{p+1}\big)\frac{dx}{\eps^n}\right|
 \leq C\|J_\eps'(Z_{\eps,q})\|_{\eps,*}\leq C\eps^s.
\]
The proof is thereby complete.
\end{proof}

With this, we can now solve~\eqref{eq:article-weak}. 

\begin{corollary}\label{cor:global-critical-point}
If $q\in\partial\Omega$ is a critical point for~$f_\eps$, then,
for every~$v\in\XX_s(\Omega)$,
\[
 J_\eps'(Z_{\eps,q}+\phi_{\eps,q})[v]=0.
\]
\end{corollary}

\begin{proof}
The correction~$\phi_{\eps,q}$ is~$C^1$ by Proposition~\ref{prop:global-reduction}. Moreover, the assumptions~\eqref{eq:reduction-lifting-hypotheses} and~\eqref{eq:sec5:lifting-correction-bound} are satisfied, thanks to~\eqref{eq:sec5:global-projected-equation} and~\eqref{eq:article-correction-bounds}. Accordingly, we can apply
Lemma~\ref{lem:critical-point-lifting} and obtain the desired claim.
\end{proof}

\section{The energy expansion and the role of the mean curvature}\label{sec:geometry}

In this section we provide the expansion of the energy around the approximate solution. Throughout this section we take~$s\in\big(\frac12,1\big)$.

Let~$q\in\partial\Omega$. Up to a rigid motion, we suppose that~$q=0$
and that the outward normal at~$0\in\partial\Omega$ is~$-e_n$.
Moreover, $\Omega$
lies locally above the graph~$x_n=h(x')$, with~$h(0)=0$ and~$Dh(0)=0$. In particular,
\begin{equation}\label{meancurvequ1234567}
 H(0)=\frac{\Tr D^2h(0)}{n-1}.
\end{equation}

\subsection{Expansion of the energy about a boundary point}
We recall the definitions in~\eqref{eq:article-fermi-global-map2}, \eqref{eq:sec4:coordinate-jacobian}, and~\eqref{eq:sec4:transformed-kernel},
and, to ease the notation, we will write~$ {F}_\eps:={F}_{\eps,0}$, $j_\eps:=j_{\eps,0}$, and~$ {K}_\eps:={K}_{\eps,0}$.

Let $\Sigma\subset\partial\Omega$
be compact and equipped
with a~$C^2$ orthonormal tangent frame~$e_1(q),\ldots,e_{n-1}(q)$.

\begin{lemma}\label{lem:geo:raw-energy}
Let $q\in \Sigma$ and let~$Z_{\eps,q}$ be as in~\eqref{eq:reduction-raw-canonical}. Then, uniformly for~$q\in \Sigma$,
\begin{equation}\label{eq:geo:unexpanded-energy}
 \begin{split}
 J_\eps(Z_{\eps,q})=\EE_{1,\R^n_+}(U_s)
 &+\frac{c_{n,s}}4\iint_{Q_{\R^n_+}}(U_s(x)-U_s(y))^2
       \left({K}_{\eps,q}(x,y)-\frac{1}{|x-y|^{n+2s}}\right)\,d x\,d y\\
 &+\int_{\R^n_+} \big(\frac12U_s^2(y)
-\frac1{p+1}U_s^{p+1}(y)\big)(j_{\eps,q}(y)-1)\,d y+O(\eps^{2s}).
 \end{split}
\end{equation}
\end{lemma}

\begin{proof}
In this proof, to make some formulas more compact and readable,
we will give a name to the nonlinearity in the equation and we will write
\begin{equation}\label{NONLINEAIRTY-456feuwguewi}
F(t):= \frac{t^2}2-\frac{|t|^{p+1}}{p+1}.
\end{equation}

Let~$q\in\Sigma$ and suppose, without loss of generality, that~$q=0$.
By Lemma~\ref{lem:coordinate-density}, we have that
\begin{equation}\label{eq:geo:density-bounds}
 \begin{split}&
 |j_\eps(y)-1|\leq C\min\{\eps|y|,1\}\\{\mbox{and }}\qquad &
 \big|{K}_\eps(x,y)|x-y|^{n+2s}-1\big|\leq C\min\{\eps(1+|x|+|y|),1\}.
 \end{split}
\end{equation}

We set~$\widetilde U_\eps(y):= \chi_\rho(\eps y)U_s(y)$,
where~$\chi_\rho $ is the cutoff function introduced in~\eqref{bcnmehrguerhgohgerho47856349},
and~$e_\eps:= \widetilde U_\eps-U_s$. Thus, by~\eqref{eq:article-raw-cutoff}, applied here with~${\vartheta}=\chi_\rho$,
we have that \begin{equation}\label{MNBVC0987t6437tu}
\|e_\eps\|_{s,\R^n_+}\leq C\eps^s.\end{equation}
Also, by~\eqref{eq:article-truncated-second-moment},
\begin{equation}\label{eq:geo:cutoff-estimates}\begin{split}&
 \iint_{Q_{\R^n_+}}(\min\{\eps(1+|x|+|y|),1\})^2
       \frac{(U_s(x)-U_s(y))^2}{|x-y|^{n+2s}}\,d x\,d y\\&\qquad+
 \int_{\R^n_+}(\min\{\eps|y|,1\})^2U^2_s(y)\,d y\leq C\eps^{2s}.\end{split}
\end{equation}

Now, since $U_s$ solves the equation in the half-space, we know that~$\EE_{1,\R^n_+}'(U_s)[e_\eps]=0$. Thus, by
Taylor's formula and~\eqref{MNBVC0987t6437tu},
\begin{equation}\label{eq:geo:cutoff-energy}
  \begin{split}
& \EE_{1,\R^n_+}(U_s+e_\eps)-\EE_{1,\R^n_+}(U_s)
 \\&\quad=\frac{c_{n,s}}4\iint_{Q_{\R^n_+}}\frac{(e_\eps(x)-e_\eps(y))^2}{|x-y|^{n+2s}}\,d x\,d y+\int_{\R^n_+}\int_0^1(1-t)
             F''(U_s+te_\eps)e_\eps^2\,d t\,d y\\
             &\quad\le  C\|e_\eps\|_{s,\R^n_+}^2
 \leq C\eps^{2s}.
 \end{split}
\end{equation}

We also recall the definitions in~\eqref{eq:article-graph-shear}
and~\eqref{eq:reduction-general-coordinate} and write~$G_\eps:={G}_{\eps,0}$ and~$C_\eps:=C_{\eps,0}$.
We point out that~$C_\eps( {F}_\eps(y))=\widetilde U_\eps(y)$. Thus,
changing variables~$x:= {F}^{-1}_\eps(X)$ and~$y:= {F}^{-1}_\eps(Y)$, we get
\begin{equation}\label{eq:fg:raw-change-of-variables}
  \begin{split}
 \EE_{1,{G}_\eps}(C_\eps)
&=\frac{c_{n,s}}4\iint_{Q_{{G}_\eps}}\frac{
   (C_\eps(X)-C_\eps(Y))^2}{|X-Y|^{n+2s}}\,d X\,d Y
           +\int_{{G}_\eps} F(C_\eps(Y))\,d Y
\\
 &=\frac{c_{n,s}}4\iint_{Q_{\R^n_+}}
   (\widetilde U_\eps(x)-\widetilde U_\eps(y))^2
{K}_\eps(x,y)\,d x\,d y+\int_{\R^n_+} F(\widetilde U_\eps(y))j_\eps(y)\,d y.
 \end{split}
\end{equation}

Let now $$\Delta K(x,y):=  {K}_\eps(x,y)-\frac1{|x-y|^{n+2s}}$$
and notice that
\begin{equation*}\begin{split}&
 \big(\widetilde U_\eps(x)-\widetilde U_\eps(y)\big)^2-(U_s(x)-U_s(y))^2
  \\&\quad =2(U_s(x)-U_s(y))(e_\eps(x)-e_\eps(y))+(e_\eps(x)-e_\eps(y))^2.
\end{split}\end{equation*}
Then, by~\eqref{eq:geo:density-bounds}, \eqref{MNBVC0987t6437tu}, and~\eqref{eq:geo:cutoff-estimates},
\begin{equation}\label{eq:geo:replacement-errors}
  \begin{split}
 &\left|\frac{c_{n,s}}4\iint_{Q_{\R^n_+}}
       \Big(    (\widetilde U_\eps(x)-\widetilde U_\eps(y))^2-
       (U_s(x)-U_s(y))^2\Big)\Delta K\,d x\,d y\right|\\
&\quad \leq C\left(\iint_{Q_{\R^n_+}}(\min\{\eps(1+|x|+|y|),1\})^2
       \frac{(U_s(x)-U_s(y))^2}{|x-y|^{n+2s}}\,d x\,d y\right)^{\frac{1}{2}}
       \|e_\eps\|_{s,\R^n_+}
\\&\qquad\qquad+C\|e_\eps\|_{s,\R^n_+}^2
\\&\quad \leq C\eps^{2s}.
 \end{split}
\end{equation}

Moreover, for every~$t\in[0,\|U_s\|_{L^\infty(\R^n)}]$,
\[
 |F'(t)|=|t-t^p|\leq
 (1+\|U_s\|_{L^\infty(\R^n)}^{p-1})t
\]
and consequently
\begin{equation*}
 |F(\widetilde U_\eps)-F(U_s)|
 =\left|e_\eps\int_0^1F'(U_s+te_\eps)\,d t\right|\leq C U_s|e_\eps|.
\end{equation*}
Thus, by~\eqref{eq:geo:density-bounds}, \eqref{MNBVC0987t6437tu}, and~\eqref{eq:geo:cutoff-estimates},
\begin{equation}\label{eq:fg:reaction-replacement-algebra}
  \begin{split}
 &\left|\int_{\R^n_+} (F(\widetilde U_\eps)-F(U_s))(j_\eps-1)\,d y\right|
\\&\qquad \leq C\left(\int_{\R^n_+}(\min\{\eps|y|,1\})^2U_s^2\,d y\right)^{\frac{1}{2}}
          \|e_\eps\|_{L^2(\R^n_+)}\leq C\eps^{2s}.
 \end{split}
\end{equation}

Now, we know by Lemma~\ref{lem:fermi-global-geometry} that~$
D_{\eps,0}\cap B_{\rho/\eps}= {G}_\eps\cap B_{\rho/\eps}$ and~$\operatorname{supp}C_\eps\subset B_{\rho/(2\eps)}$.
Thus, $$\int_{D_{\eps,0}}F(C_\eps)=\int_{ {G}_\eps}F(C_\eps).$$
Therefore,
employing Lemma~\ref{lem:domains-near-support} with~$r:=\rho/(2\eps)$ and~$R:=\rho/\eps$, we find that
\begin{equation}\label{eq:fg:remote-energy-calculation}
\left|\EE_{1,D_{\eps,0}}(C_\eps)-\EE_{1, {G}_\eps}(C_\eps)\right|
= \frac12\left|\| C_\eps\|_{s,D_{\eps,0}}^2
-\| C_\eps\|_{s,G_{\eps}}^2\right|
 \leq C\eps^{2s}\|C_\eps\|_{L^2(\R^n)}^2
 \leq C\eps^{2s}.
\end{equation}

Furthermore, we point out that, in light of~\eqref{eq:fa:rescaling-isometry} and~\eqref{eq:article-exterior-optimization},
\begin{equation}\label{eq:fg:canonical-energy-calculation}
 0\leq\EE_{1,D_{\eps,0}}(C_\eps)-J_\eps(Z_{\eps,0})
 =J_\eps(S_{\eps,0}C_\eps)-J_\eps(Z_{\eps,0}) \leq C\eps^{2s}.
\end{equation}

We now denote by
\begin{equation*}
 T_\eps(f):= \frac{c_{n,s}}4\iint_{Q_{\R^n_+}}(f(x)-f(y))^2\Delta K\,d x\,d y
               +\int_{\R^n_+} F(f)(j_\eps-1)\,d y.
\end{equation*}
Thus, in view of \eqref{eq:fg:raw-change-of-variables}, we have that
$$\EE_{1,{G}_\eps}(C_\eps)=\EE_{1,\R^n_+}(\widetilde U_\eps)+T_\eps(\widetilde U_\eps).$$
Consequently,
\begin{eqnarray*}
&& |J_\eps(Z_{\eps,0})-\EE_{1,\R^n_+}(U_s)-T_\eps(U_s)|\\&&
 \leq   |J_\eps(Z_{\eps,0})-\EE_{1,D_{\eps,0}}(C_\eps)|
 +|\EE_{1,D_{\eps,0}}(C_\eps)-\EE_{1,{G}_\eps}(C_\eps)|
 \\&&\qquad+|\EE_{1,{G}_\eps}(C_\eps)-T_\eps(\widetilde U_\eps)
 - \EE_{1,\R^n_+}(U_s)|+|T_\eps(U_s)-T_\eps(\widetilde U_{\eps})|
\\&& \leq |J_\eps(Z_{\eps,0})-\EE_{1,D_{\eps,0}}(C_\eps)|+
|\EE_{1,D_{\eps,0}}(C_\eps)-\EE_{1, {G}_\eps}(C_\eps)|
\\&&\qquad+|\EE_{1,\R^n_+}(\widetilde U_\eps)-\EE_{1,\R^n_+}(U_s)|
          +|T_\eps(\widetilde U_\eps)-T_\eps(U_s)|.
\end{eqnarray*}
Hence, recalling~ \eqref{eq:geo:cutoff-energy},
\eqref{eq:geo:replacement-errors},
\eqref{eq:fg:reaction-replacement-algebra},
\eqref{eq:fg:remote-energy-calculation},
and~\eqref{eq:fg:canonical-energy-calculation},
we conclude that
$$  |J_\eps(Z_{\eps,0})-\EE_{1,\R^n_+}(U_s)-T_\eps(U_s)|\le C\eps^{2s}.$$
This entails the desired result.
\end{proof}

For any~$q\in\partial\Omega$, we define
\begin{equation}\label{eq:geo:coefficient-normal-field}\begin{split}
 &\mathcal V_q(y):=\left(0,\ldots,0,
       \frac12 y'\cdot D^2h_q(0)y'\right)
 \\{\mbox{and }}\qquad&
 \mathcal W_q(y):=(-y_nD^2h_q(0)y',0)\end{split}\end{equation}
and we set
\begin{equation}\label{eq:geo:quadratic-fields}
 V_q:=\mathcal V_q+\mathcal W_q.
\end{equation}

Also, for any~$V\in C^1(\R^n;\R^n)$, we use the notation
\begin{equation}\label{eq:geo:kernel-variation}
 \mathcal L_V(x,y):=\operatorname{div}V(x)+\operatorname{div}V(y)
 -(n+2s)\frac{(x-y)\cdot(V(x)-V(y))}{|x-y|^2}
\end{equation} and
\begin{equation}\label{eq:geo:coefficient-functional}
\begin{split}
 \mathcal D_s(V):=&\frac{c_{n,s}}4\iint_{Q_{\R^n_+}}
 \frac{(U_s(x)-U_s(y))^2}{|x-y|^{n+2s}}\mathcal L_V(x,y)\,dx\,dy\\
 &\qquad+\int_{\R^n_+}\left(\frac{U_s(y)^2}2
 -\frac{|U_s(y)|^{p+1}}{p+1}\right)\operatorname{div}V(y)\,dy.
\end{split}
\end{equation}

The next lemma provides some useful computations for the derivatives of the coordinate map, its Jacobian and the kernel.

\begin{lemma}\label{lem:geo:coordinate-derivatives}
For every~$y\in\R^n$, 
\begin{equation}\label{eq:geo:coordinate-map-derivative}
 \lim_{\eps\searrow0}\frac{F_{\eps,q}(y)-y}{\eps}=V_q(y),
\end{equation}
\begin{equation}\label{eq:geo:coordinate-differential-derivative}
 \lim_{\eps\searrow0}\frac{DF_{\eps,q}(y)-I}{\eps}=DV_q(y),
\end{equation}
\begin{equation}\label{eq:geo:jacobian-expansion}
 \lim_{\eps\searrow0}\frac{j_{\eps,q}(y)-1}{\eps}
 =\operatorname{div}V_q(y)=-y_n\Tr D^2h_q(0),
\end{equation}
and, for every~$x\neq y$,
\begin{equation}\label{eq:fg:density-derivative-calculation}
 \lim_{\eps\searrow0}
 \frac{K_{\eps,q}(x,y)-|x-y|^{-n-2s}}{\eps}
 =\frac{\mathcal L_{V_q}(x,y)}{|x-y|^{n+2s}}.
\end{equation}
All these limits hold uniformly for~$q\in \Sigma$.
\end{lemma}

\begin{proof}
Let~$q\in\Sigma$ and suppose, without loss of generality, that~$q=0$.
We recall~$\gamma_0$ and~$\Phi_0$ introduced in~\eqref{eq:fermi-boundary-geodesic} and~\eqref{eq:article-fermi}.
For~$v\in\R^{n-1}$, the geodesic~$t\mapsto\gamma_0(tv)$ has initial
velocity~$(v,0)$ and zero tangential acceleration at~$t=0$.
Since~$\gamma_0(tv)\in\partial\Omega$,
\begin{equation*}
 (\gamma_0(tv))_n
 =h\big((\gamma_0(tv))_1,\ldots,(\gamma_0(tv))_{n-1}\big).
\end{equation*}
Differentiating twice at~$t=0$ and using~$Dh(0)=0$, we get
\begin{equation*}
 \left.\frac{d^2}{dt^2}\gamma_0(tv)\right|_{t=0}
 =\left(\sum_{i,j=1}^{n-1}\partial_{ij}h(0)v_i v_j\right)e_n.
\end{equation*}
Therefore Taylor's formula gives, for every~$y'$,
\begin{equation}\label{LABYRByt479}
 \gamma_0(\eps y')=\eps(y',0)
 +\frac{\eps^2}2\left(\sum_{i,j=1}^{n-1}
       \partial_{ij}h(0)y_i y_j\right)e_n+o(\eps^2).
\end{equation}

Moreover, the inward unit normal to the graph is
\begin{equation*}
 \nu(w,h(w))=\frac{(-Dh(w),1)}{\sqrt{1+|Dh(w)|^2}},
\end{equation*} hence
\begin{equation}\label{LABYRByt4792}
 \nu(\gamma_0(\eps y'))
 =e_n-\eps(D^2h(0)y',0)+o(\eps).
\end{equation}

For any~$y$, we can take~$\eps$ sufficiently small so that~$\theta_\rho(\eps y)=1$, being~$\theta_\rho$ the cutoff function in~\eqref{eq:article-fermi-global-map}. Hence,
using~\eqref{LABYRByt479} and~\eqref{LABYRByt4792} into~\eqref{eq:article-fermi-global-map2}, we obtain
\begin{equation}\label{eq:geo:coefficient-map-expansion}
\begin{split}&
 F_{\eps,0}(y)
 =\frac{\Phi_0(\eps y',\eps y_n)}{\eps}
 =\frac{\gamma_0(\eps y')}{\eps}+y_n\nu(\gamma_0(\eps y'))\\
 &\qquad=y+\eps\left[
       \frac12\left(\sum_{i,j=1}^{n-1}\partial_{ij}h(0)y_i y_j\right)e_n
       -y_n(D^2h(0)y',0)\right]+o(\eps)\\
 &\qquad=y+\eps V_0(y)+o(\eps).
\end{split}
\end{equation}
As a consequence, we see that
\begin{equation*}
 \frac12D^2\mathscr H_0(0)[y,y]=V_0(y)\qquad{\mbox{and}}
 \qquad D^2\mathscr H_0(0)[y,\cdot]=DV_0(y).
\end{equation*}

Thus, since~$\mathscr H_0(0)=0$ and~$D\mathscr H_0(0)=I$
by Lemma~\ref{lem:fermi-global-geometry}, we conclude that
\begin{equation}\label{bcxnwuiyr37itr7823456wquqtrcvi34567ewkfuiwetuif}
\begin{split}
& \left|\frac{F_{\eps,0}(y)-y}{\eps}-V_q(y)\right|
\leq\frac{|y|^2}{2}
       \sup_{|z|\leq\eps|y|}
       \|D^2\mathscr H_0(z)-D^2\mathscr H_0(0)\|\\{\mbox{and }} \qquad&
 \left\|\frac{DF_{\eps,0}(y)-I}{\eps}-DV_0(y)\right\|
\leq |y|\sup_{|z|\leq\eps|y|}
       \|D^2\mathscr H_0(z)-D^2\mathscr H_0(0)\|.
\end{split}\end{equation}
Also, the continuity of~$D^2\mathscr H_0(z)$ given by
Lemma~\ref{lem:fermi-global-geometry} entails that
\begin{equation*}
 \lim_{\eps\searrow0}\sup_{q\in \Sigma}\sup_{|z|\leq\eps|y|}
       \|D^2\mathscr H_q(z)-D^2\mathscr H_q(0)\|=0.
\end{equation*}
This, together with~\eqref{bcxnwuiyr37itr7823456wquqtrcvi34567ewkfuiwetuif},
proves~\eqref{eq:geo:coordinate-map-derivative} and~\eqref{eq:geo:coordinate-differential-derivative}.

By~\eqref{eq:geo:coordinate-differential-derivative}, we deduce that~$DF_{\eps,q}(y)=I+\eps DV_q(y)+o(\eps)$, uniformly for~$q\in \Sigma$.
As a result, recalling~\eqref{eq:sec4:coordinate-jacobian},
\begin{equation}\label{QWERTY3iu2rcb23iyi8398765}
 j_{\eps,q}(y)=|\det DF_{\eps,q}(y)|
 =\det(I+\eps DV_q(y)+o(\eps))
 =1+\eps \operatorname{div}V_q(y)+o(\eps).
\end{equation}
Moreover, recalling the notation in~\eqref{eq:geo:coefficient-normal-field},
\begin{equation*}
\begin{split}
& \operatorname{div}V_q(y)
=\sum_{i=1}^{n-1}\partial_{y_i}
       \left(-y_n\sum_{j=1}^{n-1}\partial_{ij}h_q(0)y_j\right)
   +\partial_{y_n}\left(\frac12 y'\cdot D^2h_q(0)y'\right)\\
 &\qquad=-y_n\sum_{i=1}^{n-1}\partial_{ii}h_q(0)
 =-y_n\Tr D^2h_q(0).
\end{split}
\end{equation*}
This and~\eqref{QWERTY3iu2rcb23iyi8398765} entail~\eqref{eq:geo:jacobian-expansion}.

Now, for any~$x\ne y$, we exploit~\eqref{eq:geo:coordinate-map-derivative} to write
\begin{equation*}
 \frac{|F_{\eps,q}(x)-F_{\eps,q}(y)|^2}{|x-y|^2}
 =1+2\eps\frac{(x-y)\cdot(V_q(x)-V_q(y))}{|x-y|^2}+o(\eps).
\end{equation*}
Therefore,
\begin{equation*}
 \frac{|x-y|^{n+2s}}{|F_{\eps,q}(x)-F_{\eps,q}(y)|^{n+2s}}
 =1-\eps(n+2s)\frac{(x-y)\cdot(V_q(x)-V_q(y))}{|x-y|^2}+o(\eps).
\end{equation*}

Also, \eqref{eq:geo:jacobian-expansion} gives
\begin{equation*}
 j_{\eps,q}(x)j_{\eps,q}(y)
 =1+\eps\big(\operatorname{div}V_q(x)+\operatorname{div}V_q(y)\big)+o(\eps).
\end{equation*}
Thus, recalling~\eqref{eq:sec4:transformed-kernel} and~\eqref{eq:geo:kernel-variation},
\begin{equation*}
\begin{split}
 &K_{\eps,q}(x,y)|x-y|^{n+2s}
 \\&=j_{\eps,q}(x)j_{\eps,q}(y)
       \frac{|x-y|^{n+2s}}{|F_{\eps,q}(x)-F_{\eps,q}(y)|^{n+2s}}\\
 &=1+\eps\left(\operatorname{div}V_q(x)+\operatorname{div}V_q(y)
 -(n+2s)\frac{(x-y)\cdot(V_q(x)-V_q(y))}{|x-y|^2}\right)+o(\eps)\\
 &=1+\eps\mathcal L_{V_q}(x,y)+o(\eps),
\end{split}
\end{equation*} which entails~\eqref{eq:fg:density-derivative-calculation}.
\end{proof}

We can now prove the following convergence result.

\begin{lemma}\label{lem:geo:fermi-density}
The integrals defining $\mathcal D_s(V_q)$
converge absolutely for every~$q\in \Sigma$, and
\begin{equation}\label{eq:geo:fermi-first-variation}
 \lim_{\eps\searrow0}\sup_{q\in \Sigma}
 \left|\frac{J_\eps(Z_{\eps,q})-\EE_{1,\R^n_+}(U_s)}{\eps}-\mathcal D_s(V_q)\right|=0.
\end{equation}
\end{lemma}

\begin{proof}
We recall that, 
for any~$q\in {\Sigma}$, by Lemma~\ref{lem:coordinate-density},
\begin{equation}\label{eq:fg:density-quotient-domination}
 \left|\frac{K_{\eps,q}(x,y)|x-y|^{n+2s}-1}{\eps}\right|
 \leq C(1+|x|+|y|)
\end{equation}
and
\begin{equation}\label{eq:geo:jacobian-quotient-domination}
 \left|\frac{j_{\eps,q}(y)-1}{\eps}\right|\leq C|y|.
\end{equation}
Thus, in light of the limits in~\eqref{eq:geo:jacobian-expansion}
and~\eqref{eq:fg:density-derivative-calculation}
of Lemma~\ref{lem:geo:coordinate-derivatives},
\begin{equation}\label{eq:geo:jacobian-quotient-domination2}
 |\mathcal L_{V_q}(x,y)|\leq C(1+|x|+|y|)\qquad{\mbox{and}}\qquad
 \qquad |\operatorname{div}V_q(y)|\leq C|y|.
\end{equation}

We recall that $U_s$ is bounded, thanks to Proposition~\ref{prop:profile-input}.
Hence, using the notation in~\eqref{NONLINEAIRTY-456feuwguewi},
\begin{equation*}
 |F(U_s)|
 =\left|\frac{U_s^2}2-\frac{|U_s|^{p+1}}{p+1}\right|
 \leq\left(\frac12+\frac{\|U_s\|_{L^\infty(\R^n_+)}^{p-1}}{p+1}\right)U_s^2.
\end{equation*}
From this and~\eqref{eq:article-weighted-moments}, used here with~$\beta:=1<2s$, we obtain
\begin{equation}\label{eq:geo:first-moment-domination}
 \iint_{Q_{\R^n_+}}(1+|x|+|y|)
 \frac{(U_s(x)-U_s(y))^2}{|x-y|^{n+2s}}\,dx\,dy
 +\int_{\R^n_+}|y|\,|F(U_s(y))|\,dy<+\infty.
\end{equation}
This bound entails that the integrals defining~$\mathcal D_s(V_q)$ converge absolutely.

Furthermore, from~\eqref{eq:geo:unexpanded-energy}
in Lemma~\ref{lem:geo:raw-energy} and~\eqref{eq:geo:coefficient-functional} we deduce that
\begin{equation}\label{eq:geo:variation-error}
\begin{split}
 &\sup_{q\in \Sigma}\left|
       \frac{J_\eps(Z_{\eps,q})-\EE_{1,\R^n_+}(U_s)}{\eps}
       -\mathcal D_s(V_q)\right|\\
 &\;\leq\frac{c_{n,s}}4\iint_{Q_{\R^n_+}}
       \frac{(U_s(x)-U_s(y))^2}{|x-y|^{n+2s}}
       \sup_{q\in \Sigma}\left|
       \frac{K_{\eps,q}(x,y)|x-y|^{n+2s}-1}{\eps}
       -\mathcal L_{V_q}(x,y)\right|dx\,dy\\
 &\qquad +\int_{\R^n_+}|F(U_s(y))|
       \sup_{q\in \Sigma}\left|
       \frac{j_{\eps,q}(y)-1}{\eps}-\operatorname{div}V_q(y)\right|dy
       +C\eps^{2s-1}.
\end{split}
\end{equation}

Thanks to the limits in~\eqref{eq:geo:jacobian-expansion}
and~\eqref{eq:fg:density-derivative-calculation}, we have pointwise convergence to zero of the integrands above.
Also, by~\eqref{eq:fg:density-quotient-domination},
\eqref{eq:geo:jacobian-quotient-domination}, \eqref{eq:geo:jacobian-quotient-domination2}, and~\eqref{eq:geo:first-moment-domination}, we can employ the
dominated convergence theorem and obtain~\eqref{eq:geo:fermi-first-variation}
by taking the limit as~$\eps\searrow0$ in~\eqref{eq:geo:variation-error}
\end{proof}

The next lemma provides a justification for the differentiation with respect to the tangential variables used in the forthcoming
Lemma~\ref{lem:geo:tangential-stationarity}.

\begin{lemma}\label{lem:geo:chain-rule}
Let $V=(V_1,\dots,V_n)\in C_c^\infty(\R^n;\R^n)$ be such that~$V_n=0$.
For any~$t\in\R$, let~$\Theta_t(x):= x+tV(x)$. Then, the map~$t\mapsto U_s\circ\Theta_t^{-1}$ is
differentiable at zero in~$\XX_s(\R^n_+)$, with derivative
\begin{equation}\label{eq:geo:inner-chain-rule}
 \left.\frac{\,d}{\,d t}\right|_{t=0}(U_s\circ\Theta_t^{-1})
 =-\sum_{i=1}^{n-1}V_i\partial_iU_s.
\end{equation}
\end{lemma}

\begin{proof}
In this proof, we write
\begin{equation}\label{eq:geo:chain-norm}
 \|f\|_*:= \|f\|_{s,\R^n_+}+\|f\|_{L^2(\R^n)}.
\end{equation}
By \eqref{eq:multiplier-on-pairs},
each bounded and Lipschitz function~$a$ satisfies
\begin{equation}\label{eq:review:chain-multiplier}
 \|af\|_*\leq C_a\|f\|_*.
\end{equation}

Since $V_n=0$, for small $|t|$ the map~$\Theta_t$ sends~$\R^n_+$ into~$\R^n_+$ and~$(\R^n_+)^c$ into~$(\R^n_+)^c$.
Also, for small~$|t|$, the map~$\Theta_t$ and its inverse have uniformly bounded derivatives. As a consequence, changing
variables~$X:=\Theta_t(x)$ and~$Y:=\Theta_t(y)$,
\begin{equation}\label{eq:fg:pullback-bound}
  \begin{split}&
 \iint_{Q_{\R^n_+}}\frac{|f(\Theta_t(x))-f(\Theta_t(y))|^2}{|x-y|^{n+2s}}\,d x\,d y
\leq C_V\iint_{Q_{\R^n_+}}\frac{|f(X)-f(Y)|^2}{|X-Y|^{n+2s}}\,d X\,d Y\\{\mbox{and }}\qquad &
 \|f\circ\Theta_t\|_{L^2(\R^n_+)}+\|f\circ\Theta_t\|_{L^2(\R^n)}
\leq C_V\big(\|f\|_{L^2(\R^n_+)}+\|f\|_{L^2(\R^n)}\big),
 \end{split}
\end{equation} and the same bounds hold true for~$\Theta_t^{-1}$.

Now, for any~$b\in\R^{n-1}$ we let~$\bar b:= (b,0)\in\R^n$ and we set
$$G_f(x,y):= \ind_{Q_{\R^n_+}}\frac{f(x)-f(y)}{|x-y|^{\frac{n+2s}2}}.$$
Thus,
setting~$g_b(x):= f(x+\bar b)-f(x)$, we have
\begin{equation*}
 \left(\iint_{Q_{\R^n_+}}\frac{|g_b(x)-g_b(y)|^2}{|x-y|^{n+2s}}\,d x\,d y\right)^{\frac{1}{2}}
 =\|G_f(\cdot+\bar b,\cdot+\bar b)-G_f\|_{L^2(\R^{2n})}.
\end{equation*}
From this and~\eqref{eq:geo:chain-norm}, we see that
\begin{equation}\label{QWEdswdetrAZSDRTT0}
 \lim_{b\to0}\|f(\cdot+\bar b)-f\|_*=0.
\end{equation}

We now\footnote{Here \label{vcbxwhrieuwt09876543wertyuioplkjhgfd}
we use the notation~$B_1^{n-1}$ to denote the ball of radius~$1$ centred at the origin in~$\R^{n-1}$.} choose~$\eta\in C_c^\infty(B_1^{n-1},[0,+\infty))$ be such that
\begin{equation}\label{QWEdswdetrAZSDRTT}
\int_{B_1^{n-1}}\eta(x')\,dx'=1,\end{equation}
and we set, for every~$\delta\in(0,1)$,
\begin{equation*}
 f_\delta(x',x_n):= \int_{\R^{n-1}}\eta(b)f(x'-\delta b,x_n)\,d b.
\end{equation*}

We will use this notation with
either~$f:=U_s$ or~$f:=\partial_iU_s$, in which cases we write
$$ U_\delta(x',x_n):= \int_{\R^{n-1}}\eta(b)U_s(x'-\delta b,x_n)\,d b$$
and we see that
\begin{eqnarray*}
(\partial_i U_s)_\delta(x',x_n)=\int_{\R^{n-1}}\eta(b)\partial_iU_s(x'-\delta b,x_n)\,d b
=\partial_i U_\delta(x',x_n).
\end{eqnarray*}
We also recall that, by Lemma~\ref{lem:halfspace-L2} and Proposition~\ref{prop:profile-input},  the ground state~$U_s$ and its tangential
derivatives belong to~$\XX_s(\R^n_+)\cap L^2(\R^n)$. 

Now, by Minkowski's inequality and~\eqref{QWEdswdetrAZSDRTT}, we have
\[
 \|f_\delta-f\|_*
 \leq\int_{\R^{n-1}}\eta(b)\|f(\cdot-\delta\bar b)-f\|_*\,d b
 \leq\sup_{b\in B^{n-1}_\delta }\|f(\cdot+\bar b)-f\|_*.
\]
From this and~\eqref{QWEdswdetrAZSDRTT0}, we infer that
\begin{equation}\label{eq:geo:tangential-mollification}
 \lim_{\delta\searrow0}
 \left(\|U_\delta-U_s\|_*
 +\sum_{i=1}^{n-1}\|\partial_iU_\delta-\partial_iU_s\|_*\right)=0.
\end{equation}

Moreover, the fundamental
theorem of calculus gives that
\begin{equation}\label{eq:fg:inner-increment-identity}
 f(\Theta_t(x))-f(x)
 =\int_0^t\sum_{i=1}^{n-1}V_i(x)\partial_i f(\Theta_r(x))\,d r.
\end{equation}
Consequently, by~\eqref{eq:review:chain-multiplier} and \eqref{eq:fg:pullback-bound},
\begin{equation}\label{eq:geo:inner-increment}
 \|f\circ\Theta_t-f\|_*
 \leq C_V|t|\sum_{i=1}^{n-1}\|\partial_if\|_*.
\end{equation}
This gives that
\begin{equation*}
  \begin{split}
\left\|\frac{U_\delta\circ\Theta_t-U_\delta}{t}
                     -\sum_{i=1}^{n-1}V_i\partial_iU_\delta\right\|_*
                     \leq\frac{C_V}{|t|}\int_0^{|t|}
             r\sum_{i,j=1}^{n-1}\|\partial_{ij}U_\delta\|_*\,d r
 \leq C_V|t|\sum_{i,j=1}^{n-1}\|\partial_{ij}U_\delta\|_*
 \end{split}
\end{equation*} and that
\begin{equation*}
  \begin{split}
 &\left\|\frac{U_s\circ\Theta_t-U_s}{t}
                      -\sum_{i=1}^{n-1}V_i\partial_iU_s\right\|_*\\
 &\qquad\leq C_V\sum_{i=1}^{n-1}\|\partial_i(U_s-U_\delta)\|_*
 +\left\|\frac{U_\delta\circ\Theta_t-U_\delta}{t}
                      -\sum_{i=1}^{n-1}V_i\partial_iU_\delta\right\|_*\\
                      &\qquad\leq
                       C_V\sum_{i=1}^{n-1}\|\partial_i(U_s-U_\delta)\|_*
                      +C_V|t|\sum_{i,j=1}^{n-1}\|\partial_{ij}U_\delta\|_*
                      .
 \end{split}
\end{equation*}
As a result,
\begin{equation*}
  \begin{split}
 & \lim_{t\to0}\left\|\frac{U_s\circ\Theta_t-U_s}{t}
                      -\sum_{i=1}^{n-1}V_i\partial_iU_s\right\|_*\\
 &\qquad\leq  \lim_{t\to0} C_V\sum_{i=1}^{n-1}\|\partial_i(U_s-U_\delta)\|_*
 +C_V|t|\sum_{i,j=1}^{n-1}\|\partial_{ij}U_\delta\|_*\\
 &\qquad=\lim_{t\to0} C_V\sum_{i=1}^{n-1}\|\partial_i(U_s-U_\delta)\|_*
                      .
 \end{split}
\end{equation*}
Thus, sending~$\delta\searrow0$ and recalling~\eqref{eq:geo:tangential-mollification}, we conclude that
\begin{equation}\label{eq:geo:forward-quotient-limit}
 \lim_{t\to0}\left\|\frac{U_s\circ\Theta_t-U_s}{t}-\sum_{i=1}^{n-1}V_i\partial_iU_s\right\|_*=0.
\end{equation}

We now set
\begin{equation}\label{recagdegigdefinitia}
g:=\sum_{i=1}^{n-1}V_i\partial_iU_s\qquad{\mbox{and}}\qquad
 g_\delta:= \sum_{i=1}^{n-1}V_i\partial_iU_\delta.
\end{equation}
The estimate \eqref{eq:review:chain-multiplier}
and the limit in~\eqref{eq:geo:tangential-mollification} give that
\begin{equation}\label{34567QASX56e23tguki}
\lim_{\delta\searrow0}\|g-g_\delta\|_*=0.\end{equation}

Now, for every~$j\in\{1,\dots,n-1\}$,
$$
 \partial_j g_\delta=\sum_{i=1}^{n-1}
   \big((\partial_jV_i)\partial_iU_\delta
                   +V_i\partial_{ij}U_\delta\big)$$
and therefore, making use of~\eqref{eq:review:chain-multiplier},
\begin{equation}\label{eq:geo:mollified-g-derivative}
 \|\partial_i g_\delta\|_*
\leq C_V\sum_{j=1}^{n-1}
   \big(\|\partial_jU_\delta\|_*+\|\partial_{ij}U_\delta\|_*\big)<+\infty.
\end{equation}

We also observe that, in light of~\eqref{eq:fg:pullback-bound},
\begin{equation*}
\|f\circ\Theta_t^{-1}\|_*\leq C_V\|f\|_*.
\end{equation*}
Accordingly, using this with~$f:=g-g_\delta$ and~$f:=g_\delta-g_\delta\circ\Theta_t$,
\begin{equation*}
\begin{split}
\| g\circ\Theta_t^{-1}-g\|_*
 &\le\|(g-g_\delta)\circ\Theta_t^{-1}\|_*
       +\|g_\delta\circ\Theta_t^{-1}-g_\delta\|_*+\|g_\delta-g\|_*\\
 &=\|(g-g_\delta)\circ\Theta_t^{-1}\|_*
       +\|(g_\delta-g_\delta\circ\Theta_t)\circ\Theta_t^{-1}\|_*
       +\|g_\delta-g\|_*\\
       &\le (C_V+1)\|g-g_\delta\|_*
       +C_V\|g_\delta-g_\delta\circ\Theta_t\|_*  .
\end{split}
\end{equation*} Thus,
using~\eqref{eq:geo:inner-increment} with~$f:=g_\delta$, gives
\begin{equation*}
 \|g\circ\Theta_t^{-1}-g\|_*
 \leq(C_V+1)\|g-g_\delta\|_*
       +C_V|t|\sum_{i=1}^{n-1}\|\partial_i g_\delta\|_*.
\end{equation*}

From this and~\eqref{eq:geo:mollified-g-derivative} we thus find that
\begin{equation}\label{eq:geo:inverse-g-limsup}
 \limsup_{t\to0}\|g\circ\Theta_t^{-1}-g\|_*
 \leq(C_V+1)\|g-g_\delta\|_*
 .\end{equation}
Sending~$\delta\searrow0$ and recalling~\eqref{34567QASX56e23tguki}, we conclude that
\begin{equation}\label{eq:geo:inverse-g-continuity}
 \lim_{t\to0}\|g\circ\Theta_t^{-1}-g\|_*=0.
\end{equation}

Additionally, we point out that
\begin{equation*}
 \frac{U_s\circ\Theta_t^{-1}-U_s}{t}
 =-\left(\frac{U_s\circ\Theta_t-U_s}{t}\right)\circ\Theta_t^{-1}.
\end{equation*} As a consequence,
\begin{equation*}
 \frac{U_s\circ\Theta_t^{-1}-U_s}{t}+g
 =-\left(\frac{U_s\circ\Theta_t-U_s}{t}-g\right)\circ\Theta_t^{-1}
       +g-g\circ\Theta_t^{-1}.
\end{equation*} This, \eqref{eq:geo:forward-quotient-limit}, and~\eqref{eq:geo:inverse-g-continuity}
entail that
\begin{equation*}
\lim_{t\to0}\left\|\frac{U_s\circ\Theta_t^{-1}-U_s}{t}+g\right\|_*
\quad\leq \lim_{t\to0}\left(C_V\left\|\frac{U_s\circ\Theta_t-U_s}{t}-g\right\|_*
       +\|g\circ\Theta_t^{-1}-g\|_*\right)=0.
\end{equation*}
Recalling~\eqref{recagdegigdefinitia}, this establishes the desired
result in~\eqref{eq:geo:inner-chain-rule}.
\end{proof}

With this technical result at hand, recalling the notation
introduced~\eqref{eq:geo:coefficient-functional}, we now establish the following:

\begin{lemma}\label{lem:geo:tangential-stationarity}
If~$V\in C_c^\infty(\R^n;\R^n)$ with~$V_n=0$, then~$\mathcal D_s(V)=0$.

Also, in the notation on~\eqref{eq:geo:coefficient-normal-field} and~\eqref{eq:geo:quadratic-fields}, we have that
\begin{equation}\label{eq:geo:tangential-stationarity}
 \mathcal D_s(\mathcal W_q)=0
 \qquad{\mbox{and}}\qquad \mathcal D_s(V_q)=\mathcal D_s(\mathcal V_q).
\end{equation}
\end{lemma}

\begin{proof} 
We stress that~$\EE_{1,\R^n_+}$ is $C^1$ in~$\XX_s(\R^n_+)$, thanks to the Sobolev inequality in~\eqref{eq:fa:halfspace-sobolev}.
Consequently, exploiting~\eqref{eq:geo:inner-chain-rule}
in Lemma~\ref{lem:geo:chain-rule}, we get
\begin{equation}\label{eq:fg:inner-stationarity-derivative}
 \left.\frac{\,d}{\,d t}\right|_{t=0}
 \EE_{1,\R^n_+}(U_s\circ\Theta_t^{-1})
 =-\EE_{1,\R^n_+}'(U_s)\sum_{i=1}^{n-1}V_i\partial_iU_s=0.
\end{equation}

Moreover, we point out that
\begin{eqnarray*}&&
 \left.\frac{\,d}{\,d t}\right|_{t=0}\det D\Theta_t(y)
   =\operatorname{div}V(y)
\\{\mbox{and }}&&
 \left.\frac{\,d}{\,d t}\right|_{t=0}
   \frac{\det D\Theta_t(x)\det D\Theta_t(y)}{|\Theta_t(x)-\Theta_t(y)|^{n+2s}}
 =\frac{\mathcal L_V(x,y)}{|x-y|^{n+2s}} .
\end{eqnarray*} Thus,
recalling the notation in~\eqref{NONLINEAIRTY-456feuwguewi},
since $V$ and $DV$ are bounded, for all sufficiently small~$|t|$
we have that
\begin{eqnarray*}&&
 \left|\partial_t\big(F(U_s(y))\det D\Theta_t(y)\big)\right|
 \leq C_V|F(U_s(y))|\\{\mbox{and }}&&
\left|\partial_t\left((U_s(x)-U_s(y))^2
 \frac{\det D\Theta_t(x)\det D\Theta_t(y)}{|\Theta_t(x)-\Theta_t(y)|^{n+2s}}\right)\right|\leq C_V\frac{(U_s(x)-U_s(y))^2}{|x-y|^{n+2s}}.
\end{eqnarray*}
Also, we recall that~$U_s\in\XX_s(\R^n_+)\cap L^\infty(\R^n)$.
We may therefore differentiate under the integral and obtain that
\begin{equation*}
 \left.\frac{\,d}{\,d t}\right|_{t=0}
 \EE_{1,\R^n_+}(U_s\circ\Theta_t^{-1})=\mathcal D_s(V).
\end{equation*}
This and~\eqref{eq:fg:inner-stationarity-derivative} give that~$\mathcal D_s(V)=0$, as desired.

Let now~$q\in\partial\Omega$.
We take~$\eta\in C_c^\infty(B_2)$ be such that~$\eta=1$ in~$B_1$ and we set, for every~$R\geq1$,
$$\mathcal W_R(y):= \eta\left(\frac{y}{R}\right)\mathcal W_q(y).$$ 
We notice that if~$x\in B_R$,
\begin{equation*}
 \mathcal W_R(x)=\mathcal W_q(x)
 \qquad{\mbox{and}}\qquad
 D\mathcal W_R(x)=D\mathcal W_q(x),
\end{equation*} therefore,
recalling~\eqref{eq:geo:kernel-variation}, if~$x$, $ y\in B_R$,
\begin{equation}\label{eq:geo:tangential-integrands-pointwise}
 \mathcal L_{\mathcal W_R}(x,y)=\mathcal L_{\mathcal W_q}(x,y)
 \qquad{\mbox{and}}\qquad
 \operatorname{div}\mathcal W_R(y)=\operatorname{div}\mathcal W_q(y).
\end{equation}

We also point out that the last component of~$\mathcal W_R$ vanishes.
Hence, by the product rule,
\begin{equation*}
 D \mathcal W_R(y)
 =D\left(\eta\left(\frac{y}{R}\right)\mathcal W_q(y)\right)
=\eta\left(\frac{y}{R}\right)D\mathcal W_q(y)+\frac1{R}\mathcal W_q(y)\otimes D\eta\left(\frac{y}{R}\right).
\end{equation*}
We notice that
$$
 \frac1{R}|\mathcal W_q(y)|\,\left|D\eta\left(\frac{y}{R}\right)\right|
 \leq \frac{C|y|^2\ind_{\{R\leq|y|\leq2R\}}}{R}
 \leq C|y|$$
and therefore
\begin{equation}\label{q1rcvbxnlwufrguew34567}
|D\mathcal W_R(y)|\leq C(1+|y|),\end{equation} for some~$C>0$
independent of~$q$ and~$R$.

As a result,
\begin{equation}\label{q1rcvbxnlwufrguew345672}
 |\mathcal W_R(x)-\mathcal W_R(y)|
 \leq |x-y|\int_0^1C(1+|y+t(x-y)|)\,d t
 \leq C\big(1+|x|+|y|\big)|x-y|.
\end{equation}

Now, recalling~\eqref{eq:geo:coefficient-functional}, 
we claim that
\begin{equation}\label{eq:geo:tangential-cutoff-convergence}
 \lim_{R\to+\infty}
 |\mathcal D_s(\mathcal W_R)-\mathcal D_s(\mathcal W_q)|=0.
\end{equation}
Indeed, we have that
\begin{equation*}
  \begin{split}
 |\mathcal D_s(\mathcal W_R)-\mathcal D_s(\mathcal W_q)|
 &\leq\frac{c_{n,s}}4\iint_{Q_{\R^n_+}}
       \frac{(U_s(x)-U_s(y))^2}{|x-y|^{n+2s}}
       |\mathcal L_{\mathcal W_R}(x,y)-\mathcal L_{\mathcal W_q}(x,y)|\,d x\,d y\\
 &\qquad+\int_{\R^n_+}|F(U_s)|\,
       |\operatorname{div}\mathcal W_R-\operatorname{div}\mathcal W_q|\,d y.
 \end{split}
\end{equation*}
Moreover, in light of~\eqref{eq:geo:tangential-integrands-pointwise},
\begin{equation}\label{eq:fg:tangential-quadratic-limit}
  \begin{split}
& |\mathcal D_s(\mathcal W_R)-\mathcal D_s(\mathcal W_q)|
 \\&\quad\leq\frac{c_{n,s}}4\iint_{Q_{\R^n_+}\setminus (B_R\times B_R)}
       \frac{(U_s(x)-U_s(y))^2}{|x-y|^{n+2s}}
       |\mathcal L_{\mathcal W_R}(x,y)-\mathcal L_{\mathcal W_q}(x,y)|\,d x\,d y\\
 &\qquad\quad+\int_{\R^n_+\setminus B_R}|F(U_s)|\,
       |\operatorname{div}\mathcal W_R-\operatorname{div}\mathcal W_q|\,d y.
 \end{split}
\end{equation}

Now, thanks to~\eqref{q1rcvbxnlwufrguew34567} and~\eqref{q1rcvbxnlwufrguew345672},
\begin{equation*}
\begin{split}
 &|\mathcal L_{\mathcal W_R}(x,y)-\mathcal L_{\mathcal W_q}(x,y)|\\
 &\quad\leq
 |\operatorname{div}\mathcal W_R(x)|+|\operatorname{div}\mathcal W_q(x)|
 +|\operatorname{div}\mathcal W_R(y)|+|\operatorname{div}\mathcal W_q(y)|\\
 &\qquad\quad+(n+2s)\frac{|x-y|}{|x-y|^2}
 \big(|\mathcal W_R(x)-\mathcal W_R(y)|
     +|\mathcal W_q(x)-\mathcal W_q(y)|\big)\\
 &\quad\leq C(1+|x|)+C(1+|y|)
       +C(n+2s)\frac{|x-y|(1+|x|+|y|)|x-y|}{|x-y|^2}\\
 &\quad\leq C(1+|x|+|y|)
\end{split}
\end{equation*}
and
\begin{equation*}
 |\operatorname{div}\mathcal W_R(y)-\operatorname{div}\mathcal W_q(y)|
\leq n\big(|D\mathcal W_R(y)|+|D\mathcal W_q(y)|\big)\leq C(1+|y|).
\end{equation*}
Plugging these two bounds into~\eqref{eq:fg:tangential-quadratic-limit} we deduce that
\begin{equation*}
  \begin{split}
 |\mathcal D_s(\mathcal W_R)-\mathcal D_s(\mathcal W_q)|
 &\leq\frac{C\,c_{n,s}}4\iint_{Q_{\R^n_+}\setminus(B_R\times B_R)}
       \frac{(U_s(x)-U_s(y))^2}{|x-y|^{n+2s}}(1+|x|+|y|)\,d x\,d y\\
 &\qquad+C\int_{\R^n_+\setminus B_R}|F(U_s)|\,
     (1+|y|)\,d y.
 \end{split}
\end{equation*}
Thus, thanks to~\eqref{eq:geo:first-moment-domination}, we can employ the dominated convergence theorem and obtain the claim in~\eqref{eq:geo:tangential-cutoff-convergence}.

Furthermore, we point out that~$ \mathcal W_R$ fulfills the assumptions
of the first part of this lemma, and therefore we can conclude that~$\mathcal D_s(\mathcal W_R)=0$. From this and~\eqref{eq:geo:tangential-cutoff-convergence} we thereby find that~$ \mathcal D_s(\mathcal W_q) =0$
and, by linearity, $ \mathcal D_s(V_q)=\mathcal D_s(\mathcal V_q)$.
This completes the proof of~\eqref{eq:geo:tangential-stationarity}.
\end{proof}

We can now compute the first order coefficient 
in the expansion of~$J_\eps(Z_{\eps,0})$.

\begin{lemma}\label{lem:geo:curvature-coefficient}
We have that
\begin{equation*}
\lim_{\eps\searrow0}
       \frac{J_\eps(Z_{\eps,0})-\EE_{1,\R^n_+}(U_s)}{\eps}=
       \mathcal D_s(V_0)= \mathcal D_s(\mathcal V_0)
       =
       -H(0)a_s,
\end{equation*}
Here~$a_s$ is the coefficient defined
in~\eqref{eq:intro-curvature-coefficient}.
\end{lemma}

\begin{proof}
We infer from Lemma~\ref{lem:geo:fermi-density} that
\begin{equation}\label{eq:geo:coefficient-first-variation}
 \lim_{\eps\searrow0}
 \frac{J_\eps(Z_{\eps,0})-\EE_{1,\R^n_+}(U_s)}{\eps}
 =\mathcal D_s(V_0).
\end{equation}
Also, by~\eqref{eq:geo:tangential-stationarity}
in Lemma~\ref{lem:geo:tangential-stationarity},
we know that
\begin{equation}\label{eq:geo:coefficient-normal-reduction}
 \mathcal D_s(V_0)
 =\mathcal D_s(\mathcal V_0).
\end{equation}

Now we observe that
\begin{equation}\label{eq:geo:coefficient-normal-dot-product0}
 \operatorname{div}\mathcal V_0(y)
 =\partial_{y_n}\left(\frac12
       \sum_{i,j=1}^{n-1}\partial_{ij}h(0)y_i y_j\right)=0
\end{equation} and
\begin{equation}\label{eq:geo:coefficient-normal-dot-product}\begin{split}
 (x-y)\cdot(\mathcal V_0(x)-\mathcal V_0(y))&=
  (x-y)\cdot \frac12\sum_{i,j=1}^{n-1}\partial_{ij}h(0)
       (x_i x_j-y_i y_j)e_n
 \\&=\frac12\sum_{i,j=1}^{n-1}\partial_{ij}h(0)
       (x_n-y_n)(x_i x_j-y_i y_j).
       \end{split}
\end{equation}

Moreover, for every~$i$, $j\in\{1,\ldots,n-1\}$ and~$x\ne y$,
\begin{equation*}
 |x_i x_j-y_i y_j|=|x_i(x_j-y_j)+y_j(x_i-y_i)|\leq (|x|+|y|)|x-y|.
\end{equation*}
Consequently, thanks to~\eqref{eq:article-weighted-moments}, used here with~$\beta:=1<2s$,
\begin{equation*}
\begin{split}
 &\iint_{Q_{\R^n_+}}(U_s(x)-U_s(y))^2
       \frac{|x_n-y_n|\,|x_i x_j-y_i y_j|}{|x-y|^{n+2s+2}}\,dx\,dy\\
 &\qquad\leq\iint_{Q_{\R^n_+}}(|x|+|y|)
       \frac{(U_s(x)-U_s(y))^2}{|x-y|^{n+2s}}\,dx\,dy<+\infty.
\end{split}
\end{equation*}

Accordingly,
\begin{eqnarray*}&&
|a_s|\le  \frac{c_{n,s}(n+2s)}8\iint_{Q_{\R^n_+}}
(U_s(x)-U_s(y))^2
\frac{|x_n-y_n|\,\big||x'|^2-|y'|^2\big|}{|x-y|^{n+2s+2}}\,dx\,dy\\
&&\quad\le  \frac{c_{n,s}(n+2s)}8\sum_{i=1}^{n-1}
\iint_{Q_{\R^n_+}}
(U_s(x)-U_s(y))^2
\frac{|x_n-y_n|\,|x_i^2-y_i^2|}{|x-y|^{n+2s+2}}\,dx\,dy
<+\infty.
\end{eqnarray*}
This allows us to use~\eqref{eq:geo:coefficient-normal-dot-product0}
and~\eqref{eq:geo:coefficient-normal-dot-product}
into~\eqref{eq:geo:coefficient-functional}
and split the integrals.
In this way, we obtain that
\begin{equation}\label{eq:geo:coefficient-hessian-sum}
\begin{split}
 &\mathcal D_s(\mathcal V_0)
 \\
 =\;&-\frac{c_{n,s}(n+2s)}8
       \sum_{i,j=1}^{n-1}\partial_{ij}h(0)
       \iint_{Q_{\R^n_+}}(U_s(x)-U_s(y))^2
       \frac{(x_n-y_n)(x_i x_j-y_i y_j)}{|x-y|^{n+2s+2}}\,dx\,dy.
\end{split}
\end{equation}

Now, since~$ U_s$ is radial in the variable~$x'$,
for every~$O\in O(n-1)$ we have that~$ U_s(Ox',x_n)=U_s(x',x_n)$
if~$x_n>0$. Also, if~$x_n<0$, recalling~\eqref{eq:article-canonical-map},
\begin{equation*}
\begin{split}
 U_s(Ox',x_n)
=\frac{\displaystyle\int_{\R^n_+}
       \frac{U_s(Oy',y_n)}{(|Ox'-Oy'|^2+|x_n-y_n|^2)^{(n+2s)/2}}\,dy}
       {\displaystyle\int_{\R^n_+}
       \frac{1}{(|Ox'-Oy'|^2+|x_n-y_n|^2)^{(n+2s)/2}}\,dy}=\frac{\displaystyle\int_{\R^n_+}\frac{U_s(y)}{|x-y|^{n+2s}}\,dy}
       {\displaystyle\int_{\R^n_+}\frac{1}{|x-y|^{n+2s}}\,dy}
 =U_s(x).
\end{split}
\end{equation*} We use this observation for specific choices of~$O\in O(n-1)$. Namely,
for every~$i\in\{1,\ldots,n-1\}$, we consider the change of variable~$O(x_1,\dots, x_i,\dots,x_{n-1})=(x_1,\dots -x_i,\dots,x_{n-1})$. In this way, for~$j\ne i$,
we find that
\begin{equation}\label{eq:geo:coefficient-mixed-integrals}
\begin{split}
 &\iint_{Q_{\R^n_+}}(U_s(x)-U_s(y))^2
       \frac{(x_n-y_n)(x_i x_j-y_i y_j)}{|x-y|^{n+2s+2}}\,dx\,dy\\
 &\quad=-\iint_{Q_{\R^n_+}}(U_s(x)-U_s(y))^2
       \frac{(x_n-y_n)(x_i x_j-y_i y_j)}{|x-y|^{n+2s+2}}\,dx\,dy=0.
\end{split}
\end{equation}

Moreover, for every~$i$, $k\in\{1,\ldots,n-1\}$, we consider~$O(x_1,\dots, x_i,\dots,x_k,\dots,x_{n-1})=(x_1,\dots x_k,\dots,x_i,\dots, x_{n-1})$ and we see that
\begin{equation*}
\begin{split}
 &\iint_{Q_{\R^n_+}}(U_s(x)-U_s(y))^2
       \frac{(x_n-y_n)(x_i^2-y_i^2)}{|x-y|^{n+2s+2}}\,dx\,dy\\
 &\quad=\iint_{Q_{\R^n_+}}(U_s(x)-U_s(y))^2
       \frac{(x_n-y_n)(x_k^2-y_k^2)}{|x-y|^{n+2s+2}}\,dx\,dy.
\end{split}
\end{equation*}
As a result,
\begin{equation}\label{eq:geo:coefficient-diagonal-integrals}
\begin{split}
 &\iint_{Q_{\R^n_+}}(U_s(x)-U_s(y))^2
       \frac{(x_n-y_n)(x_i^2-y_i^2)}{|x-y|^{n+2s+2}}\,dx\,dy\\
 &\quad=\frac1{n-1}\sum_{k=1}^{n-1}
       \iint_{Q_{\R^n_+}}(U_s(x)-U_s(y))^2
       \frac{(x_n-y_n)(x_k^2-y_k^2)}{|x-y|^{n+2s+2}}\,dx\,dy\\
 &\quad=\frac1{n-1}\iint_{Q_{\R^n_+}}(U_s(x)-U_s(y))^2
       \frac{(x_n-y_n)(|x'|^2-|y'|^2)}{|x-y|^{n+2s+2}}\,dx\,dy.
\end{split}
\end{equation}

Substituting~\eqref{eq:geo:coefficient-mixed-integrals} and~\eqref{eq:geo:coefficient-diagonal-integrals} into~\eqref{eq:geo:coefficient-hessian-sum}, we thereby obtain that
\begin{equation*}
 \mathcal D_s(\mathcal V_0)
=-\frac{c_{n,s}(n+2s)}{8(n-1)}
\sum_{i=1}^{n-1}\partial_{ii}h(0)
       \iint_{Q_{\R^n_+}}(U_s(x)-U_s(y))^2
       \frac{(x_n-y_n)(|x'|^2-|y'|^2)}{|x-y|^{n+2s+2}}\,dx\,dy.
       \end{equation*}
       Thus, recalling~\eqref{eq:intro-curvature-coefficient}
       and~\eqref{meancurvequ1234567},
\begin{equation*}
\mathcal D_s(\mathcal V_0)=-H(0)a_s.
\end{equation*}   
Combining this identity with~\eqref{eq:geo:coefficient-first-variation} and~\eqref{eq:geo:coefficient-normal-reduction}, we obtain the desired result.
\end{proof}

The next proposition gives the first-order expansions of~$f_\eps(q)$, with errors uniform in the boundary point~$q$.

\begin{proposition}\label{prop:fermi-energy}
Let $s\in\big(\frac12,1\big)$ and suppose that
assumption~\eqref{ass:nondegeneracy} holds true. Let~$f_\eps$ be defined in~\eqref{eq:article-reduced-function}.

Then,
\begin{equation*}
 \lim_{\eps\searrow0}\sup_{q\in\partial\Omega}
 \frac{|f_\eps(q)-\EE_{1,\R^n_+}(U_s)+\eps a_sH(q)|}{\eps}=0.
\end{equation*}
\end{proposition}

\begin{proof}
We notice that, up to a rigid motion, we can always suppose that a boundary point~$q$ coincides with the origin.
Accordingly, we can exploit
Lemma~\ref{lem:geo:curvature-coefficient} and obtain that
\begin{equation}\label{eq:geo:coefficient-identity}
 \mathcal D_s(V_q)=\mathcal D_s(\mathcal V_q)=-a_sH(q).
\end{equation}

For each $q\in\partial\Omega$, we set
\begin{equation*}
 r_\eps(q):= J_\eps(Z_{\eps,q})-\EE_{1,\R^n_+}(U_s)+\eps a_sH(q).
\end{equation*}
Let~$\Sigma_1,\ldots,\Sigma_m$ be compact sets covering~$\partial\Omega$ and each contained in a neighborhood with an orthonormal tangent frame. 
For every~$i\in\{1,\ldots,m\}$, we deduce from
Lemma~\ref{lem:geo:fermi-density} and~\eqref{eq:geo:coefficient-identity} that
\begin{equation*}
 \lim_{\eps\searrow0}\sup_{q\in \Sigma_i}\frac{|r_\eps(q)|}{\eps}=0.
\end{equation*} Accordingly,
\begin{equation}\label{eq:fg:global-energy-remainder}
 \lim_{\eps\searrow0}\sup_{q\in\partial\Omega}\frac{|r_\eps(q)|}{\eps}
 =\lim_{\eps\searrow0}\,\max_{i\in\{1,\dots, m\}}\,\sup_{q\in \Sigma_i}\frac{|r_\eps(q)|}{\eps}=0.
\end{equation}

Additionally, the estimate in~\eqref{eq:fr:reduced-energy-error} gives that
\begin{equation*}
 \sup_{q\in\partial\Omega}
 \frac{|f_\eps(q)-J_\eps(Z_{\eps,q})|}{\eps}
 \leq C\eps^{2s-1},
\end{equation*}
therefore\begin{equation*}
 \sup_{q\in\partial\Omega}\frac{|f_\eps(q)-\EE_{1,\R^n_+}(U_s)+\eps a_sH(q)|}{\eps}
 \leq C\eps^{2s-1}+
 \sup_{q\in\partial\Omega}\frac{|r_\eps(q)|}{\eps}.
\end{equation*}
The desired result then follows from this and~\eqref{eq:fg:global-energy-remainder}.
\end{proof}

\section{Boundary concentration and proofs of Theorems~\ref{thm:boundary-existence} and~\ref{thm:curvature-selection}}\label{sec:concentration}

Let $f_\eps\in C^1(\partial\Omega)$ be the function
in~\eqref{eq:article-reduced-function}. For $q\in\partial\Omega$, we set
\begin{equation}\label{eq:closing-family}
 u_{\eps,q}:= Z_{\eps,q}+\phi_{\eps,q},
\end{equation}
where~$Z_{\eps,q}$ is the approximate solution introduced in~\eqref{eq:reduction-raw-canonical}
and~$\phi_{\eps,q}$ is the correction given by Proposition~\ref{prop:global-reduction}.
In light of Corollary~\ref{cor:global-critical-point},
we know that if $q$ is a critical point of~$f_\eps$, 
then~$u_{\eps,q}$ is a solution of~\eqref{eq:article-weak}. 

In this section, we show that~$u_{\eps,q}$ are the desired concentrating
solutions and we establish Theorems~\ref{thm:boundary-existence} and~\ref{thm:curvature-selection}.

\subsection{Positivity and the limiting profile}

Here we show that~$u_{\eps,q}$ are positive and described in the limit
by the profile of the half-space ground state~$U_s$.


\begin{lemma}\label{lem:closing-mass}
We have that
\begin{equation}\label{eq:closing-mass}
 \lim_{\eps\searrow0}\sup_{q\in\partial\Omega}
 \left|\frac1{\eps^{n}}\int_\Omega |u_{\eps,q}(x)|^{p+1}\,d x-\int_{\R^n_+} U_s^{p+1}(y)\,d y\right|=0 .
\end{equation}
In particular, $u_{\eps,q}$ is nonzero for all sufficiently small $\eps>0$
and every $q\in\partial\Omega$.
\end{lemma}

\begin{proof} 
From~\eqref{sat1speriamo} and the change of variable~$y:=\eps^{-1}\Phi_q^{-1}(x)$,
\begin{equation}\label{eq:closing-profile-mass}
 \frac1{\eps^{n}}\int_\Omega Z_{\eps,q}^{p+1}(x)\,d x
 =\int_{\R^n_+}\chi_\rho^{p+1}(\eps y)U_s^{p+1}(y) j_q(\eps y)\,d y,
\end{equation}
where the notation in~\eqref{eq:article-fermi} and~\eqref{eq:article-fermi-det} is in use.

Recalling the properties of~$\chi_\rho$ in~\eqref{bcnmehrguerhgohgerho47856349}, given~$R>0$
we can choose~$\eps$ small enough such that~$\chi_\rho(\eps y)=1$ for all~$y\in B_R$. Also, since~$j_q(0)=1$ and the charts~$\Phi_q$ have uniform~$C^2$ bounds (recall~\eqref{eq:fermi-map-derivatives} in Lemma~\ref{lem:fermi-geometry}), we get
\begin{equation*}
  \begin{split}
& \sup_{q\in\partial\Omega}\left|\frac1{\eps^{n}}\int_\Omega Z_{\eps,q}^{p+1}(x)\,d x-\int_{\R^n_+} U_s^{p+1}(y)\,d y\right|
\\ &\quad\leq \sup_{{q\in { \partial\Omega}}\atop{y\in B_R}}|j_q(\eps y)-1|\int_{\R^n_+} U_s^{p+1}(y)\,d y
       +C\int_{\R^n_+\setminus B_R}U_s^{p+1}(y)\,d y\\
 &\quad\leq C\eps R \int_{\R^n_+} U_s^{p+1}(y)\,d y+C\int_{\R^n_+\setminus B_R}U_s^{p+1}\,d y.
 \end{split}
\end{equation*}
Therefore, sending first~$\eps\searrow0$ and then~$R\to+\infty$, we conclude that
\begin{equation}\label{eq:fc:mass-split}
\lim_{\eps\searrow0}\sup_{q\in\partial\Omega}\left|\frac1{\eps^{n}}\int_\Omega Z_{\eps,q}^{p+1}(x)\,d x-\int_{\R^n_+} U_s^{p+1}(y)\,d y\right|=0.
\end{equation}

Furthermore, by~\eqref{eq:fr:reduced-power-error},
\begin{eqnarray*}&&
 \sup_{q\in\partial\Omega}
 \left|\frac1{\eps^{n}}\int_\Omega|u_{\eps,q}(x)|^{p+1}\,d x-\int_{\R^n_+} U_s^{p+1}(y)\,d y\right|
\\&&\qquad \leq C\eps^s+
 \sup_{q\in\partial\Omega}
 \left|\frac1{\eps^{n}}\int_\Omega Z_{\eps,q}^{p+1}(x)\,d x-\int_{\R^n_+} U_s^{p+1}(y)\,d y\right|.
\end{eqnarray*}
From this and~\eqref{eq:fc:mass-split}, 
we obtain the claim in~\eqref{eq:closing-mass}. 
\end{proof}

\begin{lemma}\label{lem:closing-nonnegative}
For every sufficiently small $\eps$ and every critical point $q$ of
$f_\eps$, the solution~$u_{\eps,q}$ is nonnegative in~$\R^n$.
\end{lemma}

\begin{proof} We write~$u:=u_{\eps,q}$. For any~$t\in\R$,
we set~$t_-:= \max\{-t,0\}$ and~$t_+:= \max\{t,0\}$. The map $t\mapsto t_-$ is Lipschitz and
$0\leq u_-\leq |u|$, so $u_-\in\XX_s(\Omega)$. 
Thus, we can take~$\varphi:=u_-$ in~\eqref{eq:article-weak}.

Now, for every $a$, $b\in\R$,
\begin{equation*}
 (a-b)(a_--b_-)=-(a_--b_-)^2-a_+b_--b_+a_-
 \leq -(a_--b_-)^2 .
\end{equation*}
We also have that~$(u-|u|^{p-1}u)u_-=-u_-^2+u_-^{p+1}$.
As a result, using also~\eqref{eq:fa:physical-sobolev}
with $t:=p+1$,
\begin{equation*}\begin{split}&
 \|u_-\|_\eps^2\leq\frac1{\eps^{n}}\int_\Omega u_-^{p+1}\,d x=\|u_-\|_{L^{p+1}(\Omega,{ \frac{dx}{\eps^n}})}^{p+1}\\&\qquad=
   \|u_-\|_{L^{p+1}(\Omega,{ \frac{dx}{\eps^n}})}^{p-1}\|u_-\|_{L^{p+1}(\Omega,{ \frac{dx}{\eps^n}})}^2
 \leq C\|u_-\|_{L^{p+1}(\Omega,{\frac{dx}{\eps^n}})}^{p-1}\|u_-\|_\eps^2 .
 \end{split}
\end{equation*}

Now, since $Z_{\eps,q}\geq0$, we have that~$u_-\leq|\phi_{\eps,q}|$ in~$\Omega$. Hence,
\begin{equation*}
 \|u_-\|_\eps^2\leq\frac1{\eps^{n}}\int_\Omega u_-^{p+1}\,d x
 \leq C\|\phi_{\eps,q}\|_{L^{p+1}(\Omega,{\frac{dx}{\eps^n}})}^{p-1}\|u_-\|_\eps^2 .
\end{equation*}
Thus, using again~\eqref{eq:fa:physical-sobolev} with~$t:=p+1$ and~\eqref{eq:article-correction-bounds},
\begin{equation*}
 \|u_-\|_\eps^2
 \leq C\|\phi_{\eps,q}\|_{\eps}^{p-1}\|u_-\|_\eps^2\le C\eps^{(p-1)s}
 \|u_-\|_\eps^2 .
\end{equation*}
Taking~$\eps$ sufficiently small, we thus obtain that~$ \|u_-\|_\eps=0$,
hence~$u_-=0$, as desired.
\end{proof}

As a matter of fact, the nonnegativity statement in Lemma~\ref{lem:closing-nonnegative}
can be improved, as follows:

\begin{lemma}\label{lem:closing-positivity}
For every sufficiently small $\eps$ and every critical point $q$ of
$f_\eps$, the solution~$u_{\eps,q}$ is positive almost
everywhere in~$\R^n$.
\end{lemma}

\begin{proof} We write~$u:=u_{\eps,q}$.
By Lemma~\ref{lem:closing-nonnegative}, we already know that~$u\geq0$.
For any~$\delta>0$, let~$\psi_\delta:= (1-u/\delta)_+$. We observe that~$0\leq\psi_\delta\leq1$.
Moreover, since the map~$t\mapsto(1-t/\delta)_+$ is Lipschitz with Lipschitz constant~$\delta^{-1}$, we find that
\begin{equation*}
 |\psi_\delta(x)-\psi_\delta(y)|\leq\delta^{-1}|u(x)-u(y)|.
\end{equation*}
Therefore,~$\psi_\delta\in \XX_s(\Omega)$ and
it can be used as a test function in~\eqref{eq:article-weak}.

We notice that $0\leq u\psi_\delta\leq\delta$ in $\Omega$.
Moreover,
the map $t\mapsto(1-t/\delta)_+$ is nonincreasing. Consequently, in~$Q_\Omega$,
\begin{equation*}
(u(x)-u(y))(\psi_\delta(x)-\psi_\delta(y))\le 0.
\end{equation*}
Thus, we obtain from~\eqref{eq:article-weak} that
\begin{equation}\label{eq:closing-positive-pair}
  \begin{split}
 &0\leq -\frac{c_{n,s}\eps^{2s}}2
       \iint_{Q_\Omega}\frac{(u(x)-u(y))(\psi_\delta(x)-\psi_\delta(y))}{|x-y|^{n+2s}}\,d x\,d y
 \\&\qquad=\int_\Omega(u-u^p)\psi_\delta\,d x
\leq\int_\Omega u\psi_\delta\,d x\leq\delta|\Omega|.
 \end{split}
\end{equation}

Let now
$$A:= \{x\in\Omega:u(x)=0\}\qquad {\mbox{and}}\qquad 
B:= \{x\in\Omega:u(x)>0\}.$$ 
If~$(x,y)\in A\times B$, we have
\begin{equation*}
- \lim_{\delta\searrow0}(u(x)-u(y))(\psi_\delta(x)-\psi_\delta(y))
 =\lim_{\delta\searrow0}u(y)(1-\psi_\delta(y))=u(y).
\end{equation*}
Therefore, using
Fatou's lemma, we infer from~\eqref{eq:closing-positive-pair} that
\begin{equation}\label{eq:closing-zero-positive}\begin{split}&
 0\leq 2\int_{A\times B}\frac{u(y)}{|x-y|^{n+2s}}\,d x\,d y
\\&\qquad \leq\liminf_{\delta\searrow0}\iint_{Q_\Omega}\frac{-(u(x)-u(y))(\psi_\delta(x)-\psi_\delta(y))}{|x-y|^{n+2s}}\,d x\,d y=0.\end{split}
\end{equation}

Recall that $|B|>0$, in light of Lemma~\ref{lem:closing-mass}, therefore we deduce from~\eqref{eq:closing-zero-positive} that necessarily~$|A|=0$.
Hence, we have that~$u>0$ almost everywhere in~$\Omega$,

If~ $z\in\R^n\setminus \overline\Omega$, we use~\eqref{eq:article-canonical-map} to write
\begin{equation*}
 u(z)=\frac{\displaystyle\int_\Omega\frac{u(y)}{|z-y|^{n+2s}}\,d y}
            {\displaystyle\int_\Omega\frac{1}{|z-y|^{n+2s}}\,d y}>0 .
\end{equation*}
This completes the proof.
\end{proof}

We now deal with the convergence to the profile~$U_s$.

\begin{lemma}\label{lem:closing-profile}
Let $R>0$ and let $\Sigma$ be a compact subset of~$\partial\Omega$
equipped with a~$C^2$ orthonormal tangent frame. For any~$q\in\Sigma$, let~$\Psi_q$ be the coordinates introduced in~\eqref{eq:defpsiq}.

Then,
\begin{equation}\label{eq:closing-local-profile}
 \lim_{\eps\searrow0}\sup_{q\in \Sigma}
 \|u_{\eps,q}(\Psi_q(\eps\,\cdot))-U_s\|_{H^s(B_R\cap\R^n_+)}=0 
\end{equation} and
\begin{equation}\label{eq:closing-local-profile2}
 \lim_{\eps\searrow0}\sup_{q\in \Sigma}
 \|u_{\eps,q}(\Psi_q(\eps\,\cdot))-U_s\|_{L^{p+1}(B_R\cap\R^n_+)}=0 .
\end{equation} 
\end{lemma}

\begin{proof}
Let~$\Phi_q$ be the Fermi coordinates introduced in~\eqref{eq:article-fermi}
and set~$C_{\eps,q}(y):= \eps^{-1}\Phi_q^{-1}(\Psi_q(\eps y))$.
Let~$e_1(q),\ldots,e_{n}(q)$ be the orthonormal frame, with~$e_n(q):=\nu(q)$, being~$\nu(q)$ the inward normal to~$\partial\Omega$ at~$q$.
In this coordinate frame,
the map in~\eqref{eq:defpsiq} reads
\begin{equation}\label{eq:closing-graph-physical}
 \Psi_q(z',z_n)
 =q+\sum_{i=1}^{n-1}z_i e_i(q)
    +\bigl(h_q(z')+z_n\bigr)e_n(q).
\end{equation}
We know that~$h_q(0)=0$ and~$Dh_q(0)=0$, therefore,
recalling also~\eqref{eq:fr:fermi-origin-differential},
 for every
$a=(a_1,\ldots,a_n)\in\R^n$,
\begin{equation}\label{eq:closing-chart-origin}
 \Phi_q(0)=\Psi_q(0)=q\qquad{\mbox{and}}\qquad
 D\Phi_q(0)a=D\Psi_q(0)a=\sum_{i=1}^n a_i e_i(q).
\end{equation}

Since $\partial\Omega$ is~$C^4$ and~$\Sigma$ is compact,
we have that
\begin{equation}\label{eq:closing-graph-bound}
 \sup_{q\in\Sigma}\|D^2h_q\|_{L^\infty(B_r^{n-1})}\leq M_h,
\end{equation} for some~$r$, $M_h>0$
(and recall footnote~\ref{vcbxwhrieuwt09876543wertyuioplkjhgfd} for the notation). 

Now let $G_q:=\Phi_q^{-1}\circ\Psi_q$. By~\eqref{eq:closing-chart-origin},
we have that~$G_q(0)=0$ and~$DG_q(0)=I$.
Moreover,
$$ D^2G_q(z)[a,b]
 =D^2\Phi_q^{-1}(\Psi_q(z))[D\Psi_q(z)a,D\Psi_q(z)b]
 +D\Phi_q^{-1}(\Psi_q(z))D^2\Psi_q(z)[a,b].$$
From~\eqref{eq:fermi-inverse-derivatives} and~\eqref{eq:closing-graph-bound} we thus get
\begin{equation*}
\sup_{q\in\Sigma}\|D^2G_q\|_{L^\infty(B_r)}\leq M
\end{equation*}
for some $r$, $M>0$ independent of~$q$.

Since~$C_{\eps,q}(y)=\eps^{-1}G_q(\eps y)$,
these considerations and the fundamental theorem of calculus yield that
\begin{equation}\label{eq:closing-transition-calculation}
\begin{split}
 &|C_{\eps,q}(y)-y|
 =\left|\int_0^1(DG_q(t\eps y)-I)y\,dt\right|
 \leq \frac{M\eps}{2}|y|^2\\{\mbox{and }}\qquad &
 |DC_{\eps,q}(y)-I|
 =|DG_q(\eps y)-DG_q(0)|\leq M\eps|y|.
\end{split}
\end{equation}
Accordingly,
\begin{equation}\label{eq:closing-transition}
 \sup_{q\in \Sigma}\,\sup_{y\in B_R\cap\R^n_+}
 \Big(|C_{\eps,q}(y)-y|+|DC_{\eps,q}(y)-I|\Big)\leq C_R\eps .
\end{equation}

By~\eqref{eq:closing-transition-calculation}, we also infer that, for~$y\in B_R$ and small~$\eps$,
\begin{equation}\label{23456-QAtfeywuwei-gkjfuwejy}
|C_{\eps,q}(y)|\leq R+\frac{M\eps R^2}2<R+1,\end{equation}
thus~$C_{\eps,q}(B_R\cap\R^n_+)\subset B_{R+1}\cap\R^n_+$.

Moreover, by~\eqref{eq:closing-transition}, for small~$\eps$,
\begin{equation*}
 \frac12|y-z|\leq|C_{\eps,q}(y)-C_{\eps,q}(z)|
 \leq\frac32|y-z|\qquad{\mbox{and}}\qquad
 |\det DC_{\eps,q}^{-1}|\leq 2^n
\end{equation*}
Gathering these pieces of information, we can change variables~$\xi=C_{\eps,q}(y)$ and~$\eta=C_{\eps,q}(z)$ and obtain that
\begin{equation}\label{eq:fc:pullback-bounds}
  \begin{split}
 &\int_{B_R\cap\R^n_+}|v(C_{\eps,q}(y))|^2\,d y
 \leq C_R\int_{B_{R+1}\cap\R^n_+}|v(\xi)|^2\,d\xi\\
 {\mbox{and }} \qquad &[v\circ C_{\eps,q}]_{s,B_R\cap\R^n_+}^2
\leq C_R\frac{c_{n,s}}2\iint_{(B_{R+1}\cap\R^n_+)\times (B_{R+1}\cap\R^n_+)}
       \frac{|v(\xi)-v(\eta)|^2}{|\xi-\eta|^{n+2s}}\,d\xi\,d\eta.
 \end{split}
\end{equation}

Now, by density, there exist~$V_j\in C^\infty_c(\R^n)$
such that~$V_j$ converges to~$U_s$ in~$H^s(B_{R+1}\cap\R^n_+)$\footnote{Indeed, the even reflection $EU_s(x',x_n):=U_s(x',|x_n|)$ belongs to~$H^s(\R^n)$ by~\eqref{eq:fa:reflection-bound}.
Choose~$\zeta\in C_c^\infty(\R^n)$ with~$\zeta=1$ on~$B_{R+2}$ and let~$\varrho_{1/j}$ be standard mollifiers. Then~$V_j:=\varrho_{1/j}*(\zeta EU_s)\in C_c^\infty(\R^n)$ and
\[
\|V_j-U_s\|_{H^s(B_{R+1}\cap\R^n_+)}
\leq\|\varrho_{1/j}*(\zeta EU_s)-\zeta EU_s\|_{H^s(\R^n)}
\longrightarrow0.
\]
}. We set~$b_{j,\eps,q}:= V_j\circ C_{\eps,q}-V_j$ and
we see that, for all~$y\in B_R\cap\R^n_+$,
\begin{eqnarray*}
 |b_{j,\eps,q}(y)|
&\leq &\|DV_j\|_{L^\infty(B_{R+1}\cap\R^n_+)}
             |C_{\eps,q}(y)-y|\\{\mbox{and }}\quad
|Db_{j,\eps,q}(y)|
&\leq& \|D^2V_j\|_{L^\infty(B_{R+1}\cap\R^n_+)}
       |C_{\eps,q}(y)-y|\,|DC_{\eps,q}(y)|
      \\&&\qquad+\|DV_j\|_{L^\infty(B_{R+1}\cap\R^n_+)}
       |DC_{\eps,q}(y)-I|,
       \end{eqnarray*}
       therefore, by~\eqref{eq:closing-transition},
       \begin{equation*}
 \sup_{q\in\Sigma}\|b_{j,\eps,q}\|_{C^1(\overline{B_R\cap\R^n_+})}
 \leq C_{j,R}\eps.
\end{equation*}
As a result, we find that
\begin{equation}\label{eq:closing-smooth-hs}
  \begin{split}
 &\|b_{j,\eps,q}\|_{H^s(B_R\cap\R^n_+)}^2
 \\&\leq |B_R\cap\R^n_+|\|b_{j,\eps,q}\|_{L^\infty(B_R\cap\R^n_+)}^2
 \\&\qquad+ \frac{c_{n,s}}2\|Db_{j,\eps,q}\|_{L^\infty(B_R\cap\R^n_+)}^2
          \iint_{(B_R\cap\R^n_+)\times (B_R\cap\R^n_+)}\frac{dy\,dz}{|y-z|^{
          n+2s-2}} \\
 &\leq C_{R,s}\|b_{j,\eps,q}\|_{C^1(\overline{B_R\cap\R^n_+})}^2\\
 &\leq C_{j,R,s}\eps.
 \end{split}
\end{equation}

Moreover, we can write
\begin{equation*}
 U_s\circ C_{\eps,q}-U_s
 =(U_s-V_j)\circ C_{\eps,q}+b_{j,\eps,q}+V_j-U_s.
\end{equation*}
Hence, by~\eqref{eq:fc:pullback-bounds} and~\eqref{eq:closing-smooth-hs},
\begin{equation*}
\begin{split}
 &\|U_s\circ C_{\eps,q}-U_s\|_{H^s(B_R\cap\R^n_+)}\\
 &\quad\leq
 \|(U_s-V_j)\circ C_{\eps,q}\|_{H^s(B_R\cap\R^n_+)}
 +\|b_{j,\eps,q}\|_{H^s(B_R\cap\R^n_+)}
 +\|V_j-U_s\|_{H^s(B_R\cap\R^n_+)}\\
 &\quad\leq (1+\sqrt{C_R})\|U_s-V_j\|_{H^s(B_{R+1}\cap\R^n_+)}+C_{j,R,s}\eps.
\end{split}
\end{equation*}
Consequently,
\begin{equation*}
 \limsup_{\eps\searrow0}\sup_{q\in \Sigma}
 \|U_s\circ C_{\eps,q}-U_s\|_{H^s(B_R\cap\R^n_+)}
 \leq C_R \|U_s-V_j\|_{H^s(B_{R+1}\cap\R^n_+)} .
\end{equation*}
As a result, 
sending~$j\to+\infty$, we get that
\begin{equation}\label{QAZERTYJY98765poiuyt}
\limsup_{\eps\searrow0}\sup_{q\in \Sigma}
 \|U_s\circ C_{\eps,q}-U_s\|_{H^s(B_R\cap\R^n_+)}=0.
 \end{equation}

In light of~\eqref{23456-QAtfeywuwei-gkjfuwejy},
we can choose~$\eps$ sufficiently small in such a way that~$\chi_\rho(
\eps C_{\eps,q}(y))=1$ for all~$y\in B_R\cap\R^n_+$, where~$\chi_\rho$
is the cutoff introduced in~\eqref{bcnmehrguerhgohgerho47856349}.
As a consequence, we infer from~\eqref{sat1speriamo} that, for all~$y\in B_R\cap\R^n_+$,
\begin{equation*}
 Z_{\eps,q}(\Psi_q(\eps y))
=Z_{\eps,q}(\Phi_q(\eps C_{\eps,q}(y)))
=\chi_\rho(\eps C_{\eps,q}(y))U_s(C_{\eps,q}(y))
 =U_s(C_{\eps,q}(y)) .
\end{equation*}
This and~\eqref{QAZERTYJY98765poiuyt} entail that
\begin{equation}\label{eq:closing-uncorrected-profile}
 \lim_{\eps\searrow0}\sup_{q\in \Sigma}
 \|Z_{\eps,q}(\Psi_q(\eps\,\cdot))-U_s\|_{H^s(B_R\cap\R^n_+)}=0.
\end{equation}

Now we differentiate the map in~\eqref{eq:closing-graph-physical} and we find
that, for every~$a=(a',a_n)\in\R^n$,
\begin{equation*}
D\Psi_q(z)a
=\sum_{i=1}^{n-1}a_i e_i(q)+\big(Dh_q(z')\cdot a'+a_n\big)e_n(q),
\end{equation*}
thus $|\det D\Psi_q(z)|=1$.

Moreover, by~\eqref{eq:closing-graph-bound} and the fact that~$Dh_q(0)=0$, we have that, for every~$y$, $z\in B_R\cap\R^n_+$,
\begin{equation*}
\begin{split}
 &\left|\Psi_q(\eps y)-\Psi_q(\eps z)
   -\eps\sum_{i=1}^n(y_i-z_i)e_i(q)\right|=|h_q(\eps y')-h_q(\eps z')|
 \leq M_h\eps^2 R|y-z|\\{\mbox{and }}\qquad
 &|\Psi_q(\eps y)-\Psi_q(\eps z)|
 \leq(1+M_h\eps R)\eps|y-z|.
\end{split}
\end{equation*} Therefore, recalling the definition of the norm in~\eqref{eq:article-scaled-norm},
\begin{equation*}
\int_{B_R\cap\R^n_+}|\phi_{\eps,q}(\Psi_q(\eps y))|^2\,d y
 =\frac1{\eps^{n}}\int_{\Psi_q(\eps(B_R\cap\R^n_+))}|\phi_{\eps,q}(x)|^2\,dx
          \leq\|\phi_{\eps,q}\|_\eps^2\end{equation*} and
          \begin{equation*}\begin{split}
&[\phi_{\eps,q}(\Psi_q(\eps \cdot))]_{s,B_R\cap\R^n_+}^2
 \\&\leq (1+M_h\eps R)^{n+2s}\frac{c_{n,s}\eps^{2s-n}}2
\iint_{\Psi_q(\eps(B_R\cap\R^n_+))\times \Psi_q(\eps(B_R\cap\R^n_+))}
       \frac{|\phi_{\eps,q}(x)-\phi_{\eps,q}(x')|^2}{|x-x'|^{n+2s}}\,d x\,d x'\\
 & \leq C_{R,s}\|\phi_{\eps,q}\|_\eps^2.
 \end{split}
\end{equation*}
These estimates, together with~\eqref{eq:article-correction-bounds}, 
give that
\begin{equation*}
 \sup_{q\in \Sigma}\|\phi_{\eps,q}(\Psi_q(\eps\,\cdot))\|_{H^s(B_R\cap\R^n_+)}
 \leq C_{R,s}\eps^s .
\end{equation*}

Thus, we obtain from this and~\eqref{eq:closing-uncorrected-profile} that
\begin{equation*}
\begin{split}&
 \lim_{\eps\searrow0}\sup_{q\in \Sigma}\|u_{\eps,q}(\Psi_q(\eps\,\cdot))-U_s\|_{H^s(B_R\cap\R^n_+)}\\
 &\quad\leq
 \lim_{\eps\searrow0}\sup_{q\in \Sigma}\left( \|Z_{\eps,q}(\Psi_q(\eps\,\cdot))-U_s\|_{H^s(B_R\cap\R^n_+)}
 +\|\phi_{\eps,q}(\Psi_q(\eps\,\cdot))\|_{H^s(B_R\cap\R^n_+)}\right)\\
 &\quad \le  C_{R,s} \lim_{\eps\searrow0}\eps^s=0,
\end{split}
\end{equation*}
which prove~\eqref{eq:closing-local-profile}.

Furthermore,
the set~$B_R\cap\R^n_+$ is a bounded and Lipschitz domain and~$p+1<2n/(n-2s)$.
Thus, we can employ~\cite[Theorems~5.4 and~6.7]{DNPV2012}, which give that, for every~$v\in H^s(B_R\cap\R^n_+)$,
\begin{equation*}
 \|v\|_{L^{p+1}(B_R\cap\R^n_+)}\leq C_{n,s,p,R}\|v\|_{H^s(B_R\cap\R^n_+)}.
\end{equation*} Using this with~$v:=u_{\eps,q}(\Psi_q(\eps\,\cdot))-U_s$
and~\eqref{eq:closing-local-profile}, we establish~\eqref{eq:closing-local-profile2}.
\end{proof}

\subsection{Proofs of the main theorems}

We can now complete the proofs of Theorems~\ref{thm:boundary-existence}
and~\ref{thm:curvature-selection}.

\begin{proof}[Proof of Theorem~\ref{thm:boundary-existence}]
Let~$f_\eps$ be the functions introduced in~\eqref{eq:article-reduced-function}.
By Corollary~\ref{cor:global-energy-bounds}, we know that~$f_\eps\in C^1(\partial\Omega)$, therefore there exists a minimizer~$q_\eps\in\partial\Omega$.
Corollary~\ref{cor:global-critical-point} thus produces a solution~$u_\eps:= Z_{\eps,q_\eps}+\phi_{\eps,q_\eps}$ of~\eqref{eq:article-weak}.
In lieu of Lemma~\ref{lem:closing-positivity}, we also know
that~$u_\eps>0$ almost everywhere in~$\R^n$.

Now, let~$\eps_j\searrow0$. 
By compactness, we have that, up to a subsequence, $q_{\eps_j}$ converges to~$q_0\in\partial\Omega$ as~$j\to+\infty$.
Thanks to~\eqref{eq:closing-mass} in Lemma~\ref{lem:closing-mass} and~\eqref{eq:closing-local-profile} and~\eqref{eq:closing-local-profile2} in Lemma~\ref{lem:closing-profile}, we see that~$u_{\eps_j}$ satisfies~\eqref{eq:article-concentration} and~\eqref{eq:article-mass},
as desired.
\end{proof}

\begin{proof}[Proof of Theorem~\ref{thm:curvature-selection}]
Let~$q_0\in\partial\Omega$ be a critical point of~$H$ and suppose, without loss of generality, that~$q_0=0$. Since~$a_s\ne0$, the point~$0$ is a strict local extremum of~$a_sH$.
Let
$$\sigma:=
\begin{cases}
1, &{\mbox{ if~$0$ is a strict local maximum of~$a_sH$,}}\\
-1, &{\mbox{ if~$0$ is a strict local minimum of~$a_sH$.}}
\end{cases} $$
In this way, $\widehat H:=\sigma a_sH$ has a strict local maximum at~$0$.

Let now~$r>0$ be sufficiently small such that~$\widehat H(q)<\widehat H(0)$ for all~$q\in (\overline{B_r}\cap\partial\Omega) \setminus\{0\}$.
We point out that
\begin{equation*}
\Delta:=\widehat H(0)-\max_{q\in\partial B_r\cap\partial\Omega}\widehat H(q)>0 .
\end{equation*}

Moreover, we define
\begin{equation}\label{eq:fc:selection-remainder}
 \rho_\eps(q):= \frac1{\eps}\Big(f_\eps(q)-\EE_{1,\R^n_+}(U_s)\Big)+a_sH(q)
\end{equation} and we use
Proposition~\ref{prop:fermi-energy} to say that
\begin{equation}\label{eq:fc:selection-remainder2}
\lim_{\eps\searrow0}\|\rho_\eps\|_{L^\infty(\partial\Omega)}=0.\end{equation}
Accordingly, 
we can choose $\eps$ small enough that $$2\|\rho_\eps\|_{L^\infty(\partial\Omega)}\leq\frac{\Delta}{2}.$$

Thus, for every $ q\in\partial B_r\cap\partial\Omega$, 
\begin{equation*}
  \begin{split}
& \sigma f_\eps(q)-\sigma f_\eps(0)
 =\eps \big(\widehat H(0)-\widehat H(q)\big)
             +\eps\sigma\big(\rho_\eps(q)-\rho_\eps(0)\big)\\
 &\qquad\geq\eps\Big(\Delta-2\|\rho_\eps\|_{L^\infty(\partial\Omega)}\Big)
       \geq\frac12\eps \Delta>0.
 \end{split}
\end{equation*}
Therefore, a minimizer $q_\eps$ of $\sigma f_\eps$ in~$\overline{B_r}\cap\partial\Omega$ lies in~$ B_r\cap\partial\Omega$. 

Also, by minimality, we have that~$\sigma f_\eps(q_\eps)\leq\sigma f_\eps(0)$.
Thus, we deduce from~\eqref{eq:fc:selection-remainder} that
\begin{equation}\label{eq:closing-selected-curvature}
 0\leq  \widehat H(0)-\widehat H(q_\eps) 
 \leq\sigma\big(\rho_\eps(0)-\rho_\eps(q_\eps)\big)
 \leq 2\|\rho_\eps\|_{L^\infty(\partial\Omega)} .
\end{equation}

We now claim that
\begin{equation}\label{QWEchfer7y3487869}
\lim_{\eps\searrow0}q_\eps=0.\end{equation}
For this, for any~$\eta>0$, we define
$$ B_r^{(\eta)}:= \{q\in \overline{B_r}\cap\partial\Omega :|q|\geq\eta\}$$
and we suppose, by contradiction, that~$q_\eps\in B_r^{(\eta)}$.

Now, by maximality,
$$\Delta_\eta:= \widehat H(0)-\max_{q\in B_r^{(\eta)}}\widehat H(q)>0$$
and, in light of~\eqref{eq:fc:selection-remainder2}, we can suppose that
$$2\|\rho_\eps\|_{L^\infty(\partial\Omega)}<\Delta_\eta.$$
As a result, using also~\eqref{eq:closing-selected-curvature}, we see that
\begin{equation*}
 \Delta_\eta
 \leq  \widehat H(0)-\widehat H(q_\eps)
 \leq 2\|\rho_\eps\|_{L^\infty(\partial\Omega)}<\Delta_\eta ,\end{equation*}
which gives the desired contradiction.

Hence, we have that~$|q_\eps|<\eta$ for every~$\eps$ sufficiently small.
By the arbitrariness of~$\eta$, we obtain~\eqref{QWEchfer7y3487869}.

Now, by Corollary~\ref{cor:global-critical-point},
we have that~$u_{\eps,q_\eps}$ are solutions of~\eqref{eq:article-weak}.
Lemma~\ref{lem:closing-positivity} gives that~$u_{\eps,q_\eps}>0$ almost everywhere in~$\R^n$. Thanks to~\eqref{eq:closing-mass} in Lemma~\ref{lem:closing-mass}
and~\eqref{eq:closing-local-profile} and~\eqref{eq:closing-local-profile2}
in Lemma~\ref{lem:closing-profile}, we have that~$u_{\eps,q_\eps}$
satisfy~\eqref{eq:article-concentration} and~\eqref{eq:article-mass}.

These considerations complete the proof of Theorem~\ref{thm:curvature-selection}.
\end{proof}

\section{On the assumption \texorpdfstring{\protect\eqref{ASSasnewzero}}{(\ref{ASSasnewzero})}}\label{app:positive-coefficient}

In this section, we discuss the assumption~\eqref{ASSasnewzero}
in Theorem~\ref{thm:curvature-selection}. In particular, we show that
this assumption is fulfilled when the fractional parameter~$s$ is sufficiently close to~$1$.


For this, we define
\begin{equation}\label{eq:geo:classical-normalization}
 \nu_1:= \inf_{{w\in H^1(\R^n_+)}\atop{ \|w\|_{L^{p+1}(\R^n_+)}=1}}
       \|w\|_{H^1(\R^n_+)}^2.
\end{equation}
Let~$w_1$ be a positive minimizer, radial in the variable~$x'$, see e.g.~\cite{MR695535}, and set~$U_1:= \nu_1^{1/(p-1)}w_1$. 
We also denote by~$V$ the even extension of~$U_1$, namely~$V(x',x_n):= U_1(x',|x_n|)$.

\begin{proposition}\label{prop:positive-coefficient}
Let
\begin{equation*}
 a_1:=\int_{\R^n_+}\partial_n V(x)\big(x'\cdot\nabla'V(x)\big)\,d x.
\end{equation*}
Then,
\begin{equation}\label{eq:geo:positive-coefficient}
 \lim_{s\nearrow1}a_s=a_1>0.
\end{equation}
In particular, there exists $s_*\in\left(\frac12,1\right)$
such that~$a_s>0$ for every~$s\in(s_*,1)$.
\end{proposition}

In order to prove Proposition~\ref{prop:positive-coefficient} 
we observe that
substituting the identity~$\Gamma(2-s)=s(1-s)|\Gamma(-s)|$ in the definition
of~$c_{n,s}$ in~\eqref{eq:article-fractional-laplacian2} gives
\begin{equation*}
 \frac{c_{n,s}}{1-s}
 =\frac{\displaystyle 4^s s\Gamma\left(\frac{n}{2}+s\right)}{\displaystyle\pi^{\frac{n}{2}}\Gamma(2-s)}.
\end{equation*}
Thus, using the identity
$$|\mathbb S^{n-1}|=\frac{2\pi^{\frac{n}2}}{\displaystyle \Gamma\left(\frac{n}2\right)},$$ we obtain
\begin{equation}\label{eq:fg:gamma-normalization-calculation}
 \lim_{s\nearrow1}\frac{c_{n,s}}{1-s}
 =\frac{ \displaystyle 4\Gamma\left(\frac{n}{2}+1\right)}{\displaystyle \pi^{\frac{n}{2}}}
 =\frac{4n}{|\mathbb S^{n-1}|}.
\end{equation}

We also collect here some uniform bounds as~$s\nearrow1$ for the ground state~$U_s$.

\begin{lemma}\label{lem:geo:near-one-input}
There exists $\sigma\in(0,1)$ such that
\begin{equation}\label{eq:geo:source-uniform-bounds}
 \sup_{\sigma<s<1}
 \Big(\nu_s+\|U_s\|_{s,\R^n_+}+\|U_s\|_{L^\infty(\R^n)}\Big)<+\infty.
\end{equation}
Moreover,
\begin{equation}\label{eq:geo:source-convergence}\begin{split}&
 \lim_{s\nearrow1}\nu_s=\nu_1>0\\ {\mbox{and}}\qquad&
 \lim_{s\nearrow1}\Big(\|U_s-U_1\|_{L^2(\R^n_+)}+
                         \|U_s-U_1\|_{L^{p+1}(\R^n_+)}\Big)=0.\end{split}
\end{equation}
Also,
\begin{equation}\label{eq:geo:profile-energy-identity}
 \|U_s\|_{s,\R^n_+}^2=\int_{\R^n_+} U_s^{p+1}\,d x
 =\nu_s^{\frac{p+1}{p-1}}.
\end{equation}
\end{lemma}

\begin{proof}
By \cite[Lemmata~4.2 and~4.3]{DMV2026}, there exists $\sigma\in(0,1)$ such that
\begin{equation*}
 \sup_{\sigma<s<1}\big(\nu_s+\|w_s\|_{L^\infty(\R^n_+)}\big)<+\infty .
\end{equation*} As a matter of fact,
exploiting Lemma~\ref{lem:canonical-completion}, we obtain
\begin{equation*}
 \sup_{\sigma<s<1}\big(\nu_s+\|w_s\|_{L^\infty(\R^n)}\big)<+\infty .
\end{equation*}
As a result, since~$U_s=\nu_s^{\frac{1}{p-1}}w_s$,
we have that~$\|U_s\|_{L^\infty(\R^n)}\le C$, for some~$C>0$
independent of~$s$.

Thanks to~\cite[Lemma~5.2, equations~(5.2)--(5.3)]{DMV2026}, we also know that~$w_s$ converges to~$w_1$ in~$L^2(\R^n_+)\cap L^{p+1}(\R^n_+)$ and
$$\lim_{s\nearrow1}\nu_s=\nu_1.$$
Exploiting these convergences, we 
conclude that, for each~$q\in\{2,p+1\}$,
\begin{equation*}
  \begin{split}\lim_{s\nearrow1}
& \|U_s-U_1\|_{L^q(\R^n_+)}
\le \lim_{s\nearrow1}\nu_s^{\frac{1}{p-1}}\|w_s-w_1\|_{L^q(\R^n_+)}
+|\nu_s^{\frac{1}{p-1}}-\nu_1^{\frac{1}{p-1}}|\|w_1\|_{L^q(\R^n_+)}=0.
 \end{split}
\end{equation*}
This establishes the limits in~\eqref{eq:geo:source-convergence}.

Now, using~\cite[Corollary~2.4 and Remark~2.6]{FKNOTES}, we see that,
for every~$w\in H^1(\R^n_+)$,
\begin{equation*}
 \|w\|_{L^{p+1}(\R^n_+)}\leq C\|w\|_{H^1(\R^n_+)}.
\end{equation*}
The definition in~\eqref{eq:geo:classical-normalization} therefore gives that~$\nu_1\geq C^{-2}>0$, thus completing the proof of~\eqref{eq:geo:source-convergence}.

Furthermore,
using the equation in~\eqref{eq:article-profile-equation} with~$\varphi:=U_s$,
we have that
$$\|U_s\|_{s,\R^n_+}^2=\int_{\R^n_+} U_s^{p+1}\,d x
=\nu_s^{\frac{p+1}{p-1}}\int_{\R^n_+} w_s^{p+1}\,d x
 =\nu_s^{\frac{p+1}{p-1}}.$$
This completes the proof of~\eqref{eq:geo:source-uniform-bounds}
and~\eqref{eq:geo:profile-energy-identity}.
\end{proof}

We now recall the following by now classical result.

\begin{lemma}\label{lem:classical-profile-decay}
We have that~$V$ is radial about the origin
and solves~$-\Delta V+V=V^p$ in~$\R^n$.

There also exist constants $a$, $C>0$, depending only on~$n$ and~$p$, such that, for every~$x\in\R^n$,
\begin{equation}\label{eq:geo:classical-decay}
 |V(x)|+|\nabla V(x)|+|D^2V(x)|\leq Ce^{-a|x|}.
\end{equation}
\end{lemma}

Lemma~\ref{lem:classical-profile-decay} follows by collecting the results in~\cite[Remark~5.1]{DMV2026},
\cite[Theorem~1.2, with~$q:=p+1$]{FKNOTES},
and~\cite[Theorem~1(iv), p.~317, and Lemma~2 in
\S 4.2, p.~329]{MR695535}.

As a consequence, for any~$R>0$, we set
\begin{equation}\label{eq:geo:normalized-pair-measure}
 \mathcal A_R:= \{(x,y)\in Q_{\R^n_+}:1+|x|+|y|>R\}
\end{equation} and we have the following uniform bound:

\begin{lemma}\label{lem:geo:fixed-tails}
For every~$\sigma\in\left(\frac12,1\right)$,
there exists~$C>0$, depending only on~$n$, $p$, and~$\sigma$, 
such that, for every~$R\geq8$,
\begin{equation*}
 \sup_{\sigma<s<1}\frac{c_{n,s}}2\iint_{\mathcal A_R}(1+|x|+|y|)\frac{(V(x)-V(y))^2}{|x-y|^{n+2s}}\,d x\,d y
 \leq C\left(e^{-\frac{aR}{C}}+R^{1-2\sigma}\right).
\end{equation*}
\end{lemma}

\begin{proof}
Let $s\in(\sigma,1)$. For every~$h\in B_1$ and~~$t\in[0,1]$, we have that~$|x+th|\geq |x|-1$, therefore, in light of~\eqref{eq:geo:classical-decay},
\begin{equation*}
| V(x+h)-V(x)|^2=\left|\int_0^1\nabla V(x+th)\cdot h\,d t\right|^2
\leq C|h|^2e^{-\frac{a|x|}{C}}.
\end{equation*}
If~$h\in B_1$ we also have that~$1+|x|+|x+h|\leq2+2|x|$. Consequently, if~$(x,x+h)\in\mathcal A_R$ and~$R\geq8$, then~$|x|>R/4$.
Recalling also~\eqref{eq:fg:gamma-normalization-calculation},
it follows that
\begin{equation}\label{eq:fg:fixed-tail-near-calculation}
  \begin{split}
 &\frac{c_{n,s}}2\iint_{{(x,x+h)\in\mathcal A_R}\atop{h\in B_1 }}
       (1+|x|+|x+h|)\frac{|V(x+h)-V(x)|^2}{|h|^{n+2s}}\,d h\,d x\\
  &\quad\leq C c_{n,s}\iint_{{ x\in\R^n\setminus B_{R/4}   }\atop{h\in B_1 }}
       (1+|x| )e^{-\frac{a|x|}{C}}\frac{dh}{|h|^{n+2s-2}}\,d x      
      \\ 
 &\quad\leq C\frac{c_{n,s}}{2-2s}e^{-\frac{aR}{C}}
 \leq Ce^{-\frac{aR}{C}}.
 \end{split}
\end{equation}

If instead~$h\in\R^n\setminus B_1$,
\begin{equation}\label{eq:fg:fixed-tail-far-reduction}
 \begin{split}
 &\frac{c_{n,s}}2\iint_{{(x,x+h)\in\mathcal A_R}\atop{h\in\R^n\setminus B_1 }}(1+|x|+|x+h|)
       \frac{|V(x+h)-V(x)|^2}{|h|^{n+2s}}\,d h\,d x\\
 &\quad\le
c_{n,s}\iint_{{(x,x+h)\in\mathcal A_R}\atop{h\in\R^n\setminus B_1 }}(1+2|x|+|h|)
       \frac{|V(x)|^2}{|h|^{n+2s}}\,d h\,d x
  .
\end{split}
\end{equation}
We observe that
$$
 \int_{h\in\R^n\setminus B_1}\frac{1+2|x|+|h|}{|h|^{n+2s}}\,d h
=|\mathbb S^{n-1}|\left(\frac{1+2|x|}{2s}+\frac1{2s-1}\right)
 \leq C(1+|x|)$$ and
\begin{eqnarray*}
\int_{h\in\R^n\setminus B_{R/2}}\frac{1+2|x|+|h|}{|h|^{n+2s}}\,d h
& =&|\mathbb S^{n-1}|\left(\frac{(1+2|x|)\left(\frac{R}{2}\right)^{-2s}}{2s}
                    +\frac{\left(\frac{R}{2}\right)^{1-2s}}{2s-1}\right)\\
 &\leq& C\Big((1+|x|) R^{-2s}+R^{1-2s}\Big).
\end{eqnarray*}
Also, if $|x|\leq R/8$ and $1+|x|+|x+h|>R\geq8$, then~$|h|>R/2$.
Accordingly, we obtain from~\eqref{eq:geo:classical-decay} and~\eqref{eq:fg:fixed-tail-far-reduction} that
\begin{equation*}
  \begin{split}
 &\frac{c_{n,s}}2\iint_{{(x,x+h)\in\mathcal A_R}\atop{h\in\R^n\setminus B_1 }}(1+|x|+|x+h|)
       \frac{|V(x+h)-V(x)|^2}{|h|^{n+2s}}\,d h\,d x\\
 &\quad\leq Cc_{n,s}\left(\int_{x\in \R^n\setminus B_{R/8}}
 (1+|x|) |V(x)|^2\,d x
       +\int_{x\in B_{{R}/{8}}}|V(x)|^2
                   \Big((1+|x|) R^{-2s}+R^{1-2s}\Big)\,d x\right)\\
 &\quad\leq C\Big(e^{-\frac{aR}{C}}+R^{1-2\sigma}\Big).
 \end{split}
\end{equation*}
From this and~\eqref{eq:fg:fixed-tail-near-calculation},
we obtain the desired bound.
\end{proof}

We next obtain the corresponding bounds for~$U_s$, provided that~$s$ is sufficiently close to~$1$.

\begin{lemma}\label{lem:geo:normalized-tails}
There exist~$\sigma\in\left(\frac12,1\right)$ and~$R_0$, $C>0$ such that, for
every~$s\in(\sigma,1)$ and~$R\geq R_0$,
\begin{equation}\label{eq:geo:uniform-pair-tails}
 \frac{c_{n,s}}2\iint_{\mathcal A_R}\frac{(U_s(x)-U_s(y))^2}{|x-y|^{n+2s}}\,d x\,d y\leq CR^{-2s}
\end{equation}
and
\begin{equation}\label{eq:geo:uniform-weighted-pair-tail}
 \frac{c_{n,s}}2\iint_{\mathcal A_R}(1+|x|+|y|)\frac{(U_s(x)-U_s(y))^2}{|x-y|^{n+2s}}\,d x\,d y\leq CR^{1-2\sigma}.
\end{equation}
\end{lemma}

\begin{proof}
Let~$t\in(1/2,1)$ be such that~$p+1<2_t^*$ and let~$\sigma\in(t,1)$
be such that
Lemma~\ref{lem:geo:near-one-input} holds true.
Let~$s\in(\sigma,1)$. 

Let $Eg$ denote the even
reflection of $g$ across~$\{x_n=0\}$. By \eqref{eq:fa:reflection-bound},
\begin{equation*}
 \|Eg\|_{L^2(\R^n)}^2=2\|g\|_{L^2(\R^n_+)}^2
 \qquad{\mbox{and}}\qquad
 [Eg]_{s,\R^n}^2\leq4[g]_{s,\R^n_+}^2.
\end{equation*}
Also, by~\eqref{cdefseminotutjhfhakj876} and~\cite[Proposition~3.4]{DNPV2012}, for every~$h\in H^s(\R^n)$ we can write
\begin{equation}\label{eq:geo:normalized-fourier}
 [h]_{s,\R^n}^2=\int_{\R^n}|\xi|^{2s}|\widehat h(\xi)|^2\,d\xi.
\end{equation}
Accordingly, since~$t<s$,
\begin{equation*}
 \int_{\R^n}(1+|\xi|^{2t})|\widehat{Eg}(\xi)|^2\,d\xi
 \leq2\|Eg\|_{L^2(\R^n)}^2+[Eg]_{s,\R^n}^2
 \leq4\|g\|_{s,\R^n_+}^2.
\end{equation*}
Therefore, using the Sobolev embedding with exponent~$t$ (see e.g.~\cite[Theorem~6.5]{DNPV2012})
and interpolation, we obtain that
\begin{equation}\label{eq:geo:uniform-sobolev}
 \|g\|_{L^{p+1}(\R^n_+)}^2\leq S\|g\|_{s,\R^n_+}^2,
\end{equation} for some~$S>0$ depending only on~$n$, $p$, and~$t$.

We also observe that the beta function $B(1/2,2s+1/2)$ is continuous for~$s\in[\sigma,1]$. Hence,
\begin{equation*}
 C_\sigma:=\sup_{\sigma<s<1} 2s B\!\left(\frac{1}{2},2s+\frac{1}{2}\right)<+\infty .
\end{equation*} Thus, employing
Lemma~\ref{lem:halfspace-L2}, we get that, for every~$s\in(\sigma,1)$,
\begin{equation*}
 \|U_s\|_{L^2(\R^n)}^2
 =\|U_s\|_{L^2(\R^n_+)}^2+\|U_s\|_{L^2((\R^n_+)^c)}^2
 \leq (1+C_\sigma^2)\|U_s\|_{L^2(\R^n_+)}^2.
\end{equation*}
Combining this inequality with \eqref{eq:geo:source-uniform-bounds}, we see that
\begin{equation}\label{eq:geo:uniform-full-L2}
 \sup_{\sigma<s<1}\|U_s\|_{L^2(\R^n)}<+\infty.
\end{equation}

Also,
\begin{equation}\label{eq:fg:potential-tail-choice}
 \|U_s^{p-1}\|_{L^{\frac{p+1}{p-1}}(\R^n_+\setminus B_R)}
\leq\Big(\|U_s-U_1\|_{L^{p+1}(\R^n_+)}
       +\|U_1\|_{L^{p+1}(\R^n_+\setminus B_R)}\Big)^{p-1}.
\end{equation}
We set $d:= (2S)^{-1/(p-1)}/2$.
Since $U_1\in L^{p+1}(\R^n_+)$, there exists~$R_0\geq1$ such that
$$\|U_1\|_{L^{p+1}(\R^n_+\setminus B_{R_0})}\leq d.$$ 
Moreover, thanks to~\eqref{eq:geo:source-convergence},
possibly taking~$\sigma$ closer to~$1$, we can suppose that, for every~$s\in(\sigma,1)$,
$$\|U_s-U_1\|_{L^{p+1}(\R^n_+)}\leq d.$$ 
Combining these observations with~\eqref{eq:fg:potential-tail-choice},
we infer that,
for all~$R\geq R_0$ and all~$s\in(\sigma,1)$,
\begin{equation}\label{eq:geo:absorption-tail}
 S\|U_s^{p-1}\|_{L^{\frac{p+1}{p-1}}(\R^n_+\setminus B_R)}
 \leq S(2d)^{p-1}=\frac12.
\end{equation}

Let now~$\eta_R\in C^\infty(\R^n,[0,1])$ be such that~$\eta_R=0$ in~$B_R$ and~$\eta_R=1$ in~$\R^n\setminus B_{2R}$, with~$\|\nabla\eta_R\|_{L^\infty(\R^n)}\leq C/R$.
In this setting, for $|x-y|<R$, 
\begin{equation*}
 |\eta_R(x)-\eta_R(y)|
 \leq\|\nabla\eta_R\|_{L^\infty(\R^n)}|x-y|\leq C\frac{|x-y|}{R} .
\end{equation*}
As a consequence, recalling the notation in~\eqref{eq:multiplier-constant},
\begin{equation}\label{eq:geo:normalized-commutator}
  \begin{split}& c_{n,s}\Lambda_s(\eta_R)\\
&=
 c_{n,s}\sup_{y\in\R^n}\int_{\R^n}\frac{|\eta_R(x)-\eta_R(y)|^2}{|x-y|^{n+2s}}\,d x
 \leq Cc_{n,s}\left(R^{-2}\int_0^R r^{1-2s}\,d r
                          +\int_R^\infty r^{-1-2s}\,d r\right)\\
 &=Cc_{n,s}\left(\frac1{2-2s}+\frac1{2s}\right)R^{-2s}
 \leq CR^{-2s}.
 \end{split}
\end{equation}
Thus, recalling~\eqref{eq:geo:uniform-full-L2},
\begin{equation}\label{eq:fg:IMS-commutator-calculation}
 \begin{split}
 &\frac{c_{n,s}}2\iint_{Q_{\R^n_+}}
   \frac{|U_s(x)U_s(y)|\,|\eta_R(x)-\eta_R(y)|^2}{|x-y|^{n+2s}}\,d x\,d y\\
 &\quad\leq\frac{c_{n,s}}2\int_{\R^n}U^2_s(y)
       \left(\int_{\R^n}\frac{|\eta_R(x)-\eta_R(y)|^2}{|x-y|^{n+2s}}\,d x\right)d y\\
 &\quad\leq\frac{c_{n,s}}2\Lambda_s(\eta_R)\|U_s\|_{L^2(\R^n)}^2
       \leq CR^{-2s}.
 \end{split}
\end{equation}

Now, by~\eqref{eq:geo:uniform-full-L2} and Lemma~\ref{lem:bounded-multiplier}, we have that~$\eta_R^2U_s$ belongs to~$\XX_s(\R^n_+)$.
Thus we can use~$\varphi:=\eta_R^2U_s$ as a test function in~\eqref{eq:article-profile-equation}, obtaining that
\begin{equation*}
 \begin{split}
 &\int_{\R^n_+}\eta_R^2U_s^{p+1}\,d x
 =(U_s,\eta_R^2U_s)_{s,\R^n_+}
.
 \end{split}
\end{equation*}
Thus, using the identity
\begin{equation*}
 \begin{split}
& (\eta_R(x)U_s(x)-\eta_R(y)U_s(y))^2
\\ &\quad=(U_s(x)-U_s(y))(\eta_R(x)^2U_s(x)-\eta_R(y)^2U_s(y))+U_s(x)U_s(y)(\eta_R(x)-\eta_R(y))^2 ,
 \end{split}
\end{equation*}
we find that
\begin{equation}\label{eq:geo:normalized-IMS}
 \begin{split}
 \|\eta_RU_s\|_{s,\R^n_+}^2
 &=(U_s,\eta_R^2U_s)_{s,\R^n_+}
  +\frac{c_{n,s}}2\iint_{Q_{\R^n_+}}
    \frac{U_s(x)U_s(y)(\eta_R(x)-\eta_R(y))^2}{|x-y|^{n+2s}}\,d x\,d y
   \\
 &=\int_{\R^n_+} U_s^{p-1}(\eta_RU_s)^2\,d x
  +\frac{c_{n,s}}2\iint_{Q_{\R^n_+}}
    \frac{U_s(x)U_s(y)(\eta_R(x)-\eta_R(y))^2}{|x-y|^{n+2s}}\,d x\,d y\\
 &\leq\int_{\R^n_+} U_s^{p-1}(\eta_RU_s)^2\,d x+CR^{-2s},
 \end{split}
\end{equation} where~\eqref{eq:fg:IMS-commutator-calculation} has been used in the last line.

Also, since $\eta_R=0$ in~$B_R$, by using
H\"older's inequality with exponents~$\frac{p+1}{p-1}$ and~$\frac{p+1}{2}$, \eqref{eq:geo:uniform-sobolev} and~\eqref{eq:geo:absorption-tail},
\begin{equation*}
 \begin{split}&
 \int_{\R^n_+} U_s^{p-1}(\eta_RU_s)^2\,d x
 \leq \|U_s^{p-1}\|_{L^{\frac{p+1}{p-1}}(\R^n_+\setminus B_R)}
       \|\eta_RU_s\|_{L^{p+1}(\R^n_+)}^2\\
 &\qquad\leq S\|U_s^{p-1}\|_{L^{\frac{p+1}{p-1}}(\R^n_+\setminus B_R)}
       \|\eta_RU_s\|_{s,\R^n_+}^2
 \leq \frac12\|\eta_RU_s\|_{s,\R^n_+}^2.
 \end{split}
\end{equation*}
Inserting this into~\eqref{eq:geo:normalized-IMS}, we obtain
$$
\|\eta_RU_s\|_{s,\R^n_+}^2\leq 2CR^{-2s}.
$$
As a result,
by~\eqref{eq:article-tail-transfer} in Lemma~\ref{lem:pair-moments},
used here
with~$f=U_s$, \eqref{eq:geo:uniform-full-L2} and~\eqref{eq:geo:normalized-commutator}, we get
\begin{equation}\label{eq:fg:normalized-pair-transfer}
 \begin{split}
 &\frac{c_{n,s}}2\iint_{Q_{\R^n_+}\setminus(B_{2R}\times B_{2R})}
       \frac{(U_s(x)-U_s(y))^2}{|x-y|^{n+2s}}\,d x\,d y\\
 &\qquad\leq 4\|\eta_RU_s\|_{s,\R^n_+}^2+
       4c_{n,s}\Lambda_s(\eta_R)\|U_s\|_{L^2(\R^n)}^2\leq CR^{-2s}.
 \end{split}
\end{equation}

Now, given~$R\geq4R_0+1$, we set~$\rho:=(R-1)/4$ and we notice that~$\rho\ge R_0$. Also, we observe that if~$(x,y)\in\mathcal A_R$ then~$2\max\{|x|,|y|\}\geq |x|+|y|>R-1=4\rho$,
hence~$\mathcal A_R\subset Q_{\R^n_+}\setminus(B_{2\rho}\times B_{2\rho})$. Thus,
using~\eqref{eq:fg:normalized-pair-transfer} with~$R:=\rho$, we infer that
\begin{equation*}\begin{split} &
\frac{c_{n,s}}2\iint_{\mathcal A_R}
       \frac{(U_s(x)-U_s(y))^2}{|x-y|^{n+2s}}\,d x\,d y
       \le \frac{c_{n,s}}2\iint_{Q_{\R^n_+}\setminus({B_{2\rho}\times B_{2\rho}})}
       \frac{(U_s(x)-U_s(y))^2}{|x-y|^{n+2s}}\,d x\,d y\\&\qquad\qquad
       \leq C\rho^{-2s}
 =C\left(\frac{4R}{R-1}\right)^{2s}R^{-2s}\leq C'R^{-2s},\end{split}
\end{equation*}
where~$C'>0$ is independent of~$R$ and~$s$.
This proves~\eqref{eq:geo:uniform-pair-tails}.

Furthermore, for any~$(x,y)\in\mathcal A_R$ we can write
\begin{equation*}
 1+|x|+|y|=R+\int_R^{+\infty}\ind_{\mathcal A_t}(x,y)\,d t .
\end{equation*}
Therefore, making use of~\eqref{eq:geo:uniform-pair-tails},
\begin{eqnarray*}
& &\frac{c_{n,s}}2\iint_{\mathcal A_R}(1+|x|+|y|)
   \frac{(U_s(x)-U_s(y))^2}{|x-y|^{n+2s}}\,d x\,d y\\
   &&=
   \frac{c_{n,s}}2\iint_{\mathcal A_R}\left(R+\int_R^{+\infty}\ind_{\mathcal A_t}(x,y)\,d t\right)
   \frac{(U_s(x)-U_s(y))^2}{|x-y|^{n+2s}}\,d x\,d y\\
 && =\frac{c_{n,s}R}2\iint_{\mathcal A_R}
   \frac{(U_s(x)-U_s(y))^2}{|x-y|^{n+2s}}\,d x\,d y
 +\int_R^{+\infty}\left( \frac{c_{n,s}}2\iint_{\mathcal A_t}
   \frac{(U_s(x)-U_s(y))^2}{|x-y|^{n+2s}}\,d x\,d y\right)
\,d t\\
 && \leq C\left(R^{1-2s}+\int_R^{+\infty}\frac{dt}{t^{2s}}\right)
 = C\left(1+\frac1{2s-1}\right)R^{1-2s}
 \leq C\left(1+\frac1{2\sigma-1}\right)R^{1-2\sigma},
 \end{eqnarray*}
which establishes~\eqref{eq:geo:uniform-weighted-pair-tail}.
\end{proof}

To simplify the notation, we set
\begin{equation}\label{eq:geo:shape-comparison-form}\begin{split}
&A(x,y):= \frac{(x_n-y_n)(|x'|^2-|y'|^2)}{|x-y|^2}\\{\mbox{and }}\qquad &
 B_s(f):= \frac{c_{n,s}(n+2s)}8
 \iint_{Q_{\R^n_+}}\frac{(f(x)-f(y))^2}{|x-y|^{n+2s}}A(x,y)\,d x\,d y.
 \end{split}
\end{equation}
we observe that~$a_s=B_s(U_s)$ and
\begin{equation}\label{aggAGGfyuwtgfejw09876543}
|A(x,y)|\leq |x|+|y|.\end{equation}

\begin{lemma}\label{lem:geo:fixed-profile-limits} We have that
\begin{equation}\label{eq:geo:fixed-profile-limits}
 \lim_{s\nearrow1}\|V\|_{s,\R^n_+}^2=\int_{\R^n_+}(|\nabla V|^2+V^2)\,d x
\end{equation}
and
\begin{equation}\label{eq:geo:fixed-shape-limit}
 \lim_{s\nearrow1}B_s(V)=\int_{\R^n_+}\partial_n V(x)(x'\cdot\nabla'V(x))\,d x.
\end{equation}
\end{lemma}

\begin{proof}
The limit in~\eqref{eq:geo:fixed-profile-limits} follows e.g. from~\cite[Theorem~1]{MR4093822}
and~\cite[Corollary~4.2(i)]{DNPV2012}.

Now we observe that, thanks to~\eqref{eq:geo:classical-decay}
and~\eqref{aggAGGfyuwtgfejw09876543},
\begin{equation*}
 \begin{split}
 &c_{n,s}\iint_{\{|x-y|\geq1\}}
       \frac{(V(x)-V(y))^2|A(x,y)|}{|x-y|^{n+2s}}\,d x\,d y\\
 &\quad\leq 2      
       c_{n,s}\iint_{\{|x-y|\geq1\}}
       \frac{|V(x)|^2(|x|+|y|)}{|x-y|^{n+2s}}\,d x\,d y\\
 &\quad\leq Cc_{n,s}\int_{\R^n}\left(|V(x)|^2
       \int_{\R^n\setminus B_1}\frac{2|x|+|h|}{|h|^{n+2s}}\,d h\right)\,d x\\
 &\quad=Cc_{n,s}|\mathbb S^{n-1}|\int_{\R^n}|V(x)|^2
       \left(\frac{2|x|}{2s}+\frac1{2s-1}\right)\,d x\\&\quad
 \leq Cc_{n,s}.
 \end{split}
\end{equation*}
As a result,
\begin{equation}\label{eq:geo:fixed-large-pairs}
\lim_{s\nearrow1}c_{n,s}\iint_{\{|x-y|\geq1\}}
       \frac{(V(x)-V(y))^2 A(x,y)}{|x-y|^{n+2s}}\,d x\,d y=0.\end{equation}

Moreover, by Taylor's formula, if~$\rho\in(0,1)$ and~$\theta\in\mathbb S^{n-1}$,
\begin{equation}\label{eq:geo:fixed-taylor-identity}
 V(x+\rho\theta)-V(x)
=\rho\nabla V(x)\cdot\theta
 +\rho^2\int_0^1(1-t)\theta\cdot
           D^2V(x+t\rho\theta)\theta\,d t\end{equation}
           and
           \begin{equation}\label{eq:geo:fixed-A-identity}
 A(x,x+\rho\theta)=
  \frac{\rho\theta_n (|x'+\rho\theta'|^2-|x'|^2)}{\rho^2}
 =
 2\theta_n(x'\cdot\theta')
                       +\rho\theta_n|\theta'|^2.
\end{equation}
Therefore,
recalling also~\eqref{eq:geo:classical-decay},
\begin{equation}\label{eq:geo:fixed-crossing-pairs}
 \begin{split}
 &c_{n,s}\iint_{{\R^n_+\times (\R^n_+)^c}\atop{\{|x-y|<1\}}}
 \frac{(V(x)-V(y))^2|A(x,y)|}{|x-y|^{n+2s}}\,d x\,d y\\
 &\quad\leq Cc_{n,s}\int_0^1\rho^{1-2s}
       \int_0^\rho\int_{\R^{n-1}}
       (1+|x'|)e^{-a|x'|}\,d x'\,d x_n\,d\rho
 \leq\frac{Cc_{n,s}}{3-2s}.
 \end{split}
\end{equation}
This entails that
\begin{equation*}
\lim_{s\nearrow1}c_{n,s}\iint_{{\R^n_+\times (\R^n_+)^c}\atop{\{|x-y|<1\}}}
       \frac{(V(x)-V(y))^2 A(x,y)}{|x-y|^{n+2s}}\,d x\,d y=0.\end{equation*}
       This and~\eqref{eq:geo:fixed-large-pairs} give that
\begin{equation}\label{QAZe326rgfekwi87i}
 \lim_{s\nearrow1}
B_s(V)= \lim_{s\nearrow1} \frac{c_{n,s}(n+2s)}8
 \iint_{{\R^n_+\times \R^n_+}\atop{\{|x-y|<1\}}}\frac{(V(x)-V(y))^2}{|x-y|^{n+2s}}A(x,y)\,d x\,d y.
\end{equation}
 

Now, for any~$\rho\in(0,1)$ and~$\theta\in\mathbb S^{n-1}$,
using~\eqref{eq:geo:classical-decay} and~\eqref{eq:geo:fixed-taylor-identity} we get
\begin{equation*}
 \left|\frac{V(x+\rho\theta)-V(x)}\rho-\nabla V(x)\cdot\theta\right|
\leq\rho\int_0^1(1-t)|D^2V(x+t\rho\theta)|\,d t
 \leq C\rho e^{-a|x|},
\end{equation*} therefore
\begin{equation*}
\left|\left(\frac{V(x+\rho\theta)-V(x)}\rho\right)^2
             -(\nabla V(x)\cdot\theta)^2\right| \leq C\rho e^{-2a|x|}.
\end{equation*}
Thus, recalling
also~\eqref{eq:geo:classical-decay} and~\eqref{eq:geo:fixed-A-identity},
we find that
\begin{equation*}
 \begin{split}
 &\left|\left(\frac{V(x+\rho\theta)-V(x)}\rho\right)^2 A(x,x+\rho\theta)
             -2\theta_n(x'\cdot\theta')(\nabla V(x)\cdot\theta)^2\right|\\
 &\quad\leq |A(x,x+\rho\theta)|
       \left|\left(\frac{V(x+\rho\theta)-V(x)}\rho\right)^2
                     -(\nabla V(x)\cdot\theta)^2\right|\\
 &\qquad\quad
       +|\nabla V(x)\cdot\theta|^2
        |A(x,x+\rho\theta)-2\theta_n(x'\cdot\theta')|\\
 &\quad\leq C(2|x|+1)\rho e^{-2a|x|}
                 +C\rho e^{-2a|x|}
 \leq C\rho(1+|x|)e^{-2a|x|}.
 \end{split}
\end{equation*}

As a consequence,
\begin{equation*}
 \begin{split}
 &\Bigg| \frac{c_{n,s}(n+2s)}8
 \int_{\R^n_+}\int_{\mathbb S^{n-1}}\int_0^1\rho^{1-2s}
 \Bigg[ \left(\frac{V(x+\rho\theta)-V(x)}\rho\right)^2 A(x,x+\rho\theta)\\
 &\qquad\qquad\qquad\qquad \qquad\qquad\qquad
        -2\theta_n(x'\cdot\theta')(\nabla V(x)\cdot\theta)^2\Bigg]
        \,d\rho\,d\theta\,d x\Bigg|\\
 &\quad\leq Cc_{n,s}\int_{\R^n_+}(1+|x|)e^{-2a|x|}\,d x
                    \int_0^1\rho^{2-2s}\,d\rho
 \leq\frac{Cc_{n,s}}{3-2s}.
 \end{split}
\end{equation*}
This and~\eqref{eq:fg:gamma-normalization-calculation}
give that
\begin{equation*}
\begin{split}&\lim_{s\nearrow1} \frac{c_{n,s}(n+2s)}8
 \int_{\R^n_+}\int_{\mathbb S^{n-1}}\int_0^1\rho^{1-2s}
\left(\frac{V(x+\rho\theta)-V(x)}\rho\right)^2{A(x,x+\rho\theta)}\,d\rho\,d\theta\,d x\\
&\qquad=\lim_{s\nearrow1} \frac{c_{n,s}(n+2s)}8
 \int_{\R^n_+}\int_{\mathbb S^{n-1}}\int_0^1\rho^{1-2s}
 2\theta_n(x'\cdot\theta')(\nabla V(x)\cdot\theta)^2
        \,d\rho\,d\theta\,d x\\&\qquad =
        \frac{n(n+2)}{4|\mathbb S^{n-1}|}
   \int_{\R^n_+}\int_{\mathbb S^{n-1}}
   2\theta_n(x'\cdot\theta')(\nabla V(x)\cdot\theta)^2\,d\theta\,d x.
        \end{split}
\end{equation*}
From this and~\eqref{QAZe326rgfekwi87i} we thus conclude that
\begin{equation}\label{QAZe326rgfekwi87i2}
 \lim_{s\nearrow1}B_s(V)=
\frac{n(n+2)}{4|\mathbb S^{n-1}|}
   \int_{\R^n_+}\int_{\mathbb S^{n-1}}
   2\theta_n(x'\cdot\theta')(\nabla V(x)\cdot\theta)^2\,d\theta\,d x.\end{equation}

Now, using \eqref{eq:geo:angular-fourth}, we see that,
for each~$g=(g_1,\dots,g_n)\in\R^n$,
\begin{equation*}
  \begin{split}
 &\int_{\mathbb S^{n-1}}2\theta_n(x'\cdot\theta')(g\cdot\theta)^2\,d\theta\\
 &\quad=2\sum_{a=1}^{n-1}\sum_{i,j= 1}^n x_ag_ig_j
          \int_{\mathbb S^{n-1}}\theta_n\theta_a\theta_i\theta_j\,d\theta\\
 &\quad=\frac{2|\mathbb S^{n-1}|}{n(n+2)}
 \sum_{a=1}^{n-1}\sum_{i,j= 1}^n x_ag_ig_j
      (\delta_{na}\delta_{ij}+\delta_{ni}\delta_{aj}
                                  +\delta_{nj}\delta_{ai})\\
 &\quad=\frac{4|\mathbb S^{n-1}|}{n(n+2)}\sum_{a=1}^{n-1} x_ag_ng_a.
 \end{split}
\end{equation*}
Therefore, using this with~$g:=\nabla V(x)$,
\begin{eqnarray*}
&&\int_{\R^n_+}\partial_n V(x)(x'\cdot\nabla'V(x))\,d x
=\int_{\R^n_+}\sum_{a=1}^{n-1}x_a\partial_n V(x)\partial_a V(x)\,d x\\
&&\qquad=\frac{n(n+2)}{4|\mathbb S^{n-1}|}
\int_{\R^n_+}\int_{\mathbb S^{n-1}}
2\theta_n(x'\cdot\theta')(\nabla V(x)\cdot\theta)^2\,d\theta\,d x .
\end{eqnarray*}
This and~\eqref{QAZe326rgfekwi87i2} entail the desired limit in~\eqref{eq:geo:fixed-shape-limit}.
\end{proof}

With these preliminary estimates and limits, we can now prove the following convergence:

\begin{lemma}\label{lem:geo:strong-energy} We have that
$$
 \lim_{s\nearrow1}\|U_s-V\|_{s,\R^n_+}=0.
$$
\end{lemma}

\begin{proof}
Since~$V\in H^1(\R^n)$, using~\eqref{eq:geo:normalized-fourier} we see that
\begin{equation}\label{eq:fg:classical-profile-admissibility}
  \begin{split}&
 \frac{c_{n,s}}2\iint_{Q_{\R^n_+}}\frac{(V(x)-V(y))^2}{|x-y|^{n+2s}}\,d x\,d y
 \leq[V]_{s,\R^n}^2
 =\int_{\R^n}|\xi|^{2s}|\widehat V(\xi)|^2\,d\xi\\
 &\qquad\leq\int_{\R^n}(1+|\xi|^2)|\widehat V(\xi)|^2\,d\xi
 =\|V\|_{H^1(\R^n)}^2.
 \end{split}
\end{equation}
Hence $V\in\XX_s(\R^n_+)$ and therefore it can be used
as a test function in~\eqref{eq:article-profile-equation}, obtaining that
$$(U_s,V)_{s,\R^n_+}=\int_{\R^n_+ }U_s^pV\,d x.$$

Now, by H\"older's inequality and~\eqref{eq:geo:source-convergence}, we find that
\begin{equation*}\lim_{s\nearrow1}
 \|U_s^p-V^p\|_{L^{\frac{p+1}{p}}(\R^n_+)}
\leq 
 \lim_{s\nearrow1}
 p\big(\|U_s\|_{L^{p+1}(\R^n_+)}+\|V\|_{L^{p+1}(\R^n_+)}\big)^{p-1}
             \|U_s-V\|_{L^{p+1}(\R^n_+)}=0.
\end{equation*}
Consequently,
\begin{equation*}\lim_{s\nearrow1}
 \left|(U_s,V)_{s,\R^n_+}-\int_{\R^n_+} V^{p+1}\,d x\right|
 \leq \lim_{s\nearrow1}\|U_s^p-V^p\|_{L^{\frac{p+1}{p}}(\R^n_+)}\|V\|_{L^{p+1}(\R^n_+)}=0.
\end{equation*}

Moreover, by~\eqref{eq:geo:source-convergence} and~\eqref{eq:geo:profile-energy-identity},
\begin{equation*}
 \lim_{s\nearrow1}\|U_s\|_{s,\R^n_+}^2
 =\lim_{s\nearrow1}\|U_s\|_{L^{p+1}(\R^n_+)}^{p+1}
 =\int_{\R^n_+} V^{p+1}\,d x .
\end{equation*}

Recalling Lemma~\ref{lem:classical-profile-decay}, we know that~$V$
solves~$-\Delta V+V=V^p$ in~$\R^n$, from which we obtain that
\begin{equation*}
 \int_{\R^n_+}(|\nabla V|^2+V^2)\,d x=\int_{\R^n_+} V^{p+1}\,d x.
\end{equation*}
Gathering these pieces of information and recalling~\eqref{eq:geo:fixed-profile-limits}, we conclude that
\begin{equation*}
  \begin{split}
 &\lim_{s\nearrow1}\|U_s-V\|_{s,\R^n_+}^2
 =\lim_{s\uparrow1}\Big(\|U_s\|_{s,\R^n_+}^2+\|V\|_{s,\R^n_+}^2-2(U_s,V)_{s,\R^n_+}\Big)\\
 &\quad= \int_{\R^n_+} V^{p+1}\,d x+\int_{\R^n_+} V^{p+1}\,d x-2\int_{\R^n_+} V^{p+1}\,d x=0,
 \end{split}
\end{equation*} as desired.
\end{proof}

We can complete the proof of Proposition~\ref{prop:positive-coefficient}
by combining
the profile limits and the bounds over~$\mathcal A_R$ in
Lemmata~\ref{lem:geo:fixed-tails} and~\ref{lem:geo:normalized-tails}.

\begin{proof}[Proof of Proposition~\ref{prop:positive-coefficient}]
Let~$\sigma\in\big(\frac12,1\big)$ and~$R_0$ be as in
Lemma~\ref{lem:geo:normalized-tails}, and take~$R\geq\max\{R_0,8\}$.
Recalling the definitions in~\eqref{eq:geo:normalized-pair-measure} and~\eqref{eq:geo:shape-comparison-form},
\begin{equation}\label{eq:geo:coefficient-integral-split}
\begin{split}
 &B_s(U_s)-B_s(V)\\
 &\quad=\frac{c_{n,s}(n+2s)}8
 \iint_{Q_{\R^n_+}\setminus\mathcal A_R}
 \frac{(U_s(x)-U_s(y))^2-(V(x)-V(y))^2}{|x-y|^{n+2s}}
 A(x,y)\,d x\,d y\\
 &\qquad+\frac{c_{n,s}(n+2s)}8
 \iint_{\mathcal A_R}
 \frac{(U_s(x)-U_s(y))^2-(V(x)-V(y))^2}{|x-y|^{n+2s}}
 A(x,y)\,d x\,d y.
\end{split}
\end{equation}
Now, by~\eqref{aggAGGfyuwtgfejw09876543}, we have that,
for every~$(x,y)\in Q_{\R^n_+}\setminus\mathcal A_R$,
\begin{equation*}
 |A(x,y)|\leq |x|+|y|\leq R.
\end{equation*}
Thus, using the identity
\begin{equation*}
\begin{split}
 &(U_s(x)-U_s(y))^2-(V(x)-V(y))^2\\
 &\quad=\Big((U_s-V)(x)-(U_s-V)(y)\Big)
        \Big((U_s+V)(x)-(U_s+V)(y)\Big)
\end{split}
\end{equation*}
and the Cauchy--Schwarz inequality, we obtain
\begin{equation}\label{eq:geo:coefficient-comparison}
\begin{split}
 &\left|\frac{c_{n,s}(n+2s)}8
 \iint_{Q_{\R^n_+}\setminus\mathcal A_R}
 \frac{(U_s(x)-U_s(y))^2-(V(x)-V(y))^2}{|x-y|^{n+2s}}
 A(x,y)\,d x\,d y\right|\\
 &\quad\leq\frac{n+2s}{4}R
 \left(\frac{c_{n,s}}2\iint_{Q_{\R^n_+}}
 \frac{|(U_s-V)(x)-(U_s-V)(y)|^2}{|x-y|^{n+2s}}\,d x\,d y\right)^{\frac12}\\
 &\qquad\qquad\times\left(\frac{c_{n,s}}2\iint_{Q_{\R^n_+}}
 \frac{|(U_s+V)(x)-(U_s+V)(y)|^2}{|x-y|^{n+2s}}\,d x\,d y\right)^{\frac12}\\
 &\quad\leq CR\|U_s-V\|_{s,\R^n_+}
       \big(\|U_s\|_{s,\R^n_+}+\|V\|_{s,\R^n_+}\big).
\end{split}
\end{equation}
Moreover, Lemma~\ref{lem:geo:strong-energy}
and~\eqref{eq:geo:fixed-profile-limits} give that, for~$s$ sufficiently close to~$1$,
\begin{equation*}
 \|U_s\|_{s,\R^n_+}+\|V\|_{s,\R^n_+}
 \leq\|U_s-V\|_{s,\R^n_+}+2\|V\|_{s,\R^n_+}\leq C.
\end{equation*}
Consequently, we deduce from~\eqref{eq:geo:coefficient-comparison}
and Lemma~\ref{lem:geo:strong-energy} that
\begin{equation}\label{eq:geo:coefficient-local-limit}
 \lim_{s\nearrow1}\left|\frac{c_{n,s}(n+2s)}8
 \iint_{Q_{\R^n_+}\setminus\mathcal A_R}
 \frac{(U_s(x)-U_s(y))^2-(V(x)-V(y))^2}{|x-y|^{n+2s}}
 A(x,y)\,d x\,d y\right|=0.
\end{equation}

Next, by~\eqref{aggAGGfyuwtgfejw09876543} and Lemmata~\ref{lem:geo:fixed-tails} and~\ref{lem:geo:normalized-tails},
we have that
\begin{equation*}
\begin{split}
 &\left|\frac{c_{n,s}(n+2s)}8
 \iint_{\mathcal A_R}
 \frac{(U_s(x)-U_s(y))^2-(V(x)-V(y))^2}{|x-y|^{n+2s}}
 A(x,y)\,d x\,d y\right|\\
 &\quad\leq\frac{n+2s}{4}\,\frac{c_{n,s}}2
 \iint_{\mathcal A_R}(1+|x|+|y|)
 \frac{(U_s(x)-U_s(y))^2+(V(x)-V(y))^2}{|x-y|^{n+2s}}\,d x\,d y\\
 &\quad\leq C\left(R^{1-2\sigma}+e^{-\frac{aR}{C}}\right),
\end{split}
\end{equation*}
where~$C$ is independent of~$s$ and~$R$.

Combining this with~\eqref{eq:geo:coefficient-integral-split},
and~\eqref{eq:geo:coefficient-local-limit}, we obtain
\begin{equation*}
 0\leq\limsup_{s\nearrow1}|B_s(U_s)-B_s(V)|
 \leq C\left(R^{1-2\sigma}+e^{-\frac{aR}{C}}\right).
\end{equation*}
Since~$\sigma>\frac12$, letting~$R\to+\infty$ gives
\begin{equation*}
 \lim_{s\nearrow1}|B_s(U_s)-B_s(V)|=0.
\end{equation*}

Thus, recalling that~$a_s=B_s(U_s)$ and using~\eqref{eq:geo:fixed-shape-limit},
\begin{equation*}
 \lim_{s\nearrow1}a_s
 =\lim_{s\nearrow1}\big(B_s(U_s)-B_s(V)\big)
     +\lim_{s\nearrow1}B_s(V)
 =\int_{\R^n_+}\partial_nV(x)\big(x'\cdot\nabla'V(x)\big)\,d x=a_1.
\end{equation*}

Now, thanks to Lemma~\ref{lem:classical-profile-decay}, we know that~$V$ is radial, therefore for~$x\ne0$ we have
$$
 \nabla V(x)=\partial_nV(|x|e_n)\frac{x}{|x|} $$ 
and thus $$ \partial_nV(x)\big(x'\cdot\nabla'V(x)\big)
 =\big(\partial_nV(|x|e_n)\big)^2\frac{x_n|x'|^2}{|x|^2}.
$$
Consequently, changing variables~$x:=r\theta$ and~$(|\theta'|, \theta_n)=(\sin\varphi, \cos\varphi)$, we find
\begin{equation*}
\begin{split}
 a_1&=\int_0^{+\infty} r^n\big(\partial_nV(re_n)\big)^2\,d r
       \int_{\mathbb S^{n-1}\cap\{\theta_n>0\}}
                         \theta_n|\theta'|^2\,d\theta\\
 &=|\mathbb S^{n-2}|\int_0^{+\infty} r^n\big(\partial_nV(re_n)\big)^2\,d r
       \int_0^{\frac\pi2}\cos\varphi\sin^n\varphi\,d\varphi\\
 &=\frac{|\mathbb S^{n-2}|}{n+1}
       \int_0^{+\infty} r^n\big(\partial_nV(re_n)\big)^2\,d r>0.
\end{split}
\end{equation*}
This completes the proof of Proposition~\ref{prop:positive-coefficient}.
\end{proof}

\appendix

\section{Numerical positivity and lack of monotonicity for~$a_s$}
\label{app:numerical-curvature}

\begin{figure}[h]
\centering
\begin{tikzpicture}[x=23cm,y=.010cm,font=\footnotesize]
\definecolor{coeffblue}{RGB}{23,82,125}
\foreach \y in {0,100,200,300,400,500}{
  \draw[black!16] (.50,\y)--(1.00,\y);
  \node[left] at (.50,\y) {$\y$};
}
\draw[black!65] (.50,0)--(1.00,0);
\foreach \x/\lab in {.50/0.5,.60/0.6,.70/0.7,.80/0.8,.90/0.9,1/1.0}{
  \draw[black!65] (\x,0)-- ++(0,-.5mm);
  \node[below=3pt] at (\x,0) {$\lab$};
}
\node[anchor=south west] at (.50,505) {Approximation of $a_s$ for $n=3$, $p=3/2$};
\node[below=18pt] at (.75,0) {Fractional order $s$};
\draw[coeffblue!65,line width=.7pt] (0.520000000,445.914920000)
 .. controls (0.530000000,355.886687167) and (0.540000000,262.243038159) .. (0.550000000,238.614970000)
 .. controls (0.566666667,199.234856402) and (0.583333333,183.506247249) .. (0.600000000,172.158380000)
 .. controls (0.616666667,160.810512751) and (0.633333333,154.989459283) .. (0.650000000,149.275490000)
 .. controls (0.666666667,143.561520717) and (0.683333333,139.597188160) .. (0.700000000,135.571670000)
 .. controls (0.716666667,131.546151840) and (0.733333333,128.165730092) .. (0.750000000,124.776940000)
 .. controls (0.766666667,121.388149908) and (0.783333333,118.260965639) .. (0.800000000,115.169800000)
 .. controls (0.816666667,112.078634361) and (0.833333333,109.115729302) .. (0.850000000,106.207550000)
 .. controls (0.866666667,103.299370698) and (0.883333333,100.475350061) .. (0.900000000,97.708440000)
 .. controls (0.916666667,94.941529939) and (0.933333333,92.251337836) .. (0.950000000,89.597040000)
 .. controls (0.960000000,88.004461299) and (0.970000000,86.440224583) .. (0.980000000,84.892190000);
\foreach \x/\y in {0.52/445.91492 ,0.55/238.61497 ,0.6/172.15838 ,0.65/149.27549 ,0.7/135.57167 ,0.75/124.77694 ,0.8/115.16980 ,0.85/106.20755 ,0.9/97.70844 ,0.95/89.59704 ,0.98/84.89219}
  \fill[coeffblue] (\x,\y) circle[radius=1.8pt];
\foreach \x/\y in {.52/435.77884,.55/233.35966,.60/168.55391,.65/146.37614,
 .70/133.18846,.75/122.85613,.80/113.66429,.85/105.06791,
 .90/96.87525,.95/89.01893,.98/84.44587}
  \draw[orange!75!black,line width=.65pt] (\x,\y) ++(-2.4pt,-2.4pt) -- ++(4.8pt,4.8pt)
  (\x,\y) ++(-2.4pt,2.4pt) -- ++(4.8pt,-4.8pt);
\fill[coeffblue] (.781,445) circle[radius=1.8pt];
\node[right=4pt] at (.781,445) {Gaussian approximation (9 widths)};
\draw[orange!75!black,line width=.65pt] (.781,414) ++(-2.4pt,-2.4pt) -- ++(4.8pt,4.8pt)
 (.781,414) ++(-2.4pt,2.4pt) -- ++(4.8pt,-4.8pt);
\node[right=4pt] at (.781,414) {Lattice approximation};
\draw[black,line width=.8pt,fill=white] (.781,383) circle[radius=2pt];
\node[right=4pt] at (.781,383) {Classical endpoint};
\draw[black,line width=.8pt,fill=white] (1,81.71159) circle[radius=2pt];
\end{tikzpicture}
\caption{Numerical simulation for $n=3$, $p=3/2$.
Dots show the Gaussian approximations of~$a_s$,
and crosses show an independent lattice calculation.
The open circle is the computed classical value $a_1\simeq81.71$.
The curve is a smooth interpolation through the dots, used only as a guide to the eye.}
\label{fig:num-coefficient}
\end{figure}
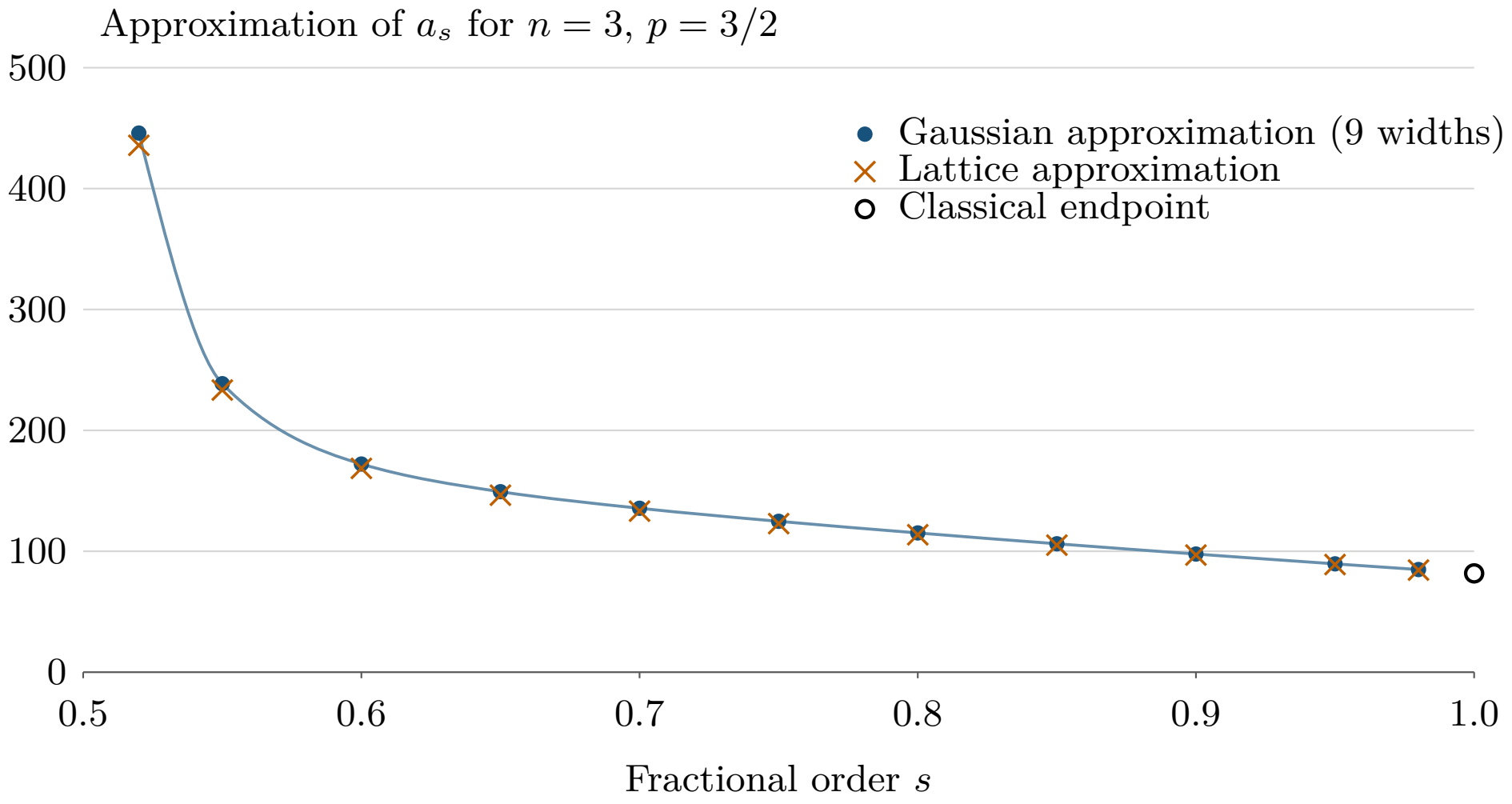

In view of assumption~\eqref{ASSasnewzero}, an interesting open question is to establish whether or not~$a_s\ne0$ for all~$s\in(1/2,1)$.
To this end, we point out that
a numerical approximation of~$U_s$ can be obtained
using Gaussian sums.
Figure~\ref{fig:num-coefficient} shows eleven
numerical estimates of~$a_s$ when~$n=3$ and~$p=3/2$, giving a heuristic indication that~$a_s$ is positive in this case.
For comparison, the crosses show a second computation on a regular three-dimensional grid.
In this calculation, the solution is approximated by its values at the grid points,
and the integral in~\eqref{eq:intro-curvature-coefficient}
is evaluated after interpolating those values.

In light of Figure~\ref{fig:num-coefficient}, it is tempting to conjecture that~$a_s$ is monotone decreasing for~$s\in(1/2,1)$.

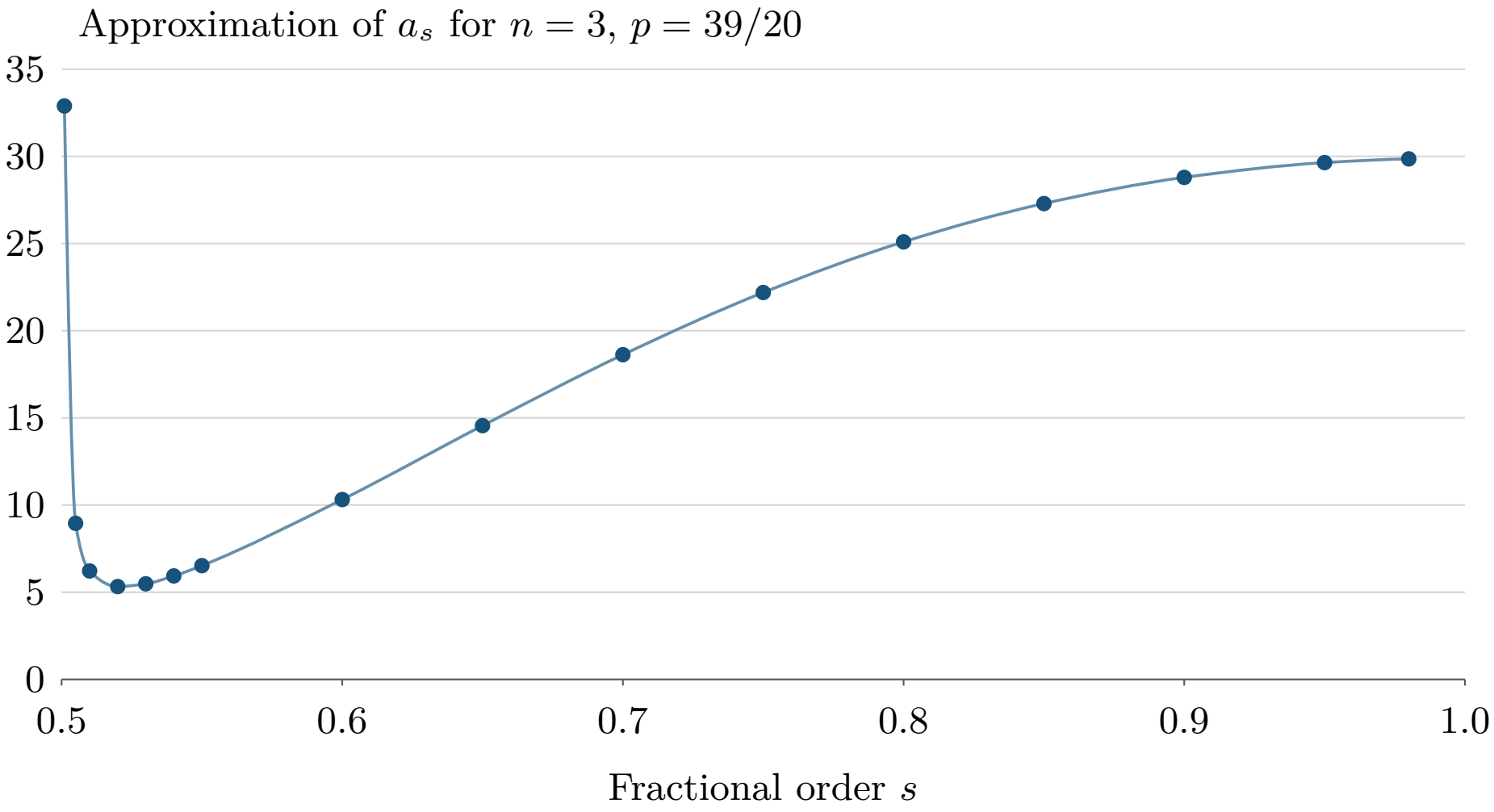
\begin{figure}[h]
\centering
\begin{tikzpicture}[x=23cm,y=.1428571429cm,font=\footnotesize]
\definecolor{coeffblue}{RGB}{23,82,125}
\foreach \y in {0,5,10,15,20,25,30,35}{
  \draw[black!16] (.50,\y)--(1,\y);
  \node[left] at (.50,\y) {$\y$};
}
\draw[black!65] (.50,0)--(1,0);
\foreach \x/\lab in {.50/0.5,.60/0.6,.70/0.7,.80/0.8,.90/0.9,1/1.0}{
  \draw[black!65] (\x,0)-- ++(0,-.5mm);
  \node[below=3pt] at (\x,0) {$\lab$};
}
\node[anchor=south west] at (.50,35.4) {Approximation of $a_s$ for $n=3$, $p=39/20$};
\node[below=18pt] at (.75,0) {Fractional order $s$};
\draw[coeffblue!65,line width=.7pt] (0.501000000,32.890730000)
 .. controls (0.502333333,21.689228963) and (0.503666667,10.331132265) .. (0.505000000,8.953690000)
 .. controls (0.506666667,7.231887169) and (0.508333333,6.500872638) .. (0.510000000,6.222130000)
 .. controls (0.513333333,5.664644725) and (0.516666667,5.326490000) .. (0.520000000,5.326490000)
 .. controls (0.523333333,5.326490000) and (0.526666667,5.406527527) .. (0.530000000,5.484620000)
 .. controls (0.533333333,5.562712473) and (0.536666667,5.765972804) .. (0.540000000,5.936500000)
 .. controls (0.543333333,6.107027196) and (0.546666667,6.310855868) .. (0.550000000,6.525960000)
 .. controls (0.566666667,7.601480661) and (0.583333333,8.982812347) .. (0.600000000,10.316990000)
 .. controls (0.616666667,11.651167653) and (0.633333333,13.172091462) .. (0.650000000,14.556020000)
 .. controls (0.666666667,15.939948538) and (0.683333333,17.357160223) .. (0.700000000,18.624080000)
 .. controls (0.716666667,19.890999777) and (0.733333333,21.123010632) .. (0.750000000,22.190500000)
 .. controls (0.766666667,23.257989368) and (0.783333333,24.262440682) .. (0.800000000,25.096420000)
 .. controls (0.816666667,25.930399318) and (0.833333333,26.698555065) .. (0.850000000,27.292990000)
 .. controls (0.866666667,27.887424935) and (0.883333333,28.432788665) .. (0.900000000,28.793910000)
 .. controls (0.916666667,29.155031335) and (0.933333333,29.479017618) .. (0.950000000,29.641480000)
 .. controls (0.960000000,29.738957429) and (0.970000000,29.821554833) .. (0.980000000,29.856570000);
\foreach \x/\y in {0.501/32.89073,0.505/8.95369,0.51/6.22213,0.52/5.32649,0.53/5.48462,0.54/5.93650,0.55/6.52596,0.6/10.31699,0.65/14.55602,0.7/18.62408,0.75/22.19050,0.8/25.09642,0.85/27.29299,0.9/28.79391,0.95/29.64148,0.98/29.85657}
  \fill[coeffblue] (\x,\y) circle[radius=1.8pt];

\end{tikzpicture}
\caption{Numerical simulation for $n=3$, $p=39/20$.
Dots show the sixteen Gaussian approximations of~$a_s$.
The curve is a smooth interpolation through the dots, used only as a guide to the eye.}
\label{fig:reversal}
\end{figure}

However,
Figure~\ref{fig:reversal} considers
the case~$n=3$ and~$p=39/20$,
accounts for sixteen computed values
of the Gaussian approximation of~$a_s$,
and
suggests that, in general, $a_s$ is not monotone.

\section{Proof of Lemma~\ref{lem:exterior-orthogonality}}\label{app:energy-space-proof}

\begin{proof}[Proof of Lemma~\ref{lem:exterior-orthogonality}]
We first prove the decomposition and orthogonality. We then prove that~$Y_D$ and~$V_D$ are complete, from which the completeness of~$\XX_s(D)$ follows.

For every $u\in\XX_s(D)$, its restriction $u|_D$ belongs to $H^s(D)$.
By Lemma~\ref{lem:canonical-completion}, we have that~$N_D(u|_D)\in Y_D$, while~$u-N_D(u|_D)$ vanishes in~$D$ and belongs to~$V_D$. Thus
\begin{equation*}
 u=N_D(u|_D)+\big(u-N_D(u|_D)\big)\in Y_D+V_D .
\end{equation*}
Also, for every $v\in H^s(D)$ and $w\in V_D$, we use
\eqref{eq:fa:zero-average} to compute
\begin{equation}\label{eq:fa:completion-orthogonality}
 (N_Dv,w)_{s,D}
 =c_{n,s}\int_{\R^n\setminus D}w(z)
   \left(\int_D\frac{N_Dv(z)-v(y)}{|z-y|^{n+2s}}\,d y\right)\,d z=0 .
\end{equation}
In particular, $Y_D\cap V_D=\{0\}$, so the decomposition is unique.

We now prove that $Y_D$ is complete. For every $v\in H^s(D)$, we have that
\begin{equation}\label{bvwkeg4yi365748392okfbjkSDFGHJ}
 \|v\|_{L^2(D)}^2+[v]_{s,D}^2\leq\|N_Dv\|_{s,D}^2 .
\end{equation}

Moreover, we take an extension~$\widetilde v\in H^s(\R^n)$
with~$\widetilde v|_D=v$ and
\begin{equation}\label{cjnekwfgi374567ubjkewf}
 \|\widetilde v\|_{H^s(\R^n)}^2\leq C_D\|v\|_{H^s(D)}^2 .
\end{equation}
For bounded $D$, one can take the Sobolev extension provided by~\cite[Theorem~5.4]{DNPV2012}, while if~$D=\R^n_+$, one can take the even extension.

By the minimizing property~\eqref{eq:fa:minimizing-extension} and~\eqref{cjnekwfgi374567ubjkewf},
\begin{equation*}
 \|N_Dv\|_{s,D}^2
 \leq\|\widetilde v\|_{s,D}^2
 \leq C_s\|\widetilde v\|_{H^s(\R^n)}^2
 \leq C_D\|v\|_{H^s(D)}^2 .
\end{equation*}
Combining this with~\eqref{bvwkeg4yi365748392okfbjkSDFGHJ}, we obtain that
\begin{equation}\label{eq:fa:completion-equivalence}
 C_D^{-1}\|v\|_{H^s(D)}^2\leq\|N_Dv\|_{s,D}^2
 \leq C_D\|v\|_{H^s(D)}^2 ,
\end{equation}
where $C_D\geq1$ may depend on~$n$, $s$ and~$D$.

Let now~$(u_j)$ be a Cauchy sequence in $Y_D$. Then, $u_j=N_Dv_j$ for some~$v_j\in H^s(D)$.
Applying \eqref{eq:fa:completion-equivalence} to $v_j-v_k$, we obtain
\begin{equation*}
\|v_j-v_k\|_{H^s(D)}^2\leq C_D\|N_Dv_j-N_Dv_{k}\|_{s,D}^2
=C_D\|u_j-u_k\|_{s,D}^2 .
\end{equation*}
This entails that~$(v_j)$ is a Cauchy sequence in~$H^s(D)$, therefore there exists~$v\in H^s(D)$ such that~$v_j$ converges to~$v$ in~$H^s(D)$.

Furthermore, applying the upper bound in \eqref{eq:fa:completion-equivalence},
\begin{equation*}
 \|u_j-N_Dv\|_{s,D}^2
 =\|N_D(v_j-v)\|_{s,D}^2
 \leq C_D\|v_j-v\|_{H^s(D)}^2 .
\end{equation*}
Consequently,
\begin{equation*}
 \lim_{j\to+\infty}\|u_j-N_Dv\|_{s,D}=0 .
\end{equation*}
Since $N_Dv\in Y_D$, this proves the completeness of $Y_D$.

We next prove that $V_D$ is complete. If $w=0$ in $D$, then
\begin{equation*}
 \|w\|_{s,D}^2
 =c_{n,s}\int_{\R^n\setminus D}|w(z)|^2
\int_D \frac{1}{|z-y|^{n+2s}}\,d y\,d z .
\end{equation*}
This entails that~$V_D$ is isometric to the weighted space
\begin{equation*}
 L^2\left(\R^n\setminus D,\,
 c_{n,s}\left(\int_D\frac{1}{|z-y|^{n+2s}}\,d y\right)\,d z\right),
\end{equation*} hence the completeness of~$V_D$ follows from
the completeness of this~$L^2$ space.
\end{proof}

\section{Two standard lemmata}\label{app:standard-lemmas}
We give proofs of two standard facts to keep the paper self-contained.

\subsection{Perturbations of operators on projected subspaces}

Given a Hilbert space~$\mathcal H$ and a projection~$P$ on~$\mathcal H$, we use the notation
$$P\mathcal H:=\{Pv:v\in\mathcal H\}.$$

\begin{lemma}\label{lem:inverse-perturbation}
Let $\mathcal H$ be a Hilbert space, let~$P$, $Q$ be orthogonal projections
on~$\mathcal H$, and let~$L$, $M:\mathcal H\to\mathcal H$ be
self-adjoint operators such that
\begin{equation}\label{eq:inverse-operator-bounds}
 \|L\|_{\mathrm{op}}+\|M\|_{\mathrm{op}}\leq B,
\end{equation}
for some~$B>0$.

Suppose that~$PL:P\mathcal H\to P\mathcal H$ is invertible with
\begin{equation}\label{eq:inverse-initial-bound}
 \big\|(PL|_{P\mathcal H})^{-1}\big\|_{\mathrm{op}}\leq C_0,
\end{equation} for some~$C_0>0$.

Then, there exist $d_0$, $C>0$, depending only on~$B$ and~$C_0$, such that
if
\begin{equation}\label{eq:reduction-inverse-smallness}
 \|P-Q\|_{\mathrm{op}}+\|L-M\|_{\mathrm{op}}\leq d_0
\end{equation}
then $QM:Q\mathcal H\to Q\mathcal H$ is invertible and
\begin{equation}\label{eq:inverse-conclusion}
 \big\|(QM|_{Q\mathcal H})^{-1}\big\|_{\mathrm{op}}\leq C.
\end{equation}
\end{lemma}

\begin{proof}
Let $v\in Q\mathcal H$ 
and set~$t:= v-Pv$.
Since~$Qv=v$ and~$Pv\in P\mathcal H$, we have that~$ t=(Q-P)v$. Therefore, by~\eqref{eq:inverse-initial-bound},
\begin{equation}\label{eq:fr:inverse-decomposition}
 \|t\|\leq \|P-Q\|_{\mathrm{op}}\|v\|
\qquad{\mbox{and}}\qquad
\|Pv\|\le  C_0\|PL(Pv)\|.\end{equation}

Now, 
\begin{equation}\label{eq:reduction-inverse-identity}
 PL(Pv)=PQMv+P(I-Q)Mv+P(L-M)v-PLt.
\end{equation}
Since $P(I-Q)=(P-Q)(I-Q)$, using~\eqref{eq:inverse-operator-bounds},
and~\eqref{eq:fr:inverse-decomposition}, we get
\begin{equation}\label{eq:fr:inverse-terms}
  \begin{split}
& \|PQMv\|\leq\|QMv\|,\\
& \|P(I-Q)Mv\|\leq  \|P-Q\|_{\mathrm{op}}\|M\|_{\mathrm{op}}\|v\|\leq 
B\|P-Q\|_{\mathrm{op}}\|v\|,\\
& \|P(L-M)v\|\leq \|L-M\|_{\mathrm{op}}\|v\|,\\
{\mbox{and }}\qquad & \|PLt\|\leq\|L\|_{\mathrm{op}}\|t\|\leq B\|P-Q\|_{\mathrm{op}}\|v\|.
 \end{split}
\end{equation}
These bounds, together with~ \eqref{eq:fr:inverse-decomposition}
and~\eqref{eq:reduction-inverse-identity}, give that
\begin{equation}\label{cbxneywyuwrwtr78432}\begin{split}&
 \|v\|\leq\|Pv\|+\|t\|
 \\&\leq C_0\|QMv\|+\Big(\|P-Q\|_{\mathrm{op}}+C_0\left(2B\|P-Q\|_{\mathrm{op}}+\|L-M\|_{\mathrm{op}}\right)\Big)\|v\|.
 \end{split}
\end{equation}


We now choose 
$$d_0:= \frac1{2(1+C_0(2B+1))}.$$ 
If $ \|P-Q\|_{\mathrm{op}}+\|L-M\|_{\mathrm{op}}\leq d_0$, 
we infer from~\eqref{cbxneywyuwrwtr78432} that
\begin{equation}\label{eq:reduction-inverse-absorption}
 \|v\|\leq 2C_0\|QMv\|.
\end{equation}
Thus, 
$T:= QM|_{Q\mathcal H}:Q\mathcal H\to Q\mathcal H$ is injective,
and $T(Q\mathcal H)$ is closed. Since $M$ is self-adjoint, we have that,
for every~$v$, $w\in Q\mathcal H$,
$$
(Tv,w)=(Mv,w)=(v,Mw)=(v,Tw) $$ and
$$ \{w\in Q\mathcal H:(Tv,w)=0\text{ for every }v\in Q\mathcal H\}
=\{w\in Q\mathcal H:Tw=0\}=\{0\}.
$$ This shows that the
closed subspace~$T(Q\mathcal H)$ has zero orthogonal
complement in~$Q\mathcal H$, so~$T(Q\mathcal H)=Q\mathcal H$.
In light of these observation~\eqref{eq:inverse-conclusion} follows from~\eqref{eq:reduction-inverse-absorption} by taking~$C:=2C_0$.
\end{proof}

\subsection{Moments of surface measure on the sphere}

\begin{lemma}\label{lem:geo:angular-moments}
For every $i$, $j\in\{1,\ldots,n\}$, 
\begin{equation}\label{eq:geo:angular-moments}
 \int_{\mathbb S^{n-1}}\theta_i\theta_j\,d\theta=\frac{|\mathbb S^{n-1}|}n\delta_{ij}
\end{equation} and,
for every $i$, $j$, $k$, $l\in\{1,\ldots,n\}$,
\begin{equation}\label{eq:geo:angular-fourth}
 \int_{\mathbb S^{n-1}}\theta_i\theta_j\theta_k\theta_l\,d\theta
 =\frac{|\mathbb S^{n-1}|}{n(n+2)}
 (\delta_{ij}\delta_{kl}+\delta_{ik}\delta_{jl}+\delta_{il}\delta_{jk}).
\end{equation}
\end{lemma}

\begin{proof} For every~$\theta=(\theta_1,\dots,\theta_n)\in\mathbb S^{n-1}$, let
$$P(\theta):= \prod_{i=1}^n\theta_i^{m_i}.$$ Let $e_i$ be the $i$th coordinate vector in $\R^n$. The orthogonal matrix
$S_i:= I_n-2e_i e_i^{\mathsf T}$ preserves surface measure and
changes the sign of $\theta_i$. Therefore, substituting~$S_i\theta$ for~$\theta$ we get
\begin{equation*}
 \int_{\mathbb S^{n-1}}P(\theta)\,d\theta
 =(-1)^{m_i}\int_{\mathbb S^{n-1}}P(\theta)\,d\theta .
\end{equation*}
The integral is therefore zero whenever any $m_i$ is odd. 

Moreover, for $i\ne j$,
the orthogonal matrix $P_{ij}:= I_n-(e_i-e_j)(e_i-e_j)^{\mathsf T}$
exchanges the $i$th and $j$th coordinates. The substitution thus~$\theta=P_{ij}\omega$ gives
\begin{equation*}
 \int_{\mathbb S^{n-1}}\theta_i^2\,d\theta=
 \int_{\mathbb S^{n-1}}\omega_j^2\,d\omega.
\end{equation*}
As a result,
\begin{equation*}
 n\int_{\mathbb S^{n-1}}\theta_1^2\,d\theta
   =\int_{\mathbb S^{n-1}}\sum_{i=1}^n\theta_i^2\,d\theta=|\mathbb S^{n-1}|.
\end{equation*}
These observations entail \eqref{eq:geo:angular-moments}, as desired.

To prove~\eqref{eq:geo:angular-fourth}, one has to consider
\begin{equation*}
 b_4:= \int_{\mathbb S^{n-1}}\theta_1^4\,d\theta
 \qquad\text{and}\qquad
 b_{22}:= \int_{\mathbb S^{n-1}}\theta_1^2\theta_2^2\,d\theta .
\end{equation*}
Rotate the first two coordinates through $\pi/4$ and use the vanishing
of the odd terms to obtain
\begin{equation*}
 b_4=\frac14\int_{\mathbb S^{n-1}}(\theta_1+\theta_2)^4\,d\theta
     =\frac14(2b_4+6b_{22}).
\end{equation*}
Thus $b_4=3b_{22}$. Consequently, integrating the identity
$$1=\left(\sum_{i=1}^n\theta_i^2\right)^2,$$ we get  
\begin{equation}\label{eq:fg:angular-moment-constants}
 |\mathbb S^{n-1}|=nb_4+n(n-1)b_{22}=n(n+2)b_{22}.
\end{equation}
For two distinct pairs of equal indices, precisely one product of
Kronecker deltas in~\eqref{eq:geo:angular-fourth} equals one. For four
equal indices all three equal one. These values give $b_{22}$ and $b_4$,
respectively, as required.
\end{proof}

\section*{The story of this paper}
The authors started working on this paper
on 16 September 2011, at 5.30 PM, on the occasion\footnote{See
\url{https://umi2011.dm.unibo.it/docs/congrumi11_programma.pdf}.}
of the {\em XIX Congresso dell'Unione Matematica Italiana}, Bologna.
The recent results in~\cite{AudritoFelipeNavarroRosOton2023,DMV2026,DipierroRosOtonValdinociWeidner2025} paved the way for this paper, and the design of
a theory building architecture by Joaquim Serra
for LLM models 
was helpful
to quickly develop and review the details of some calculations (the AI-assisted component needed, however, very significant
human intervention).

\vfill
\end{document}